\documentclass[a4paper, 10pt,  reqno]{amsart}
\usepackage[margin=1.2in]{geometry}
\usepackage{amsmath,amssymb,amscd,amsthm,amsxtra, esint, comment}
\usepackage{mathtools} 
\usepackage{mhequ}
\usepackage{microtype} 
\usepackage{cprotect} 
\usepackage{enumitem} 

\usepackage{subcaption}

\usepackage{tikz}
\usepackage{ifthen}
\usepackage{mathrsfs} 
\usepackage[colorlinks=true,linkcolor=darkred,citecolor=darkblue]{hyperref}

\usepackage{color} 
\usepackage{ulem}
\usepackage[makeroom]{cancel}

\usetikzlibrary{external}
\usetikzlibrary{calc}
\tikzsetexternalprefix{tikz/}
\ifnum\pdfstrcmp{\jobname}{output}=0
\else
\fi

\setlist[itemize]{itemsep=3pt}

\allowdisplaybreaks[2]

\definecolor{gr}{rgb}   {0.,   0.69,   0.23 }
\definecolor{bl}{rgb}   {0.,   0.5,   1. }
\definecolor{mg}{rgb}   {0.85,  0.,    0.85}
\definecolor{yl}{rgb}   {0.8,  0.7,   0.}
\definecolor{or}{rgb}  {0.7,0.2,0.2}

\definecolor{darkred}{rgb}{0.7, 0.0, 0.0}
\definecolor{darkblue}{rgb}{0, 0.0, 0.7}

\newcommand{\VVert}[1]{{\left\vert\kern-0.35ex \left\vert\kern-0.35ex \left \vert #1 
    \right\vert\kern-0.35ex \right\vert\kern-0.35ex \right\vert}} 

\usepackage{etoolbox}

\makeatletter

\renewcommand{\contentsnamefont}{\normalfont\bfseries}
\patchcmd{\@starttoc}
  {\centering\contentsnamefont}
  {\raggedright\contentsnamefont}
  {}{}

\renewcommand{\l@section}{%
  \@tocline{1}{6pt}{0pt}{}{%
    \bfseries
    \def\@tocpagenum##1{\hss\bfseries ##1}%
  }%
}

\renewcommand{\l@subsection}{%
  \@tocline{2}{0pt}{2pc}{5pc}{}%
}

\patchcmd{\@tocline}
  {\hfil\hbox to\@pnumwidth{\@tocpagenum{#7}}}
  {\ifnum#1=2\space\dotfill\else\hfil\fi
   \hbox to\@pnumwidth{\@tocpagenum{#7}}}
  {}{}

\renewcommand{\tocsection}[3]{%
  \indentlabel{\@ifnotempty{#2}{\ignorespaces#1 #2\quad}}#3%
}

\makeatother

\usepackage{etoolbox}

\makeatletter
\patchcmd{\abstract}
  {\item[\hskip\labelsep\scshape\abstractname.]}
  {\item[]\noindent{\normalfont\bfseries\normalsize\abstractname}\par
\nobreak\smallskip\noindent\ignorespaces}
  {}{}
\makeatother

\usepackage{orcidlink}

\makeatletter

\renewcommand{\@setauthors}{%
  \par\vspace{2.5em}%
  \begingroup
    \parindent=0pt
    \leftskip=3pc
    \rightskip=3pc

    {\normalfont\bfseries\large
      \noindent
      \begingroup
        \def\and{\unskip,\space}%
        \authors
      \endgroup
      \par
    }

    \vspace{0.6em}

    {\normalfont\footnotesize
      \def\author##1{}%
      \def\address##1##2{%
        \par\noindent
        \textsuperscript{##1}\enspace
        ##2\unskip.\space
      }%
      \def\email##1##2{%
        Email: \texttt{##2}\par
      }%
      \addresses
    }%
  \endgroup
  \global\let\addresses\@empty
}

\makeatother

\usepackage{etoolbox}

\date{\today}

\makeatletter

\apptocmd{\@settitle}{%
  \par\vspace{0.6em}
  \begin{center}
    \normalfont\normalsize\@date
  \end{center}
}{}{}

\patchcmd{\@adminfootnotes}
  {\ifx\@empty\@date\else \@footnotetext{\@setdate}\fi}
  {}{}{}

\makeatother

\makeatletter
\patchcmd{\section}
  {\normalfont\scshape\centering}
  {\normalfont\bfseries\centering
   \def\@secnumfont{\bfseries}}
  {}{}
\makeatother

\newtheorem{theorem}{Theorem} [section]

\newtheorem{lemma}[theorem]{Lemma}
\newtheorem{proposition}[theorem]{Proposition}

\newtheorem{corollary}[theorem]{Corollary}

\newtheorem{assumption}[theorem]{Assumption}

\theoremstyle{definition}
\newtheorem*{ackno}{Acknowledgements}
\newtheorem*{aiusage}{AI usage statement}
\newtheorem{remark}[theorem]{Remark}

\numberwithin{equation}{section}
\numberwithin{theorem}{section}

\DeclareMathOperator*{\supp}{supp}

\DeclareMathOperator{\Id}{Id}

\newcommand{\I}{\hspace{0.5mm}\text{I}\hspace{0.5mm}}

\newcommand{\Z}{\mathbb{Z}}
\newcommand{\R}{\mathbb{R}}

\let\Re=\undefined\DeclareMathOperator*{\Re}{Re}
\let\Im=\undefined\DeclareMathOperator*{\Im}{Im}

\let\P= \undefined
\newcommand{\P}{\mathbf{P}}

\newcommand{\E}{\mathbb{E}}

\newcommand{\al}{\alpha}
\newcommand{\be}{\beta}
\newcommand{\dl}{\delta}

\newcommand{\nb}{\nabla}

\newcommand{\Dl}{\Delta}
\newcommand{\eps}{\varepsilon}

\newcommand{\g}{\gamma}

\newcommand{\ld}{\lambda}
\newcommand{\Ld}{\Lambda}
\newcommand{\s}{\sigma}

\newcommand{\ft}{\widehat}

\newcommand{\wt}{\widetilde}
\newcommand{\cj}{\overline}

\newcommand{\too}{\longrightarrow}

\renewcommand{\o}{\omega}
\renewcommand{\O}{\Omega}

\newcommand{\les}{\lesssim}
\newcommand{\ges}{\gtrsim}

\newcommand{\jb}[1]
{\langle #1 \rangle}

\newcommand{\ind}{\mathbf 1}

\newcommand{\M}{\mathcal{M}}

\newcommand{\N}{\mathbb{N}}

\newcommand{\J}{\mathcal{J}}

\newcommand{\PP}{\mathbb{P}}

\newcommand{\C}{\mathbb{C}}

\DeclareMathOperator{\Law}{Law}

\newcommand{\dr}{\theta}
\newcommand{\Dr}{\Theta}

\newcommand{\Ha}{\mathbb{H}_a}

\def\Wick#1{\mathopen{:}#1\mathclose{:}}

\colorlet{symbols}{black}
\colorlet{darkgreen}{green!60!black}
\colorlet{testcolor}{green!60!black}

\def\1{\mathbf{{1}}}

\makeatletter
\def\DeclareSymbol#1#2#3{%
	\expandafter\gdef\csname MH@symb@#1r\endcsname{{\tikzsetnextfilename{symbol#1r}\colorlet{symbols}{darkred}%
	\tikz[baseline=#2,scale=0.15,draw=symbols,line join=round,line cap=round]{#3}}}%
	\expandafter\gdef\csname MH@symb@#1rs\endcsname{\scalebox{0.75}{\tikzsetnextfilename{symbol#1r}\colorlet{symbols}{darkred}%
	\tikz[baseline=#2,scale=0.15,draw=symbols,line join=round,line cap=round]{#3}}}%
	\expandafter\gdef\csname MH@symb@#1rss\endcsname{\scalebox{0.65}{\tikzsetnextfilename{symbol#1r}\colorlet{symbols}{darkred}%
	\tikz[baseline=#2,scale=0.15,draw=symbols,line join=round,line cap=round]{#3}}}%
	\expandafter\gdef\csname MH@symb@#1\endcsname{\tikzsetnextfilename{symbol#1}%
	\tikz[baseline=#2,scale=0.15,draw=symbols,line join=round,line cap=round]{#3}}%
	\expandafter\gdef\csname MH@symb@#1s\endcsname{\scalebox{0.75}{\tikzsetnextfilename{symbol#1}%
	\tikz[baseline=#2,scale=0.15,draw=symbols,line join=round,line cap=round]{#3}}}%
	\expandafter\gdef\csname MH@symb@#1ss\endcsname{\scalebox{0.65}{\tikzsetnextfilename{symbol#1}%
	\tikz[baseline=#2,scale=0.15,draw=symbols,line join=round,line cap=round]{#3}}}%
	}
\def\<#1>{\ifthenelse{\boolean{mmode}}{\mathchoice{\csname MH@symb@#1\endcsname}{\csname MH@symb@#1\endcsname}{\csname MH@symb@#1s\endcsname}{\csname MH@symb@#1ss\endcsname}}{\csname MH@symb@#1\endcsname}}
\makeatother

\tikzset{
	root/.style={circle,fill=testcolor,inner sep=0pt, minimum size=2mm},		
	dot/.style={circle,fill=black,draw=black, solid,inner sep=0pt,minimum size=0.75mm},
	bdot/.style={circle,fill=blue,draw=dblue, solid,inner sep=0pt,minimum size=0.75mm},
	}

\DeclareSymbol{sunset}{-3}{\draw (0,0) circle [x radius = 1.5, y radius = 1]; \draw (-1.5,0) node[dot] {} -- (1.5,0) node[dot] {};}
\DeclareSymbol{tadpole}{-3}{\draw (0,0) circle [x radius = 0.75, y radius = 1]; \draw (0,-1) node[dot] {};}

\makeatletter 
\DeclareRobustCommand*{\act}{%
  \mathbin{\mathpalette\bigcdot@{}}%
}
\DeclareRobustCommand*{\place}{%
  \mathord{\kern0.1em\mathpalette\bigcdot@{}\kern0.1em}%
}
\newcommand*{\bigcdot@scalefactor}{.5}
\newcommand*{\bigcdot@widthfactor}{1.15}
\newcommand*{\bigcdot@}[2]{%
  \sbox0{$#1\vcenter{}$}
  \sbox2{$#1\cdot\m@th$}%
  \hbox to \bigcdot@widthfactor\wd2{%
    \hfil
    \raise\ht0\hbox{%
      \scalebox{\bigcdot@scalefactor}{%
        \lower\ht0\hbox{$#1\bullet\m@th$}%
      }%
    }%
    \hfil
  }%
}
\makeatother

\def\dash{\leavevmode\unskip\kern0.15em\scalebox{0.85}[1]{---}\penalty\exhyphenpenalty\kern0.15em}
\def\slash{\leavevmode\unskip\kern0.15em/\penalty\exhyphenpenalty\kern0.15em}

\let\d\partial

\usetikzlibrary{decorations.markings}

\DeclarePairedDelimiter{\abs}{\lvert}{\rvert}

\begin{document}
\baselineskip = 14pt

\title
{Fluctuations of vortex Gibbs measures}

\author[Martin Hairer]{Martin Hairer\textsuperscript{1}\,\orcidlink{0000-0002-2141-6561}}
\address[1]{EPFL, Switzerland and Imperial College London, UK}
\email{martin.hairer@epfl.ch}

\author[Kihoon Seong]{Kihoon Seong\textsuperscript{2}\,\orcidlink{0009-0000-2783-6076}}
\address[2]{EPFL, Switzerland}
\email{kihoon.seong@epfl.ch}



\begin{abstract}
We prove central limit theorems for vortex Gibbs measures in Ginzburg--Landau theory, thereby developing a fluctuation analysis around an infinite-energy soliton, namely the vortex.  Under two different scaling regimes, we establish radial and angular central limit theorems, two distinct types of fluctuations of the Gibbs measure: in one regime, white-noise fluctuations along the radial direction of the vortex, and in the other, massless free field fluctuations along the angular direction together with a finite-dimensional Gaussian component arising from vortex-center fluctuations. 
We further prove that, despite the coupling between the radial and angular directions, the radial, angular bulk, and vortex-center fluctuations become mutually independent in the limit.
As an intermediate step, we also prove concentration of the measure around the multi-vortex manifold.

\vspace{1em}




\end{abstract}

\maketitle

\vspace{-5.5mm}
\tableofcontents

\section{Introduction}

Topological solitons are central objects in field theories, appearing in various forms such 
as kinks, monopoles, and instantons, all characterized by nontrivial topological structure. 
In two dimensions, complex-valued field theories admit \textit{vortices}, an important class of 
topological solitons, where the phase exhibits a nontrivial winding number. In this paper, we study 
vortex configurations in the Ginzburg--Landau theory and their statistical mechanics, in particular 
concentration and central limit theorems for the associated Gibbs measure at very low temperature.

The problem we are considering has two small parameters: $\eps$ denotes the typical size of the 
soliton, which is adjusted by tuning the relative strengths of the kinetic and potential parts of
the Ginzburg--Landau energy functional. Given $\eps>0$, we then consider the corresponding Gibbs measure
at inverse temperature $\beta_\eps \gg 1$. We will always take $\eps \ll 1$ and furthermore either $\beta_\eps \gg \eps^{-2}$
or $\beta_\eps \gg \eps^{-8}$, depending on the specific result. The way in which a homotopy class
is imposed is by imposing Dirichlet boundary conditions with $|\phi(x)| = 1$ on $x \in \d \Omega$, but having 
a non-zero winding number. Here, $\O \subset \R^2$ is a bounded, simply connected domain with smooth boundary.
Our main results can be summarised in the following loose statement
which will be made precise in Theorems~\ref{THM:1} and~\ref{THM:2}, as well as Remark~\ref{REM:SR} below.

\begin{theorem}\label{THM:0}
The Gibbs measures for Ginzburg--Landau theory restricted to a given homotopy class concentrate around the vortex manifold. In the case of the degree-one vortex on a circular domain, the field $\phi(x)$ under the Gibbs ensemble can be schematically represented as
\begin{align}
\phi(x) \approx u_\eps(x- \be_\eps^{-\frac 12} \mathcal{Z})\Bigl(1+\frac{\eps}{\sqrt{\be_\eps}}\cdot \xi_{\textup{rad}}+\frac{i}{\sqrt{\be_\eps}} \cdot \xi_{\textup{ang}}\Bigr),
\label{CC9}
\end{align}
in the joint limit $\eps\to0$ and $\beta_\eps\to\infty$. Here $u_\eps \approx u_1(\eps^{-1} \place)$ is the degree-one vortex
(but with fixed boundary condition on the unit ball). The Gaussian vector
\begin{align*}
\mathcal {Z}=(Z_1,Z_2), \qquad  Z_j \sim \mathcal{N}(0,\tfrac1{2\pi})
\end{align*}
describes vortex-center fluctuations, while the real-valued generalised random fields 
$\xi_{\mathrm{rad}}$ and $\xi_{\mathrm{ang}}$ denote bulk fluctuations along the radial \textup{(}modulus\textup{)} and angular \textup{(}phase\textup{)} directions of the vortex $u_\eps$, where
\begin{align*}
\Law(\xi_{\textup{rad}})=\textup{white noise}, \qquad  \Law(\xi_{\textup{ang}})=\textup{massless GFF},
\end{align*}
with covariance kernels $\frac 12 \dl(x-y)$ and $(-\Dl)^{-1}(x,y)$, respectively, where $-\Dl$ denotes the Dirichlet Laplacian.
Furthermore, despite the coupling between the radial and angular directions at fixed $\eps>0$, the three fluctuation 
components $\xi_{\textup{rad}}, \xi_{\textup{ang}}$, and $\mathcal{Z}$ become mutually independent in the limit $\eps \to 0$.
\end{theorem}

The main part of the paper is devoted to proving the central limit theorems for the radial and angular fluctuations.  
The reason why these are stated separately is that the corresponding convergence statements refer to two slightly 
different scaling regimes.
In particular we show that, when averaging against a smooth test function, the size 
of the radial fluctuations is much smaller than that of the angular fluctuations, indicating that the radial 
direction is considerably more rigid. 



The presence of these two distinct scaling regimes distinguishes the vortex problem from fluctuation results for solitons in other 
QFT models, such as $\Phi^4$ and sine-Gordon, where the corresponding fluctuations exhibit a single scaling regime. A further 
distinction is that the $\Phi^4$ and sine-Gordon solitons have finite energy, whereas the vortex is an infinite-energy soliton.  
In this sense, our results also develop a fluctuation analysis around an infinite-energy soliton. A key challenge 
is to control the correlations between the radial and angular bulk fluctuations, as well as the vortex-center fluctuations. Since these three effects are coupled, we need to control these interactions to establish central limit theorems in each direction.
As a further outcome of our proofs, we obtain extensions and refinements of stability and spectral results for Ginzburg--Landau vortices, which may be of independent interest in the calculus of variations and PDE.


In Section~\ref{SUBSEC:main results}, we state the main results in a more precise form together with further explanations. In 
Section~\ref{SUBSEC:compare}, we discuss the new aspects of Theorem~\ref{THM:2} compared to previously known fluctuation results 
for other QFT and vortex models.

\subsection{Multi-vortex as infinite energy soliton}\label{SUBSEC:GLtheory}

Given a bounded, simply connected domain $\O \subset \R^2$ with smooth boundary, the Ginzburg--Landau energy 
is given by 
\begin{align}
E_\eps(\phi)= \int_{\O}  \frac 12 |\nb \phi|^2 +\frac{1}{4\eps^2}(1-|\phi|^2 )^2 dx,
\label{GL1}
\end{align}
where $\phi:\Omega \to \mathbb{C}$ and $\varepsilon > 0$ is a small parameter representing the vortex core size. As $\varepsilon \to 0$, the potential energy strongly penalizes deviations of $|\phi|$ from $1$, so that minimizers are nearly $\mathbb{S}^1$-valued. This naturally leads to considering $\mathbb{S}^1$-valued boundary data, for which the energy space $\mathcal{C}$ decomposes into disjoint topological sectors $\mathcal{C}_Q$, determined by the homotopy class (degree) of the boundary maps\footnote{ Here $\mathcal{H}^1(\O;\C)$  denotes the usual first-order Sobolev space, with no boundary condition imposed; see Remark~\ref{REM:trace}. By the trace theorem, every $\phi \in \mathcal{H}^1(\O;\C)$ admits a well-defined boundary trace
$\phi|_{\partial\O}$. For an $\mathbb{S}^1$-valued trace,  its topological degree is well defined. }
\begin{align}
\mathcal{C}\coloneqq \{  \phi \in \mathcal{H}^1(\O; \C):  \phi|_{\partial \O}: \partial \O \to \mathbb{S}^1 \}=\bigsqcup_{Q \in \Z} \mathcal{C}_Q,
\label{homotopy} 
\end{align}
where $\mathcal{C}_Q$ arises from the classification $\pi_1(\mathbb{S}^1)=\mathbb{Z}$
\begin{align}
\mathcal{C}_Q\coloneqq \{\phi \in \mathcal{C}: \deg(\phi|_{
\partial \O})=Q  \}.
\label{TOPDEG}
\end{align}
Here $\textup{deg}(\phi|_{
\partial \O})$ denotes the Brouwer degree, namely the winding number associated with the boundary map 
$\phi|_{\partial \O} : \partial \O \to \mathbb{S}^1$. The degree being invariant under homotopy, the 
classes $\mathcal{C}_Q$ are mutually disconnected. Consequently, the variational problem decouples across 
these topological sectors, and it is natural to study minimizers within each fixed degree class. 
To pose a well-defined variational problem in $\mathcal{C}_Q$, we fix a representative boundary map $g : \partial \O \to \mathbb{S}^1 $ with $\deg(g)=Q$ and consider
\begin{equ}
\inf_{\phi \in \mathcal{C}_{Q,g}} E_\eps(\phi),
\label{GL2}
\end{equ}
where $\mathcal{C}_{Q,g}\coloneqq \{\phi \in \mathcal{C}_Q: \phi|_{\partial \O}=g  \}$, that is, $\mathcal{C}_Q$ is decomposed according to the choice of boundary data $g$.
In contrast to one-dimensional topological solitons such as the $\Phi^4$ and sine-Gordon kinks, which have finite energy, 
\textit{vortices} $v_\eps$, arising as minimizing configurations of the energy \eqref{GL2} with $Q\neq 0$, 
exhibit a logarithmic energy divergence of the form\footnote{We assume $Q>0$, since the case $Q<0$ can be treated analogously.}
\begin{align}
\inf_{\phi \in  \mathcal{C}_{Q,g}} E_\eps(\phi) =E_\eps(v_\eps)=Q \pi \abs{\log \eps}+O(1) \to \infty
\label{div1}
\end{align}
as $\eps \to 0$. Here $v_\eps$ denotes a multi-vortex configuration of degree $Q$, whose profile is approximately given by (see Proposition~\ref{PROP:BBH1}) 
\begin{align}
v_\eps(x)\approx e^{ih(x)}\prod_{j=1}^{Q} \rho\bigg(\frac{|x-\xi_j^\eps|}{\eps}\bigg)
e^{i\dr(x-\xi_j^\eps)},
\label{VOR1}
\end{align}
where $\xi_1^\eps,\dots,\xi^\eps_{Q}$ denote the zeros of $v_\eps$. Here, $\rho=\rho(r)$ is a suitable 
radial profile satisfying $\rho(r) \approx c_* r$ with some $c_*  > 0$ for $r \ll 1$ and $\rho(r) \approx 1-\frac1{2r^{2}}$ for
$r \gg 1$, see \cite{Abri57,GL58,Kametaka} for some early derivations of this profile. 
The real-valued function $h$ is the harmonic function such that $e^{ih(x)}\prod_j e^{i\dr(x-\xi_j^\eps)} = g(x)$ on $\d\O$.
We also used the notation $e^{i\dr(x-\xi_j^\eps)}=e^{i\textup{arg}(x-\xi_j^\eps)}=\frac{x-\xi_j^\eps}{|x-\xi_j^\eps|}$ for the phase factor.  The presence of the singularities $\xi_1^\eps,\dots,\xi_Q^\eps$ (topological defects) is enforced by the boundary degree $Q$ since a nontrivial winding 
number implies the presence of zeros in the interior (in particular $h$ wouldn't be well-defined if $Q$ didn't match the winding number of $g$).  
In particular, the divergence \eqref{div1} 
arises from the fact that $\abs{\nb \theta(x)} \sim |x|^{-1}$, so that the kinetic energy of a single vortex 
configuration diverges logarithmically at infinity, leading to a $\abs{\log\eps}$ divergence of the
energy for the rescaled profile in regions of order unit size.


These vortices, as infinite-energy topological solitons, have attracted significant attention in the geometric analysis community, particularly following the influential works of Bethuel–Brezis–Hélein \cite{BBH}. After subtracting the singular core energy $Q \pi  \abs{\log \eps}$, they identified the next-order behavior of the 
energy  through the introduction of the renormalized energy $W$
\begin{align}
\inf_{\phi \in \mathcal{C}_{Q,g} } E_\eps(\phi)=Q \pi \abs{\log \eps} +\inf_{(\xi_1,\dots, \xi_Q)\in \O^Q } W(\xi_1, \dots,\xi_Q)+\g Q +o_\eps(1) 
\label{REENERGY0}
\end{align}
as $\eps \to 0$, where $\g$ is a universal constant. Here the renormalized energy $W$, given in \eqref{REENERGY1} below, 
governs the optimal vortex locations
$(\xi_1^*,\dots,\xi_Q^*)$ through their Coulomb interaction as $\eps \to 0$; see Proposition~\ref{PROP:BBH1} and Remarks~\ref{REM:Q1} and~\ref{REM:Q3}.

The main goal of this paper is to study the statistical mechanics of Ginzburg–Landau theory in the low temperature
and large scale (or equivalently small $\eps$) regime. At a formal level, we think of the corresponding Gibbs measure 
as being the probability measure such that
\begin{equ}[e:formalGibbs]
d\rho^Q_{\eps,\beta_\eps}(\phi) \propto \exp\bigl(-\be_\eps E_\eps(\phi)  \big) \ind_{  \{ \phi \in \mathcal{C}_{Q,g}   \}  }d\phi\,
\end{equ}
where $\be_\eps > 0$ denotes the inverse temperature. For a precise definition, see Sections~\ref{SUBSEC:Gauss}--\ref{SUBSEC:Gibbs}. In the real-valued case, where there is no phase rotation structure $\theta(\cdot-\xi_j)$ as in \eqref{VOR1} and hence only trivial minimizers $\pm 1$, this measure reduces to the Euclidean $\Phi^4_2$ quantum field theory. In this paper, we prove concentration and  central limit theorems for the measure $\rho^Q_{\eps,\beta_\eps}$ in the joint vanishing vortex-core $\eps \to 0$ and low-temperature $\be_\eps \to \infty$ limits.




\subsection{Main results}\label{SUBSEC:main results}
In this subsection, we present our main theorems.  In the following, the topological degree $Q \in \Z$ with $|Q| \ge 1$ is fixed but arbitrary. For simplicity, we assume $Q>0$, since the case $Q<0$ can be treated analogously. Moreover, $\eta>0$ denotes a sufficiently small fixed constant. Recall that $\O \subset \R^2$ is a bounded, simply connected domain with smooth boundary.

%
%
%
%
%

We first describe the concentration of the Gibbs measure $\rho^{Q}_{\eps,\be}$ around the multi-vortex manifold $\M^{Q}_\eps$ in the joint vortex-core $\eps \to 0$ and low-temperature $\be_{\eps} \to \infty$ limits.

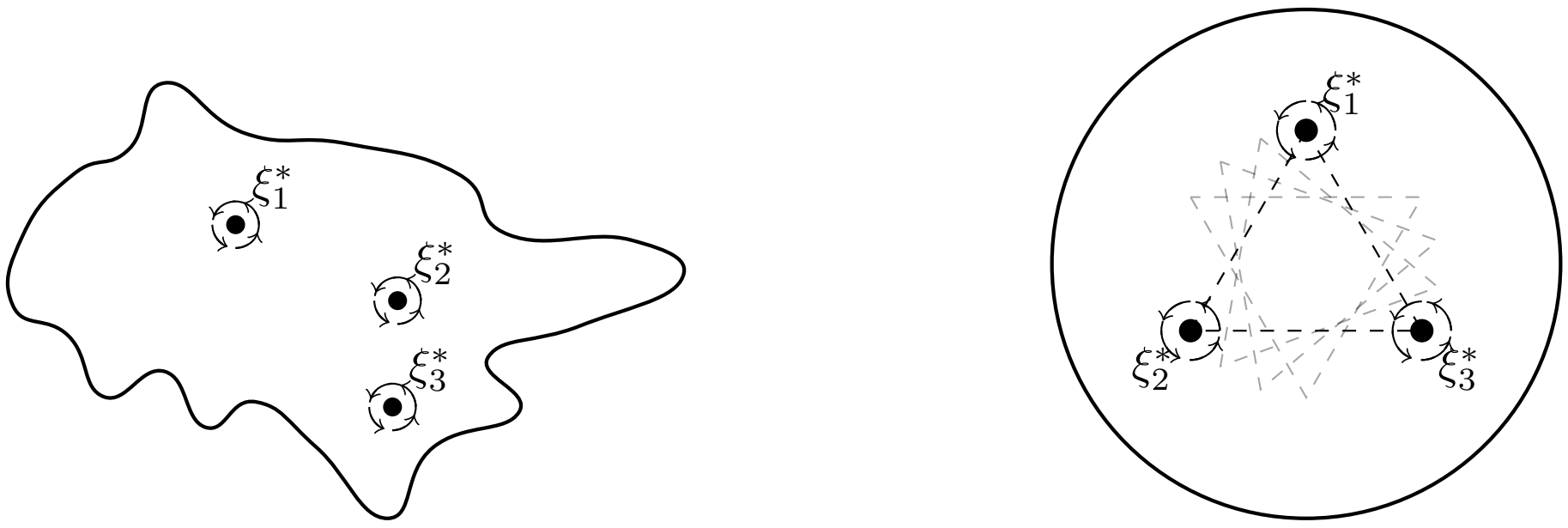
\begin{figure}[t]
\centering

\begin{minipage}[t]{0.50\textwidth}
\centering
\begin{tikzpicture}[scale=0.78]

\draw[thick, smooth cycle, tension=0.85]
plot coordinates {
  (-3.15,0.55)
  (-2.65,1.15)
  (-2.10,1.40)
  (-1.75,2.05)
  (-0.95,1.55)
  (0.05,1.45)
  (1.15,1.15)
  (1.65,0.55)
  (2.85,0.50)
  (3.35,0.10)
  (2.35,-0.35)
  (1.45,-0.65)
  (1.75,-1.20)
  (0.90,-1.55)
  (0.45,-2.25)
  (-0.25,-1.55)
  (-0.85,-1.10)
  (-1.35,-1.35)
  (-1.75,-0.80)
  (-2.35,-1.05)
  (-2.70,-0.45)
  (-3.25,-0.15)
};

\filldraw (-1.05,0.65) circle (2.4pt) node[above right] {$\xi_1^*$};
\filldraw (0.55,-0.10) circle (2.4pt) node[above right] {$\xi_2^*$};
\filldraw (0.50,-1.15) circle (2.4pt) node[above right] {$\xi_3^*$};

\draw[dashed] (-1.05,0.65) circle (0.23);
\draw[dashed] (0.55,-0.10) circle (0.23);
\draw[dashed] (0.50,-1.15) circle (0.23);

\begin{scope}[shift={(-1.05,0.65)}]
\draw[->] (0.23,0) arc[start angle=0,end angle=70,radius=0.23];
\draw[->] (0,0.23) arc[start angle=90,end angle=160,radius=0.23];
\draw[->] (-0.23,0) arc[start angle=180,end angle=250,radius=0.23];
\draw[->] (0,-0.23) arc[start angle=270,end angle=340,radius=0.23];
\end{scope}

\begin{scope}[shift={(0.55,-0.10)}]
\draw[->] (0.23,0) arc[start angle=0,end angle=70,radius=0.23];
\draw[->] (0,0.23) arc[start angle=90,end angle=160,radius=0.23];
\draw[->] (-0.23,0) arc[start angle=180,end angle=250,radius=0.23];
\draw[->] (0,-0.23) arc[start angle=270,end angle=340,radius=0.23];
\end{scope}

\begin{scope}[shift={(0.50,-1.15)}]
\draw[->] (0.23,0) arc[start angle=0,end angle=70,radius=0.23];
\draw[->] (0,0.23) arc[start angle=90,end angle=160,radius=0.23];
\draw[->] (-0.23,0) arc[start angle=180,end angle=250,radius=0.23];
\draw[->] (0,-0.23) arc[start angle=270,end angle=340,radius=0.23];
\end{scope}

\end{tikzpicture}

\smallskip
\textup{(i) Asymmetric case}
\end{minipage}
\hspace{-0.02\textwidth}
\begin{minipage}[t]{0.50\textwidth}
\centering
\begin{tikzpicture}[scale=0.98]

\draw[thick] (0,0) circle (2);

\foreach \ang in {0,20,40,60} {
  \draw[dashed, opacity=0.35, rotate=\ang]
    (90:1.05) -- (210:1.05) -- (330:1.05) -- cycle;
}

\coordinate (v1) at (90:1.05);
\coordinate (v2) at (210:1.05);
\coordinate (v3) at (330:1.05);

\draw[dashed] (v1) -- (v2) -- (v3) -- cycle;

\filldraw (v1) circle (2.4pt) node[above right] {$\xi_1^*$};
\filldraw (v2) circle (2.4pt) node[below left] {$\xi_2^*$};
\filldraw (v3) circle (2.4pt) node[below right] {$\xi_3^*$};

\draw[dashed] (v1) circle (0.23);
\draw[dashed] (v2) circle (0.23);
\draw[dashed] (v3) circle (0.23);

\begin{scope}[shift={(v1)}]
\draw[->] (0.23,0) arc[start angle=0,end angle=70,radius=0.23];
\draw[->] (0,0.23) arc[start angle=90,end angle=160,radius=0.23];
\draw[->] (-0.23,0) arc[start angle=180,end angle=250,radius=0.23];
\draw[->] (0,-0.23) arc[start angle=270,end angle=340,radius=0.23];
\end{scope}

\begin{scope}[shift={(v2)}]
\draw[->] (0.23,0) arc[start angle=0,end angle=70,radius=0.23];
\draw[->] (0,0.23) arc[start angle=90,end angle=160,radius=0.23];
\draw[->] (-0.23,0) arc[start angle=180,end angle=250,radius=0.23];
\draw[->] (0,-0.23) arc[start angle=270,end angle=340,radius=0.23];
\end{scope}

\begin{scope}[shift={(v3)}]
\draw[->] (0.23,0) arc[start angle=0,end angle=70,radius=0.23];
\draw[->] (0,0.23) arc[start angle=90,end angle=160,radius=0.23];
\draw[->] (-0.23,0) arc[start angle=180,end angle=250,radius=0.23];
\draw[->] (0,-0.23) arc[start angle=270,end angle=340,radius=0.23];
\end{scope}

\end{tikzpicture}

\smallskip
\textup{(ii) Symmetric case}
\end{minipage}

\caption{Three-vortex configurations $(Q=3)$.}
\label{FIG:1}
\end{figure}


\begin{theorem}\label{THM:1}
Let $\be_\eps \ge \eps^{-2-}$ and $\dl>0$. Then there exists a constant $c=c(\dl)>0$ such that 
\begin{align*}
\limsup_{\eps \to 0}  \be_\eps^{-1} \log \rho_{\eps, \beta_\eps}^Q \big( \{  \textup{dist}_{H^{-\eta}}(\phi, \M^Q_\eps ) \ge \dl   \}  \big) \le -c(\dl). 
\end{align*}
Here  
\begin{align}
\M^{Q}_\eps\coloneqq \big\{ V_{\xi_1^*,\dots, \xi_{Q}^*}^\eps: (\xi_1^*,\dots,\xi_{Q}^*) \in \mathcal{W}    \big\},
\label{multivortexman}
\end{align}
where 
\begin{align}
V^\eps_{\xi_1^*,\dots, \xi_{Q}^*}(x)\coloneqq e^{ih_{\xi^*}(x)}  \prod_{j=1}^Q \rho\bigg(\frac{|x-\xi_j^{*}|}{\eps} \bigg)  e^{i \theta(x-\xi_j^{*} )},
\label{multivortex} 
\end{align}
$h_{\xi^*}(x)=h_{\xi_1^*,\dots,\xi_{Q}^*}(x)$ is a harmonic function in $\O$
\footnote{$h_{\xi^*}$ is defined by the boundary matching condition  on $\partial \O$; see Proposition~\ref{PROP:BBH1} and Remark~\ref{REM:phase}. }, and $\mathcal{W}$ denotes the family of minimizers of the renormalized energy $W$ in \eqref{REENERGY0}.

\end{theorem}

Theorem~\ref{THM:1} implies that for every $\dl>0$, there exist $c=c(\dl)>0$ and $\eps_0=\eps_0(\dl)>0$ such that 
\begin{align*}
\rho_{\eps, \beta_\eps}^Q \big( \{ \textup{dist}_{H^{-\eta} }(\phi, \M^{Q}_\eps ) \ge \dl \} \big)
\le e^{-\frac{c(\dl)}{2} \be_\eps} 
\end{align*}
for all $0<\eps<\eps_0$.  This shows that as $\eps \to 0$, the Gibbs measure $\rho^Q_{\eps, \be_\eps} $ concentrates around multi-vortex configurations $V^\eps_{\xi_1^*,\dots, \xi_{Q}^*}$.

We now turn to the radial and angular central limit theorems under two different scaling regimes for the degree-one vortex
\begin{align*}
u_\eps(x)=\rho_\eps(|x|)e^{i \theta(x)}
\end{align*}
in the unit disk $B_1=\{|x|<1\}$, defined in \eqref{single}, where the radial profile\footnote{$\rho(\tfrac1\eps)$ does not exactly match the prescribed boundary condition $u_\eps=g=e^{i\dr}$ on $\partial B_1$, whereas $\rho_\eps$ is defined so that $\rho_\eps(1)=1$; see \eqref{single}.} $\rho_\eps(|x|)$ is asymptotically described by $\rho(\frac{|x|}{\eps})$; see \eqref{appox1}.  For further discussion of the choice of the degree-one vortex and the unit disk, see Subsubsections~\ref{SUBSUBSEC:restriction} and~\ref{SUBSUBSEC:corotat}. Throughout the paper, when $Q=1$, we suppress the superscript $Q$ and write $\rho_{\eps, \be_\eps}$ for $\rho^Q_{\eps, \be_\eps}$.

\begin{remark} 
The optimal location of the single vortex in $B_1$ is $\xi^*=0$. Hence, $u_\eps$ is centered at the origin; see Remark~\ref{REM:Q1}. For a vortex centered at  $\xi \in B_1$, $\xi\neq 0$, and the corresponding vortex-center fluctuations, see \eqref{vortexxi} and Subsection~\ref{SUBSEC:tranfluct}.
\end{remark}

By Theorem~\ref{THM:1} or  Corollary~\ref{COR:LDPsingle},
\begin{align*}
\rho_{\eps, \beta_\eps} \big( \{  \| \phi-u_\eps \|_{H^{-\eta}} \ge \dl   \}  \big) \le e^{-c(\dl) \be_\eps} \to 0
\end{align*}
as $\eps \to 0$.  Thus, the Gibbs measure $\rho_{\eps, \beta_\eps}$ is concentrated around the vortex $u_\eps$.  The next theorem describes the fluctuations of the field around $u_\eps$ in two distinct scaling regimes.



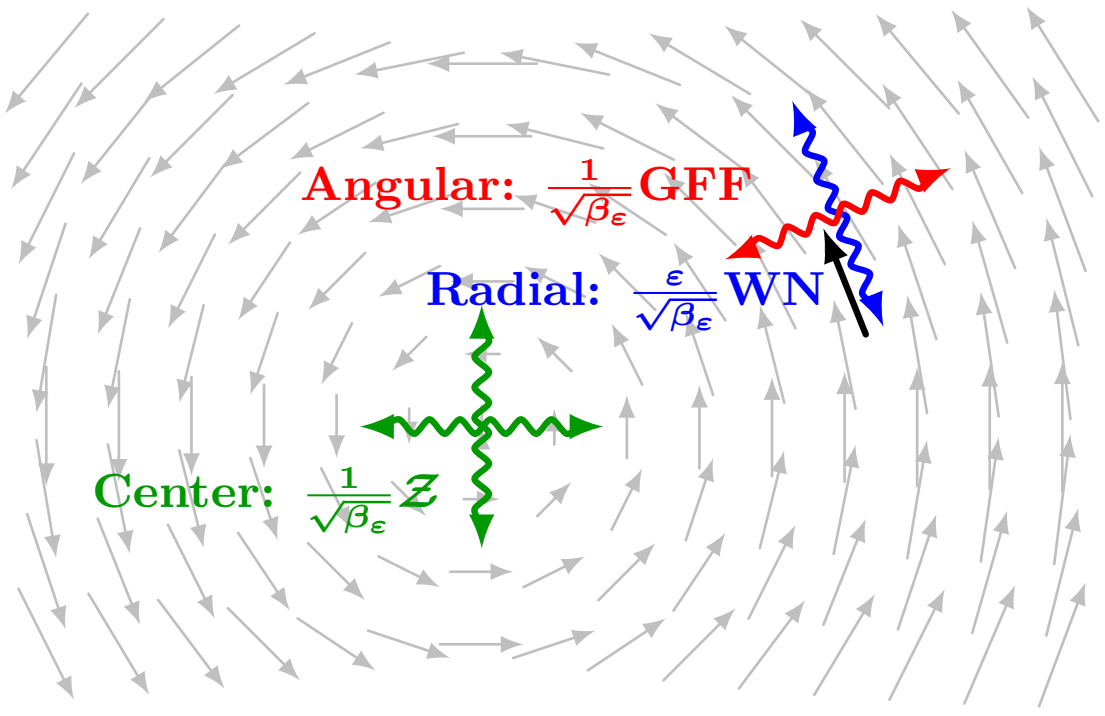
\begin{figure}[t]
\centering

\begin{tikzpicture}[
    scale=0.48,
    line cap=round,
    line join=round,
    >=latex
]


\coordinate (O) at (0,0);



\foreach \x in {-6,...,8} {
\foreach \y in {-3,...,5} {
	\def\r{(1-exp(-sqrt((\x*\x+\y*\y)/12)))/(0.01+sqrt(\x*\x+\y*\y))}
  \draw[->,line width=0.5pt,draw=gray!50]
	($(\x,\y)+\r*(\y,-\x)$) -- ($(\x,\y)+\r*(-\y,\x)$);
}
}

\def\x{5}
\def\y{2}
\def\r{(1-exp(-sqrt((\x*\x+\y*\y)/12)))/(0.01+sqrt(\x*\x+\y*\y))}
\coordinate (PB) at ($(\x,\y)+\r*(-\y,\x)+(0.2,0.2)$);

  \draw[->,line width=1.2pt,draw=black]
	($(\x,\y)+\r*(\y,-\x)$) -- ($(\x,\y)+\r*(-\y,\x)$);

\def\bluegap{0.60}

\node[font=\small,text=darkgreen,anchor=north east] at (-0.3,-0.3) {\bf Center: $\boldsymbol{ \frac {1}{\sqrt{\be_\eps}} \mathcal{Z}}$};
\node[font=\small,text=red,anchor=south east] at (4,2.5) {\bf Angular: $\boldsymbol{\frac{1}{\sqrt{\beta_\eps}}\mathrm{GFF} }$};
\node[font=\small,text=blue,anchor=north east] at (5,2.4) {\bf Radial: $\boldsymbol{\frac{\eps}{\sqrt{\beta_\eps}}\mathrm{WN} }$};


\foreach \color/\angle/\position in {darkgreen/0/O,darkgreen/90/O,blue/112/PB,red/22/PB} {

\begin{scope}[shift={(\position)},rotate=\angle]

\draw[draw=\color,line width=1.2pt]
plot[smooth] coordinates {
  (-1.35,0.00)
  (-1.14,0.10)
  (-0.93,-0.10)
  (-0.72,0.10)
  (-0.51,-0.10)
  (-0.30,0.10)
  (-0.09,-0.10)
  ( 0.12,0.10)
  ( 0.33,-0.10)
  ( 0.54,0.10)
  ( 0.75,-0.10)
  ( 0.96,0.10)
  ( 1.17,-0.10)
  ( 1.35,0.00)
};

\draw[draw=\color,line width=1.2pt,->] (-1.35,0) -- (-1.68,0);
\draw[draw=\color,line width=1.2pt,->] ( 1.35,0) -- ( 1.68,0);

\end{scope}

}
\end{tikzpicture}

\caption{Fluctuation components}
\label{FIG:2}
\end{figure}

\begin{theorem}\label{THM:2}
Let $\be_\eps \ge \eps^{-8-}$ and $F$ be a bounded continuous functional on $\mathcal{D}'(B_1)$ (equipped with the vague topology).  We then have the following two central limit theorems with two different scaling regimes, together with the asymptotic independence of the radial, angular and vortex-center fluctuations.
\begin{itemize}
\item[\textup{(i)}] \textup{\bf Radial CLT}: under the scaling $\frac{\sqrt{\beta_\eps}}{\eps}$,
\begin{align*}
\lim_{\eps \to 0} \int F\bigg(   \frac{ \sqrt{\beta_\eps}}{\eps} 
\Pi^{ u_\eps }_{ \textup{rad}  }\big(\phi-u_\eps \big)  \bigg) \rho_{\eps,\beta_\eps}(d\phi)= \int F(\phi) \ld(d\phi).
\end{align*}
Here $\Pi^{ u_\eps }_{ \textup{rad}  }$ is the projection onto the radial direction of $u_\eps$, defined in \eqref{PRO5}, and $\ld=\Law(\mathcal{W})$, where $\mathcal{W}$ is a centered Gaussian white noise on $B_1$ characterized by
\begin{align*}
\E\big[\jb{\mathcal{W}, f } \jb{\mathcal{W}, g} \big]=\frac 12 \int_{B_1} f(x)g(x) dx
\end{align*}
for every $f,g \in C^\infty_c$.

\item[\textup{(ii)}] \textup{\bf Angular CLT}: under the scaling $\sqrt{\be_\eps }$,
\begin{align*}
\lim_{\eps \to 0} \int F\big(   \sqrt{\be_\eps}  \Pi^{ u_\eps }_{ \textup{ang}  }\big(\phi- u_\eps \big)  \big) \rho_{\eps,\beta_\eps}(d\phi)= \int F(\phi) \nu(d\phi),
\end{align*}
where $\Pi^{ u_\eps }_{ \textup{ang}  }$ is the projection onto the angular direction of $u_\eps$, defined in \eqref{PRO5}, and 
\begin{align*}
\nu=\Law( \Phi+ q_1Z_1+ q_2Z_2 ).
\end{align*}
Here $\Phi$ is the centered Dirichlet Gaussian free field on $B_1$, characterized by
\begin{align*}
\E\big[ \jb{\Phi, f} \jb{\Phi, g} \big]=\jb{f, (-\Dl)^{-1} g},
\end{align*}
where $-\Dl$ is the Dirichlet Laplacian on $B_1$ and $f,g \in C^\infty_c$. The random variables $Z_1, Z_2 \sim \mathcal{N}\big(0,\frac 1{2\pi}\big)$ are independent of each other and of $\Phi$, and  $q_1, q_2$ are the limiting angular profiles                    
\begin{align*}
q_1(r,\theta)=\bigg(\frac 1r-r\bigg)\sin \dr, \qquad  q_2(r,\dr)=-\bigg(\frac 1r-r \bigg)\cos \dr. 
\end{align*}
In other words,  $\nu$ is the law of the massless free field \textup{(GFF)} together with a finite-dimensional Gaussian component arising from vortex-center fluctuations.

\item[\textup{(iii)}] \textup{\bf Asymptotic radial–angular decoupling}: the convergences in \textup{(i)} and \textup{(ii)} hold jointly. More precisely, under $\rho_{\eps, \be_\eps}$, as $\eps \to 0$
\begin{align}
\Big( \frac{ \sqrt{\be_\eps} }{\eps} \Pi^{u_\eps}_{\textup{rad}} (\phi-u_\eps), \sqrt{\be_\eps} \Pi^{u_\eps}_{\textup{ang}}(\phi-u_\eps)   \Big) \too (\mathcal{W}, \Phi+q_1Z_1+q_2 Z_2).
\label{CC8}
\end{align}
Here, the convergence is weak, and, despite the radial–angular coupling at finite $\eps$, the limiting random objects $\mathcal{W}, \Phi, Z_1, Z_2$ are mutually independent. 
\end{itemize}

\end{theorem}

Theorem~\ref{THM:2} shows that there is a separation of fluctuation scales between the radial and angular directions. The radial component has to be rescaled by $\frac{\sqrt{\beta_\eps}}{\eps}$ in order to obtain a nontrivial Gaussian limit when tested against a fixed test function, whereas the angular component requires only the rescaling $\sqrt{\beta_\eps}$. This difference reflects the distinct correlation structures of the limiting fields. The additional factor $\eps$ in the radial component may therefore be interpreted as stronger rigidity in the radial direction.


The main challenges in proving Theorem~\ref{THM:2} arise from the infinite-energy nature of the vortex and the correlations among the radial, angular, and vortex-center fluctuations. The associated Gaussian fluctuation fields and covariance structures exhibit an $\eps$-dependent blow-up near the vortex core, requiring careful control of these singularities. Moreover, the radial, angular, and vortex center components are coupled at finite $\eps$. A precise analysis of the correlations among these three fluctuation components is therefore essential to establish the central limit theorems in each direction.  We discuss these issues in more detail in the next subsection.

A distinction from other solitonic objects in QFT is that vortex-location fluctuations are sufficiently strong to contribute nontrivially to the limiting angular field through $q_1 Z_1+q_2 Z_2$, where $q_1$ and $q_2$ are the angular profiles arising from infinitesimal movements $\partial_x u_\eps$ and $\partial_y u_\eps$ of the vortex center in the $x$- and $y$-directions. On the other hand, due to the stronger rigidity of the radial direction, the radial components associated with these infinitesimal movements become negligible. Thus, vortex-center fluctuations $(Z_1,Z_2)$ contribute nontrivially only to the limiting angular field, not to the radial white-noise limit.

\begin{remark} \label{REM:SR}
Recall that $u_\eps=\rho_\eps e^{i \dr}$. A small perturbation of its modulus and phase can be formally expanded as
\begin{align*}
u_\eps+\dl u_\eps\coloneqq  (\rho_\eps +\dl \rho_\eps) e^{i(\dr+\dl \theta )} \approx u_\eps\Big(1+ \frac{\dl \rho_\eps}{\rho_\eps} +i \dl \dr \Big).
\end{align*}
Taking the modulus and phase fluctuations at their respective scales, we obtain $\dl \rho_\eps \approx \frac{\eps }{\sqrt{\be_\eps}} \rho_\eps \xi_{\textup{rad}}$ and $\dl \theta \approx \frac{1}{\sqrt{\be_\eps}} \xi_{\textup{ang}}$, where $\rho_\eps(r) \to 1$ as $\eps \to 0$ when $r \neq 0$. This recovers the radial and angular bulk fluctuations in the schematic representation of \eqref{CC9}.

To account for vortex-center fluctuations of order $\be_\eps^{-\frac 12}$, we formally expand the displaced vortex
\begin{align*}
u_\eps(x- \be_\eps^{-\frac 12} \mathcal{Z}) \approx u_\eps(x)- \be_\eps^{-\frac 12} \nb u_\eps(x) \cdot \mathcal{Z}.
\end{align*}
Substituting this expansion into \eqref{CC9} 
\begin{align*}
\phi(x) \approx u_\eps(x- \be_\eps^{-\frac 12} \mathcal{Z})\Bigl(1+\frac{\eps}{\sqrt{\be_\eps}}\cdot \xi_{\textup{rad}}+\frac{i}{\sqrt{\be_\eps}} \cdot \xi_{\textup{ang}}\Bigr)
\end{align*}
and retaining only the terms linear in $\be_\eps^{-\frac 12}$, since $\be_\eps^{-1} \ll \be_\eps^{-\frac 12}$, we formally obtain 
\begin{align*}
\sqrt{\be_\eps}(\phi-u_\eps) \approx -\nb u_\eps \cdot \mathcal{Z  } +\eps u_\eps \xi_{\textup{rad}}+iu_\eps \xi_{\textup{ang}}.
\end{align*}
As explained above, the radial component of $\nb u_\eps$ becomes negligible, whereas the angular components of the infinitesimal movements $\nb u_\eps$ of the vortex center converge to $(q_1,q_2)$ as $\eps \to 0$. This heuristic explains the form of the convergence in  \eqref{CC8} and is consistent with the typical behavior of the field $\phi$ under the Gibbs measure, as described in \eqref{CC9}.
\end{remark}

\subsection{Previous related results}\label{SUBSEC:compare}

In this subsection, we survey existing results allowing us to place
Theorem~\ref{THM:2} in a broader context.

\subsubsection{\bf Fluctuations of QFT measures with solitons}
We compare our central limit theorems with fluctuation behaviors arising in other QFT models with solitons. In \cite{SS24}, Sosoe and the second author studied fluctuations in the focusing $\Phi^4$ theory, while in \cite{SSS25} Shen, Sosoe, and the second author investigated fluctuations in the sine-Gordon theory.
These models exhibit a single scaling regime and one type of Gaussian fluctuation behavior, whereas Theorem~\ref{THM:2} exhibits two distinct scaling regimes. This shows that vortices possess a richer fluctuation structure, with qualitatively different behaviors in the radial and angular directions, compared to other solitonic objects,  such as localized solitons and kinks, arising in QFT.


Another fundamental difference from finite-energy soliton problems like the $\Phi^4$ and sine-Gordon models  is that the vortex is an infinite-energy soliton.  This infinite-energy structure gives rise to an additional singularity, beyond the ultraviolet divergence in QFT. 
The typical size of the Gaussian fluctuation field itself exhibits a blow-up near the vortex core.  To control this vortex-core singularity, we use large-deviation techniques.  We show that trajectories entering the vortex-core region become increasingly rare. 
This large-deviation analysis is substantially more delicate in the angular regime than in the radial one; see Remark~\ref{REM:LDPang}.


\subsubsection{\bf Fluctuations of point-vortex Gibbs ensembles}

Closely related Gibbs ensembles arise naturally in two-dimensional incompressible fluid dynamics. Indeed, the dynamic
of point vortices $\xi_1, \dots, \xi_Q$ under the incompressible Euler flow is described by a Hamiltonian system whose 
Hamiltonian is closely related to the renormalized energy $W$ in \eqref{REENERGY0}. 
The fluctuations of the corresponding Gibbs ensembles in the mean field regime $Q \to \infty$ have been 
studied by Bodineau--Guionnet \cite{BG99}, Grotto--Romito \cite{GR20}, and Grotto--Luongo--Romito \cite{GLR24}
and were shown to
converge to Gaussian limits. 
The Gibbs measure studied in the present article involves the full Ginzburg–Landau field, 
rather than only the vortex positions. Consequently, the divergent vortex energy and the 
associated $\eps$-dependent stochastic singularities must be controlled in the fluctuation analysis.

\subsubsection{\bf Fluctuations of Coulomb gases}
Rider--Virág \cite{RV07}, Ameur--Hedenmalm--Makarov \cite{AHM11, AHM15},  Leblé--Serfaty \cite{LS18}, Bauerschmidt--Bourgade--Nikula--Yau \cite{BBNY19}, and Serfaty \cite{Ser23} studied fluctuations of two-dimensional Coulomb gases on $\R^2$, whose Hamiltonian is analogous to the renormalized energy $W$ in \eqref{REENERGY0}, but with an additional confining potential instead of the boundary interaction terms.
Their results describe fluctuations of the empirical particle distribution
$\sum_{j=1}^{|Q|}\dl_{\xi_j}$  through linear statistics $\sum_{j=1}^{|Q|}F(\xi_j)$ tested against test functions $F$, 
with $(\xi_1,\dots,\xi_Q)$ distributed according to the Gibbs measure with energy $W$.
The early works \cite{RV07, AHM11, AHM15} established macroscopic Gaussian fluctuations in the determinantal case $\be=2$, with GFF-type covariance structures. Lebl\'e--Serfaty \cite{LS18} and Bauerschmidt--Bourgade--Nikula--Yau \cite{BBNY19} studied fluctuations at different spatial scales, 
including both macroscopic and mesoscopic regimes, for arbitrary fixed $\be >0$. 
In both regimes, Gaussian fluctuations with GFF-type covariance structures are obtained, although the precise form of the covariance depends on the spatial scale. Serfaty \cite{Ser23} further  extended these GFF-type fluctuation results to regimes where the inverse temperature $\be=\be_Q$ may tend to zero or infinity as $Q \to \infty$, and to spatial scales approaching the microscopic scale.

In contrast, the two central limit theorems in Theorem~\ref{THM:2} arise from decomposing the field fluctuations into the radial and angular directions of the vortex. In particular, the two fluctuation directions exhibit different covariance structures.   Moreover, the fluctuation fields and covariances develop an $\eps$-dependent blow-up near the vortex core, which requires careful control in our analysis.


\subsubsection{\bf Concentration of QFT measures around solitons}

Weber \cite{WEB10}, Otto--Weber--Westdickenberg \cite{OWW14}, and Bertini--Buttà--Di Gesù \cite{BBG} studied Gibbs measures concentrating around kink manifolds (1D topological solitons) in the joint low-temperature and large-volume limit. In particular, \cite{OWW14} identified the optimal scaling of the spatial interval length and proved concentration of the measure under this scaling.
More recently, \cite{BBG} showed that beyond the optimal interval scale, the measure no longer concentrates, and the interfaces (namely, the soliton centers) become asymptotically distributed according to a Poisson point process. It would be interesting to investigate the optimal thermal fluctuation scale $\be_\eps$ 
for which Theorems~\ref{THM:1} and~\ref{THM:2} remain valid and to understand the behavior beyond this scale.

Concentration of Gibbs measures around (non-topological) soliton manifolds has also been extensively studied in the focusing $\Phi^4$ theory with localized 1D solitons. McKean \cite{McK1} initiated the study of the behavior in the infinite-volume limit. Later, Rider \cite{Rider} and Tolomeo--Weber \cite{TW} proved that the measure concentrates around the soliton manifold. 
We emphasize that, unlike the results on concentration around solitons in \cite{Rider, WEB10, OWW14, TW, BBG}, Theorem~\ref{THM:1} studies concentration phenomena in a singular setting, where the underlying field is no longer a function, but merely a distribution. In this context, our method is inspired by Barashkov--Gubinelli \cite{BG} and Gubinelli--Meyer \cite{GS0}.

\subsubsection{\bf Radial–angular coupling and non-corotational fluctuations}\label{SUBSUBSEC:corotat}
A number of previous works have studied the asymptotic stability of vortex solutions in various PDE models.
Both nonlinear asymptotic stability and  related linearized dynamical stability results have so far mainly 
been obtained under co-rotational assumptions; see for instance \cite{WX96} for the dissipative 
Ginzburg--Landau flow and  \cite{PP24, LSS25, LS25, LPPSS26c} for dispersive models, including Schr\"odinger 
and wave-type equations. In the fluctuation coordinates introduced in \eqref{coordinate} below, namely
\begin{align}
\phi=u_\eps+\be_\eps^{-\frac 12}v,
\label{coordinate2} 
\end{align}
such a co-rotational restriction corresponds to taking
$v(r,\dr)=e^{i\dr}(a(r)+ib(r))$, whereas our analysis allows for general angular dependence 
$v(r,\dr)=e^{i\dr}(a(r,\dr)+ib(r,\dr) )$.
Of course, one could then in principle absorb the phase factor $e^{i\dr}$ into the definitions of $a$ and $b$.
The reason for not doing so is that they will end up scaling in different ways.

As a consequence, when considering the Hessian of the energy functional at the minimiser,
the radial and angular components do not decouple and their interaction must be analyzed explicitly. 
See Sections~\ref{SUBSEC:coup1}--\ref{SUBSEC:tranfluct} (in particular \eqref{Inverse}) 
for the effect of the radial-angular coupling.  A central part of our analysis is 
to understand this coupling and how the associated modes contribute to the limiting fluctuation field.
Through this coupling, vortex-center fluctuations contribute nontrivially to the limiting angular field in 
the form of the Gaussian component $q_1Z_1+q_2Z_2$. This phenomenon is absent from the fluctuation picture 
for solitons in models such as $\Phi^4$ and sine-Gordon, as well as in the corotational setting.

\subsubsection{\bf Spectral theory of the linearized operator}\label{SUBSUBSEC:spec}
While the preceding subsection concerns dynamical stability, the positivity and  coercivity properties of the Hessian of the Ginzburg–Landau energy at a degree-one vortex in the disk were studied in earlier works of Lieb--Loss \cite{LL94}, Mironescu \cite{Mir95}, and Lin \cite{Lin97, Lin00}. Lin \cite{Lin00} further studied the two lowest eigenvalues and established a uniform spectral gap above them.    For our 
fluctuation analysis, we refine these results by deriving precise asymptotics for the two lowest 
eigenvalues (Lemma~\ref{LEM:eigenvalue}) and improving the approximation of the corresponding eigenfunctions 
by infinitesimal vortex-translation directions
(Lemma~\ref{LEM:approx}). We also establish refined $H^1$-coercivity estimates (Lemma~\ref{LEM:coercivity}) away from these translation modes.
These spectral and coercivity estimates also play a key role in establishing nonlinear stability (Lemma~\ref{LEM:nonlinsta}) and quantitative energy-gap estimates (Lemma~\ref{LEM:Qenergygap}). Furthermore, in Appendix~\ref{SEC:Appendix}, we establish spectral gap estimates for the radial and angular operators. These stability, energy-gap, and spectral-gap results for Ginzburg--Landau vortices may also be of independent interest in PDE and the calculus of variations.

\subsubsection{\bf Scope of the fluctuation theorem}\label{SUBSUBSEC:restriction}

We comment on the scope of our main fluctuation theorem. First, although we establish concentration of the Gibbs measure around multi-vortex configurations, our fluctuation theorem is restricted to a single vortex with rotationally symmetric boundary conditions. The main obstruction to extending the argument to the multi-vortex setting is that, to the best of our knowledge,  a sufficiently precise spectral theory for the linearized operator around a multi-vortex is not currently available.  We expect the spectral theory for the multi-vortex problem to be substantially more involved, due in particular to vortex--vortex interactions and the resulting more intricate radial \slash angular coupling.


The inverse-temperature condition $\be_\eps \ge \eps^{-8-}$ in Theorem~\ref{THM:2} arises from controlling the Gibbs density in the reduction to the Gaussian measure; see Proposition~\ref{PROP:lowCLT}. For a more detailed explanation of this exponent, see Proposition~\ref{PROP:QLDP} and Remark~\ref{REM:QLDP}.

%
%
%
%
%
%
%

\subsubsection{\bf Gibbs measures, solitons, and stochastic PDEs}
The study of Gibbs measures and topological solitons in QFT goes back to the seminal series of papers by Fr\"ohlich--Marchetti \cite{FM87, FM88, FM89}.
We also mention the works of Lebowitz--Rose--Speer \cite{LRS88}, Oh--Sosoe--Tolomeo \cite{OST22}, Oh--Okamoto--Tolomeo \cite{OOT24, OOT25}, and Barashkov, Sosoe, and the second author \cite{BSS26} on the construction of focusing Gibbs measures and related threshold phenomena associated with (non-topological) solitons.
We further refer to the work of Bringmann \cite{Bring}. In \cite{Bring}, exterior equivariant wave maps, which admit topological solitons, were studied. \cite{Bring} constructed the Gibbs measure on each homotopy class and proved its invariance under the wave map equation.
We also mention a stability phenomenon for stochastic PDEs with topological solitons. For the 1D stochastic Allen–Cahn equation, Funaki \cite{FUN95}, Brassesco--De Masi--Presutti \cite{BDMP95}
and Xu--Zhao--Zhou \cite{XZZ25} studied the stability of the kink manifold under the flow of the stochastic Allen–Cahn equation.
Finally, we mention the stochastic quantization approach to concentration phenomena for Gibbs measures studied in Klose--Mayorcas \cite{KM24}.


\subsubsection{\bf Ginzburg–Landau theory and vortices}
The mathematical theory of Ginzburg--Landau vortices was developed in works such as \cite{BBH,  PR00, SS07}.
We remark that, as discussed by Manton--Sutcliffe \cite{MSTOPSOL}, gauged Ginzburg–Landau theory, also
known as Abelian Yang–Mills–Higgs theory, possesses much richer vortex structures. 
As a next step, it would be 
natural to investigate whether the concentration and fluctuation behavior of the Abelian Yang–Mills–Higgs Gibbs measures constructed in \cite{AbelianHiggsI,AbelianHiggsII,AbelianHiggsIII},  and more recently via the variational approach in \cite{BCCKM26}
and stochastic quantization in \cite{BjoernSky}, can be studied by similar techniques. The present work may be  viewed as a preliminary step in this direction.

\begin{aiusage}
The authors used AI tools (specifically GPT-5.6 and GPT-6 Astra) for correcting typographical errors, 
tweaking the exposition, and providing suggestions and discussions concerning the spectral analysis 
of the two lowest eigenvalues of the linearized operator, particularly in the proof of 
Lemma~\ref{LEM:eigenvalue}. All other mathematical arguments and proofs were developed and written 
exclusively by the authors. The authors have carefully verified all mathematical statements and proofs 
and take full responsibility for the contents of this paper.
\end{aiusage}

\begin{ackno} 
KS would like to thank Jos\'e Palacios for helpful discussions on the spectral theory and stability of the degree-one vortex. The work of MH was partially supported by the Simons Collaboration ``probabilistic paths to QFT"
as well as by the Swiss NSF, grant number 10006872.
\end{ackno}

\section{Preliminaries: deterministic and probabilistic results}

\subsection{Notations}
We use $a-$ 
and $a+$ to denote $a- \eta$ and $a+ \eta$, respectively for arbitrarily small but fixed $\eta > 0$, independent of $\eps$. 
We write $ A \les B$ to indicate an estimate of the form $ A \leq CB$ for some $C> 0$. We also write  $ A \sim B $ to denote $ A \les B $ and $ B \les A $ and use $ A \ll B $  when we have $A \leq \zeta B$ for some small $\zeta > 0$.
We may include subscripts to show dependence on external parameters; for example, $A\les_{p} B$ means $A\le C(p) B$, where the constant $C(p)$ depends on a parameter $p$.  We use $c>0$ to denote an unimportant positive constant whose value may change from line to line.

We fix a bounded simply connected domain $\O \subset \R^2$ with smooth boundary and treat complex-valued functions as elements of real Hilbert and Banach spaces.  In particular, the inner product is taken to be the real inner product
\begin{align*}
\jb{u,v}\coloneqq \Re \int_{\O} u(x) \cj {v(x)} dx.
\end{align*}
With this inner product, we view $L^2(\O;\C)$ as a real Hilbert space,      identified with
$L^2(\O;\R)\oplus L^2(\O; \R)$. We henceforth fix an orthonormal eigenbasis $\{e_n\}_{n \ge 1}$ of the 
Dirichlet Laplacian on $L^2(\O; \R)$. The corresponding orthonormal basis of $L^2(\O ; \C)$, viewed
as a real Hilbert space, is $\{e_n, ie_n\}_{n \ge 1}$.

All $L^p$-norms appearing below are understood to be taken over the domain $\O$, and we suppress the domain $\O$ from the notation 
\begin{align*}
\|\phi\|_{L^p}^p=\|\phi\|_{L^p(\O) }^p=\int_{\O}|\phi|^p dx, \quad  \| \phi\|_{L^\infty}=\| \phi\|_{L^\infty(\O)}
\end{align*}
for $1\le p < \infty$.
Let $A_1,\dots, A_k$ be measurable sets. In the following, we use the notation 
\begin{align*}
\E \Big[F(\phi) \, ;  \, A_1,\dots A_k \Big]=\E\bigg[F(\phi)\prod_{j=1}^k \ind_{A_j} \bigg],
\end{align*}
where $\E$ denotes the expectation with respect to the underlying probability space.

Regarding the  degree $Q \in \Z$ defined in \eqref{TOPDEG}, we mainly consider the case $Q>0$.  When $Q<0$, the same results follow by symmetry.   When $Q=1$, we suppress the superscript $Q$ and write $\rho_{\eps, \be}$ and $\mu_\be$ for $\rho_{\eps, \be}^Q$ and $\mu_\be^Q$, respectively, where $\rho_{\eps, \be}^Q$ and $\mu_\be^Q$ are the Gibbs and Gaussian measures in \eqref{Gibbs} and \eqref{DGFF0}, respectively.



\subsection{Multi-vortex and renormalized energy}


Given smooth boundary data $g:\partial \O \to \mathbb{S}^1$ with topological degree $\text{deg}(g)=Q$, we consider the minimization problem
\begin{align}
\inf_{\phi \in \mathcal{C}_{Q,g}} E_\eps(\phi).
\label{Min1}
\end{align}
As shown in Bethuel–Brezis–H\'elein \cite{BBH}, this problem admits smooth minimizers $v_\eps $, satisfying the Euler-Lagrange equation
\begin{align*}
\begin{cases}
\Dl v_\eps+ \frac{1}{\eps^2} v_\eps (1-|v_\eps|^2)=0 \quad &\textup{in} \quad \O\\
v_\eps=g \quad    &\textup{on} \quad \partial \O. 
\end{cases}
\end{align*}
Moreover, any such minimizer satisfies $|v_\eps(x)| \le 1$ a.e. and
$|v_\eps(x)| \to 1$ a.e. as $\eps \to 0$.  The boundary condition $\textup{deg}(g)=Q \neq 0$ imposes a topological constraint, which forces $v_\eps$ to vanish at some points in $\O$. These zeros $\xi_1,\dots, \xi_Q$, called vortices, contribute the energy cost of $\pi \abs{\log \eps}$ in the energy expansion 
\begin{align}
E_\eps(v_\eps)=Q \pi \abs{\log \eps}+\inf_{(\xi_1,\dots,\xi_Q)\in \O^Q}W(\xi_1,\dots,\xi_Q)+\g Q+o_\eps(1)
\label{OPTE}
\end{align}
as $\eps \to 0$, where  $W$ describes the interaction between vortices after subtracting the singular core energy $Q \pi \abs{\log \eps}$, and $\g$ is a universal constant. More precisely, the renormalized energy $W$ is given by
\begin{align}
W(\xi_1,\dots,\xi_Q)=-2\pi  \sum_{1 \le i <j \le Q} \log |\xi_i-\xi_j |+\frac 12 \int_{\partial \O } \Psi (g\times g_\tau)  -\pi \sum_{j=1}^Q R(\xi_j),
\label{REENERGY1}
\end{align}
where the logarithmic interaction term $-\log |\xi_i-\xi_j|$ describes the repulsion between vortices. The two terms in \eqref{REENERGY1}  involving $\Psi$ and $R$, where
\begin{align*}
\begin{cases}
\Delta \Psi= 2\pi \sum_{j=1}^Q \delta_{\xi_j}  \quad &\text{in} \quad \O \\
\frac{\partial  \Psi }{ \partial \nu }=g\times g_{\tau} \quad &\text{on} \quad \partial \O
\end{cases}
\end{align*}
and $R(x)=\Psi(x)-\sum_{j=1}^Q \log |x-\xi_j|$ account for the influence of the boundary geometry $\partial \O$ and boundary data $g$. Here $\nu=(\nu_1, \nu_2)$ is the outward unit normal, $\tau=(-\nu_2, \nu_1)$ is the counterclockwise unit tangent to $\partial \O$, and $a \times b\coloneqq \Im(\cj{a} b)$ for $a, b\in \C$.  In particular, since $|g|=1$, we have $g\times g_{\tau}=-i g^{-1} g_{\tau}$, where $g_{\tau}=\frac{\partial g}{\partial \tau}$. Moreover, $W$ attains its minimum on $\O^Q$, and each minimizer consists of $Q$ distinct points in $\O^Q$.

\begin{remark}
Since $\Dl \log|x-\xi_j|=2\pi\delta_{\xi_j}$, $R$ extends harmonically across the vortex points $\xi_1,\dots, \xi_Q$, so that
$R(\xi_j)$ appearing in \eqref{REENERGY1} is in fact finite.
\end{remark}

Since the energy diverges like $Q \pi \log \frac 1\eps$ as in  \eqref{OPTE},
the minimizing family $\{v_\eps\}_{\eps>0}$ is not uniformly bounded in the energy space as $\eps \to 0$.  Nevertheless, Bethuel–Brezis–Hélein \cite{BBH} established the following nontrivial compactness results as $\eps \to 0$.
The following statement combines the results of \cite{BBH, SHA, MIR, CM96}; see, in particular, \cite[Chap.~1]{PR00} for a unified presentation.

\begin{proposition}\label{PROP:BBH1} Let $v_\eps$ be a minimizer of \eqref{Min1}. 

\begin{itemize}
\item[\textup{(i)}] For all sufficiently small $\eps > 0$, $v_\eps$ has exactly $Q$ zeros in $\O$.

\item[\textup{(ii)}] There exists a harmonic function\footnote{$h=h_{\xi^* }$ is chosen so that $u_{\xi^* }(x)=e^{ih(x)}\prod_{j=1}^Q e^{i\dr(x-\xi_j^*)}$ has the prescribed boundary value $g$, that is, $u_{\xi^* }=g$ on $\partial \O$, where $(\xi_1^\eps, \dots, \xi_Q^\eps) \to \xi^* $ as $\eps \to 0$. See also Remark~\ref{REM:phase} for a specific example of $h$ on $B_1$.} $h:\O\to \R$ such that
\begin{align*}
\bigg\| v_{\eps }- e^{i h}  \prod_{j=1}^Q \rho\bigg(\frac{|x-\xi_j^\eps|}{\eps}\bigg)
e^{i\dr(x-\xi_j^\eps)}    \bigg\|_{L^\infty(\O)} \to 0
\end{align*}
as $\eps \to 0$, where $\xi_1^\eps,\dots, \xi_Q^\eps$ denote the zeros of  $v_\eps$ from \textup{(i)}. Here $\rho=\rho(r)$ is the smooth increasing radial profile satisfying $\rho(0)=0$ and $\rho(r) \to 1$ as $r \to \infty$, which solves
\begin{equ}
-\rho'' -\frac 1r  \rho' +\frac 1{r^2} \rho=(1-\rho^2)\rho.
\label{AJ} 
\end{equ}
Here $\rho(r)=1-\frac{1 }{2r^2}+O(\frac 1{r^4} )$ as $r \to \infty$ and $\rho(r)=c_{*}r+O(r^3)$ as $r \to 0$ for some $c_{*}>0$.

\item[\textup{(iii)}] For $j=1, \dots,Q$
\begin{align*}
|\xi_j^\eps-\xi_j^* | \to 0
\end{align*}
as $\eps \to 0$, where\footnote{Here and below, convergence of the vortex locations as $\eps \to 0$ is understood up to extraction of a subsequence and relabelling of the zeros.} $(\xi_1^* ,\dots,\xi_Q^* )$ minimizes the renormalized energy $W$ in \eqref{REENERGY1}. Each singularity $\xi_j^*$ has winding number $+1$.


\end{itemize}

\end{proposition}




We now specialize to the unit disk $\O=B_1 \subset \R^2$ with boundary condition $g=e^{i \dr}$, which has topological degree $Q=1$. The corresponding degree-one vortex is given by 
\begin{align}
u_\eps(x)=\rho_\eps(|x|)e^{i \theta(x)}.
\label{single}
\end{align}
The radial profile $\rho_\eps : [0,1 ]  \to [0,1]$ satisfies the rescaled version of \eqref{AJ}
(but with boundary conditions $\rho_\eps(0)=0$ and $\rho_\eps(1)=1$) and is such that
\begin{align}
0 \le \rho_\eps(r)-\rho(\tfrac r\eps)\les \eps^2 e^{-c(1-r)/\eps  }, \qquad 0 \le r \le 1
\label{appox1} 
\end{align}
for some $c>0$, independent of $\eps>0$; see Lemma~\ref{LEM:APP}. The following bound holds uniformly up to the boundary:
\begin{align}
0\le 1-\rho_\eps(r) \les \frac{\eps^2}{r^2}, \qquad 0< r \le 1.
\label{approx} 
\end{align}
In the interior, we have the sharper asymptotic expansion: for every fixed $r_0 \in (0,1)$,
\begin{align}
\rho_\eps(r)=1-\frac{\eps^2}{2r^2}+O_{r_0}\Big( \frac{\eps^4}{r^4} \Big), \qquad \eps \le r \le r_0, 
\label{Approx} 
\end{align}
uniformly in $r$. (This cannot extend to $r=1$ since $\rho_\eps(1)=1$.) This follows from \eqref{appox1} and $|\rho(r)-1+\frac 1{2r^2}|\les \frac{1}{r^4}$ when $r \ge 1$.   Near the origin, using Lemma~\ref{LEM:APP},
\begin{align}
\rho_\eps(r)=c_\eps r+O_\eps(r^3), \qquad r \to 0,
\label{origin} 
\end{align}
where $c_\eps=\rho_\eps'(0)>0$ satisfies $c_\eps=\frac{c_*}{\eps}+O(\eps e^{-c/\eps})  $ as $\eps \to 0$. Here $c_{*}=\rho'(0)$. 



\begin{remark} 
The centered single vortex $u_\eps$ in \eqref{single} is an exact critical point of the Ginzburg--Landau energy $E_\eps$,
while the multi-vortex profile $V_{\xi_1^*,\dots, \xi_Q^*}^\eps$ in \eqref{multivortex}
is generally not a critical point.
\end{remark}

\begin{remark} \label{REM:Q1} 
The location $\xi^*=0$ of the degree-one vortex $u_\eps$ is determined by the renormalized energy $W$. In the unit disk $B_1$, with boundary datum $g=e^{i \dr}$, the renormalized energy associated with a vortex located at $\xi \in B_1$ is given by 
$W(\xi)=-\pi \log(1-|\xi|^2)$. Thus, $\xi^*=0$, the center of the disk, is the unique minimizer of the renormalized energy and hence the energetically optimal location of the degree-one vortex.
\end{remark}

\begin{remark} \label{REM:Q3}
In the unit disk $B_1$, with the canonical boundary condition $g=e^{i Q \dr}$, the renormalized energy $W$ is invariant under simultaneous rotations of the vortex locations. For $Q=2,3$, it is shown in \cite{ILR} that the minimizing configuration is unique up to rotation. Thus, in these cases, all minimizing configurations are obtained by rotating a single canonical minimizing configuration; see Figure~\ref{FIG:1} for an illustration of the case $Q=3$.

\end{remark}


\subsection{Gaussian measures on topological sectors and function spaces}\label{SUBSEC:Gauss}

Given smooth boundary data $g$ with topological degree $Q$, we define the corresponding free field
measure $\mu^Q_{\be}$ which, analogously to \eqref{e:formalGibbs}, we think of as
\begin{align}
\mu^Q_{\be}(d\phi) \propto \exp\Big( -\frac{\be}{2} \int_{\O} |\nb \phi|^2 dx \Big) \ind_{  \{ \phi \in \mathcal{C}_{Q,g}   \}  }\, d\phi\;, 
\label{DGFF0}
\end{align}
To make this precise, let $h_g$ be the harmonic extension of $g$ to $\O$, namely the unique solution 
to the Dirichlet problem $\Delta h_g=0$ in $\O$ satisfying $h_g=g$ on $\partial \O$.

Writing $\Dl$ for the Laplacian on $\O$ with Dirichlet boundary condition, 
we then define $\mu_{\be}^Q$ as the Gaussian measure with mean $h_g$ and covariance
$(-\be \Dl)^{-1}$. In other words, a typical sample from $\mu_{\be}^Q$ can be written as
\begin{align}
\phi = h_g+ \be^{-\frac 12} X,
\label{Gauss1}
\end{align}
with $X$ a complex-valued centred generalised Gaussian field such that
\begin{equ}
\E\big[ \jb{X,\chi} \jb{X, \psi} \big]=\jb{\chi, (-\Dl)^{-1} \psi }_{L^2(\O)}
\label{Gauss0}
\end{equ}
for any complex-valued test functions $\chi,\psi$.

\begin{remark} 
Throughout, we suppress the dependence on the fixed boundary datum $g$ with $\deg(g)=Q$ in the notation $\mu_\be^Q$.
\end{remark}




Fix smooth functions $\psi$, $\chi \in C^\infty_c(\R)$ such that $\supp \psi \subset [-\tfrac 43,\tfrac 43] $, $\supp \chi \subset  [\tfrac{3}{4}, \tfrac{8}{3}]$, and $\psi (r)+\sum_{j=0}^\infty \chi(2^{-j}r)=1$ for all $r \ge 0$. For complex-valued $f$, define the Littlewood--Paley projections associated with the Dirichlet Laplacian by $\Dl_{-1}f\coloneqq \psi(\sqrt{-\Dl})f$ and
\begin{align}
\Delta_j f&\coloneqq \chi(2^{-j} \sqrt{-\Dl} )f=\sum_{n=1}^\infty \chi(2^{-j} \sqrt{\ld_n} )(\jb{f,e_n}e_n+ \jb{f, ie_n}ie_n  )
\label{Kernel} 
\end{align}
for $j \ge 0$, where $\{e_n\}_{n \ge 1}$ is a real-valued orthonormal eigenbasis of the Dirichlet Laplacian with corresponding eigenvalues $\{\ld_n\}_{n \ge 1}$. 
For $s\in \R$ and $1\le p,q \le \infty$,  the Besov space $B^{s}_{p,q}(\O)$ is defined as the completion of smooth functions under the norm
\begin{align}
\| f\|_{B^{s}_{p,q}(\O) }\coloneqq \Big\| 2^{js}     \| \Dl_j f\|_{L^p(\O)}  \Big\|_{\ell^q_{j \ge -1} }.
\label{Besov}
\end{align}
In the following, we suppress the domain $\Omega$ from the notation and write
$\| f\|_{B^{s}_{p,q}(\O) }=\| f\|_{B^{s}_{p,q} }$. 
We denote the H\"older–Besov space by $C^{s}\coloneqq B^{s}_{\infty,\infty}$.
When $p=q=2$, we write $H^s=B^{s}_{2,2}$. We equip $H^s$ with the equivalent spectral norm $\| f\|_{H^s}=\| (-\Dl)^{\frac s2} f\|_{L^2} $.
In particular, functions in $H^1$ have zero trace on $\partial \O$.
Since $h_g$ has boundary trace $g$, it follows that  $h_g+H^1=\mathcal{C}_{Q,g}$.


\begin{remark}  \label{REM:trace} 
In \eqref{homotopy}, we introduced the usual first-order Sobolev space
$\mathcal{H}^1(\O;\C)\coloneqq \{\phi \in L^2(\O;\C): \partial_j \phi \in L^2(\O;\C), \, j=1,2 \}$, with no boundary condition imposed. In contrast, $H^1=B_{2,2}^1$ defined above through the Dirichlet Laplacian consists precisely of those functions in $\mathcal{H}^{1}(\O;\C)$ having vanishing trace on $\partial \O$, namely, $H^1=\{\phi \in \mathcal{H}^1(\O; \C):   \phi|_{\partial \O}=0 \}$, where $\phi|_{\partial \O}$ denotes the Sobolev trace.
\end{remark}

We now study Wick powers on the function spaces defined above. Given $N\in \N$, define the spectral projector by
\begin{align}
\P_N f=\sum_{n=1}^N (\jb{f,e_n} e_n + \jb{f, ie_n}ie_n).
\label{PR1} 
\end{align}
We set $f_N\coloneqq \P_N f$. Then, for $X$ as in \eqref{Gauss0}, we have
\begin{align}
\<tadpole>_{N}(x)=\E \Big[|X_{N}(x)|^2\Big] &=2 \sum _{\substack{ n=1 }}^N \frac{|e_n(x)|^2}{\ld_n} \sim \log N,
\end{align}
where the factor $2$ comes from the fact that $X$ is complex-valued. Since one furthermore
has $\E \Big[X_{N}^2(x)\Big] = 0$, the relevant Wick products \slash powers up to degree four are given by 
\begin{equs}
\Wick{|X_N|^2}&= |X_N|^2 - \<tadpole>_{N}\;,\qquad&
\Wick{ |X_N|^4 } &= |X_N|^4 -4\<tadpole>_{N} |X_N|^2+ 2 \<tadpole>_N^2\;.
\label{Wick1} \\
\Wick{ |X_N|^2 X_N    } &=  \big( |X_N|^2-2 \<tadpole>_{N}   \big) X_N \;,\qquad&
\Wick{ |X_N|^2  \cj{X_N}    } &=  \big( |X_N|^2-2 \<tadpole>_{N}   \big) \cj{X_N}.
\label{Wick2}
\end{equs}
The definitions \eqref{Wick1}--\eqref{Wick2} have the effect of removing all divergent contributions from these expressions, 
so that their limits exist as  $N\to \infty$.

\begin{lemma}\label{LEM:moment}   
For any finite $p \ge 2$ and $\eta>0$, each Wick power in \eqref{Wick1}--\eqref{Wick2}, viewed as a $C^{ - \eta}$-valued
random variable, converges in $L^p$ to a finite limit as $N\to \infty$.
\end{lemma}

\subsection{Ginzburg--Landau Gibbs measure}\label{SUBSEC:Gibbs}

Since the Dirichlet Gaussian free field $X$ in \eqref{Gauss1} is distribution-valued, the nonlinear interaction term 
appearing in the Ginzburg--Landau energy cannot be defined directly. However, extending the definitions \eqref{Wick1}
to Wick powers of $\phi$ via \eqref{Gauss1} and linearity, we can define a renormalised interaction functional
\begin{equ}[RENP]
\mathcal{V}(\phi) \coloneqq  \frac 1{4} \int_{\O} \Wick{(1-|\phi(x)|^2)^2}\,dx
\end{equ}
It is by now standard \cite{Nelson, OTh, BG} that even though $\mathcal{V}$ is not bounded below,
$\exp(-\mathcal{V}(\phi))$ has moments of all orders under $ \mu_\be^Q$. In particular, this allows us to define
the Ginzburg--Landau Gibbs measure as follows.
\begin{proposition}\label{PROP:Gibbs}
For every $\eps, \beta>0$, one has
\begin{equ}[e:defZ]
Z_{\eps,\be}^Q= \int \exp\Big(-\frac \be{\eps^2}
\mathcal{V}(\phi)  \Big) \mu_\be^Q(d\phi) < \infty\;.
\end{equ}
In particular, the expression
\begin{equ}
d\rho^Q_{\eps, \be }(\phi)\coloneqq \frac{1}{Z_{\eps,\be}^Q} \exp\Big(-\frac \be{\eps^2}
\mathcal{V}(\phi)  \Big) \mu_\be^Q(d\phi),
\label{Gibbs}
\end{equ}
yields a probability measure on $C^{-\eta}$ for every $\eta > 0$.
\end{proposition}

It will be convenient to express Gaussian functional integrals with respect to the base measure $\mu^Q_\be=\Law\big(h_g+\be^{-\frac 12}X)$ defined in \eqref{Gauss1} in terms of an optimal control problem. We first define a centered Gaussian process $Y$ by
\begin{align}
Y(t,x)=\sum_{n \ge 1} \frac{B_n(t)}{\sqrt{\ld_n}} e_n(x), 
\end{align}
Here $\{B_n\}_{n \ge 1}$ are independent complex Brownian motions whose real and imaginary parts are independent standard real Brownian motions. Then
$\mu^Q_\be=\Law\big( h_g +  \be^{-\frac 12} Y(1) \big)$.
By setting $Y_N=\P_N Y$, we have $\Law(\P_N h_g +  \be^{-\frac 12} Y_N(1)  )=(\P_N)_{\#}\mu^Q_\be$.

Next, let $\mathbb{H}_a$ denote the space of progressively measurable processes $\Dr$ with paths in $H^1([0,1]; H^1(\O))$, satisfying $\Dr(0)=0$ and
\begin{align*}
\E\bigg[\int_0^1 \|  \dot{\Dr}(t) \|_{H^1_x}^2 dt \bigg]<\infty,
\end{align*}
where $ \dot{\Dr}$ denotes the time derivative. We are now ready to state the  Bou\'e--Dupuis variational formula \cite{BD, Ust}; in particular, see \cite[Thm~7]{Ust} and \cite[Thm~2]{BG}.

\begin{lemma}\label{LEM:BD}
Let $Q\in \N$, $N \in \N$, and let $\be>0$. Suppose that  $F$ is a measurable real-valued functional such that
$\E_{\mu_\be^Q}\big[|F(\phi_N)|^p\big] < \infty$ and $\E_{\mu_\be^Q}\big[|e^{-F(\phi_N)}|^q \big] < \infty$ for some $1 < p, q < \infty$ with $\frac 1p + \frac 1q = 1$.
Then, we have
\begin{align}
-\log \E_{\mu^Q_\be}\Big[ e^{-F(\phi_N)}   \Big]=\inf_{ \Dr \in \Ha }  \E\bigg[ F\big(
\P_N (h_g +  \be^{-\frac 12}Y(1)
+\be^{-\frac 12} \Dr(1)) \big)  +\frac 12 \int_0^1 \|  \dot{\Dr}(t) \|_{H^1_x}^2 dt  \bigg], 
\label{VAR1}
\end{align}
where $h_g$ is the harmonic extension of the boundary data $g$ with  degree $Q$, as in \eqref{Gauss1}, and $\Dr_N=\P_N \Dr$. Here the expectation $\E = \E_\PP$ is an  expectation with respect to the underlying probability measure~$\PP$. 
\end{lemma}

In the following, we use the shorthand notations $Y_1\coloneqq Y(1)$ and $\Dr_1\coloneqq \Dr(1)$ for convenience. Note that in Lemma~\ref{LEM:BD}, the variational formula \eqref{VAR1} is stated with an ultraviolet (small-scale) cutoff $\P_N$. Using the $\Gamma$-convergence argument in \cite[Theorem 1]{BG}, one can remove this cutoff $\P_N$ in the variational characterization of the Ginzburg–Landau Gibbs measure $\rho_{\eps,\beta}^Q$.

\begin{lemma}\label{LEM:VARGA}
Let $f: H^{-\eta}(\O) \to \R$ be a continuous and bounded functional, and let $\mathcal{V}$ be the renormalized potential. Then
\begin{align}
&-\log  \E_{\mu^Q_\be}\Big[  e^{-f(\phi) -\frac{\be}{\eps^2} \mathcal{V}(\phi)   }      \Big]  \notag \\
& = \inf_{\Dr \in \Ha}  \E\bigg[   f(h_g+ \be^{-\frac 12}Y_1+ \be^{-\frac 12}\Dr_1  )+\frac{\be}{\eps^2}\mathcal{V}(h_g+\be^{-\frac 12} Y_1+  \be^{-\frac 12}  \Dr_1  )         +\frac 12 \int_0^1 \|\dot\Dr(t) \|_{H^1_x}^2 dt  \bigg]. 
\label{VAR2}
\end{align}
\end{lemma}

\begin{proof}
Applying the Boué–Dupuis formula Lemma~\ref{LEM:BD}, we obtain that for any ultraviolet cutoff $\P_N$, $N \ge 1$,
\begin{align*}
&-\log  \E_{\mu^Q_\be}\Big[  e^{-f(\phi_N) -\frac{\be}{\eps^2} \mathcal{V}(\phi_N)   }      \Big] \\
& = \inf_{ \Dr \in \Ha}  \E\bigg[   f\big(\P_N( h_g+ \be^{-\frac 12}Y_1+  \be^{-\frac 12}  \Dr_1  ) \big)+\frac{\be}{\eps^2}\mathcal{V}\big(\P_N( h_g+\be^{-\frac 12} Y_1+ \be^{-\frac 12}  \Dr_1 ) \big)         +\frac 12 \int_0^1 \|\dot\Dr(t) \|_{H^1_x}^2 dt  \bigg]. 
\end{align*}
Using the proof of \cite[Theorem 1]{BG}, in particular the $\Gamma$-convergence as $N \to \infty$, we obtain \eqref{VAR2}.
\end{proof}

\section{Concentration of the measure }



Before proving Theorem~\ref{THM:1}, we first establish the asymptotic behavior of the free energy $\log Z_{\eps, \be_\eps}^Q$ 
defined in \eqref{e:defZ} in the joint limit $\eps \to 0$ and $\be_\eps \to \infty$. One has
\begin{proposition}\label{PROP:freeEne}
Let $\be_\eps \ge \eps^{-2-}$. Then 
\begin{align}
\be_\eps^{-1} \log Z^Q_{\eps, \be_\eps}=-\inf_{\phi \in h_g+ H^1 } E_\eps(\phi)+\tfrac 12 \| \nb h_g \|_{L^2}^2+o_\eps(1),
\label{free} 
\end{align}
where $h_g$ is the harmonic extension  defined in \eqref{Gauss1}.

\end{proposition}

\begin{remark} \label{REM:center}
Since the space $H^1$ defined in \eqref{Besov} consists of functions with vanishing trace on $\partial \O$, and $h_g$ has trace $g$, we have $h_g+H^1=\mathcal{C}_{Q,g}$.
Moreover, in \eqref{free}, the leading-order behavior of the free energy is not given solely by the minimal energy $\inf  E_\eps(\phi)$, but also includes the additional term $\frac 12\| \nabla h_g\|_{L^2}^2$. This is due to the definition of the base Gaussian measure centered at $h_g$, defined in \eqref{Gauss1}.
\end{remark}

\begin{proof}
We first derive the upper bound for the free energy. Using the variational representation of the partition function $Z^Q_{\eps,\be_\eps}$ from Lemma~\ref{LEM:VARGA}
\begin{align}
\be_\eps^{-1} \log Z^Q_{\eps, \be_\eps} &=\sup_{\Dr \in \Ha} \E\bigg[  -\frac{1}{\eps^2} \mathcal{V}(h_g+\be_\eps^{-\frac 12}(Y_1+\Dr_1) )-\frac{\be_\eps^{-1}}{2} \int_0^1 \|\dot\Dr(t) \|_{H^1_x}^2 dt           \bigg]  \notag \\
&=\sup_{\Dr \in \Ha}  \E\bigg[  -\frac{1}{\eps^2} \mathcal{V}(h_g+\be_\eps^{-\frac 12}Y_1+\Dr_1 )-\frac{1}{2} \int_0^1 \|\dot\Dr(t) \|_{H^1_x}^2 dt     \bigg],
\label{LAP0}
\end{align}
where, in the second equality, we perform a change of variables $\be_\eps^{-\frac 12 }\Dr \to \Dr$, which does not affect the variational problem. Since $\| \Dr_1\|_{  {H}^{1}}^2 \leq \int_0^1 \|  \dot{\Dr}(t) \|_{{H}^1}^2dt$ by Cauchy--Schwarz, 
\begin{align}
\be_\eps^{-1} \log Z^Q_{\eps, \be_\eps}\le \sup_{\Dr_1 \in  \mathbb{H}^1 }  \E\bigg[  -\frac{1}{\eps^2} \mathcal{V}(h_g+\be_\eps^{-\frac 12}Y_1+\Dr_1 )-\frac{1}{2} \|\nb\Dr_1 \|_{L^2}^2       \bigg],
\label{CG14}
\end{align}
where $\mathbb{H}^1$ denotes the space of $H^1$-valued random variables. Here, $\| \Dr_1 \|_{H^1} = \| \nb \Dr_1 \|_{L^2} $, which follows from our definition of the Dirichlet Sobolev space norm. Taking the change of variable 
\begin{align}
W=h_g+\Dr_1,
\label{LAP1}
\end{align}
we have
\begin{align}
\be_\eps^{-1} \log Z^Q_{\eps, \be_\eps}&\le \sup_{ W \in h_g+  \mathbb{H}^1 }  \E\bigg[  -\frac{1}{\eps^2} \mathcal{V}(\be_\eps^{-\frac 12}Y_1+W )-\frac{1}{2} \| \nb W \|_{L^2_x}^2   -\frac 12 \| \nb h_g \|_{L^2_x}^2 \notag \\
&\hphantom{XXXXXXXX} +\Re \int_{\O} \nb W \cdot \cj{ \nb h_g} \, dx     \bigg].
\label{LAP00}
\end{align}
Since $W-h_g \in H^1$ by \eqref{LAP1} and $h_g$ is harmonic in $\O$,
integration by parts gives
\begin{align} 
\int_{\O} \nb (W-h_g) \cdot \cj{ \nb h_g} \, dx=0,
\label{LAP2}
\end{align}
where the boundary term vanishes since $H^1$ is the Dirichlet zero-boundary Sobolev space; see \eqref{Besov}. Using \eqref{LAP00} and \eqref{LAP2}, we obtain 
\begin{align}
\be_\eps^{-1} \log Z^Q_{\eps, \be_\eps} &\le \sup_{ W \in h_g+  \mathbb{H}^1 }  \E\bigg[  -\frac{1}{\eps^2} \mathcal{V}(\be_\eps^{-\frac 12}Y_1+W )-\frac{1}{2} \| \nb W \|_{L^2_x}^2  \bigg]+\frac 12 \| \nb h_g \|_{L^2}^2.
\label{LAP6}
\end{align}
Expanding the potential $\mathcal{V}$ in \eqref{RENP} and grouping the terms according to their chaos order in $Y_1$,
\begin{align}
\frac 1{\eps^2}\mathcal{V}(\be_\eps^{-\frac 12}Y_1+W )&= \frac{1}{4\eps^2} \int_{\O} (|W|^2-1)^2 dx+\frac{\be_\eps^{-\frac 12} }{\eps^2} \Re \int_{\O} (|W|^2-1)Y_1 \cj W dx \notag \\
&\hphantom{X}+\frac{\be_\eps^{-1} }{\eps^2} \int_{\O} \Big[ \frac 12 (|W|^2-1) \Wick{|Y_1|^2} +     \Wick{ \big(  \Re(Y_1 \cj W) \big)^2   } \Big] dx \notag \\
&\hphantom{X}+\frac{\be_\eps^{-\frac 32} }{\eps^2} \Re \int_{\O} \Wick{|Y_1|^2 Y_1} \cj W dx+ \frac{\be_\eps^{-2} }{4\eps^2} \int_{\O} \Wick{|Y_1|^4} dx.
\label{JA14}
\end{align}
We omit the pure fourth-chaos term $\Wick{|Y_1|^4}$ since $\E[\Wick{|Y_1|^4}]=0$.
By combining the pure drift terms in \eqref{LAP6} and \eqref{JA14}, we obtain
\begin{align*}
-\frac{1}{2} \| \nb W \|_{L^2_x}^2 -\frac{1}{4\eps^2} \int_{\O} (|W|^2-1)^2 dx=-E_\eps(W).
\end{align*}
We now estimate the remaining terms in \eqref{JA14} as errors, starting with the largest term, of order $\frac{\be_\eps^{-\frac 12}}{\eps^2}$. From the definition of the energy $E_\eps$ in \eqref{GL1}, 
\begin{align}
&\| |W|^2-1 \|_{L^2} \le 2\eps E_\eps(W)^{\frac 12}, \qquad \| \nb W \|_{L^2}^2\le 2 E_\eps(W) \notag \\
&  \| W \|_{L^4}^4  \le 2 \| |W|^2-1 \|_{L^2}^2+2 |\O| \le 8\eps^2 E_\eps(W)+2 |\O|, 
\label{JA16} 
\end{align}
where $|\O|$ denotes the volume of  $\O$.
This implies
\begin{align}
\| (|W|^2-1) W\|_{L^1} &\le \| |W|^2-1 \|_{L^2} \| W\|_{L^2} \les \eps (1+E_\eps(W))^{\frac 34} \label{SF8} \\
\| \nb \big( (|W|^2-1)     W \big) \|_{L^1} &\les (1+ \|W \|_{L^4}^2)\| \nb W \|_{L^2} \les 1+E_\eps(W). \label{SF10} 
\end{align}
Hence, the interpolation  $\| f\|_{B_{1,1}^\eta} \les \| f\|_{L^1}^{1-\eta} \| \nb f\|_{L^1}^\eta+\| f\|_{L^1}$ gives
\begin{align}
\| (|W|^2-1)W \|_{B^{\eta}_{1,1} } \les \eps^{1-\eta}(1+E_\eps(W))^{\frac {3+\eta}{4}}.
\label{JA15}
\end{align}
Using the duality between $B_{1,1}^{\eta}$ and $C^{-\eta}$, \eqref{JA15}, and Young's inequality,   
\begin{align}
\bigg| \frac{\be_\eps^{-\frac 12} }{\eps^2}  \int_{\O} (|W|^2-1)Y_1 \cj W dx \bigg| &\les \be_\eps^{-\frac 12} \eps^{-2} \| Y_1\|_{C^{-\eta}} \eps^{1-\eta} (1+E_\eps(W))^{\frac{3+\eta}{4}} \notag \\
&\les \frac{\be_\eps^{-\frac 12} }{\eps^{1+\eta}}\Big(1+E_\eps(W)+\| Y_1 \|_{C^{-\eta}}^{\frac{4}{1-\eta}} \Big).
\label{JA20} 
\end{align}
This, together with Lemma~\ref{LEM:moment}, implies that 
\begin{align}
\E \bigg| \frac{\be_\eps^{-\frac 12} }{\eps^2} \Re  \int_{\O} (|W|^2-1)Y_1 \cj W dx \bigg| \les \frac{\be_\eps^{-\frac 12} }{\eps^{1+\eta}}\big(1+   \E[ E_\eps(W) ] \big).
\label{JA17}
\end{align}
Combining Lemma~\ref{LEM:Dr1}, Lemma~\ref{LEM:moment} and \eqref{JA16}, we control the remaining error terms in \eqref{JA14} as follows 
\begin{align}
\E\bigg| \frac{\be_\eps^{-1} }{\eps^2} \int_{\O} \Big[ \frac 12 (|W|^2-1) \Wick{|Y_1|^2} +     \Wick{ \big(  \Re(Y_1 \cj W) \big)^2   } \Big] dx \bigg| &\les \frac{\be_\eps^{-1} }{\eps^2} \Big(1+ \E[ E_\eps(W) ] \Big) \notag \\
\E \bigg| \frac{\be_\eps^{-\frac 32} }{\eps^2} \Re \int_{\O} \Wick{|Y_1|^2 Y_1} \cj W dx \bigg|  &\les \frac{\be_\eps^{-\frac 32} }{\eps^2} \Big(1+ \E[ E_\eps(W) ] \Big).
\label{JA18}
\end{align}
Under the condition $\be_\eps \ge \eps^{-2-} $, we have  $\be_\eps^{-1} \eps^{-2} \le \be_\eps^{-\frac 12 } \eps^{-1-\eta}$ and $\be_\eps^{-\frac 32}\eps^{-2} \le  \be_\eps^{-\frac 12 } \eps^{-1-\eta}$. This, together with \eqref{LAP6}, \eqref{JA17}, and \eqref{JA18}, implies
\begin{align}
\be_\eps^{-1} \log Z^Q_{\eps, \be_\eps} \le \sup_{ W \in h_g+  \mathbb{H}^1 }  \E\bigg[ -E_{\eps}(W) + \frac{C\be_\eps^{-\frac 12} }{\eps^{1+\eta}}\big(1+    E_\eps(W)  \big)  \bigg]+\frac 12 \| \nb h_g \|_{L^2}^2
\label{JA19} 
\end{align}
for some $C>0$. Note that 
\begin{align*}
&-E_{\eps}(W) + \frac{C\be_\eps^{-\frac 12} }{\eps^{1+\eta}}\big(1+    E_\eps(W)  \big)\\
&=-E_\eps(v_\eps)-\bigg(1-\frac{C\be_\eps^{-\frac 12} }{\eps^{1+\eta}}  \bigg)\big(E_\eps(W)-E_\eps(v_\eps) \big) +\frac{C\be_\eps^{-\frac 12} }{\eps^{1+\eta}}\big(1+    E_\eps(v_\eps)  \big),
\end{align*}
where $v_\eps$ is a minimizer of the energy $E_\eps$ in \eqref{Min1}. Since $ \frac{C\be_\eps^{-\frac 12 } }{\eps^{1+\eta}} \le \frac 12$, $E_\eps(W)-E_\eps(v_\eps) \ge 0$, and $E_\eps(v_\eps)\les Q \abs{\log \eps}$, 
\begin{align*}
-E_{\eps}(W) + \frac{C\be_\eps^{-\frac 12} }{\eps^{1+\eta}}\big(1+    E_\eps(W)  \big) \le -\frac 12 E_\eps(W)-\frac 12 E_\eps(v_\eps) +\frac{C\be_\eps^{-\frac 12} }{\eps^{1+\eta}}\big(1+    \abs{\log \eps}  \big).
\end{align*}
This, together with \eqref{JA19}, implies that 
\begin{align}
\be_\eps^{-1} \log Z^Q_{\eps, \be_\eps} &\le \sup_{ W \in h_g+  \mathbb{H}^1 } \E\Big[-\frac 12 E_\eps(W) \Big]-\frac 12 E_\eps(v_\eps)+\frac 12 \| \nb h_g\|_{L^2}^2+\frac{C\be_\eps^{-\frac 12} }{\eps^{1+\eta}}\big(1+    \abs{\log \eps}  \big) \notag  \\
&=- E_\eps(v_\eps)+\frac 12 \| \nb h_g\|_{L^2}^2+\frac{C\be_\eps^{-\frac 12} }{\eps^{1+\eta}}\big(1+    \abs{\log \eps}  \big),
\label{JA21}
\end{align}
where $\sup_W \E\big[- E_\eps(W)\big]=- E_\eps(v_\eps)$. Hence under $\be_\eps \ge \eps^{-2-}$,
\begin{align}
\be_\eps^{-1} \log Z^Q_{\eps, \be_\eps} \le -\inf_{\phi \in h_g+H^1 } E_\eps(\phi)  +\frac 12  \| \nb h_g \|_{L^2}^2+O(\eps^{0+})
\label{LAP14} 
\end{align}
as $\eps \to 0$, where we used that $v_\eps$ is a minimizer of the energy $E_\eps$.

Next, we derive the lower bound for the free energy. Recall from \eqref{LAP0} that
\begin{align}
\be_\eps^{-1} \log Z^Q_{\eps, \be_\eps}    =\sup_{ \Dr \in \Ha}  \E\bigg[  -\frac{1}{\eps^2} \mathcal{V}(h_g+\be_\eps^{-\frac 12}Y_1+\Dr_1 )-\frac{1}{2} \int_0^1 \|\dot\Dr(t) \|_{H^1_x}^2 dt      \bigg].
\label{LAP7}
\end{align}
We choose the deterministic drift
\begin{align}
\Dr^0(t)=t(-h_g+v_\eps), \qquad 0 \le t \le 1,
\label{LAP8} 
\end{align} 
where $v_\eps$ is a minimizer of the energy $E_\eps$ in \eqref{Min1}.
Note that in \eqref{LAP8} the choice of the drift $\Dr^0(t)$  is admissible $\Dr^0 \in \Ha$ since $h_g, v_\eps$ are deterministic, and hence $\Dr^0$ is adapted and satisfies the required regularity condition. Applying \eqref{LAP8} to \eqref{LAP7}, 
\begin{align}
\be_\eps^{-1} \log Z^Q_{\eps, \be_\eps} \ge \E\bigg[-\frac{1}{\eps^2} \mathcal{V}\big( \be_\eps^{-\frac 12}Y_1    + v_\eps \big)   - \frac{1}{2} \int_0^1 \|\dot\Dr^0(t) \|_{H^1_x}^2 dt    \bigg].
\label{LAP11}
\end{align}
By the definition of the chosen drift $\Dr^0$ in \eqref{LAP8}
\begin{align}
\frac 12 \int_0^1 \| \dot \Dr^0(t) \|_{H^1_x}^2 dt&= \frac 12   \|   \nb (-h_g+v_\eps )    \|_{L^2}^2 \notag \\
&=\frac 12 \| \nb v_\eps \|_{L^2}^2+\frac 12 \| \nb h_g \|_{L^2}^2 -\Re \int_{\O} \cj{ \nb h_g } \nb v_\eps dx \notag \\
&=\frac 12 \| \nb v_\eps \|_{L^2}^2- \frac 12 \| \nb h_g \|_{L^2}^2,
\label{LAP10} 
\end{align}
where in the last line we used \eqref{LAP2}. By plugging \eqref{LAP10} into \eqref{LAP11},
\begin{align}
\be_\eps^{-1} \log Z^Q_{\eps, \be_\eps} \ge \E\bigg[-\frac{1}{\eps^2} \mathcal{V}\big( \be_\eps^{-\frac 12}Y_1  + v_\eps \big)   -\frac 12 \| \nb v_\eps \|_{L^2}^2     \bigg]+\frac 12 \| \nb h_g \|_{L^2}^2.
\label{LAP12}
\end{align}
Since $v_\eps$ is deterministic and all non-zero Wick powers are centered, every stochastic term in \eqref{JA14} has zero expectation. Therefore,
\begin{align}
\be_\eps^{-1} \log Z^Q_{\eps, \be_\eps }\ge - E_\eps(v_\eps)+\frac 12 \| \nb h_g\|_{L^2}^2=-\inf_{\phi \in h_g+H^1 } E_\eps(\phi)  +\frac 12  \| \nb h_g \|_{L^2}^2.
\label{LAP15} 
\end{align}
Combining \eqref{LAP14} and \eqref{LAP15}, we complete the proof. 
\end{proof}

\begin{remark} 
A key point in controlling the first-order chaos contribution in \eqref{JA14} and \eqref{JA20} is that the two terms $\frac{\be_\eps^{-\frac 12}}{\eps^2}\int |W|^2 \cj{W} Y_1 dx  $ and $\frac{\be_\eps^{-\frac 12} }{\eps^2} \int Y_1 \cj W dx $ should be combined before being estimated. These terms carry the largest prefactor $\be_\eps^{-\frac 12}\eps^{-2}$. Estimating them separately only yields control under the stronger condition $\be_\eps \ge \eps^{-4-}$. By combining the two terms and exploiting the resulting Ginzburg–Landau energy structure, as in \eqref{JA15}, we gain an additional factor of $\eps^{1-\eta}$ through \eqref{JA20}. Consequently, the first-order chaos contribution can be controlled under the weaker condition $\be_\eps \ge \eps^{-2-}$.
\end{remark}

We present the lemma, which was used in the proof of Proposition~\ref{PROP:freeEne}.  
\begin{lemma} \label{LEM:Dr1}
Let $\eta>0$. For every $\dl>0$, there exists $c(\dl)>0$ such that
\begin{align*}
\bigg| \int_{\O}  \Wick{|Y_1|^2 Y_1}  W dx  \bigg|
&\le c(\dl) \| \Wick{|Y_1|^2 Y_1}   \|_{C^{-\eta}}^2  
+ \dl 
\| W \|_{ \mathcal{H}^{1}}^2   
\\
\bigg| \int_{\O}  \Wick{|Y_1|^2} |W|^2 dx \bigg|
&\le c(\dl) \| \Wick{|Y_1|^2} \|_{C^{-\eta}}^4  
+ \dl \Big(
\| W \|_{ \mathcal{H}^{1}}^2 + 
\| W \|_{L^4}^4   \Big)   
 \\
\bigg| \int_{\O }  Y_1 |W|^2 W    dx\bigg|
&\le c(\dl)  \| Y_1 \|_{C^{-\eta}}^{c_0}+ \dl \Big(
\| W\|_{ \mathcal{H}^{1}}^2 + 
\| W \|_{L^4}^4   \Big)
\\
\bigg| \int_{\O}  Y_1 W dx \bigg| &\le c(\dl) \|Y_1 \|_{C^{-\eta}}^2 +\dl \| W \|_{\mathcal{H}^1}^2
\end{align*}
for some $c_0>0$.
\end{lemma}

\begin{proof}
The estimates follow from Besov space duality, embedding, and Young's inequality. For details, see \cite[Lemma 3.5]{OSeoT}.
\end{proof}


In order to prove Theorem~\ref{THM:1}, we also study the stability of the multi-vortex manifold.
\begin{lemma}\label{LEM:STABILITY}
For any $\dl>0$, there exist $c=c(\dl)>0$ and $\eps_0=\eps_0(\dl)>0$ such that if $\phi \in h_g +H^1$ satisfies
\begin{align*}
\textup{dist}_{L^2}(\phi, \mathcal{M}^Q_\eps )=\inf_{(\xi_1^*,\dots, \xi_Q^*) \in \mathcal{W} } \| \phi- V^\eps_{\xi_1^*,\dots, \xi_Q^*} \|_{L^2} \ge \dl, 
\end{align*}
then
\begin{align*}
E_\eps(\phi) \ge \inf_{\phi \in h_g+H^1 } E_\eps(\phi)+c(\dl)
\end{align*}
for all $0<\eps \le \eps_0$.

\end{lemma}

\begin{proof}
We prove Lemma~\ref{LEM:STABILITY} by contradiction. Suppose that the conclusion fails. Then there exists $\delta>0$ such that for every $n\in\N$, there exist $\eps_n \to 0 $ and $\psi_n \in h_g+H^1$ satisfying
\begin{align}
\textup{dist}_{L^2}( \psi_n , \mathcal{M}^Q_{\eps_n} ) \ge \delta
\label{sta0} 
\end{align}
but
\begin{align}
\inf_{\phi \in h_g+H^1} E_{\eps_n}(\phi) \le E_{\eps_n}(\psi_n) < \inf_{\phi \in h_g+H^1} E_{\eps_n}(\phi) + \frac1n.
\label{sta}
\end{align}
This implies that $\psi_n$ has the same energy expansion as the minimizers \eqref{OPTE}
\begin{align*}
E_{\eps_n}(\psi_n)= Q \pi \log \frac 1{\eps_n}+\inf_{(\xi_1, \dots, \xi_Q) \in \O^Q} W(\xi_1,\dots, \xi_Q)+ \g Q +o_n(1)
\end{align*}
as $n  \to \infty$.  Hence, by the compactness theorem for minimizing Ginzburg--Landau sequences, as developed in \cite[Theorems 1.1 and 1.3]{PR00} or \cite[Theorem 14.1]{SS07}, and originally proved in \cite[Chapters VI--VIII]{BBH}, after passing to a subsequence, there exists $\xi^*=(\xi_1^*,\dots, \xi_Q^*) \in \mathcal{W}$, where $\mathcal{W}$ denotes the set of minimizers of  $W$, such that
\begin{align}
\| \psi_n- u_{\xi^*} \|_{L^2} \to 0
\label{min1} 
\end{align}
as $n \to \infty$. Here $u_{\xi^*}(x)= e^{ih_{\xi^*}(x) } \prod_{j=1}^Q e^{ i \dr(x-\xi_j^*) }$, where $h_{\xi^*}$ is the harmonic correction introduced to match the boundary condition, as in Proposition~\ref{PROP:BBH1}.
Since 
\begin{align*}
V_{\xi_1^*,\dots, \xi_Q^*}^\eps(x)= e^{ih_{\xi^*}(x)}  \prod_{j=1}^Q \rho\bigg(\frac{|x-\xi_j^{*}|}{\eps} \bigg)  e^{i \theta(x-\xi_j^{*} )}  
\end{align*}
as defined in \eqref{multivortex}, and $\rho(r ) \to 1$ as $r \to \infty$,
\begin{align}
\| u_{\xi^*}- V_{\xi_1^*,\dots, \xi_Q^*}^{\eps_n} \|_{L^2} \to 0
\label{min2}
\end{align}
as $\eps_n \to 0$. Combining \eqref{min1} and \eqref{min2} yields 
\begin{align*}
\textup{dist}_{L^2}( \psi_n , \mathcal{M}^Q_{\eps_n} )\le \| \psi_n- u_{\xi^*} \|_{L^2}+\| u_{\xi^*} -V_{\xi_1^*,\dots,\xi_Q^*}^{\eps_n} \|_{L^2} \to 0 
\end{align*}
as $n \to \infty$. This contradicts \eqref{sta0}.
\end{proof}

Before presenting the proof of Theorem~\ref{THM:1}, we prove the following lemma, which will be used together with Proposition~\ref{PROP:freeEne}. 
\begin{lemma}\label{LEM:uppfree}
Let $\be_\eps \ge \eps^{-2-}$, $\dl>0$, and $ \eta>0$. Then, writing
$A_{\eps, \dl}=\big\{ \textup{dist}_{H^{-\eta}}(\phi, \M_\eps^Q) \ge \dl   \big\} $ for $\M_\eps^Q$ the vortex manifold defined in \eqref{multivortexman} and setting
\begin{align}
Z^Q_{\eps, \be}[A]=\int_{A} \exp\Big( -\frac {\be}{\eps^2} \mathcal{V}(\phi)  \Big) \mu_{\be}^Q(d\phi),
\label{PART0}
\end{align}
one has
\begin{align*}
\be_\eps^{-1} \log Z^Q_{\eps, \be_\eps}[A_{\eps, \dl}]\le -\inf_{\phi \in h_g+H^1} E_\eps(\phi)-c(\dl) +\tfrac 12 \| \nb h_g \|_{L^2}^2 +o_\eps(1),
\end{align*}
where $c(\dl)>0$ is from Lemma~\ref{LEM:STABILITY}.
\end{lemma}

\begin{proof}
To handle the restriction to $A_{\eps,\dl}$, we introduce the bounded continuous penalty function
\begin{align*}
\Psi_{\eps,\dl}(\phi)\coloneqq \Big( \dl - \textup{dist}_{H^{-\eta}}(\phi, \mathcal{M}^Q_\eps )  \Big)^2_{+},
\end{align*}
where $x_{+}\coloneqq \max\{x,0\}$. Then $0 \le \Psi_{\eps,\dl}(\phi) \le \dl^2$ for all $\phi$ and  $\Psi_{\eps,\dl}(\phi)=0$  whenever  $\phi \in A_{\eps,\dl}$. This implies that  for any $M>0$,
\begin{align*}
\ind_{ A_{\eps,\dl}   }(\phi) \le e^{-\be_\eps  M  \Psi_{\eps,\dl}(\phi)  }.
\end{align*}
Then, the definition of $Z^Q_{\eps, \be_\eps}[A_{\eps, \dl}]$ gives
\begin{align*}
Z^Q_{\eps, \be_\eps}[A_{\eps, \dl}] \le \int e^{ -\frac{\be_\eps}{\eps^2 } \mathcal{V}(\phi)-\be_\eps  M    \Psi_{\eps,\dl}(\phi)  } \mu^Q_{\be_\eps}(\phi).
\end{align*}
Following \eqref{LAP0}, \eqref{LAP00}, and \eqref{LAP6} with $W=h_g+\Dr_1$ as in \eqref{LAP1},
\begin{align*}
&\be_\eps^{-1} \log Z^Q_{\eps, \be_\eps}[A_{\eps, \dl}]\\
&\le \sup_{ W \in h_g+  \mathbb{H}^1 }  \E\bigg[  -\frac{1}{\eps^2} \mathcal{V}(\be_\eps^{-\frac 12}Y_1+W ) -M  \Psi_{\eps,\dl}(\be_\eps^{-\frac 12}Y_1+W )  -\frac{1}{2} \| \nb W \|_{L^2_x}^2  \bigg]+\frac 12 \| \nb h_g \|_{L^2}^2.
\end{align*}
Following the same steps as in the derivation of \eqref{JA21}, we obtain
\begin{align}
\be_\eps^{-1} \log Z^Q_{\eps, \be_\eps}[A_{\eps, \dl}] \le & \sup_{ W \in h_g+  \mathbb{H}^1 } \E\Big[-\tfrac 12 E_\eps(W)-M  \Psi_{\eps,\dl}(\be_\eps^{-\frac 12}Y_1+W ) \Big] \notag \\
&\hphantom{X}-\tfrac 12 E_\eps(v_\eps)+\tfrac 12 \| \nb h_g\|_{L^2}^2+\frac{C\be_\eps^{-\frac 12} }{\eps^{1+\eta}}\big(1+    \abs{\log \eps}  \big),
\label{HG5} 
\end{align}
where $v_\eps$ is a minimizer of the energy $E_\eps$. Define $G_\eps\coloneqq \big\{ \| \be_\eps^{-\frac 12}Y_1 \|_{H^{-\eta}} \le \frac{\dl}{4}     \big\}$. Since, from Lemma~\ref{LEM:moment}, $\E\big[ \| \be_\eps^{-\frac 12} Y_1 \|_{H^{-\eta}}^p \big] \to 0$ as $\eps \to 0$, we obtain 
\begin{align}
\PP(G_\eps) =1+O(\eps^{0+})
\label{SF1} 
\end{align}
as $\eps \to 0$. On the set $G_\eps$, we consider the two cases: $\textup{dist}_{H^{-\eta}}(W, \mathcal{M}^Q_\eps ) \ge \frac \dl4 $ and $\textup{dist}_{H^{-\eta}}(W, \mathcal{M}^Q_\eps ) < \frac \dl4 $. 

For the first case, since $\textup{dist}_{L^2}(W, \mathcal{M}^Q_\eps ) \ges \frac \dl4$, thanks to Lemma~\ref{LEM:STABILITY} and $\Psi_{\eps,\dl} \ge 0$,
\begin{align}
\tfrac 12 E_\eps(W)+M \Psi_{\eps,\dl}(\be_\eps^{-\frac 12}Y_1+W ) \ge \tfrac 12 \inf_{\phi \in h_g+H^1} E_\eps(\phi)+c_0( \dl/4),
\label{HG0}
\end{align}
where $c_0( \dl/4)>0$. For the second case $\textup{dist}_{H^{-\eta}}(W, \mathcal{M}^Q_\eps ) < \frac \dl4 $, on the set $G_\eps$, we have  $\textup{dist}_{H^{-\eta}}(W+\be_\eps^{-\frac 12}Y_1, \mathcal{M}^Q_\eps ) < \frac \dl2 $.
This implies that $\Psi_{\eps,\dl}(W+\be_\eps^{-\frac 12}Y_1) \ge (\dl-\dl/2)^2=\frac{\dl^2}{4}  $. Hence 
\begin{align}
\tfrac 12 E_\eps(W)+M \Psi_{\eps,\dl}(\be_\eps^{-\frac 12}Y_1+W ) \ge \tfrac 12 \inf_{\phi \in h_g+H^1} E_\eps(\phi)+\frac{M \dl^2}{4}.
\label{HG1}
\end{align}
Choose $M=\frac{4c_0(\dl/4) }{\dl^2}$. Then, combining \eqref{HG0} and \eqref{HG1} gives 
\begin{align}
\tfrac 12 E_\eps(W)+M \Psi_{\eps,\dl}(\be_\eps^{-\frac 12}Y_1+W ) \ge \tfrac 12 \inf_{\phi \in h_g+H^1} E_\eps(\phi)+c_0( \dl/4) \qquad \textup{on $G_\eps$}.
\label{HG2}
\end{align}
At least on $G_\eps^c$, we have that since $\Psi_{\eps,\dl} \ge 0$, 
\begin{align}
\tfrac 12 E_\eps(W)+M \Psi_{\eps,\dl}(\be_\eps^{-\frac 12}Y_1+W ) \ge  \tfrac 12\inf_{\phi \in h_g+H^1} E_\eps(\phi) \qquad \textup{on $G_\eps^c$}.
\label{HG3}
\end{align}
Combining \eqref{HG2} and \eqref{HG3}, we obtain the following pointwise bound
\begin{align*}
\tfrac 12 E_\eps(W)+M \Psi_{\eps,\dl}(\be_\eps^{-\frac 12}Y_1+W ) \ge \tfrac 12 \inf_{\phi \in h_g+H^1} E_\eps(\phi)+c_0(\dl/4) \cdot \ind_{G_\eps}.
\end{align*}
Since $\PP(G_\eps)=1-O(\eps^{0+})$ as $\eps \to 0$, we have
\begin{align}
\sup_{ W \in h_g+  \mathbb{H}^1 }  \E\Big[ -\tfrac 12 E_{\eps}(W)  -M  \Psi_{\eps,\dl}(\be_\eps^{-\frac 12}Y_1+W )      \Big]  \le -\tfrac 12\inf_{\phi \in h_g+H^1} E_\eps(\phi)-c_0(\dl/4)(1-O(\eps^{0+})).
\label{HG4}
\end{align}
Combining \eqref{HG5} and \eqref{HG4},
\begin{align}
\be_\eps^{-1} \log Z^Q_{\eps, \be_\eps}[A_{\eps, \dl}]\le -\inf_{\phi \in h_g+H^1} E_\eps(\phi) +\tfrac 12 \| \nb h_g \|_{L^2}^2-c(\dl/4)  +\frac{C\be_\eps^{-\frac 12} }{\eps^{1+\eta}}\big(1+    \abs{\log \eps}  \big).
\label{SF3} 
\end{align}
This completes the proof. 
\end{proof}

We are now ready to prove Theorem~\ref{THM:1}.

\begin{proof}[Proof of Theorem~\ref{THM:1}]
By denoting $A_{\eps, \dl}=\big\{ \textup{dist}_{H^{-\eta}}(\phi, \M_\eps^Q) \ge \dl   \big\} $, we write 
\begin{align*}
\be_\eps^{-1} \log \rho^Q_{\eps, \beta_\eps} \big(   A_{\eps,\dl} \big)=\be_\eps^{-1} \log  \frac{Z^Q_{\eps,\be_\eps}[A_{\eps,\dl}] }{Z^Q_{\eps,\be_\eps}}, 
\end{align*}
where $Z^Q_{\eps, \be_\eps}[A_{\eps, \dl}]$ is defined in \eqref{PART0}. Using Proposition~\ref{PROP:freeEne} and Lemma~\ref{LEM:uppfree},
\begin{align*}
\limsup_{\eps \to 0} \be_\eps^{-1} \log \rho^Q_{\eps, \beta_\eps} \big(   A_{\eps,\dl} \big)
\le -c(\dl).
\end{align*}
This completes the proof of Theorem~\ref{THM:1}.
\end{proof}





As a corollary, we now consider the single-vortex case $u_\eps(x)=\rho_\eps(|x|)e^{i \dr(x)}$, introduced in \eqref{single}.
\begin{corollary}\label{COR:LDPsingle}
Let $\be_\eps \ge \eps^{-2-}$ and $\dl>0$. Then there exists a constant $c=c(\dl)>0$ such that 
\begin{align*}
\limsup_{\eps \to 0}  \be_\eps^{-1} \log \rho_{\eps, \beta_\eps} \big( \{  \| \phi-u_\eps \|_{H^{-\eta}} \ge \dl   \}  \big) \le -c(\dl). 
\end{align*}

\end{corollary}

\begin{proof}
By Remark~\ref{REM:Q1}, the renormalized energy $W$ has the unique minimizer $\xi^*=0$.
Moreover, by Remark~\ref{REM:phase}, the corresponding harmonic correction vanishes, that is,  $h_{\xi^*}=0$. Therefore, Theorem~\ref{THM:1} implies 
\begin{align}
\limsup_{\eps \to 0}  \be_\eps^{-1} \log \rho_{\eps, \beta_\eps} \Big( \big\{  \| \phi-\rho(\tfrac{|\cdot|}{\eps})e^{i\dr} \|_{H^{-\eta}} \ge \tfrac \dl2   \big\}  \Big) \le -c(\dl). 
\label{LDP0} 
\end{align}
Note that  $\| \rho_\eps  e^{i \dr} - \rho(\frac{\cdot}{\eps}) e^{i\dr}  \|_{H^{-\eta}} \le \| \rho_\eps   - \rho(\frac{\cdot}{\eps})   \|_{L^2 } \to 0$ as $\eps \to 0$. This implies
\begin{align*}
\big\{ \| \phi- \rho_\eps e^{i\dr} \|_{H^{-\eta}} \ge \dl  \big \} \subset \big\{  \| \phi-\rho(\tfrac{\cdot}{\eps}) e^{ i\dr} \|_{H^{-\eta}} \ge \tfrac \dl2    \big \}.
\end{align*}
This, together with \eqref{LDP0}, completes the proof.
\end{proof}

\section{Correlation analysis}\label{SEC:RACLT}

Before proving the central limit theorems in Theorem~\ref{THM:2}, we establish several preliminary results, focusing in particular on a new covariance operator.
In this section, we study the Gaussian measure with covariance $\mathcal{L}_{u_\eps}^{-1}$, where $\mathcal{L}_{u_\eps}$ is the second variation operator evaluated at $u_\eps$
\begin{align}
\mathcal{L}_{u_\eps} v\coloneqq \nb^2 E_\eps(u_\eps)v =-\Dl v -\frac 1{\eps^2}(1-|u_\eps|^2)v +\frac{2}{\eps^2} \Re(\cj{u_\eps} v )u_\eps,
\label{LIN}
\end{align}
subject to zero Dirichlet boundary conditions\footnote{This measure acts on the fluctuation variable $v$ in the coordinate representation $\phi=u_\eps+v$, where $\phi$ and $u_\eps$ have the same boundary data; see Subsection~\ref{SUBSEC:COORD}.}.  Note that the Schr\"odinger operator $\mathcal{L}_{u_\eps}$ is strictly positive, see Proposition \ref{PROP:spec} below. 
By introducing a new basis corresponding to the radial and angular directions of the vortex $u_\eps$, we express the covariance operator as
\begin{align*}
G_{u_\eps}=\mathcal{L}_{u_\eps}^{-1}&=\begin{pmatrix}
G_{ \textup{11} } &  *  \\
* &   G_{ \textup{22} }
\end{pmatrix}.
\end{align*}
Here $G_{11}$ and $G_{22}$ denote the radial–radial and angular–angular components, respectively; see Subsection \ref{SUBSEC:racoordinate} for more precise definitions. In this section, we mainly study the correlation structures associated with $G_{11}$ and $G_{22}$ and their scaling limits; see Propositions~\ref{PROP:G11} and \ref{PROP:G22}. These covariance limits describe the limiting Gaussian fluctuation structures underlying Theorem~\ref{THM:2}, with the Gaussian reduction of the Gibbs measure in Section~\ref{SEC:DET}.

\subsection{Partition function for Schr\"odinger operators}

In this subsection, we study the determinant associated with the following Schr\"odinger operator $\mathcal{L}_{u_\eps}$ in \eqref{LIN}.

The usual Fredholm determinant used to study the partition function associated with the operator $\mathcal{L}_{u_\eps}$ diverges due to its singular nature. We therefore introduce the renormalized determinant, the so-called Carleman--Fredholm determinant.
Before introducing the Carleman--Fredholm determinant, note that the operator $\mathcal{L}_{u_\eps}$ is not complex-linear since the term $\Re(\cj{u_\eps} v )u_\eps$
breaks complex linearity. 
Instead, we rewrite the operator in real vector form with $u_\eps=(\Re u_{\eps}, \Im u_{\eps} )$ and $v=(\Re v, \Im v)$, which implies $\Re(\cj{u_\eps} v )u_\eps=(\Re u_{\eps} \Re v+ \Im u_{\eps} \Im v)u_\eps=(u_\eps \cdot v ) u_\eps $. Then 
\begin{align}
\mathcal{L}_{u_\eps} v&=-\Dl v -\frac 1{\eps^2}(1-|u_\eps|^2)v +\frac{2}{\eps^2} (u_\eps \cdot v) u_\eps \notag \\
&= (-\Dl +B_{u_\eps})v,
\label{defBe}
\end{align}
where
\begin{align}
 B_{u_\eps}\coloneqq  -\frac{1}{\eps^2} (1-|u_\eps|^2) \Id_{2\times 2}+\frac{2}{\eps^2}(u_\eps \otimes u_\eps ).
\label{defBe1}
\end{align}
Here $B_{u_\eps}(x)$ is a real symmetric matrix and so $\mathcal{L}_{u_\eps}=-\Dl+B_{u_\eps}$ is a real-linear self-adjoint operator. The formal expression of the Gaussian measure  with
covariance $\mathcal{L}_{u_\eps}^{-1}$ is given by
\begin{align}
\mu^\perp_{u_\eps}(dv) \propto \exp\Big( -\frac 12 \jb{ \mathcal{L}_{u_\eps} v,v    }   \Big) dv. 
\label{FDET}
\end{align}
We now express the Gaussian measure $\mu^\perp_{u_\eps}$ in terms of the  free field measure $\mu^\perp$ with covariance $(-\Dl)^{-1}$, subject to zero Dirichlet boundary conditions.

In two dimensions, Weyl's law implies that $(-\Dl)^{-1}$ is Hilbert–Schmidt (but not trace class). Since $B_{u_\eps}$ is a bounded multiplication operator for every fixed $\eps>0$, $(-\Dl)^{-1} B_{u_\eps} $ is Hilbert–Schmidt. Hence, by the Feldman--H\'ajek equivalence criterion,   $\mu^\perp_{u_\eps}$ and $\mu^\perp$ are equivalent. Moreover, their Radon--Nikodym derivative is given by
\begin{align}
\frac{d\mu^\perp_{u_\eps}}{d\mu^\perp}(v)=\textup{det}_2\big(\Id+(-\Dl)^{-1} B_{u_\eps} \big)^{\frac 12}\exp\Big(-\frac 12 \Wick{\jb{B_{u_\eps} v,v } } \Big).
\label{density} 
\end{align}
See~\cite[Theorem 6.4.6, Corollary 6.4.11]{Bog98} and also Remark~\ref{REM:density}. Here, $\textup{det}_2$ denotes the renormalized determinant, namely the Carleman--Fredholm determinant, and $\Wick{\jb{B_{u_\eps} v,v } }$ denotes the Wick-renormalized quadratic form with respect to $\mu^\perp$; see Remark~\ref{REM:density}.

To justify the density formula~\eqref{density} rigorously, recall that $\P_N$ acts componentwise and has range $\textup{span}_{\R}\{e_j, ie_j: 1 \le j \le N \}$, a real $2N$-dimensional space. We then define the truncated operator as follows
\begin{align}
\mathcal{L}_{u_\eps , N}\coloneqq \P_N \mathcal{L}_{u_\eps} \P_N&=  \P_N (-\Dl ) \P_N  \big( \Id + (\P_N (-\Dl) \P_N)^{-1} \P_N B_{u_\eps} \P_N  \big) \notag \\
&=-\Dl_N \big( \Id + ( -\Dl_N )^{-1}  B_{u_\eps, N}  \big),
\label{cutoffL}
\end{align}
where
$\Dl_N\coloneqq \P_N \Dl \P_N $ and $ B_{u_\eps,N}\coloneqq \P_N B_{u_\eps} \P_N$.

\begin{remark}\label{REM:density}
Let $\mu^\perp_{u_\eps, N}$ and $\mu^\perp_N$ denote the Gaussian measures with covariance operators $(\mathcal{L}_{u_\eps , N})^{-1}$ and $(-\Dl_N)^{-1}$, respectively. Using \eqref{cutoffL}, the finite-dimensional density formula gives
\begin{align}
\frac{d\mu^\perp_{u_\eps, N}}{d\mu^\perp_N}(v_N)=\textup{det}\big(\Id+(-\Dl_N)^{-1} B_{u_\eps, N} \big)^{\frac 12}\exp\Big(-\frac 12 \jb{B_{u_\eps} v_N,v_N }  \Big).
\label{density1} 
\end{align}
While this formula is well-defined for each finite $N$, the unrenormalized quadratic form does not  admit a meaningful limit as $N \to \infty$ since $v$ has law $\mu^\perp$.  Moreover, since $(-\Dl)^{-1} B_{u_\eps} $ is Hilbert–Schmidt but not necessarily trace class, the usual Fredholm determinant is not well-defined in the infinite-dimensional setting.
To pass to the limit $N\to \infty$, we introduce the Carleman--Fredholm determinant
\begin{align}
\textup{det}_2\big(\Id+(-\Dl)^{-1} B_{u_\eps} \big)&=\lim_{N \to \infty}\bigg( \textup{det}\big(\Id+(-\Dl_N)^{-1} B_{u_\eps,N} \big)e^{ -\textup{Tr}\big( (-\Dl_N)^{-1} B_{u_\eps,N} \big) } \bigg) 
\label{RENDET}
\end{align}
and the renormalized quadratic form
\begin{align*}
\Wick{\jb{B_{u_\eps} v,v } }&= \lim_{N \to \infty} \Big( \jb{B_{u_\eps,N} v_N,v_N } -\textup{Tr}\big( (-\Dl_N)^{-1} B_{u_\eps,N} \big) \Big),
\end{align*}
Here we used $\E_{\mu^\perp}\big[\jb{B_{u_\eps,N} v_N,v_N }\big]=\textup{Tr}\big( (-\Dl_N)^{-1} B_{u_\eps,N} \big)$. The same trace appears in both renormalizations, and the corresponding exponential corrections cancel exactly at the finite-dimensional level~\eqref{density1}. Passing to the limit yields the renormalized Gaussian density formula~\eqref{density}.
\end{remark}

We first compute this trace $\textup{Tr}\big(( -\Dl_N )^{-1}  B_{u_\eps, N}  \big)$ explicitly in Lemma~\ref{LEM:DET0}. The resulting trace formula will also be used in Lemma~\ref{LEM:trans}, particularly in~\eqref{ASP11} and \eqref{ASP10}, to justify the change of Gaussian reference measure and the renormalization of the Fredholm determinant.

\begin{lemma}\label{LEM:DET0}
Let $\eps>0$ and $N \ge 1$. Then
\begin{align}
\textup{Tr}\big(( -\Dl_N )^{-1}  B_{u_\eps, N}  \big)= \frac{1}{\eps^2} \sum_{j=1}^N \frac{4}{\ld_j} \int_{B_1 } \big( |u_\eps|^2-\tfrac 12  \big) |e_j(x)|^2 dx,
\label{TRACE} 
\end{align}
where  $e_j$ and $\ld_j$ denote the eigenfunctions and eigenvalues of the Dirichlet Laplacian $-\Dl$, respectively.
\end{lemma}

\begin{proof}
The operator 
\begin{align}
B_{u_\eps}\coloneqq  -\frac{1}{\eps^2} (1-|u_\eps|^2) \Id_{2\times 2}+\frac{2}{\eps^2}(u_\eps \otimes u_\eps )
\label{det1}
\end{align}
is a real symmetric $2\times 2$ matrix field, acting on $\R^2$-valued functions. Hence if $e_j$ is a Dirichlet eigenfunction of $-\Dl$, then in the real vector setting, a corresponding basis is given by $\mathbf{e}_{j,1}=(e_j,0)$ and $\mathbf{e}_{j,2}=(0, e_j)$.  Note that  $B_{u_\eps,N}\mathbf{e}_{j,\al}=\sum_{\substack{ i=1,\dots,N \\ \be=1,2 }} \jb{ B_{u_\eps } \mathbf{e}_{j,\al},  \mathbf{e}_{i, \be }    }\mathbf{e}_{i,\be}$. Since $(-\Dl_N)^{-1}\mathbf{e}_{i,\be}=\ld_{i}^{-1} \mathbf{e}_{i,\be}$ for $1\le i \le N$ and $\be=1,2$,  the operator $(-\Dl_N)^{-1} B_{u_\eps, N}$ is represented in the basis $\{  \mathbf{e}_{j,\al}  \}_{1\le j \le N, 1 \le \al \le 2}$ by the matrix

\begin{align*}
(-\Dl_N)^{-1} B_{u_\eps, N}=  \bigg(   \frac{   \jb{ B_{u_\eps } \mathbf{e}_{j,\al},  \mathbf{e}_{i, \be }    }        }{ \ld_i   }   \bigg)_{ \substack{ 1\le i, j \le N \\  1\le \al, \be \le 2  }}.
\end{align*}
Hence 
\begin{align}
\textup{Tr}\big(( -\Dl_N )^{-1}  B_{u_\eps, N}  \big)=\sum_{\substack{j=1, \dots, N \\ \al=1,2  }} \frac{1}{\ld_j}   \jb{ B_{u_\eps } \mathbf{e}_{j,\al},  \mathbf{e}_{j, \al }    }. 
\label{det2}
\end{align}
Note that 
\begin{align}
\sum_{\al=1}^2 \jb{ B_{u_\eps,N} \mathbf{e}_{j,\al},  \mathbf{e}_{j, \al }    }= \sum_{\al=1}^2 \int_{ B_1 } \mathbf{e}_{j,\al}(x) \cdot B_{u_\eps }(x)\mathbf{e}_{j, \al }(x) dx=  \int_{ B_1 } |e_j(x)|^2 \,  \textup{Tr}_{\R^2} B_{u_\eps }(x) dx.  
\label{det3}
\end{align}
Since $\textup{Tr}_{\R^2}(\Id_{2\times 2})=2$ and $\textup{Tr}_{\R^2}(u_\eps \otimes u_\eps)=|u_\eps|^2$, it follows from \eqref{det1} that
\begin{align}
\textup{Tr}_{\R^2} B_{u_\eps}(x)=-\frac{2}{\eps^2}(1-|u_\eps|^2)+\frac{2}{\eps^2} |u_{\eps}|^2=\frac{2}{\eps^2}(2|u_\eps|^2-1).
\label{det4}
\end{align}
Combining \eqref{det2}, \eqref{det3}, and \eqref{det4} yields 
\begin{align*}
\textup{Tr}\big(( -\Dl_N )^{-1}  B_{u_\eps, N}  \big)=\frac{1}{\eps^2} \sum_{j=1}^N \frac{4}{\ld_j} \int_{B_1 } \big( |u_\eps|^2-\tfrac 12  \big) |e_j(x)|^2 dx.
\end{align*}
This completes the proof of Lemma~\ref{LEM:DET0}.
\end{proof}

We  now present the convergence of the renormalized determinant defined in \eqref{RENDET}.

\begin{lemma}\label{LEM:redet}
The renormalized determinant, defined in \eqref{RENDET},  converges 
\begin{align}
\o_{u_\eps, N}=\Big( \textup{det}\big(\Id + ( -\Dl_N )^{-1}  B_{u_\eps, N} \big)e^{-\textup{Tr}\big(( -\Dl_N )^{-1}  B_{u_\eps, N}  \big) } \Big)^{-\frac 12}
\too \o_{u_\eps}
\label{REDET} 
\end{align}
as $N \to \infty$. 



\end{lemma}



\begin{proof}
The renormalization factor $e^{-\textup{Tr}(( -\Dl_N )^{-1}  B_{u_\eps, N}  ) } $ in \eqref{REDET} combines with the usual determinant $\textup{det}\big(\Id + ( -\Dl_N )^{-1}  B_{u_\eps, N} \big)$ to give the Carleman--Fredholm determinant, which is well defined for Hilbert-Schmidt perturbations of the identity; recall that $( -\Dl_N )^{-1}  B_{u_\eps, N}$ is Hilbert–Schmidt. Hence $\o_{u_\eps,N}$ converges as $N\to\infty$; see \cite[Chapter 5]{Simon}.
\end{proof}





\subsection{Radial and angular coordinates}\label{SUBSEC:racoordinate}

Before proving the main results of the correlation analysis, Propositions~\ref{PROP:rad},~\ref{PROP:ang},~\ref{PROP:G11}, and~\ref{PROP:G22}, we first introduce the following notations. For the vortex $u_\eps$ of the form
\begin{align*}
u_\eps(x)=\rho_\eps(|x|) e^{i \dr(x) },
\end{align*}
the radial direction, corresponding to changes in the modulus, is given by 
$\partial_{\rho_\eps} u_\eps=e^{i\dr}=\mathbf{e}_{\textup{rad}}^{u_\eps}$, which points outward from the origin in $\C  \simeq \R^2 $.  The angular direction, corresponding to phase variations, is given by 
$\partial_{\dr} u_\eps= \rho_{\eps} ie^{i \dr}=\rho_{\eps} \mathbf{e}_{\textup{ang}}^{u_\eps} $, and the vector $\mathbf{e}_{\textup{ang}}^{u_\eps}=i \mathbf{e}_{\textup{rad}}^{u_\eps}$ is tangent to the circle of radius $\rho_\eps$.  Then, for each fixed $x \in \O$, $\{ \mathbf{e}_{\textup{rad}}^{u_\eps}(x), \mathbf{e}_{\textup{ang}}^{u_\eps}(x)     \}$ forms an orthonormal frame in $\C \simeq \R^2$.

For the vortex configuration $u_\eps $, define  
\begin{align}
\mathbf{e}_{\textup{rad}}^{u_\eps}(x)= \frac{ u_\eps(x) }{|u_\eps(x)|} \qquad \textup{and} \qquad 
\mathbf{e}_{\textup{ang}}^{u_\eps}(x)=i \mathbf{e}_{\textup{rad}}^{u_\eps}(x),
\label{PRO1} 
\end{align}
where $\mathbf{e}_{\textup{rad}}^{u_\eps}(x)$ is well-defined away from the origin $x=0$. These two orthonormal moving frames $\mathbf{e}_{\textup{rad}}^{u_\eps}(x)$ and $\mathbf{e}_{\textup{ang}}^{u_\eps}(x)$ in $\C \simeq \R^2$ represent the radial and angular directions of the vortex $u_\eps$. Then, for any $\C$-valued function $v$,
\begin{align}
v=    
\pi^{u_\eps}_{\textup{rad}}(v) \mathbf{e}_{\textup{rad}}^{u_\eps}+\pi^{u_\eps}_{\textup{ang}}(v) \mathbf{e}_{\textup{ang}}^{u_\eps},
\label{PRO2}
\end{align}
where 
\begin{align}
\pi^{u_\eps(x)}_{\textup{rad}}(v)(x)=\Re\big(v(x) \cj{\mathbf{e}_{\textup{rad}}^{u_\eps}(x)} \big) \qquad \textup{and} \qquad 
\pi^{u_\eps(x)}_{\textup{ang}}(v)(x)=\Re\big(v(x) \cj{ \mathbf{e}_{\textup{ang}}^{u_\eps}(x)   } \big).
\label{PRO3}
\end{align}
See also Remark~\ref{REM:R2C} for the $\R^2$-valued representations of the projections in \eqref{PRO3}. Here $\pi^{u_\eps}_{\textup{rad}}$ and $\pi^{u_\eps}_{\textup{ang}}$
are the radial and angular projections onto $\mathbf{e}_{\textup{rad}}^{u_\eps}$ and $\mathbf{e}_{\textup{ang}}^{u_\eps}$, respectively.
In order to properly define the projections, we fix $\al \in (0,1)$ and 
we introduce a smooth increasing radial cutoff $\varphi^{\eps}(r) = \varphi(r/\eps^\al)$ such
that
\begin{align}
\varphi(x)\coloneqq 
\begin{cases}
1 \quad \textup{on} \quad  |x| \ge 1,\\
0 \quad \textup{on} \quad  |x| \le \frac12.
\end{cases}
\label{cutoff}
\end{align}
We then set
\begin{align}
\Pi^{u_\eps}_{\textup{rad}}(v)=\pi^{u_\eps}_{\textup{rad}}(v) \varphi^{\eps}  \qquad \textup{and} \qquad 
\Pi^{u_\eps}_{\textup{ang}}(v)=\pi^{u_\eps}_{\textup{ang}}(v)\varphi^{\eps}\;.
\label{PRO5}
\end{align}


\begin{remark} \label{REM:R2C}
As discussed in \eqref{defBe}, the second variation operator $\mathcal{L}_{u_\eps}$ is not complex-linear but real-linear. Therefore, we work on  $L^2(\O;\C) \simeq L^2(\O;\R^2)$, identifying $\C$ with $\R^2$ via  $v=v_1+i v_2$, where $(v_1, v_2) \in \R^2$. Then the inner product is given by 
\begin{align*}
\Re(\cj v w)=v_1 w_1+v_2w_2=v^{\mathrm{T}} w =v \cdot w.
\end{align*}
In this case, the projections in \eqref{PRO3} are given by
\begin{align}
\pi^{u_\eps(x)}_{\textup{rad}}(v)(x)=\mathbf{e}_{\textup{rad}}^{u_\eps}(x)^{\mathrm{T}} v(x), \qquad  \pi^{u_\eps(x)}_{\textup{ang}}(v)(x)=\mathbf{e}_{\textup{ang}}^{u_\eps}(x)^{\mathrm{T}} v(x). 
\label{RAc} 
\end{align}
Also, under the identification $\C \simeq \R^2$, multiplication by $i$ in \eqref{PRO1} is represented by $\mathbf{e}_{\textup{ang}}^{u_\eps}(x)=J \mathbf{e}_{\textup{rad}}^{u_\eps}(x)$, where $J = \begin{pmatrix}
0 & -1 \\
1 & 0
\end{pmatrix}$ is the rotation by $\frac \pi2$. 
For notational convenience, when no confusion arises, we use the notations \eqref{PRO3} and \eqref{RAc} interchangeably, depending on whether we work in $\C$ or $\R^2$.

\end{remark}

In order to study the central limit theorems in the radial and angular directions, we express the operator $\mathcal{L}_{u_\eps}=-\Dl+B_{u_\eps}$, defined in \eqref{defBe}, and its Green function $G_{u_\eps}(x,y)$  in the basis $\{ \mathbf{e}_{\textup{rad}}^{u_\eps}, \mathbf{e}_{\textup{ang}}^{u_\eps}   \}$.  We first consider the potential operator $B_{u_\eps}$ in \eqref{defBe1}  
\begin{align}
B_{u_\eps}v&\coloneqq  -\frac{1}{\eps^2} (1-|u_\eps|^2) \Id_{2\times 2}v +\frac{2}{\eps^2}(u_\eps \otimes u_\eps )v \notag \\
&=-\frac{1}{\eps^2} (1-|u_\eps|^2)v +\frac{2}{\eps^2}(u_\eps \cdot v )u_\eps
\label{C1}  
\end{align}
under the coordinate $v=\pi^{u_\eps}_{\textup{rad}}(v) \mathbf{e}_{\textup{rad}}^{u_\eps}+\pi^{u_\eps}_{\textup{ang}}(v) \mathbf{e}_{\textup{ang}}^{u_\eps}$ in  \eqref{PRO2}. From the definition of $\mathbf{e}_{\textup{rad}}^{u_\eps}=\frac{u_\eps(x)}{|u_\eps(x)|}$, we have  $u_\eps \cdot v=|u_\eps| \pi^{u_\eps}_{\textup{rad}}(v)$. This implies that
\begin{align}
\frac{2}{\eps^2}(u_\eps \cdot v )u_\eps=\frac{2|u_\eps|^2 }{\eps^2} \pi^{u_\eps}_{\textup{rad}}(v)  \mathbf{e}_{\textup{rad}}^{u_\eps}.  
\label{C2} 
\end{align}
Combining \eqref{C1} and \eqref{C2} gives
\begin{align*}
B_{u_\eps}v= \frac{3|u_\eps|^2-1}{\eps^2} \pi^{u_\eps}_{\textup{rad}}(v) \mathbf{e}_{\textup{rad}}^{u_\eps}    +\frac{|u_\eps|^2-1}{\eps^2}\pi^{u_\eps}_{\textup{ang}}(v) \mathbf{e}_{\textup{ang}}^{u_\eps}.
\end{align*}
Hence the potential part $B_{u_\eps} $ is exactly diagonalized in the radial and angular basis $\{ \mathbf{e}_{\textup{rad}}^{u_\eps}, \mathbf{e}_{\textup{ang}}^{u_\eps}   \}$ as follows
\begin{align*}
\begin{pmatrix}
\frac{3|u_\eps|^2-1 }{\eps^2 } & 0 \\
0 &    \frac{|u_\eps|^2-1}{\eps^2}
\end{pmatrix}.
\end{align*}
Using the same basis, we expand the Laplacian term $-\Dl$. Then off-diagonal terms arise from expressing the Laplacian $-\Dl$ in this basis, yielding the following block representation  for $a,b \in C_c^\infty(B_1 \setminus \{0\}) $: 
\begin{align}
\mathcal{L}_{u_\eps} \begin{pmatrix}
a \\ b 
\end{pmatrix}
= \begin{pmatrix}
\mathcal{L}_{\textup{rad}} & \frac{2}{r^2} \partial_{\theta}  \\
-\frac{2}{r^2} \partial_{\theta} &   \mathcal{L}_{\textup{ang}}
\end{pmatrix}  \begin{pmatrix}
a \\ b 
\end{pmatrix}.
\label{RCLT0}
\end{align}
Here, the radial–radial and angular–angular components are
\begin{align}
\mathcal{L}_{ \textup{rad} }&=-\Dl  +\frac 1{r^2}    + \frac{3\rho_\eps^2-1 }{\eps^2 }
\label{RRcoord}\\
\mathcal{L}_{ \textup{ang} }&=-\Dl +\frac 1{r^2} +  \frac{\rho_\eps^2-1}{\eps^2},
\label{AAcoord}
\end{align}
both subject to zero Dirichlet boundary conditions. 

\begin{remark}\label{REM:domain0}
When considered separately, $\mathcal{L}_{\textup{rad}}$ and $\mathcal{L}_{\textup{ang}}$  are defined as the self-adjoint operators associated with their quadratic forms on the common form domain $\big\{h \in H^1(B_1; \R): \frac{h}{r} \in L^2(B_1) \big\}$. 
The full operator $\mathcal{L}_{u_\eps}=-\Dl+B_{u_\eps}$, on the other hand, has domain\footnote{In the radial–angular coordinates, the operator domain consists of pairs $(a,b ) \in L^2(B_1; \R^2)$ such that $e^{i \dr}(a+ib)\in H^2$, while the quadratic-form domain is obtained by requiring $e^{i\dr}(a+ib )\in H^1$.} $H^2(B_1; \R^2)$ and quadratic form domain  $H^1(B_1; \R^2)$.
In particular, due to the singularity of the radial–angular frame at the origin, the domain of the full operator $\mathcal{L}_{u_\eps}$ is not the direct sum of the domains of these individual operators, since the singular terms may cancel between the components.  More precisely, under the identification $v=e^{i\dr}(a+ib)$,
\begin{align*}
D(\mathcal{L}_{\textup{rad}} ) \oplus D(\mathcal{L}_{\textup{ang}}) \subsetneq D(\mathcal{L}_{u_\eps}).
\end{align*}
Indeed, requiring $a\in D(\mathcal{L}_{\textup{rad}})$ and $b\in D(\mathcal{L}_{\textup{ang}} ) $ separately would exclude some functions $v=e^{i\dr}(a+ib)$ belonging to $D(\mathcal{L}_{u_\eps})$. Thus, the block representation~\eqref{RCLT0} is valid away from the origin, and its use in the resolvent analysis requires care with the full operator domain; see Remark~\ref{REM:domain}.
\end{remark}

In this section, our main goal is to study the covariance operator
$G_{u_\eps}\coloneqq \mathcal{L}_{u_\eps}^{-1}$. Since $\mathcal{L}_{u_\eps}$ is a strictly positive self-adjoint operator (see Proposition \ref{PROP:spec}), $G_{u_\eps}$ is well defined independently of the block representation \eqref{RCLT0}. Under the  radial–angular change of coordinates, we write
\begin{align}
G_{u_\eps}=\mathcal{L}_{u_\eps}^{-1}&=\begin{pmatrix}
G_{ \textup{11} } &  G_{ \textup{12} }  \\
G_{ \textup{21} } &   G_{ \textup{22} }
\end{pmatrix}.
\label{inversematrix} 
\end{align}
The radial–angular coupling gives rise to the following representations of the diagonal components:
\begin{align}
G_{11}=G_{\textup{rad}}+G_{\textup{rad}}D G_{22} D^* G_{\textup{rad}} \qquad \textup{and} \qquad  G_{22}=G_{\textup{ang}}+ G_{\textup{ang}} D G_{11} D^* G_{\textup{ang}},
\label{inverseblock}
\end{align}
where $G_{\textup{rad}}=\mathcal{L}_{\textup{rad}}^{-1}$, $G_{\textup{ang}}=\mathcal{L}_{\textup{ang}}^{-1}$, $D=\frac{2}{r^2}  \partial_{\theta}$, and $D^*=-\frac{2}{r^2}  \partial_{\theta}$. The main goal of this section is to analyze the correlations associated with the covariance operators $G_{11}$ and $G_{22}$, corresponding to the radial–radial and angular–angular components, respectively, and to study their scaling limits; see Propositions~\ref{PROP:G11} and~\ref{PROP:G22}.

\begin{remark} \label{REM:domain}
The identities in \eqref{inverseblock} for the diagonal blocks of $G_{u_\eps}$ do not follow directly from a formal inversion of \eqref{RCLT0}, since the domain of the full operator $\mathcal{L}_{u_\eps}$ is not determined by the domains of the individual blocks, as explained in Remark~\ref{REM:domain0}. We therefore justify these identities using the quadratic form associated with 
$\mathcal{L}_{u_\eps}$ as follows.

For $f \in L^2(B_1)$ such that $D^*G_{\textup{rad}}f\in L^2(B_1)$, and for any $(a,b)\in C_c^\infty(B_1\setminus\{0\}; \R^2)$, we have
\begin{align}
\bigg\langle \begin{pmatrix}
G_{\textup{rad}}f \\ 0
\end{pmatrix}, \mathcal{L}_{u_\eps} \begin{pmatrix}
a \\ b
\end{pmatrix} \bigg\rangle_{L^2(B_1;\R^2)} = \jb{ G_{\textup{rad}}f, \mathcal{L}_{\textup{rad}}a + Db }=\jb{f,a}+\jb{D^* G_{\textup{rad}}f, b }.
\label{domain} 
\end{align}
Since $C_c^\infty(B_1\setminus\{0\};\R^2) $ is a form core for the full operator $\mathcal{L}_{u_\eps}$, the quadratic-form identity \eqref{domain} extends to all $(a,b)$ in the full form domain. Then, the first representation theorem\footnote{Let $Q$ denote the quadratic form associated with $\mathcal{L}_{u_\eps}$. Then the representation theorem gives $D(\mathcal{L}_{u_\eps})=\{v \in D(Q): \; \text{there exists} \; g \in L^2(B_1; \R^2) \; \text{such that} \; Q(v,w)=\jb{g,w} \; \text{for all} \; w\in D(Q) \}$ with $\mathcal{L}_{u_\eps}v=g$.} implies
\begin{align*}
\mathcal{L}_{u_\eps}\begin{pmatrix}
G_{\textup{rad}}f \\ 0
\end{pmatrix}=
\begin{pmatrix}
 f \\ D^* G_{\textup{rad}}f
\end{pmatrix}.
\end{align*}
Applying $G_{u_\eps}$ and using \eqref{inversematrix} together with self-adjointness, we obtain
\begin{align*}
\jb{f, (G_{11}-G_{\textup{rad}})f }=\jb{D^* G_{\textup{rad}} f, G_{22} D^* G_{\textup{rad}} f}.
\end{align*}
The corresponding identity for $G_{22}-G_{\textup{ang}}$ follows analogously. In the applications below, we use these identities \eqref{inverseblock} for the cutoff test functions $\varphi^\eps f$ since $D^*G_{\textup{rad}}(\varphi^\eps f), DG_{\textup{ang}}(\varphi^\eps f) \in L^2(B_1)$ when $f \in C_c^\infty(B_1)$; see Subsections~\ref{SUBSEC:coup1} and \ref{SUBSEC:coup2}. 
\end{remark}

Before moving to the next subsection, we present the spectral properties of the linearized operator $\mathcal{L}_{u_\eps}$ established in \cite{Mir95, Lin97, Lin00}.

\begin{proposition}\label{PROP:spec}
There exist $\eps_0, c_0>0$, independent of $\eps$, such that for $0<\eps \le \eps_0$, the following hold:

\begin{itemize}
\item[\textup{(i)}] The lowest eigenvalue $\ld_\eps$ of $\mathcal{L}_{u_\eps}$ is strictly positive and its eigenspace is exactly two-dimensional.  Moreover, its eigenspace admits an orthonormal basis of the form, in the radial-angular coordinates,
\begin{align}
\Psi_{1,\eps}=\begin{pmatrix}
A_\eps(r) \cos \dr  \\
-B_\eps(r) \sin \dr 
\end{pmatrix}, \qquad 
\Psi_{2,\eps}=\begin{pmatrix}
A_\eps(r) \sin \dr \\
B_\eps(r) \cos \dr
\end{pmatrix}
\label{Eigenmatrix}
\end{align}
for  some real-valued radial functions $A_\eps$ and $B_\eps$.

\item[\textup{(ii)}] The rest of the spectrum is uniformly bounded away from zero. Namely,
\begin{align*}
\jb{v, \mathcal{L}_{u_\eps}   v}_{L^2(B_1;\R^2)} \ge c_0 \| v\|_{L^2(B_1;\R^2)}^2
\end{align*}
for every $v$ satisfying
\begin{align*}
\jb{v, \Psi_{1,\eps} }_{L^2(B_1;\R^2)}=\jb{v, \Psi_{2,\eps} }_{L^2(B_1;\R^2)}=0.
\end{align*}

\item[\textup{(iii)}] The lowest eigenvalue satisfies 
$0<\ld_\eps=O\big(\abs{\log \eps}^{-1} \big)$.

\end{itemize}

\end{proposition}

\begin{remark} \label{REM:sector1} 
In \cite{Lin00}, it is shown that the eigenspace corresponding to the lowest eigenvalue
$\ld_\eps$  is spanned by the two eigenfunctions
\begin{align*}
a_\eps(r)+b_\eps(r)e^{2 i \dr}&=e^{i \dr}\big( (a_\eps+b_\eps)\cos \dr -i(a_\eps-b_\eps) \sin \dr  \big)\\
ia_\eps(r)-ib_\eps(r)e^{2 i \dr}&=e^{i \dr}\big( (a_\eps+b_\eps)\sin \dr +i(a_\eps-b_\eps) \cos \dr  \big)
\end{align*}
for  some real-valued radial functions $a_\eps$ and $b_\eps$. Their forms in the radial-angular coordinates are exactly given by \eqref{Eigenmatrix}.
In particular, their angular dependence is given by $\cos \dr$ and $\sin \dr$, corresponding to the Fourier modes $e^{im \dr}$ with $m=\pm 1$ in the angular variable $\dr$.

\end{remark}

\begin{remark} \label{REM:tran}  
On the whole plane $\R^2$, the energy $E_\eps$ is invariant under translations. Consequently, differentiating the Euler-Lagrange equation along the two translation directions $x_1$ and $x_2$ yields $\mathcal{L}_{u_\eps}(\partial_{x_j} u_\eps)=0$
for $j=1,2$, where $u_\eps$ denotes the degree-one vortex. Thus, $\partial_{x_1} u_\eps$ and $\partial_{x_2} u_\eps$ are exact zero modes of the linearized operator $\mathcal{L}_{u_\eps}$ on the whole plane; see \cite{PR00, DJM25}.

On the unit disk $B_1$, however, the Dirichlet boundary condition breaks the translation invariance. As a consequence, these zero modes are lifted to a two-dimensional eigenspace associated with the small positive eigenvalue $\ld_\eps=O\big(\abs{\log \eps}^{-1}\big) \to 0$ as $\eps \to 0$.
This also explains why the eigenfunctions associated with $\ld_\eps$ are asymptotically approximated by the infinitesimal translation directions as $\eps \to 0$; see \cite[Proposition I]{Lin00} and Lemma~\ref{LEM:approx}.
See also Remark~\ref{REM:comp} for a comparison of the translation tangent vectors on the whole plane and on the unit disk.

\end{remark}

\begin{remark}  
The lowest eigenvalue $\ld_\eps$ is not produced by either of the diagonal radial and angular operators becoming small. Indeed, the radial operator satisfies
$\mathcal{L}_{\textup{rad}} \ge \frac{c}{\eps^2} \Id$, while the angular operator is uniformly coercive, $\mathcal{L}_{\textup{ang}} \ge c \Id$ for some $c>0$ independent of $\eps$; see Lemmas~\ref{LEM:massgap} and~\ref{LEM:massgap2}. Consequently, the asymptotically small eigenvalue $\ld_\eps$ of the full linearized operator $\mathcal{L}_{u_\eps}$ is a genuinely coupled effect, arising from a cancellation between the diagonal terms $\mathcal{L}_{\textup{rad}}$, $\mathcal{L}_{\textup{ang}}$ and the off-diagonal radial-angular interaction $\frac{2}{r^2}\partial_\dr $.

\end{remark}

\subsection{Correlation analysis: radial resolvent}
In this subsection, we study the scaling behavior of the radial Green function  
\begin{align*}
G_{\textup{rad}}\coloneqq \bigg(-\Dl+ \frac {1}{r^2}+\frac{3\rho_\eps^2-1}{\eps^2} \bigg)^{-1},
\end{align*}
associated with the radial–radial component $\mathcal{L}_{\textup{rad}}$ in \eqref{RRcoord}.  In the following proposition, we show that under the scaling $\eps^{-2}$, the Green function $\eps^{-2} G_{ \textup{rad}}(x,y)$ converges to the Dirac correlation $\frac 12\dl(x-y)$.
\begin{proposition}\label{PROP:rad} 
Let $f \in C^\infty_c(B_1)$ be a real-valued test function and let  $\varphi^{\eps}$
be the cutoff function defined in \eqref{cutoff}. Then 
\begin{align*}
\eps^{-2} \jb{  f\varphi^{\eps }, G_{ \textup{rad}      }(f \varphi^{\eps })     }= \tfrac 12 \| f\|_{L^2}^2  +O(\eps^{2-2\al})+O(\eps^{2\al})
\end{align*}
as $\eps \to 0$ where $0<\al <1$.




\end{proposition}

We postpone the proof until the end of this subsection.


\begin{remark}
The main strategy is to compare the radial Green operator $G_{\textup{rad}}$ with
$G_{\textup{OU}}=\big(-\Delta+\frac{2}{\eps^2}\big)^{-1}$ and to show that the behavior of $ \eps^{-2} G_{\textup{rad}}$ is determined by $\eps^{-2} G_{\textup{OU}}$ as $\eps \to 0$.
\end{remark}

To control the singular behavior near the vortex core, we introduce an artificial hole and consider the following modified domain and operators.  Let  $\O_\eps= B_1 \setminus \cj { B_{\frac{\eps^\al}{4}}  } $, where $0<\al<1$. We denote by $\mathcal{L}_{\textup{rad}}^\circ$ the operator
\begin{align}
\mathcal{L}_{\textup{rad}}^\circ=-\Dl+\frac 1{r^2}+\frac{3\rho_\eps^2-1}{\eps^2}
\label{hole} 
\end{align}
on $\O_\eps$,  with zero Dirichlet boundary conditions imposed on both boundary components, $\partial B_1$ and $\partial B_{\frac{\eps^\al}{4}}$. We then set $G_{\textup{rad}}^\circ=(\mathcal{L}_{\textup{rad}}^\circ)^{-1}$. Similarly, we define
$\mathcal{L}_{\textup{OU}}^\circ=-\Dl+\frac 2{\eps^2}$ on $\O_\eps$, again with zero Dirichlet boundary conditions on both $\partial B_1$ and $\partial B_{\frac{\eps^\al}{4}}$, and write $G_{\textup{OU}}^\circ=(\mathcal{L}_{\textup{OU}}^\circ)^{-1}$. Based on these definitions, we decompose as follows
\begin{align}
\eps^{-2}\jb{f \varphi^\eps, G_{\textup{rad}}  (f \varphi^\eps)  }-\frac 12 \| f\|_{L^2}^2=\I_1+\I_2+\I_3+\I_4,
\label{FK18}
\end{align}
where
\begin{align}
\I_1&=\eps^{-2} \jb{   f \varphi^\eps, (G_{\textup{rad}}-G_{\textup{rad}}^\circ )f \varphi^\eps  } \label{I1}\\
\I_2&=\eps^{-2} \jb{f \varphi^\eps, (G_{\textup{rad}}^\circ-G_{\textup{OU}}^\circ)      f \varphi^\eps } \label{I2}  \\
\I_3&=\eps^{-2} \jb{f \varphi^\eps, G_{\textup{OU}}^\circ (f \varphi^\eps)  } -\frac 12 \|f \varphi^\eps \|_{L^2}^2 \label{I3} \\
\I_4 &=  \frac 12 \|f \varphi^\eps \|_{L^2}^2-\frac 12 \|f \|_{L^2}^2.
\label{I4}
\end{align}

\begin{remark}\label{REM:hole1}
A direct comparison between $G_{\textup{rad}}$ and $G_{\textup{OU}}=\big(-\Dl+\frac 2{\eps^2}\big)^{-1}$ is not straightforward due to the singularity at the vortex core, namely the origin. We therefore introduce an artificial hole around the origin to avoid this singularity in the comparison. In the following, we show that the contribution from paths reaching the removed region is exponentially small due to a large deviation effect; see Lemma~\ref{LEM:I1} and Remark~\ref{REM:LDPhole1}.
\end{remark}

In the following four lemmas (Lemmas~\ref{LEM:I1},~\ref{LEM:I2},~\ref{LEM:I3}, and~\ref{LEM:I4}), we estimate each term. We first control the first term $\I_1$ in \eqref{I1} using the Feynman--Kac formula.

\begin{lemma}\label{LEM:I1}
Let $f \in C^\infty_c(B_1)$ be a real-valued test function and let  $\varphi^{\eps}$
be the cutoff function defined in \eqref{cutoff}. Then 
\begin{align*}
|\eps^{-2} \jb{   f \varphi^\eps, (G_{\textup{rad}}-G_{\textup{rad}}^\circ )f \varphi^\eps  } | \les e^{-c \eps^{\al-1}}
\end{align*}
as $\eps \to 0$, where $0<\al<1$.

\end{lemma}

\begin{proof}
For the Schr\"odinger operator $\mathcal{L}_{\textup{rad}}=-\Dl+V$, where $V(x)=\frac 1{|x|^2}+\frac{3\rho_\eps^2(|x|)-1}{\eps^2}$, we apply the Feynman–Kac formula to represent the corresponding Green function. Define  $\tau_{ \partial B_1   }\coloneqq \inf \{ t \ge 0: W_t \notin B_1   \}$. For $x\in B_1$, the Feynman–Kac formula\footnote{In the Feynman–Kac representations below, Brownian motion is normalized to have generator $\Dl$.} gives
\begin{align}
G_{\textup{rad}}(\varphi^\eps f)(x)=\E_x\bigg[ \int_0^{\tau_{\partial B_1}   } e^{ -\int_0^t  V(W_s)  ds}  \varphi^\eps(W_t) f(W_t) dt  \bigg],
\label{FK1}
\end{align}
where $\E_x$ denotes expectation with respect to the Brownian motion $\{W_t\}_{t \ge 0}$ started at $x$, and   $V(W_s)=\frac{1}{|W_s|^2}  +\frac{3 \rho_\eps^2(|W_s|) -1 }{\eps^2}$. For the operator $\mathcal{L}_{\textup{rad}}^\circ$ with the hole, defined in \eqref{hole}, set 
\begin{align}
\tau_{\textup{hole}}&\coloneqq \inf \Big\{ t \ge 0: |W_t| \le \frac{\eps^\al }{4}    \Big\}.
\label{FK0}
\end{align}
Applying the Feynman–Kac formula, we obtain, for $x \in B_1$
\begin{align}
G_{\textup{rad}}^\circ(\varphi^\eps f)(x)=\E_x\bigg[ \int_0^{\tau_{\partial B_1} \wedge \tau_{\textup{hole}}   } e^{-\int_0^t V(W_s) ds  }   \varphi^\eps(W_t) f(W_t) dt  \bigg],
\label{FK2}
\end{align}
where the Brownian path is stopped as soon as it reaches either boundary. Hence, using \eqref{FK1} and \eqref{FK2}, the difference can be written as
\begin{align}
(G_{\textup{rad}} -G_{\textup{rad}}^\circ )(\varphi^\eps f)(x)&=\E_x\bigg[ \int^{\tau_{\partial B_1}}_{ \tau_{\partial B_1} \wedge \tau_{\textup{hole}}    }   e^{-\int_0^t V(W_s) ds  }   \varphi^\eps(W_t) f(W_t) dt   \bigg] \notag  \\
&=\E_x\bigg[ \ind_{  \{ \tau_{\textup{hole}}<\tau_{\partial B_1}     \}     }  \int^{\tau_{\partial B_1}}_{  \tau_{\textup{hole}}    }   e^{-\int_0^t V(W_s) ds  }   \varphi^\eps(W_t) f(W_t) dt      \bigg].
\label{FK3}
\end{align}
Using the change of variables $t=\tau_{\textup{hole}}+u$,
\begin{align}
\int^{\tau_{\partial B_1}}_{  \tau_{\textup{hole}}    }   e^{-\int_0^t V(W_s) ds  }   \varphi^\eps(W_t) f(W_t) dt= \int_0^{ \tau_{\partial B_1}-\tau_{\textup{hole}} } e^{-\int_0^{\tau_{\textup{hole}}  +u }   V(W_s) ds      } (\varphi^\eps f)(W_{\tau_{\textup{hole}  }+u}) du.
\label{FK4}
\end{align}
Under the change of variables $s=\tau_{\textup{hole}}+v$,
\begin{align}
e^{-\int_0^{\tau_{\textup{hole}}  +u }   V(W_s) ds      }&=e^{-\int_0^{\tau_{\textup{hole}}} V(W_s) ds  } e^{-\int_{\tau_{\textup{hole}}}^{\tau_{\textup{hole}} +u } V(W_s) ds     }=e^{-\int_0^{\tau_{\textup{hole}}} V(W_s) ds  }e^{-\int_0^u V(W_{\tau_{\textup{hole} }+v }) dv     }
\label{FK5}
\end{align}
Combining \eqref{FK3}, \eqref{FK4}, and \eqref{FK5} gives 
\begin{align*}
&(G_{\textup{rad}} -G_{\textup{rad}}^\circ )(\varphi^\eps f)(x)\\
&=\E_x\bigg[ \ind_{  \{ \tau_{\textup{hole}}<\tau_{\partial B_1}     \}     } e^{-\int_0^{\tau_{\textup{hole}}} V(W_s) ds  } \int_0^{ \tau_{\partial B_1}-\tau_{\textup{hole}} }  e^{-\int_0^u V(W_{\tau_{\textup{hole} }+v }) dv     }      (\varphi^\eps f)(W_{\tau_{\textup{hole}  }+u }) du          \bigg].
\end{align*}
Since $\mathcal{F}_{ \tau_{\textup{hole}} }$ contains all the information about the Brownian path up to time $\tau_{\textup{hole}}$,   both  $\ind_{  \{ \tau_{\textup{hole}}<\tau_{\partial B_1}     \}     }$ and $e^{-\int_0^{\tau_{\textup{hole}}} V(W_s) ds  }$ are $\mathcal{F}_{ \tau_{\textup{hole}} }$-measurable. This implies 
\begin{align}
(G_{\textup{rad}} -G_{\textup{rad}}^\circ )(\varphi^\eps f)(x)=
&\E_x\bigg[\ind_{  \{ \tau_{\textup{hole}}<\tau_{\partial B_1}     \}     }  e^{-\int_0^{\tau_{\textup{hole}}} V(W_s) ds  } \cdot Y   \bigg],
\label{FK6}
\end{align}
where $Y=\E_x\bigg[ \int_0^{ \tau_{\partial B_1}-\tau_{\textup{hole}} }  e^{-\int_0^u V(W_{\tau_{\textup{hole} }+v }) dv     }      (\varphi^\eps f)(W_{\tau_{\textup{hole}  }+u }) du   \, \bigg| \,  \mathcal{F}_{\tau_{\textup{hole}} } \bigg]$.
The strong Markov property says that the future shifted path  $W_{\tau_{\textup{hole} }+u  }$   has the same law as a new Brownian motion starting from $W_{\tau_{\textup{hole}} }$. Hence,  
\begin{align}
&\E_x\Bigg[ \int_0^{ \tau_{\partial B_1}-\tau_{\textup{hole}} }  e^{-\int_0^u V(W_{\tau_{\textup{hole} }+v }) dv     }      (\varphi^\eps f)(W_{\tau_{\textup{hole}  }+u }) du   \, \bigg| \,  \mathcal{F}_{\tau_{\textup{hole}} } \Bigg] \notag  \\
&= \E_{ W_{\tau_{\textup{hole}}}   } \bigg[ \int_0^{ \tau_{ \partial B_1}    }  e^{-\int_0^u    V(W_v)  dv  }   \varphi^\eps(W_u) f(W_u) du       \bigg]=G_{\textup{rad}}(\varphi^\eps f)(W_{\tau_{\textup{hole}}} ).
\label{FK7}
\end{align}
Combining \eqref{FK6} and \eqref{FK7} yields 
\begin{align}
(G_{\textup{rad}} -G_{\textup{rad}}^\circ )(\varphi^\eps f)(x)=\E_x\bigg[ \ind_{  \{ \tau_{\textup{hole}}<\tau_{\partial B_1}     \}     } \cdot  e^{-\int_0^{\tau_{\textup{hole}}}  V(W_s)     ds     } \cdot    G_{\textup{rad}}(\varphi^\eps f)(W_{\tau_{\textup{hole}}} )   \bigg].
\label{FK12}
\end{align}
Since $\varphi^\eps=0$ for $r \le \frac{\eps^\al}{2}$, 
\begin{align}
\jb{   f \varphi^\eps, (G_{\textup{rad}}-G_{\textup{rad}}^\circ )f \varphi^\eps  }=\int_{|x| \ge \frac{\eps^\al}{2}} (f \varphi^\eps)(x)(G_{\textup{rad}}-G_{\textup{rad}}^\circ )(f \varphi^\eps)(x)dx.
\label{FK14} 
\end{align}
This shows that it suffices to consider Brownian paths starting at points $x$ satisfying $|x| \ge \frac{\eps^\al}{2}$. From \eqref{FK12},
\begin{align}
|(G_{\textup{rad}} -G_{\textup{rad}}^\circ )(\varphi^\eps f)(x)| \le   \E_x\bigg[ \ind_{  \{ \tau_{\textup{hole}}<\tau_{\partial B_1}     \}     } \cdot  e^{-\int_0^{\tau_{\textup{hole}}}  V(W_s)     ds     } \bigg] \cdot  \sup_{|y|=\frac{\eps^\al}{4}} | G_{\textup{rad}}(\varphi^\eps f)(y)  |.
\label{FK13} 
\end{align}
From now on, we estimate each term on the right-hand side.

Since $1-\rho_\eps^2= (1-\rho_\eps)(1+\rho_\eps)\les 2 (1-\rho_\eps)$ and, by \eqref{approx}, $|1-\rho_\eps(r)| \les \frac{\eps^2}{r^2}$ when $r \gg \eps$, we obtain
\begin{align}
|1-\rho_\eps^2(r) | \les \frac{\eps^2}{r^2}
\label{squareapprox} 
\end{align} 
away from the vortex core $r \gg \eps$. In particular, for $|r| \ge \frac{\eps^\al}{4}$ with $0<\al<1$, 
\begin{align}
V(r)=\frac{1}{r^2}+\frac{3\rho_\eps^2(r)-1}{\eps^2}=\frac{1}{r^2}+\frac{2}{\eps^2}+\frac{3(\rho_\eps(r)^2-1)}{\eps^2}  \ge \frac{2}{\eps^2}-\frac{ c_0}{\eps^{2\al}}  \ge \frac{c}{\eps^2}
\label{FK8} 
\end{align}
for some $c_0, c>0$. Before $\tau_{\textup{hole}}$, defined in \eqref{FK0}, we have  $|W_s| \ge \frac{\eps^\al}{4}$. This, together with \eqref{FK8}, implies that
\begin{align}
e^{-\int_0^{\tau_{\textup{hole}}}  V(W_s)     ds     } \le e^{-c \tau_{\textup{hole}}/\eps^2 }.
\label{FK15}
\end{align}
Take a deterministic $T>0$ whose value will be specified later. Then 
\begin{align}
&\E_x\Big[ e^{-c \tau_{\textup{hole}}/\eps^2 } \, ;  \, \tau_{\textup{hole}}<\tau_{\partial B_1}   \Big] \notag \\
&=\E_x\Big[ e^{-c \tau_{\textup{hole}}/\eps^2 } \, ;  \, \tau_{\textup{hole}}\le T, \,  \tau_{\textup{hole}}<  \tau_{\partial B_1}   \Big]+\E_x\Big[ e^{-c \tau_{\textup{hole}}/\eps^2 } \, ;  \,  T< \tau_{\textup{hole}}<\tau_{\partial B_1}   \Big] \notag \\
&\le \mathbb{P}_x   \big\{  \tau_{\textup{hole}} \le T  \big\}  +e^{-c T/\eps^2}.
\label{FK9} 
\end{align}
To hit the core region $|r| \le \frac{\eps^\al}{4}$ before time $T$, Brownian motion starting at $x$, with $|x| \ge \frac{\eps^\al}{2}$, must travel a distance of at least
\begin{align}
d \ge |x|- \tfrac{\eps^\al}{4} \ge \tfrac{\eps^\al}{4}.
\label{FK11}
\end{align}
Together with the Brownian maximal estimate, this gives
\begin{align}
\mathbb{P}_x   \big\{  \tau_{\textup{hole}} \le T  \big\}\le \mathbb{P}_x\bigg\{ \sup_{0 \le s \le T }|W_s-x| \ge d \bigg\}\les e^{-c d^2/T  }.
\label{FK10}
\end{align}
We now optimize $T$ in \eqref{FK9} by balancing the two terms $\frac{d^2}{T}$ and $\frac{T}{\eps^2}$, which gives $T \sim d \eps$. This, together with \eqref{FK9}, \eqref{FK10}, and \eqref{FK11}, implies   
\begin{align}
\sup_{|x| \ge \frac{\eps^\al}{2}} \E_x\Big[ e^{-c \tau_{\textup{hole}}/\eps^2 } \, ;  \, \tau_{\textup{hole}}<\tau_{\partial B_1}   \Big] \les e^{-c d^2/T  }+e^{-c T/\eps^2} \les e^{-c d/\eps}\les e^{-c/\eps^{1-\al}}.
\label{FK16}
\end{align}
This gives control of the first term in \eqref{FK13}.

We now consider the second term $\sup_{|y|=\frac{\eps^\al}{4}} | G_{\textup{rad}}(\varphi^\eps f)(y)  |$ in \eqref{FK13}. Using the interior elliptic regularity estimate (Lemma~\ref{LEM:elliptic}),
\begin{align}
\sup_{|y|=\frac{\eps^\al}{4}} | G_{\textup{rad}}(\varphi^\eps f)(y)  | \les \frac{1}{\eps} \|G_{\textup{rad}}(\varphi^\eps f) \|_{L^2(B_{2\eps}(y) ) } \les \eps^{-1} \| f \|_{L^2},
\label{FK17}
\end{align}
where we used $\| G_{\textup{rad}} \|_{L^2 \to L^2} \les 1$ which follows from the uniform spectral gap (Lemma~\ref{LEM:massgap}).

Combining \eqref{FK14}, \eqref{FK13}, \eqref{FK15}, \eqref{FK16}, and \eqref{FK17} gives  
\begin{align*}
&|\eps^{-2}\jb{   f \varphi^\eps, (G_{\textup{rad}}-G_{\textup{rad}}^\circ )f \varphi^\eps  }| \\
&\le \eps^{-2}  \sup_{|x| \ge \frac{\eps^\al}{2}} \E_x\Big[ e^{-c \tau_{\textup{hole}}/\eps^2 } \, ;  \, \tau_{\textup{hole}}<\tau_{\partial B_1}   \Big] \cdot \sup_{|y|=\frac{\eps^\al}{4}} | G_{\textup{rad}}(\varphi^\eps f)(y)  | \cdot \| f\varphi^\eps \|_{L^1}\\
&\les \eps^{-2}  \cdot e^{-c/\eps^{1-\al}} \cdot \eps^{-1} \les e^{-\frac 12  c/\eps^{1-\al}}.
\end{align*}
This completes the proof. 
\end{proof}

\begin{remark}\label{REM:LDPhole1}
Lemma~\ref{LEM:I1} can be interpreted probabilistically as showing that the radial resolvent is asymptotically insensitive to the vortex core.  Indeed, trajectories that reach the core region before exiting $B_1$ are exponentially suppressed by the large positive killing potential.
Thus, although a Brownian trajectory may enter the core region, its contribution is a large deviation type effect as $\eps \to 0$: see \eqref{FK16}. This explains why the modification of the operator inside the vortex core does not affect the limiting radial correlation.
\end{remark}

We next control the second term $\I_2$ in \eqref{I2} using the hole condition. 

\begin{lemma}\label{LEM:I2}
Let $f \in C^\infty_c(B_1)$ be a real-valued test function and let  $\varphi^{\eps}$
be the cutoff function defined in \eqref{cutoff}. Then 
\begin{align*}
| \eps^{-2} \jb{f \varphi^\eps, (G_{\textup{rad}}^\circ-G_{\textup{OU}}^\circ)      f \varphi^\eps } | \les \eps^{2-2 \al} \| f\|_{L^2}^2
\end{align*}
as $\eps \to 0$, where $0<\al<1$.

\end{lemma}

\begin{proof}
Recall that $\mathcal{L}_{\textup{rad}}^\circ=-\Dl+\frac 1{r^2}+\frac{3\rho_\eps^2-1}{\eps^2}=\mathcal{L}_{\textup{OU}}^\circ+W_\eps$,
where $\mathcal{L}_{\textup{OU}}^\circ=-\Delta+\frac{2}{\eps^2}$, $W_\eps=\frac 1{r^2}+\frac{3(\rho_\eps^2-1 )  }{\eps^2}$,
$G_{\textup{rad}}^\circ=(
\mathcal{L}_{\textup{rad}}^\circ)^{-1}$ and  $G_{\textup{OU}}^\circ=(\mathcal{L}_{\textup{OU}}^\circ)^{-1}$.
The resolvent identity gives
\begin{align}
G_{\textup{rad}}^\circ-G_{\textup{OU}}^\circ=-G_{\textup{OU}}^\circ W_\eps G_{\textup{rad}}^\circ.
\label{FA1}
\end{align}
We now estimate each term on the right hand side. Since $-\Delta+\frac {2}{\eps^2} \ge \frac {2}{\eps^2}\Id$, we have 
\begin{align}
\| G_{\textup{OU}}^\circ\|_{L^2 \to L^2} \le \frac{\eps^2}{2}.
\label{FA2}
\end{align}
From \eqref{squareapprox}, $|1-\rho_\eps^2(r) | \les \frac{\eps^2}{r^2}$ on $\O_\eps= B_1 \setminus \cj { B_{\frac{\eps^\al}{4}}  } $. This implies that on $\O_\eps$
\begin{align}
|W_\eps(r)| \les \frac{1}{r^2}\les \frac{1}{\eps^{2\al}}.
\label{FA3}
\end{align}
For any $g \in H^1(\O_\eps)$,
\begin{align*}
\jb{g, \mathcal{L}_{\textup{rad}}^\circ g }=\jb{g, 
\mathcal{L}_{\textup{OU}}^\circ  g} +\int_{\O_\eps} W_\eps |g|^2& \ge  \frac {2}{\eps^2} \|g \|_{L^2}^2- \|W_\eps \|_{L^\infty(\O_\eps)} \| g \|_{L^2}^2\\
& \ge \bigg( \frac{2}{\eps^2} -\frac{c}{\eps^{2\al}}\bigg) \| g\|_{L^2}^2 \ges \frac 1{\eps^2} \| g\|_{L^2}^2,
\end{align*}
where in the last line we used $0<\al<1$. This implies that 
\begin{align}
\| G_{\textup{rad}}^\circ \|_{L^2  \to L^2} \les \eps^2. 
\label{FA4}
\end{align}
Combining \eqref{FA1}, \eqref{FA2}, \eqref{FA3} and \eqref{FA4} yields 
\begin{align*}
| \eps^{-2} \jb{f \varphi^\eps, (G_{\textup{rad}}^\circ-G_{\textup{OU}}^\circ)      f \varphi^\eps } |&= | \eps^{-2} \jb{ f\varphi^\eps,  G_{\textup{OU}}^\circ W_\eps G_{\textup{rad}}^\circ    (f\varphi^\eps)  } |\\
&\le  \eps^{-2}  \|G_{\textup{OU}}^\circ (f\varphi^\eps)  \|_{L^2} \| W_\eps \|_{L^\infty(\O_\eps)}  \| G_{\textup{rad}}^\circ    (f\varphi^\eps)\|_{L^2}\\ 
&\les \eps^{2-2\al} \|f \|_{L^2}^2.
\end{align*}
This completes the proof. 
\end{proof}

We next control the third term $\I_3$ in \eqref{I3} by showing that, under the scaling
$\eps^{-2}$, $G_{\textup{OU}}^\circ$ converges to the Dirac correlation operator.

\begin{lemma}\label{LEM:I3}
Let $f \in C^\infty_c(B_1)$ be a real-valued test function and let  $\varphi^{\eps}$
be the cutoff function defined in \eqref{cutoff}. Then 
\begin{align*}
\Big| \eps^{-2} \jb{f \varphi^\eps, G_{\textup{OU}}^\circ (f \varphi^\eps)  } -\frac 12 \|f \varphi^\eps \|_{L^2}^2 \Big| =O(\eps^2)
\end{align*}
as $\eps \to 0$.

\end{lemma}

\begin{proof}
Since $\O_\eps= B_1 \setminus \cj { B_{\frac{\eps^\al}{4}}  } $ is bounded, there exists an orthonormal basis $\{e_j^\eps\} \subset L^2(\O_\eps)$, satisfying the zero Dirichlet boundary condition on $\partial \O_\eps$, such that  $-\Delta e_j^\eps =\ld_j^\eps e_j^\eps$, where $0<\ld_1^\eps \le \ld_2^\eps \le \cdots$. 
Set $f_{\eps}=f \varphi^\eps$ and expand $f_\eps=\sum_{j=1}^\infty f_{\eps, j} e_j^\eps $, where $f_{\eps,j}=\jb{f_\eps, e_j^\eps }$. Then 
\begin{align*}
\frac 12 \|f_\eps \|_{L^2}^2- \eps^{-2} \jb{f_\eps, G_{\textup{OU}}^\circ f_\eps   }&=\frac 12 \|f_\eps \|_{L^2}^2- \jb{f_\eps, (-\eps^2  \Dl +2  )^{-1} f_\eps   }\\
&=\sum_{j=1}^\infty \bigg( \frac 12-  \frac{1}{2+\eps^2 \ld_j^\eps } \bigg) |f_{\eps,j}|^2\\
&=\sum_{j=1}^\infty \frac{\eps^2 \ld_j^\eps }{2(2+\eps^2 \ld_j^\eps)} |f_{\eps,j}|^2 \le \frac{\eps^2}{4} \sum_{j=1}^\infty \ld_j^\eps |f_{\eps,j}|^2.
\end{align*}
This implies that
\begin{align}
0 \le \frac 12 \|f_\eps \|_{L^2}^2- \eps^{-2} \jb{f_\eps, G_{\textup{OU}}^\circ f_\eps   } \le \frac{\eps^2}{4} \| \nb f_\eps \|_{L^2}^2.
\label{RROU1}
\end{align}
Note that 
\begin{align}
\| \nb f_\eps  \|_{L^2}^2 \le 2 \| \varphi^\eps \nb f \|_{L^2}^2+ 2\| f \nb \varphi^\eps \|_{L^2}^2.
\label{RROU2}
\end{align}
Recall that $\nb \varphi^\eps $ is supported in an annulus of radius comparable to $\eps^\al$. There, $|\nb \varphi^\eps| \les \eps ^{-\al}$, while the annulus has area $\eps^{2\al}$. Hence
\begin{align}
\| f \nb \varphi^\eps \|_{L^2}^2 \les \|f \|_{L^\infty}^2 \eps^{-2\al} \cdot \eps^{2\al} \les \| f \|_{L^\infty}^2.
\label{RROU3}
\end{align}
Combining \eqref{RROU1}, \eqref{RROU2}, and \eqref{RROU3} yields  $\eps^{-2} \jb{f_\eps, G_{\textup{OU}}^\circ f_\eps   }=\frac 12 \|f_\eps \|_{L^2}^2+O(\eps^2)$. This completes the proof.
\end{proof}

We next control the last term $\I_4$ in \eqref{I4}.

\begin{lemma}\label{LEM:I4}
Let $f \in C^\infty_c(B_1)$ be a real-valued test function and let  $\varphi^{\eps}$
be the cutoff function defined in \eqref{cutoff}. Then 
\begin{align*}
\big|  \|f \varphi^\eps \|_{L^2}^2- \|f \|_{L^2}^2 \big|=O(\eps^{2\al})
\end{align*}
as  $\eps \to 0$, where $0<\al<1$.

\end{lemma}

\begin{proof}
Since $\varphi^\eps=1$ outside $B_{\eps^\al }$,
\begin{align*}
0\le \| f\|_{L^2}^2-\|f \varphi^\eps \|_{L^2}^2=\int (1-|\varphi^\eps|^2)|f|^2 dx \le \int_{B_{\eps^\al} }  |f|^2  dx \les \| f\|_{L^\infty }^2 \cdot \eps^{2\al}.
\end{align*}
This completes the proof.
\end{proof}

Before moving to the proof of Proposition~\ref{PROP:rad}, we prove the interior elliptic regularity estimate used in the proof of Lemma~\ref{LEM:I1}.
\begin{lemma}\label{LEM:elliptic}
For $|y|=\frac{\eps^\al}{4}$ with $0<\al<1$,
\begin{align*}
| G_{\textup{rad}}(\varphi^\eps f)(y)  | \le \frac{c}{\eps} \|G_{\textup{rad}}(\varphi^\eps f) \|_{L^2(B_{2\eps}(y) ) }
\end{align*}
for some constant $c>0$ independent of $y$.

\end{lemma}

\begin{proof}

Recall that $\varphi^\eps(x)=0$ when $|x| \le \frac{\eps^\al}{2}$ and $B_{2\eps}(y) \subset B_{\frac{\eps^\al}{2}} $, where we used $|y|=\frac{\eps^\al}{4}$ and $\eps \ll \eps^\al$ for $0<\al<1$. This implies that on $B_{2\eps}(y)$,  $G_{\textup{rad}}(\varphi^\eps f)$ solves the homogeneous equation 
$\big( -\Dl+\frac 1{|x|^2}+\frac{3\rho_\eps^2-1}{\eps^2} \big) G_{\textup{rad}}(\varphi^\eps f) (x)=0$.
Rescaling the small ball by setting $x=y+\eps z $, where $x \in B_{2\eps}(y)$ and $z \in B_2$, and defining $v(z)=G_{\textup{rad}}(\varphi^\eps f) (y+\eps z)$, $v(z)$ solves  
\begin{align*}
\bigg[ -\Dl_z+\frac {\eps^2}{|y+\eps z|^2}+3\rho_\eps^2(y+\eps z)-1 \bigg] v(z)=(-\Dl_z+q_\eps)v(z)=0 \quad \textup{in} \quad B_2,
\end{align*}
where we used $\Dl_z v(z)=\eps^2 \Dl_x G_{\textup{rad}}(\varphi^\eps f) (y+\eps z)$. Note that on $|z| \le 2$, $\| q_\eps \|_{L^\infty(B_2)} \les 1$, uniformly in $\eps>0$ since $\frac {\eps^2}{|y+\eps z|^2} \les \eps^{2-2\al} \les 1 $.

By the interior elliptic regularity estimate, we obtain $\| v\|_{W^{2,2}(B_1)}\le c\big( \| \Dl v \|_{L^2(B_{3/2} )} + \| v\|_{L^2(B_{3/2})  } \big)$.
Since $\Dl v=q_\eps v $, we have $\| \Dl v \|_{L^2(B_{3/2} )}  \le \| q_\eps \|_{L^\infty(B_2)} \| v\|_{L^2(B_{3/2})}  $. This implies  $\| v\|_{W^{2,2}(B_1)}\le c \| v\|_{L^2(B_2)}$. By the Sobolev embedding $W^{2,2}(B_1) \hookrightarrow L^\infty(B_1)$ in two dimensions,
\begin{align}
|v(0)|\le \| v\|_{L^\infty(B_1) }\le c\| v\|_{W^{2,2}(B_1)}\le c \| v\|_{L^2(B_2)}.
\label{IE1}
\end{align}
Now change variables back to $x=y+\eps z$. Since $dx=\eps^2 dz$, 
\begin{align}
\|v \|_{L^2(B_2)}^2= \int_{B_2} |G_{\textup{rad}} (\varphi^\eps f)(y+\eps z) |^2 dz=\eps^{-2} \int_{B_{2\eps}(y)} |G_{\textup{rad}}(\varphi^\eps f)(x) |^2 dx.
\label{IE2}
\end{align}
Combining \eqref{IE1} and \eqref{IE2} gives  $| G_{\textup{rad}}(\varphi^\eps f)(y)  | \le \frac{c}{\eps} \|G_{\textup{rad}}(\varphi^\eps f) \|_{L^2(B_{2\eps}(y) ) }$. This completes the proof. 
\end{proof}

We now conclude this subsection by presenting the proof of Proposition~\ref{PROP:rad}, combining all the lemmas presented above.

\begin{proof}[Proof of Proposition~\ref{PROP:rad}]
From \eqref{FK18}, we write 
\begin{align*}
\big| \eps^{-2}\jb{f \varphi^\eps, G_{\textup{rad}}  (f \varphi^\eps)  }-\frac 12 \| f\|_{L^2}^2 \big |=| \I_1+\I_2+\I_3+\I_4|.
\end{align*}
By combining Lemmas~\ref{LEM:I1},~\ref{LEM:I2},~\ref{LEM:I3}, and~\ref{LEM:I4}, 
\begin{align*}
\big| \eps^{-2}\jb{f \varphi^\eps, G_{\textup{rad}}  (f \varphi^\eps)  }-\frac 12 \| f\|_{L^2}^2 \big | \les e^{-c \eps^{\al-1}}+\eps^{2-2 \al}+ \eps^2+ \eps^{2\al}.
\end{align*}
This completes the proof. 
\end{proof}

\subsection{Correlation analysis: angular resolvent}
In this subsection, we study the angular Green function 
\begin{align}
G_{\textup{ang}}\coloneqq \bigg(-\Dl+ \frac {1}{r^2}+\frac{\rho_\eps^2-1}{\eps^2} \bigg)^{-1},
\label{GA1} 
\end{align}
associated with the angular–angular component $\mathcal{L}_{\textup{ang}}$ in \eqref{AAcoord}, in the limit $\eps \to 0$.  In the following proposition, we show that the Green function $ G_{ \textup{ang}}$ converges to the massless free-field covariance $(-\Dl)^{-1}$ as $\eps \to 0$.

\begin{proposition}\label{PROP:ang}
Let $f \in C^\infty_c(B_1)$ be a real-valued test function and let  $\varphi^{\eps}$
be the cutoff function defined in \eqref{cutoff}. Then 
\begin{align*}
\jb{  f\varphi^{\eps }, G_{ \textup{ang}   }(f \varphi^{\eps })     }=\jb{f, (-\Dl)^{-1}f } +O\big(\abs{\log \eps}^{-1} \big),
\end{align*}
as $\eps \to 0$, where $0<\al <1$.

\end{proposition}

We postpone the proof until the end of this subsection.

\begin{remark}\label{REM:LDPang}
The main strategy is to apply the ground-state transform to $\mathcal{L}_{\textup{ang}}$, using $\rho_\eps$ as its ground state, 
and to exploit the associated diffusion process with generator $\Dl+2 \nb \log \rho_\eps \cdot \nb$ to compare the Green operator $G_{\textup{ang}}$ with  $(-\Dl)^{-1}$.

Notice that, unlike in the radial case considered in Proposition~\ref{PROP:rad}, the error is only of order $\abs{\log \eps}^{-1}$. In the radial direction, contributions from trajectories reaching the vortex core are exponentially suppressed by the large positive mass of the radial component, whereas in the angular direction the core contribution decays only at the logarithmic scale $O(\abs{\log \eps}^{-1})$. Therefore, the large-deviation analysis required to control the angular resolvent is substantially more delicate than in the radial case.
\end{remark}

As in Proposition~\ref{PROP:rad}, in order to control the singular behavior near the vortex core, we introduce an artificial hole and consider the following modified domain and operators.  Let  $\O_\eps^\circ= B_1 \setminus \cj { B_{\frac{\eps^\al}{2}}  } $, where $0<\al<1$. We denote by $\mathcal{L}_{\textup{ang}}^\circ$ the operator 
\begin{align}
\mathcal{L}_{\textup{ang}}^\circ=-\Dl+\frac 1{r^2}+\frac{\rho_\eps^2-1}{\eps^2}
\label{GA2}
\end{align}
on $\O_\eps^\circ$,  with zero Dirichlet boundary conditions imposed on both boundary components, $\partial B_1$ and $\partial B_{\frac{\eps^\al}{2}}$. We then set $G_{\textup{ang}}^\circ=(\mathcal{L}_{\textup{ang}}^\circ)^{-1}$. Similarly, we define
\begin{align}
-\Dl_{\O_\eps^\circ}
\end{align}
on $\O_\eps^\circ$, again with zero Dirichlet boundary conditions on both $\partial B_1$ and $\partial B_{\frac{\eps^\al}{2}}$. Based on these definitions, we decompose as follows
\begin{align}
\jb{  f\varphi^{\eps }, G_{ \textup{ang}   }(f \varphi^{\eps })     }-\jb{f, (-\Dl)^{-1}f }= \J_1+\J_2+\J_3+\J_4, 
\label{ANG2}
\end{align}
where 
\begin{align}
\J_1&= \jb{   f \varphi^\eps, (G_{\textup{ang}}-G_{\textup{ang}}^\circ )f \varphi^\eps  } \label{J1}\\
\J_2&= \jb{f \varphi^\eps, \big(G_{\textup{ang}}^\circ- (-\Dl_{\O_\eps^\circ} )^{-1}  \big)      f \varphi^\eps } \label{J2}\\
\J_3&= \jb{f \varphi^\eps, \big((-\Dl_{\O_\eps^\circ} )^{-1} -  (-\Dl )^{-1}  \big) f \varphi^\eps  }  \label{J3}\\
\J_4 &= \jb{ f\varphi^\eps, (-\Dl )^{-1}  f\varphi^\eps     }-\jb{f, (-\Dl )^{-1}   f}.
\label{J4}
\end{align}

\begin{remark}\label{REM:hole2}
As in the radial case, a direct comparison between $G_{\textup{ang}}$ and $(-\Dl)^{-1}$ is not straightforward due to the singularity at the vortex core, namely the origin. We therefore introduce an artificial hole around the origin to avoid this singularity in the comparison. The contribution from the removed region is controlled by a large deviation type argument, which is more delicate than in the radial case and yields only logarithmic decay; see Lemma~\ref{LEM:J1} and Remark~\ref{REM:LDPhole2}.
\end{remark}

In the following four lemmas (Lemmas~\ref{LEM:J1},~\ref{LEM:J2},~\ref{LEM:J3}, and~\ref{LEM:J4}), we control each term $\J_j$ separately.

Before controlling each term $J_j$,  we present, for later use, the ground state transform and the diffusion representation for the angular operator $\mathcal{L}_{\textup{ang}}$.

\begin{lemma}\label{LEM:Gtransform}
Let $\mathcal{L}_{\textup{ang}}$, $G_{\textup{ang}}$, and $G^\circ_{\textup{ang}}$ be as in \eqref{GA1} and \eqref{GA2}. Then we have the following:

\begin{itemize}
\item[\textup{(}1\textup{)}] Ground-state transformation: $\rho_\eps$ is the ground state\footnote{Zero is not a Dirichlet eigenvalue of $\mathcal{L}_{\textup{ang}}$.
Although $\rho_\eps $  satisfies $\mathcal{L}_{\textup{ang}}\rho_\eps=0$, it is not an eigenfunction of the Dirichlet operator $\mathcal{L}_{\textup{ang}}$ since 
$\rho_\eps$ does not satisfy the zero Dirichlet boundary condition $\rho_\eps(1)=1\neq 0$.}   
\begin{align}
\mathcal{L}_{\textup{ang}}\rho_\eps=0
\label{GR4} 
\end{align}
for $r=|x|>0$. This implies that 
\begin{align}
\mathcal{L}_{\textup{ang}}(\rho_\eps v)=-\frac{1}{\rho_\eps}\textup{div}(\rho_\eps^2 \nb v)
\label{GR5}
\end{align}
for $r=|x|>0$. In particular, if $v=\frac{G_{\textup{ang}}(\varphi^\eps f) }{\rho_\eps}$, then 
\begin{align}
-\frac{1}{\rho_\eps^2}\textup{div}(\rho_\eps^2 \nb v) =\frac{\varphi^\eps f}{\rho_\eps}
\label{GR7} 
\end{align}
for $r=|x|>0$, where $f$ is a real-valued test function. The same formulas hold for $\mathcal{L}^\circ_{\textup{ang}}$ and $G_{\textup{ang}}^\circ$ on $\O_\eps^\circ$.

\item[\textup{(}2\textup{)}] Diffusion representation: Let $X_t^\eps$ be the diffusion process starting from $X_0^\eps =x $
\begin{align}
dX_t^\eps = 2 \nb \log \rho_\eps(X_t^\eps )dt +\sqrt{2} dW_t,
\label{diffusion}
\end{align} 
where $W_t$ is a standard two-dimensional Brownian motion. Then, for $|x|>0$,
\begin{align}
\frac{G_{\textup{ang}}(\varphi^\eps f)(x)  }{\rho_\eps(x)}&=\E_x \bigg[ \int^{\tau_1}_{0   } \frac{\varphi^\eps f (X_t^\eps)}{\rho_\eps(X_t^\eps)   }   dt     \bigg] \label{GR1}  \\ 
\frac{G^\circ_{\textup{ang}}(\varphi^\eps f)(x)  }{\rho_\eps(x)}&= \E_x \bigg[ \int^{\tau_1 \wedge \tau_{\textup{hole}}}_{0   } \frac{\varphi^\eps f (X_t^\eps)}{\rho_\eps(X_t^\eps)   }   dt     \bigg],
\label{GR2}
\end{align}
where $\E_x$ means the expectation with respect to the law of $X_t^\eps $ starting from $x$. Here,  $\tau_1=\inf\{  t \ge 0: |X_t^\eps|=1    \}  $ and $\tau_{\textup{hole}}=\inf\big\{  t \ge 0: |X_t^\eps|=\frac{\eps^\al}{2}  \big\}$.
\end{itemize}

\end{lemma}

\begin{proof}

Substituting $u_\eps=\rho_\eps e^{i\theta}$ into the Euler–Lagrange equation $-\Dl u_\eps+\frac{|u_\eps|^2-1}{\eps^2}u_\eps=0$ for the Ginzburg–Landau energy $E_\eps$ gives $\big(-\rho_\eps''-\frac 1r \rho_\eps' +\frac{\rho_\eps}{r^2}+\frac{\rho_\eps^2-1}{\eps^2}\rho_\eps \big)e^{i \theta}=0$.
Recall that $\mathcal{L}_{\textup{ang}}=-\Dl+\frac 1{r^2}+\frac{\rho_\eps^2-1}{\eps^2}$. Since  $\rho_\eps$ is radial,  $\Dl \rho_\eps=\rho_\eps''+\frac{1}{r} \rho_\eps' $. Hence 
\begin{align*}
\mathcal{L}_{\textup{ang}}\rho_\eps=-\rho_\eps''-\frac 1r \rho_\eps' +\frac{\rho_\eps}{r^2}+\frac{\rho_\eps^2-1}{\eps^2}\rho_\eps=0.
\end{align*}
This proves \eqref{GR4}. Using $\mathcal{L}_{\textup{ang}}\rho_\eps=0$, we have 
\begin{align}
\mathcal{L}_{\textup{ang}}(\rho_\eps v)=-\rho_\eps \Dl v-2\nb \rho_\eps \cdot \nb v+v\mathcal{L}_{\textup{ang}}\rho_\eps =-\rho_\eps \Dl v-2\nb \rho_\eps \cdot \nb v=-\frac{1}{\rho_\eps} \textup{div}(\rho_\eps^2 \nb v).
\label{GR6} 
\end{align}
This proves \eqref{GR5}. Defining $v=\frac{G_{\textup{ang}}(\varphi^\eps f) }{\rho_\eps}$ for $r=|x|>0$ and using \eqref{GR6}, we obtain 
\begin{align}
\frac{\varphi^\eps f}{\rho_\eps}= \frac{\mathcal{L}_{\textup{ang}}(\rho_\eps v)}{\rho_\eps}=-\frac{1}{\rho_\eps^2} \textup{div}(\rho_\eps^2 \nb v).
\label{GR8}
\end{align}
This proves \eqref{GR7}.

We now prove the diffusion representations \eqref{GR1} and \eqref{GR2}. By expanding \eqref{GR8}, we have 
\begin{align}
\frac{1}{\rho_\eps^2} \textup{div}(\rho_\eps^2 \nb v)&=\frac{1}{\rho_\eps^2}(\rho_\eps^2 \Dl v +2\rho_\eps  \nb \rho_\eps \cdot \nb v) =\Dl v+2 \nb \log \rho_\eps \cdot \nb v.
\label{GR9}
\end{align}
Thus, from \eqref{GR8} and \eqref{GR9}, $v=\frac{G_{\textup{ang}}(\varphi^\eps f) }{\rho_\eps}$ solves  $-(\Dl +2 \nb \log \rho_\eps \cdot \nb ) v=\frac{\varphi^\eps f}{\rho_\eps}$ for $|x|>0$. Note that the diffusion process $X_t^\eps$ solving $dX_t^\eps = 2 \nb \log \rho_\eps(X_t^\eps )dt +\sqrt{2} dW_t$ has its generator $\Dl+2 \nb \log \rho_\eps \cdot \nb $. Since $-(\Dl +2 \nb \log \rho_\eps \cdot \nb ) v=\frac{\varphi^\eps f}{\rho_\eps}$, Itô's formula applied to $v(X^\eps_{t \wedge   \tau_1 })$ gives 
\begin{align}
\E_x[ v(X^\eps_{t \wedge   \tau_1 })]=v(x)-\E_x\bigg[ \int_0^{t \wedge \tau_1}  \frac{\varphi^\eps f (X_s^\eps)}{\rho_\eps (X_s^\eps) }    ds \bigg],
\label{GR10}
\end{align} 
where $\tau_1=\inf\{  t \ge 0: |X_t^\eps|=1    \}$. Let $t \to \infty$. 
Since $G_{\textup{ang}}(\varphi^\eps f)=0$ at $r=1$, and $v=\frac{G_{\textup{ang}}(\varphi^\eps f) }{\rho_\eps}$, $\rho_\eps(1)>0$, we have $v=0$ at $r=1$. Therefore, $v(X^\eps_{\tau_1})=0$. This, together with \eqref{GR10}, implies 
\begin{align*}
\frac{G_{\textup{ang}}(\varphi^\eps f)(x) }{\rho_\eps(x)}=v(x)=\E_x \bigg[ \int^{\tau_1}_{0   } \frac{\varphi^\eps f (X_t^\eps)}{\rho_\eps(X_t^\eps)   }   dt     \bigg].
\end{align*}
This proves \eqref{GR1}.

Define $v^\circ=\frac{G^\circ_{\textup{ang}}(\varphi^\eps f) }{\rho_\eps}$ for $r=|x|>0$. Then $v^\circ$ solves the same equation $-(\Dl +2 \nb \log \rho_\eps \cdot \nb ) v^\circ=\frac{\varphi^\eps f}{\rho_\eps}$, but in the annulus $ \frac{\eps^\al}{2}<r<1$, with boundary conditions $v^\circ=0$ at $r=\frac{\eps^\al}{2}$ and $r=1$. Define $\tau_{\textup{hole}}=\inf\big\{  t \ge 0: |X_t^\eps|=\frac{\eps^\al}{2}  \big\}$. Then the diffusion is now killed at whichever boundary is reached first. Hence
\begin{align*}
\frac{G^\circ_{\textup{ang}}(\varphi^\eps f)(x) }{\rho_\eps(x)}=v^\circ(x)=\E_x \bigg[ \int^{\tau_{\textup{hole}}\wedge \tau_1}_{0   } \frac{\varphi^\eps f (X_t^\eps)}{\rho_\eps(X_t^\eps)   }   dt     \bigg].
\end{align*}
This proves \eqref{GR2}.
\end{proof}

We now start by controlling the first term $\J_1$ in \eqref{J1} using the ground state transform and the diffusion representation in Lemma~\ref{LEM:Gtransform}.

\begin{lemma}\label{LEM:J1}
Let $f \in C^\infty_c(B_1)$ be a real-valued test function and let  $\varphi^{\eps}$
be the cutoff function defined in \eqref{cutoff}. Then 
\begin{align*}
|\jb{   f \varphi^\eps, (G_{\textup{ang}}-G_{\textup{ang}}^\circ )f \varphi^\eps  } |=O\bigg(\frac{1}{\abs{\log \eps}} \bigg)
\end{align*}
as $\eps \to 0$.

\end{lemma}

\begin{proof}[Proof of Lemma~\ref{LEM:J1}]
Because $\varphi^\eps=0$ inside $B_{\frac{\eps^\al}{2}}$, the quadratic-form integral only needs to be considered outside this disk $|x| \ge \frac{\eps^\al}{2}$
\begin{align}
\jb{f \varphi^\eps, (G_{\textup{ang}}-G_{\textup{ang}}^\circ ) f \varphi^\eps  }=\int_{|x| \ge \frac{\eps^\al}{2}}  f \varphi^\eps(x) (G_{\textup{ang}}-G_{\textup{ang}}^\circ ) f \varphi^\eps(x) dx.
\label{CAL13}
\end{align}
Subtracting the two expressions \eqref{GR1} and \eqref{GR2} gives that for $|x| \ge \frac{\eps^\al}{2}$
\begin{align}
\frac{G_{\textup{ang}}(\varphi^\eps f)(x)  }{\rho_\eps(x)}-\frac{G^\circ_{\textup{ang}}(\varphi^\eps f)(x)  }{\rho_\eps(x)}&=\E_x \bigg[ \int^{\tau_1}_{ \tau_{\textup{hole}} \wedge \tau_1  } \frac{\varphi^\eps f (X_t^\eps)}{\rho_\eps(X_t^\eps)   }   dt     \bigg] \notag \\
&=\E_x \bigg[  \ind_{    \{  \tau_{\textup{hole}}< \tau_1   \}   }  \int_{\tau_{\textup{hole}}}^{\tau_1} \frac{\varphi^\eps f (X_t^\eps)}{\rho_\eps(X_t^\eps)   }   dt     \bigg] \notag \\
&= \E_x \Bigg[  \ind_{    \{  \tau_{\textup{hole}}< \tau_1   \}   }  \E_x\Bigg[ \int_{\tau_{\textup{hole}}}^{\tau_1}   \frac{\varphi^\eps f (X_t^\eps)}{\rho_\eps(X_t^\eps)   }   dt   \, \bigg| \,  \mathcal{F}_{\tau_{\textup{hole}} } \Bigg]   \Bigg],
\label{CAL18} 
\end{align}
where we used $\ind_{    \{  \tau_{\textup{hole}}< \tau_1   \}   } \in \mathcal{F}_{\tau_{\textup{hole}}}  $.
The strong Markov property says that the future shifted path  $X^\eps_{\tau_{\textup{hole} }+u }$   has the same law as a new process starting from $X^\eps_{\tau_{\textup{hole}} }$. Hence 
\begin{align}
\E_x\Bigg[ \int_{\tau_{\textup{hole}}}^{\tau_1}   \frac{\varphi^\eps f (X_t^\eps)}{\rho_\eps(X_t^\eps)   } dt   \, \bigg| \,  \mathcal{F}_{\tau_{\textup{hole}} } \Bigg]&=\E_x\Bigg[ \int_{0}^{\tau_1-\tau_{\textup{hole}}} 
\frac{\varphi^\eps f (X^\eps_{\tau_{\textup{hole}}+u})}{\rho_\eps(X^\eps_{\tau_{\textup{hole}}+u})   }
du   \, \bigg| \,  \mathcal{F}_{\tau_{\textup{hole}} } \Bigg] \notag \\
&=\E_{ X^\eps_{\tau_{\textup{hole}}}  } \bigg[ \int_0^{\tau_1}   \frac{\varphi^\eps f (X_t^\eps)}{\rho_\eps(X_t^\eps)   }   dt     \bigg]  =\frac{G_{\textup{ang}}(\varphi^\eps f)(X^\eps_{\tau_{\textup{hole}}} )  }{\rho_\eps(X^\eps_{\tau_{\textup{hole}}} )},
\label{CAL19}
\end{align}
where in the last line we used \eqref{GR1}. Combining \eqref{CAL18} and \eqref{CAL19} gives 
\begin{align}
|(G_{\textup{ang}}-G_{\textup{ang}}^\circ )(f \varphi^\eps)(x)|&=\bigg| \rho_\eps(x)\E_x\bigg[ \ind_{    \{  \tau_{\textup{hole}}< \tau_1   \}   }  \frac{ G_{\textup{ang}} (\varphi^\eps f)  }{\rho_\eps} (X^\eps_{\tau_{\textup{hole}}})    \bigg] \bigg| \notag \\
&\le  |\mathbb{P}_x\{  \tau_{\textup{hole}} <\tau_1  \}| \cdot \sup_{|y|=\frac{\eps^\al}{2}} \bigg|\frac{ G_{\textup{ang}} (\varphi^\eps f)(y)  }{\rho_\eps(y)} \bigg|. 
\label{CAL14}
\end{align}
Define $h_\eps(x)=\mathbb{P}_x  \{  \tau_{\textup{hole}} <\tau_1 \}$. Because 
$\rho_\eps$ is radial and the domain $\O_\eps^\circ= B_1 \setminus \cj { B_{\frac{\eps^\al}{2}}  }$ is a concentric annulus, both the generator and the domain are invariant under rotations.
Hence the probability $h_\eps(x)$ depends only on $r=|x|$. 
Hence, we may write $h_\eps(x)=h_\eps(r)$. Also, $h_\eps $ is harmonic with respect to the generator, with boundary conditions 
\begin{align}
\begin{cases}
(\Dl+2 \nb \log \rho_\eps \cdot \nb )h_\eps =0 \quad \textup{for} \quad \frac{\eps^\al}{2}<r<1\\
h_\eps(\tfrac {\eps^\al}{2} )=1, \;   h_\eps(1)=0.
\end{cases}
\label{CAL10} 
\end{align}
For radial functions $h_\eps$ and $\rho_\eps$, $\Dl h_\eps = h_\eps''+\frac 1r h_\eps'$ and $2 \nb \log \rho_\eps \cdot \nb h_\eps=2 \frac{\rho_\eps'}{\rho_\eps} h_\eps' $. Hence
\begin{align*}
(\Dl+2 \nb \log \rho_\eps \cdot \nb )h_\eps=h_\eps''+\bigg(\frac 1r+2\frac{\rho_\eps'}{\rho_\eps} \bigg)h_\eps'=0.
\end{align*}
Multiply by $r \rho_\eps^2$
\begin{align*}
r \rho_\eps^2 h_\eps''+(\rho_\eps^2 +2r \rho_\eps \rho_\eps'  )h_\eps'=(r \rho_\eps^2 h_\eps')'=0.
\end{align*}
Therefore, $h_\eps'(r)=\frac{C}{r \rho_\eps^2(r)}$ for some constant $C$. By integrating from $r$ to $1$, $h_\eps(1)-h_\eps(r)=C\int_{r}^1 \frac{1}{s\rho_\eps^2(s)} ds$. Using the boundary conditions  $h_\eps(\tfrac {\eps^\al}{2} )=1$ and   $h_\eps(1)=0$ in \eqref{CAL10}, we get the exact hitting probability formula
\begin{align}
h_\eps(x)=\mathbb{P}_x\{  \tau_{\textup{hole}} <\tau_1  \}=\frac{  \int_{|x|}^1 \frac{1}{s \rho_\eps^2(s)}   ds }{ \int^1_{\frac{\eps^\al}{2} }  \frac{1}{s \rho_\eps^2(s)}  ds }.
\label{CAL11}
\end{align}
Since $1 \ge \rho_\eps(r) \ge \frac 12 $ for $r \ge \frac{\eps^\al}{2}$,
\begin{align}
\int_{|x|}^1 \frac{ds}{s \rho_\eps^2(s)} \le 4 \int^1_{|x|} \frac{ds}{s} =4\log \frac{1}{|x|} \qquad \textup{and} \qquad 
\int^1_{\eps^\al/2} \frac{ds}{s\rho^2_\eps(s)} \ge \int_{\eps^\al/2 }^1 \frac{ds}{s}=\log \frac{2}{\eps^\al}.
\label{CAL12} 
\end{align}
Combining \eqref{CAL11} and \eqref{CAL12} gives  $|\mathbb{P}_x\{  \tau_{\textup{hole}} <\tau_1  \}| \le \frac{4 \log(1/|x|)}{\log(2/\eps^\al)} \les \frac{ \log(1/|x|) }{\abs{\log \eps}}$, which implies 
\begin{align}
\| \mathbb{P}_x\{  \tau_{\textup{hole}} <\tau_1  \}\|_{L^1(|x| \ge \frac{\eps^\al}{2} )} \les \frac{2\pi}{\abs{\log \eps} }  \int_0^1 \log(1/r)r dr  \les \frac{1}{\abs{\log \eps}}.
\label{CAL15}
\end{align}
We now control the second term on the right hand side of \eqref{CAL14}.
Since $\varphi^\eps =0$ for $r \le \frac{\eps^\al}{2}$ and $\rho_\eps \ge \frac 12$ where $\varphi^\eps \neq 0$, we have $\big| \frac{\varphi^\eps f}{\rho_\eps} \big|  \le  2 \| f\|_{L^\infty}$. This, together with \eqref{GR1}, implies 
\begin{align*}
\sup_{|y|=\frac{\eps^\al}{2}} \bigg|\frac{ G_{\textup{ang}} (\varphi^\eps f)(y)  }{\rho_\eps(y)} \bigg|=
\sup_{|y|=\frac{\eps^\al}{2}} \bigg| \E_y \bigg[ \int^{\tau_1}_{0   } \frac{\varphi^\eps f (X_t^\eps)}{\rho_\eps(X_t^\eps)   }   dt     \bigg] \bigg| \le 2 \|f \|_{L^\infty} \cdot \sup_{|y|=\frac{\eps^\al}{2}} \E_y[\tau_1].
\end{align*}
From Lemma~\ref{LEM:exit}, the expected exit time is uniformly bounded in $\eps>0$. Hence 
\begin{align}
\sup_{|y|=\frac{\eps^\al}{2}} \bigg|\frac{ G_{\textup{ang}} (\varphi^\eps f)(y)  }{\rho_\eps(y)} \bigg| \les \| f\|_{L^\infty},
\label{CAL16}
\end{align}
uniformly in $\eps >0$. Combining \eqref{CAL13}, \eqref{CAL14}, \eqref{CAL16}, and \eqref{CAL15}  gives 
\begin{align*}
|\jb{f \varphi^\eps, (G_{\textup{ang}}-G_{\textup{ang}}^\circ ) f \varphi^\eps  }| &\le \int_{|x| \ge \frac{\eps^\al}{2}} |f \varphi^\eps (x)| \sup_{|y|=\frac{\eps^\al}{2}} \bigg|\frac{ G_{\textup{ang}} (\varphi^\eps f)(y)  }{\rho_\eps(y)} \bigg| \cdot   \mathbb{P}_x  \{  \tau_{\textup{hole}} <\tau_1 \} dx \\
&\les \| \mathbb{P}_x  \{  \tau_{\textup{hole}} <\tau_1 \} \|_{L^1(|x| \ge \eps^\al/2 )} \les \frac{1}{\abs{\log \eps}}.
\end{align*}
This completes the proof. 
\end{proof}

\begin{remark}\label{REM:LDPhole2}
In probabilistic terms, the difference between $G_{\textup{ang}}$ and $G_{\textup{ang}}^\circ$ is entirely due to diffusion paths that reach the vortex core before exiting $B_1$; see \eqref{CAL14}. Hence, in this sense, the diffusion paths asymptotically do not feel the vortex core. In contrast to the radial case, however, this effect is not exponentially small: the core is felt at the logarithmic scale $O\big(\frac{1}{\abs{\log \eps}}\big) \to 0$,  reflecting the logarithmic capacity of a small set in two dimensions.

\end{remark}

Before moving on to the second term $\J_2$ in \eqref{J2}, we present the proof of the following exit-time lemma, which is used in \eqref{CAL16}.

\begin{lemma}\label{LEM:exit}
Let $\tau_1$ be the exit time of the diffusion $X_t^\eps$ defined in \eqref{diffusion}. Then 
\begin{align*}
\sup_{|y|=\frac{\eps^\al}{2}} \E_y[\tau_1] \les 1, 
\end{align*}
uniformly in $\eps >0$.
\end{lemma}

\begin{proof}
Take $\frac{1-r^2}{4}$. In two dimensions, $-\Dl \frac{1-r^2}{4}=1$. Also, $\nb \frac{1-r^2}{4}=-\frac{x}{2}$. Since $\nb \log \rho_\eps =\frac{\rho_\eps'}{\rho_\eps} \frac{x}{r}$, we get 
$-(\Dl+2 \nb \log \rho_\eps \cdot \nb ) \frac{1-r^2}{4 } =1-2\big( \frac{\rho_\eps'}{\rho_\eps} \frac{x}{r} \big) \cdot \big(-\frac{x}{2}\big)=1+r \frac{\rho_\eps'}{\rho_\eps}$.
Since the radial profile satisfies $\rho_\eps'(r) \ge 0$, $-(\Dl+2 \nb \log \rho_\eps \cdot \nb ) \frac{1-r^2}{4 } \ge 1 $. Applying Itô's formula to $(1-|X_t^\eps|^2)/4$ gives $\E_y[\tau_1] \le \frac{1-|y|^2}{4} \le \frac{1}{4}$ for $|y|=\frac{\eps^\al}{2}$. This completes the proof. 
\end{proof}

We next control the second term $\J_2$ in \eqref{J2} using the ground state transform and the hole condition.
\begin{lemma}\label{LEM:J2}
Let $f \in C^\infty_c(B_1)$ be a real-valued test function and let  $\varphi^{\eps}$
be the cutoff function defined in \eqref{cutoff}. Then 
\begin{align*}
|\jb{f \varphi^\eps, \big(G_{\textup{ang}}^\circ- (-\Dl_{\O_\eps^\circ} )^{-1}  \big)      f \varphi^\eps }|=O(\eps^{2-2\al})
\end{align*}
as $\eps \to 0$, where $0<\al<1$.
\end{lemma}

\begin{proof}

Define $\psi$ as follows 
\begin{align*}
G_{\textup{ang}}^\circ(\varphi^\eps f)=\rho_\eps  \psi.
\end{align*}
Recall that $\mathcal{L}_{\textup{ang}}^\circ(G_{\textup{ang}}^\circ(\varphi^\eps f))=\varphi^\eps f $ on $\O_\eps^\circ$ with $G_{\textup{ang}}^\circ(\varphi^\eps f)=0$ on $\partial B_1 \cup \partial B_{\frac{\eps^\al}{2}}$. Since $\rho_\eps>0$ on $\cj{\O_\eps^\circ}$, we have that $\psi=0$ on $\partial B_1 \cup \partial B_{\frac{\eps^\al}{2}}$, that is, $\psi \in H^1(\O_\eps^\circ)$.
Using the ground state transform in \eqref{GR7}, we write 
\begin{align}
-\textup{div}(\rho_\eps^2 \nb \psi)= \rho_\eps \varphi^\eps f.
\label{H0}
\end{align}
Set $w\coloneqq (-\Dl_{\O_\eps^\circ})^{-1}(\varphi^\eps f)$. Using $\rho_\eps^2=1+(\rho_\eps^2-1)$, 
\begin{align}
-\textup{div}(\rho_\eps^2 \nb w)=-\Dl w -\textup{div}( (\rho_\eps^2-1)\nb w ) =\varphi^\eps f-\textup{div}( (\rho_\eps^2-1)\nb w ),
\label{H00}
\end{align} 
Subtracting \eqref{H00} from \eqref{H0} gives
\begin{align*}
-\textup{div}(\rho_\eps^2   \nb(\psi-w)  )=(\rho_\eps-1) \varphi^\eps f+\textup{div} ( (\rho_\eps^2-1) \nb w ).
\end{align*}
Multiply by $\psi - w \in H^1(\O_\eps^\circ)$, which has vanishing trace on $\partial \O_\eps^\circ$, and integrate over $\O_\eps^\circ$. Then integration by parts gives
\begin{align}
\int_{\O_\eps^\circ} \rho_\eps^2 |\nb (\psi-w)|^2 dx=\int_{\O_\eps^\circ} (\rho_\eps-1) (\varphi^\eps f) (\psi -w ) dx -\int_{\O_\eps^\circ }(\rho_\eps^2-1) \nb w  \cdot \nb (\psi-w )dx.
\label{H3}
\end{align}
From \eqref{approx} and \eqref{squareapprox}, on $\O_\eps^\circ= B_1 \setminus \cj { B_{\frac{\eps^\al}{2}}  }$
\begin{align}
|1-\rho_\eps(r) | \les \frac{\eps^2}{r^2} \les \eps^{2-2\al} \qquad \textup{and} \qquad 
|1-\rho_\eps^2(r) | \les \frac{\eps^2}{r^2} \les \eps^{2-2\al} \label{H2}.
\end{align}
Also, $\rho _\eps \ge \frac 12 $  on $\O_\eps^\circ$ from \eqref{H2}. This, together with 
\eqref{H3} and \eqref{H2}, implies that  
\begin{align}
\frac 14 \| \nb (\psi -w) \|_{L^2(\O_\eps^\circ)}^2 \les \eps^{2-2\al} \| \psi-w \|_{L^2(\O_\eps^\circ)}+\eps^{2-2\al} \| \nb w \|_{L^2(\O_\eps^\circ)} \| \nb (\psi-w) \|_{L^2(\O_\eps^\circ)}.
\label{H4} 
\end{align}
Recall that $\psi, w \in H^1(\O_\eps^\circ)$, and hence both have vanishing trace on $\partial \O_\eps^\circ$. Extending $\psi $ and $w$ by zero inside the hole, their extensions have vanishing trace on $\partial B_1$. Therefore, the Poincaré inequality on $B_1$ gives 
\begin{align}
\|  \psi-w \|_{L^2}\le c \| \nb (\psi-w) \|_{L^2},
\label{H5}
\end{align}
where $c$ is independent of $\eps$. Since $w=(-\Dl_{\O_\eps^\circ})^{-1}(\varphi^\eps f)$, the energy estimate gives
$\|w \|_{H^2}\les \| \varphi^\eps f \|_{L^2}$. This, together with \eqref{H4} and \eqref{H5}, gives  $\| \nb( \psi -w )\|_{L^2} \les \eps^{2-2\al}$. Again, by the Poincaré inequality,
\begin{align}
\| \psi -w \|_{L^2} \les \eps^{2-2\al}.
\label{H6}
\end{align}
Recall that $G_{\textup{ang}}^\circ(f\varphi^\eps)= \rho_\eps \psi$ and $w=(-\Dl_{\O_\eps^\circ})^{-1}(\varphi^\eps f)$. Thus, using \eqref{H6} and \eqref{H2}, 
\begin{align*}
\| G_{\textup{ang}}^\circ(f\varphi^\eps) -(-\Dl_{\O_\eps^\circ})^{-1}(\varphi^\eps f) \|_{L^2(\O_\eps^\circ)}& \le \| \rho_\eps(\psi-w)\|_{L^2(\O_\eps^\circ)} +\| (\rho_\eps-1) w \|_{L^2(\O_\eps^\circ)} \les \eps^{2-2\al}.
\end{align*}
This implies that
\begin{align*}
|\jb{f \varphi^\eps, \big(G_{\textup{ang}}^\circ- (-\Dl_{\O_\eps^\circ} )^{-1}  \big)      f \varphi^\eps }| &\le \| \varphi^\eps f \|_{L^2(\O_\eps^\circ)}\| G_{\textup{ang}}^\circ(f\varphi^\eps) -(-\Dl_{\O_\eps^\circ})^{-1}(\varphi^\eps f) \|_{L^2(\O_\eps^\circ)} \les \eps^{2-2\al}.
\end{align*}
This completes the proof. 
\end{proof}

We next control the third term $\J_3$ in \eqref{J3} using the Feynman–Kac formula.

\begin{lemma}\label{LEM:J3}
Let $f \in C^\infty_c(B_1)$ be a real-valued test function and let  $\varphi^{\eps}$
be the cutoff function defined in \eqref{cutoff}. Then, as $\eps \to 0$, 
\begin{align*}
|\jb{f \varphi^\eps, \big((-\Dl_{\O_\eps^\circ} )^{-1} -  (-\Dl )^{-1}  \big) f \varphi^\eps  }|=O\bigg(\frac{1}{\abs{\log \eps}} \bigg).
\end{align*}
\end{lemma}

\begin{proof}
Because $\varphi^\eps=0$ inside $B_{\frac{\eps^\al}{2}}$, the quadratic-form integral only needs to be considered outside this disk $|x| \ge \frac{\eps^\al}{2}$
\begin{align}
\jb{f \varphi^\eps, \big((-\Dl_{\O_\eps^\circ} )^{-1} -  (-\Dl )^{-1}  \big) f \varphi^\eps  }=\int_{|x| \ge \frac{\eps^\al}{2}}  f \varphi^\eps(x) \big((-\Dl_{\O_\eps^\circ} )^{-1} -  (-\Dl )^{-1}  \big) f \varphi^\eps(x) dx.
\label{CAL6}
\end{align}
Let $W_t$ be Brownian motion starting at $x \in B_1\setminus \cj{ B_{\frac{\eps^\al}{2}} }$. Define $\tau_1=\inf\{  t \ge 0: |W_t|=1    \}$ and $\tau_{\textup{hole}}=\inf\Big\{  t \ge 0: |W_t|=\frac{\eps^\al}{2}  \Big\}$. For $|x|\ge  \frac{\eps^\al}{2}$, the Feynman–Kac formula gives
\begin{align}
(-\Dl)^{-1}(f \varphi^\eps)(x)=\E_x \bigg[ \int_0^{\tau_1}  f\varphi^\eps(W_t) dt    \bigg].
\label{CAL1} 
\end{align}
For the punctured domain $\O_\eps^\circ= B_1 \setminus \cj { B_{\frac{\eps^\al}{2}}  }$, Brownian path $W_t$ is killed as soon as it reaches either boundary
\begin{align}
(-\Dl_{\O_\eps^\circ })^{-1}(f \varphi^\eps)(x)=\E_x \bigg[ \int_0^{\tau_1 \wedge \tau_{\textup{hole}} }  f\varphi^\eps(W_t) dt    \bigg].
\label{CAL2}
\end{align}
Subtracting \eqref{CAL2} from \eqref{CAL1} gives
\begin{align}
(-\Dl)^{-1}(f \varphi^\eps)(x)-(-\Dl_{\O_\eps^\circ })^{-1}(f \varphi^\eps)(x)
= \E_x \Bigg[  \ind_{    \{  \tau_{\textup{hole}}< \tau_1   \}   }  \E_x\Bigg[ \int_{\tau_{\textup{hole}}}^{\tau_1}   f\varphi^\eps (W_t) dt   \, \bigg| \,  \mathcal{F}_{\tau_{\textup{hole}} } \Bigg]   \Bigg],
\label{CAL3}
\end{align}
where we used $\ind_{    \{  \tau_{\textup{hole}}< \tau_1   \}   } \in \mathcal{F}_{\tau_{\textup{hole}}}  $.
Using the strong Markov property, 
\begin{align}
\E_x\Bigg[ \int_{\tau_{\textup{hole}}}^{\tau_1}   f\varphi^\eps (W_t) dt   \, \bigg| \,  \mathcal{F}_{\tau_{\textup{hole}} } \Bigg]&=\E_x\Bigg[ \int_{0}^{\tau_1-\tau_{\textup{hole}}}   f\varphi^\eps (W_{\tau_{\textup{hole}}+u} ) du   \, \bigg| \,  \mathcal{F}_{\tau_{\textup{hole}} } \Bigg] \notag \\
&=\E_{ W_{\tau_{\textup{hole}}}  } \bigg[ \int_0^{\tau_1}  \varphi^\eps f (W_t) dt     \bigg]  =(-\Dl)^{-1}(\varphi^\eps f)(W_{\tau_{\textup{hole}}} ),
\label{CAL4}
\end{align}
where in the last line we used \eqref{CAL1}. Combining \eqref{CAL3} and \eqref{CAL4} gives 
\begin{align}
|(-\Dl)^{-1}(f \varphi^\eps)(x)-(-\Dl_{\O_\eps^\circ })^{-1}(f \varphi^\eps)(x)|&=\big| \E_x\big[  \ind_{  \{ \tau_{\textup{hole}}<\tau_1   \}  }  \cdot   (-\Dl)^{-1}(\varphi^\eps f)(W_{\tau_{\textup{hole}}} )    \big] \big| \notag \\
&\le \sup_{|y|=\frac{\eps^\al}{2}} |(-\Dl)^{-1}(\varphi^\eps f)(y)|  \cdot   \mathbb{P}_x  \{  \tau_{\textup{hole}} <\tau_1 \}.
\label{CAL7} 
\end{align}
The Dirichlet Laplacian inverse satisfies $\|  (-\Dl)^{-1 } g \|_{L^\infty } \le c \|g \|_{L^2}$ for some $c>0$. This implies 
\begin{align}
\sup_{|y|=\frac{\eps^\al}{2}} |(-\Dl)^{-1}(\varphi^\eps f)(y)| \le c \| \varphi^\eps f  \|_{L^2}\le c \|f \|_{L^2}.
\label{CAL8}
\end{align}
Define $h_\eps(x)=\mathbb{P}_x  \{  \tau_{\textup{hole}} <\tau_1 \}$. Because the domain $\O_\eps^\circ= B_1 \setminus \cj { B_{\frac{\eps^\al}{2}}  }$ is a concentric annulus, the probability $h_\eps(x)$ depends only on $r=|x|$. 
Hence, we may write $h_\eps(x)=h_\eps(r)$. Also, $h_\eps $ is harmonic with boundary conditions 
\begin{align}
\begin{cases}
\Dl h_\eps =0 \quad \textup{for} \quad \frac{\eps^\al}{2}<r<1\\
h_\eps(\tfrac {\eps^\al}{2} )=1, \;   h_\eps(1)=0.
\end{cases}
\label{CAL5} 
\end{align}
Since $h_\eps$ is radial, we have $\Dl h_\eps = h_\eps''+\frac{1}{r} h_\eps'=0  $, or equivalently, $(rh_\eps')'=0$. Therefore $h_\eps(r)=A \log r+B$ for constants $A,B$. Using the boundary conditions in \eqref{CAL5} gives $\mathbb{P}_x  \{  \tau_{\textup{hole}} <\tau_1 \}=h_\eps(x)=\frac{\log(1/|x|) }{\log (2/ \eps^\al)}$.
Using polar coordinates, we obtain
\begin{align}
\| \mathbb{P}_x  \{  \tau_{\textup{hole}} <\tau_1 \} \|_{L^1(B_1)} \le \frac{2\pi}{\log (2/ \eps^\al)} \int_0^1 r \log \frac 1r dr \les \frac{1}{\abs{\log \eps}}.
\label{CAL9}
\end{align}
Combining \eqref{CAL6}, \eqref{CAL7}, \eqref{CAL8}, and \eqref{CAL9} gives 
\begin{align*}
|\jb{f \varphi^\eps, \big((-\Dl_{\O_\eps^\circ} )^{-1} -  (-\Dl )^{-1}  \big) f \varphi^\eps  }| &\le \int_{B_1} |f \varphi^\eps (x)| \sup_{|y|=\frac{\eps^\al}{2}} |(-\Dl)^{-1}(\varphi^\eps f)(y)|  \cdot   \mathbb{P}_x  \{  \tau_{\textup{hole}} <\tau_1 \} dx \\
&\les \| \mathbb{P}_x  \{  \tau_{\textup{hole}} <\tau_1 \} \|_{L^1(B_1)} \les \frac{1}{\abs{\log \eps}}.
\end{align*}
This completes the proof. 
\end{proof}

We next control the last term $\J_4$ in \eqref{J4}.

\begin{lemma}\label{LEM:J4}
Let $f \in C^\infty_c(B_1)$ be a real-valued test function and let  $\varphi^{\eps}$
be the cutoff function defined in \eqref{cutoff}. Then 
\begin{align*}
|\jb{ f\varphi^\eps, (-\Dl )^{-1}  f\varphi^\eps     }-\jb{f, (-\Dl )^{-1}   f}|=O(\eps^{\al})
\end{align*}
as $\eps \to 0$, where $0<\al <1$.

\end{lemma}

\begin{proof}
We decompose $|\jb{ f\varphi^\eps, (-\Dl )^{-1}  f\varphi^\eps     }-\jb{f, (-\Dl )^{-1}   f}|=|\jb{\varphi^\eps f-f, (-\Dl)^{-1} \varphi^\eps f } +\jb{f,    (-\Dl)^{-1}(\varphi^\eps f-f) }|$. By the definition of $\varphi^\eps$,
\begin{align}
\| \varphi^\eps f- f\|_{L^2}^2=\int |1-\varphi^\eps|^2 |f|^2  dx \le \int_{B_{\eps^\al}} |f|^2 dx \les \eps^{2\al}.
\label{JZ1}
\end{align}
The first Dirichlet eigenvalue satisfies $\ld_1(-\Dl)>0$. Hence, $0<\|   (-\Dl)^{-1} \|_{L^2\to L^2}=\frac{1}{\ld_1(-\Dl) }<\infty$.
Combining with \eqref{JZ1}, this completes the proof. 
\end{proof}

We now conclude this subsection by presenting the proof of Proposition~\ref{PROP:ang}, combining all the lemmas presented above.

\begin{proof}[Proof of Proposition~\ref{PROP:ang}]
From \eqref{ANG2}, we write 
\begin{align*}
|\jb{  f\varphi^{\eps }, G_{ \textup{ang}   }(f \varphi^{\eps })     }-\jb{f, (-\Dl)^{-1}f }|=| \J_1+\J_2+\J_3+\J_4|.
\end{align*}
By combining Lemmas~\ref{LEM:J1},~\ref{LEM:J2},~\ref{LEM:J3}, and~\ref{LEM:J4}, 
\begin{align*}
\big| \jb{  f\varphi^{\eps }, G_{ \textup{ang}   }(f \varphi^{\eps })     }-\jb{f, (-\Dl)^{-1}f } \big | \les \frac{1}{\abs{\log \eps}} +\eps^{2-2\al}+\eps^{\al},
\end{align*}
where $0<\al<1$. This completes the proof. 
\end{proof}

\subsection{Correlation analysis: radial–angular interaction, part I} \label{SUBSEC:coup1}

In this subsection, we control the radial–angular interaction term in the expression for the resolvent $G_{11}$ in \eqref{G22}. Recall that 
\begin{align}
\mathcal{L}_{u_\eps}
= \begin{pmatrix}
\mathcal{L}_{\textup{rad}} & \frac{2}{r^2} \partial_{\theta}  \\
-\frac{2}{r^2} \partial_{\theta} &   \mathcal{L}_{\textup{ang}}
\end{pmatrix},
\quad \quad G_{u_\eps}=\mathcal{L}_{u_\eps}^{-1}&=\begin{pmatrix}
G_{ \textup{11} } &  G_{ \textup{12} }  \\
G_{ \textup{21} } &   G_{ \textup{22} }
\end{pmatrix}.
\label{Inverse} 
\end{align}
Here,
\begin{align}
G_{11}=G_{\textup{rad}}+G_{\textup{rad}}D G_{22} D^* G_{\textup{rad}}
\qquad \textup{and} \qquad 
G_{22}=G_{\textup{ang}}+ G_{\textup{ang}} D G_{11} D^* G_{\textup{ang}},
\label{G22}
\end{align}
where $D=\frac{2}{r^2}  \partial_{\theta}$ and $D^*=-\frac{2}{r^2}  \partial_{\theta}$.
The main part of this subsection is to prove the following proposition.

\begin{proposition}\label{PROP:G11}
Let $f \in C^\infty_c(B_1)$ be a real-valued test function and let  $\varphi^{\eps}$
be the cutoff function defined in \eqref{cutoff}. Then 
\begin{align*}
\eps^{-2} \jb{  f\varphi^{\eps }, G_{ \textup{11}      }(f \varphi^{\eps })     }= \tfrac 12 \| f\|_{L^2}^2  +O(\eps^{2-2\al} \abs{\log \eps})+O(\eps^{2\al})
\end{align*}
as $\eps \to 0$ where $0<\al <1$.
\end{proposition}

In view of Proposition~\ref{PROP:rad}, this boils down to approximating the operator $G_{11}$ by the radial resolvent
$G_{\textup{rad}}$. This in turn relies on bounding the operator $D$ in a suitable way, which is what we turn to first.
From the expression of $G_{11}$ in \eqref{G22}, we write  
\begin{align*}
\eps^{-2} \jb{  \varphi^\eps f, (G_{11}- G_{\textup{rad}} ) \varphi^\eps f  }&=
\eps^{-2} \jb{  \varphi^\eps f,   G_{\textup{rad}} D G_{22} D^* G_{\textup{rad}}(\varphi^\eps f)    }\\
&=\eps^{-2} \jb{  D^* G_{\textup{rad}}(\varphi^\eps f), G_{22} D^* G_{\textup{rad}}(\varphi^\eps f)    }.
\end{align*}
We will show in Lemma~\ref{LEM:eigenvalue} below that $\|G_{22} \|_{L^2 \to L^2} \les \abs{\log \eps}$, so that 
\begin{align*}
|\eps^{-2} \jb{  \varphi^\eps f, (G_{11}- G_{\textup{rad}} ) \varphi^\eps f  }| \les \eps^{-2} \abs{\log \eps} \| D G_{\textup{rad}}(\varphi^\eps f)\|_{L^2}^2. 
\end{align*}
In the following two lemmas (Lemmas~\ref{LEM:out} and~\ref{LEM:in}), we will show that
\begin{align*}
\| D G_{\textup{rad}}(\varphi^\eps f)\|_{L^2}=\Big\| \frac 2{r^2} \partial_\theta G_{\textup{rad}}(\varphi^\eps f) \Big\|_{L^2} \les \eps^{2-\al}.
\end{align*}
Then, this implies
\begin{align}
|\eps^{-2} \jb{  \varphi^\eps f, (G_{11}- G_{\textup{rad}} ) \varphi^\eps f  }| \les \eps^{-2} \abs{\log \eps}  \cdot \eps^{4-2\al} \les \eps^{2-2\al} \abs{\log \eps}.
\label{INS12} 
\end{align}
Note that the coefficients of $\mathcal{L}_{\textup{rad}}$ depend only on $r$
and the domain and the zero Dirichlet boundary conditions are rotationally invariant.
Hence  $\partial_{\theta}$ commutes with $\mathcal{L}_{\textup{rad}}$. Moreover, since $\varphi^\eps$ is radial, $\frac 1{r^2} \partial_\theta G_{\textup{rad}}(\varphi^\eps f)= \frac{1}{r^2} G_{\textup{rad}}(\varphi^\eps  \partial_{\theta} f)$.
We first control the region outside the core $|x| \ge \frac{\eps^\al}{2}$.

\begin{lemma}\label{LEM:out}
Let $f \in C^\infty_c(B_1)$ be a real-valued test function and let  $\varphi^{\eps}$
be the cutoff function defined in \eqref{cutoff}. Then 
\begin{align*}
\Big\| \frac 1{r^2} \partial_\theta G_{\textup{rad}}(\varphi^\eps f) \Big\|_{L^2(|x| \ge   \eps^\al/2 )} \les \eps^{2-\al},
\end{align*}
where $0<\al<1$.

\end{lemma}

\begin{proof}
Define $\tau_1=\inf \{ t \ge 0: W_t \notin B_1   \}$. For $|x| \ge \frac{\eps^\al}{2}$, the Feynman–Kac formula gives
\begin{align}
G_{\textup{rad}}(\varphi^\eps \partial_{\theta} f)(x)=\E_x\bigg[ \int_0^{\tau_1   } e^{ -\int_0^t  V(W_s)  ds}  \varphi^\eps(W_t) \partial_{\theta} f(W_t) dt  \bigg],
\label{RAC1}
\end{align}
where $\E_x$ denotes expectation with respect to the Brownian motion $\{W_t\}_{t \ge 0}$ started at $x$, and $V(W_s)=\frac{1}{|W_s|^2}  +\frac{3 \rho_\eps^2(|W_s|) -1 }{\eps^2}$. Define $\tau_{\textup{hole}}\coloneqq \inf \big\{ t \ge 0: |W_t| \le \frac{\eps^\al }{4}    \big\}$. We split the path at $\tau_{\textup{hole}}$
\begin{align}
\int_0^{\tau_1   } \dots dt
=\int_0^{\tau_1 \wedge \tau_{\textup{hole}}   }  \dots dt + \ind_{ \{ \tau_{\textup{hole}}<\tau_1 \} }
\int_{\tau_{\textup{hole}}}^{\tau_1   }  \dots dt.
\label{RAC2}
\end{align}
If $\tau_1 \le \tau_{\textup{hole}}$, then there is no second integral.
Substituting \eqref{RAC2} into \eqref{RAC1},
\begin{align}
G_{\textup{rad}}(\varphi^\eps \partial_{\theta} f)(x)&=\E_x\bigg[ \int_0^{\tau_1 \wedge \tau_{\textup{hole}}   } e^{ -\int_0^t  V(W_s)  ds}  \varphi^\eps(W_t) \partial_{\theta} f(W_t) dt  \bigg] \notag \\
&\hphantom{X}+\E_x\bigg[ \ind_{ \{ \tau_{\textup{hole}}<\tau_1 \} }
\int_{\tau_{\textup{hole}}}^{\tau_1   } e^{ -\int_0^t  V(W_s)  ds}  \varphi^\eps(W_t) \partial_{\theta} f(W_t) dt  \bigg].
\label{RAC4}
\end{align}
We first estimate the first term in \eqref{RAC4}.  Up to any time $t\le \tau_{\textup{hole}}$, we have  $|W_s| \ge \frac{\eps^\al}{4}$ for any $0<s\le t$. Hence, using \eqref{FK8}, we have $V(W_s) \ge \frac{c}{\eps^2}$
for any $0<s \le t$, where $c>0$. This implies 
\begin{align}
\bigg| \E_x\bigg[ \int_0^{\tau_1 \wedge \tau_{\textup{hole}}   } e^{ -\int_0^t  V(W_s)  ds}  \varphi^\eps(W_t) \partial_{\theta} f(W_t) dt  \bigg] \bigg|\le \| \partial_{\theta}f \|_{L^\infty} \int_0^\infty e^{-\frac{ct}{\eps^2}}dt \les \eps^2.  
\label{RAC8} 
\end{align}
This gives control of the first term in \eqref{RAC4}.

We next estimate the second term in \eqref{RAC4}. Since $t \ge \tau_{\textup{hole}}$,
\begin{align}
e^{-  \int_0^t    V(W_s)ds   }=e^{-\int_0^{\tau_{\textup{hole}}} V(W_s)ds   } e^{-\int_{\tau_{\textup{hole}}}^t  V(W_s) ds     }.
\label{RAC3} 
\end{align}
Both  $\ind_{  \{ \tau_{\textup{hole}}<\tau_{1}     \}     }$ and $e^{-\int_0^{\tau_{\textup{hole}}} V(W_s) ds  }$ are $\mathcal{F}_{ \tau_{\textup{hole}} }$-measurable. This, together with \eqref{RAC3}, implies 
\begin{align}
&\E_x\bigg[ \ind_{ \{ \tau_{\textup{hole}}<\tau_1 \} }
\int_{\tau_{\textup{hole}}}^{\tau_1   } e^{ -\int_0^t  V(W_s)  ds}  \varphi^\eps(W_t) \partial_{\theta} f(W_t) dt  \bigg] \notag \\
&=\E_x\Bigg[ \ind_{ \{ \tau_{\textup{hole}}<\tau_1 \} }e^{-\int_0^{\tau_{\textup{hole}}} V(W_s)ds   } \cdot \E_x\Bigg[
\int_{\tau_{\textup{hole}}}^{\tau_1   } e^{ -\int_{\tau_{\textup{hole}} }^t  V(W_s)  ds}  \varphi^\eps(W_t) \partial_{\theta} f(W_t) dt  \, \bigg| \,  \mathcal{F}_{\tau_{\textup{hole}} }  \Bigg] \Bigg].
\label{RAC5} 
\end{align}
The strong Markov property says that the future shifted path  $W_{\tau_{\textup{hole} }+u  }$   has the same law as a new Brownian motion starting from $W_{\tau_{\textup{hole}} }$.  Hence  
\begin{align}
&\E_x\Bigg[
\int_{\tau_{\textup{hole}}}^{\tau_1   } e^{ -\int_{\tau_{\textup{hole}} }^t  V(W_s)  ds}  \varphi^\eps(W_t) \partial_{\theta} f(W_t) dt  \, \bigg| \,  \mathcal{F}_{\tau_{\textup{hole}} }  \Bigg]  \notag  \\
&= \E_{ W_{\tau_{\textup{hole}}}   } \bigg[ \int_0^{ \tau_{1}    }  e^{-\int_0^u    V(W_v)  dv  }   \varphi^\eps(W_u) \partial_{\theta} f(W_u) du       \bigg]=G_{\textup{rad}}(\varphi^\eps  \partial_{\theta} f)(W_{\tau_{\textup{hole}}} ).
\label{RAC6}
\end{align}
Combining \eqref{RAC5} and \eqref{RAC6} gives 
\begin{align}
\eqref{RAC5}=\E_x\bigg[ \ind_{ \{ \tau_{\textup{hole}}<\tau_1 \} }e^{-\int_0^{\tau_{\textup{hole}}} V(W_s)ds   }   \cdot G_{\textup{rad}}(\varphi^\eps  \partial_{\theta} f)(W_{\tau_{\textup{hole}}} ) \bigg].
\label{RAC7} 
\end{align}
Therefore, by following the steps \eqref{FK13}, \eqref{FK15}, \eqref{FK9}, \eqref{FK16}, and \eqref{FK17} in Proposition~\ref{PROP:rad}, we obtain
\begin{align}
|\eqref{RAC7}| \les e^{-c/\eps^{1-\al}}.
\label{RAC9}
\end{align}
Hence, combining \eqref{RAC4}, \eqref{RAC8}, \eqref{RAC7}, and \eqref{RAC9}, we obtain that, for $|x| \ge \frac{\eps^\al}{2}$,
\begin{align}
|\partial_{\theta}G_{\textup{rad}}(\varphi^\eps  f)(x)|=|G_{\textup{rad}}(\varphi^\eps \partial_{\theta} f)(x)| \les \eps^2+e^{-c  \cdot \eps^{\al-1}} \les \eps^2. 
\label{INS2}
\end{align}
This implies that $\Big\| \frac 1{r^2} \partial_\theta G_{\textup{rad}}(\varphi^\eps f) \Big\|_{L^2(|x| \ge   \eps^\al/2 )}^2 \les \eps^4 \int_{ \frac{\eps^\al}{2}  }^1 \frac{1}{r^4} \cdot r dr  \les \eps^{4-2\al}$. This completes the proof. 
\end{proof}

We next control the region inside the core $|x|< \frac{\eps^\al}{2}$.
Here, the role of the angular derivative $\partial_{\theta}$ is crucial: it removes the zero Fourier mode, while the remaining Fourier modes vanish faster than $r$ near $r=0$, which makes $\frac 1{r^2} \partial_\theta G_{\textup{rad}}(\varphi^\eps f) \in L^2$.

\begin{lemma}\label{LEM:in}
Let $f \in C^\infty_c(B_1)$ be a real-valued test function and let  $\varphi^{\eps}$
be the cutoff function defined in \eqref{cutoff}. Then 
\begin{align*}
\Big\| \frac 1{r^2} \partial_\theta G_{\textup{rad}}(\varphi^\eps f) \Big\|_{L^2(|x| <   \eps^\al/2 )} \les \eps^{2-\al},
\end{align*}
where $0<\al<1$.
\end{lemma}

\begin{proof}

Since the domain is the unit ball $B_1$, for every fixed $r>0$, $\{(r,\dr): 0 \le \dr<2\pi\}$ is the circle of radius $r$. Hence, for each fixed $r$, $\dr \to G_{\textup{rad}}(\varphi^\eps f)(r,\dr)$ is a $2\pi$ periodic function of $\dr$. Hence, for every fixed $r>0$, $G_{\textup{rad}}(\varphi^\eps f)$ admits a Fourier expansion in the angular variable $\dr$
\begin{align}
G_{\textup{rad}}(\varphi^\eps f)(r,\theta)=\sum_{m \in \Z} u_m(r) e^{i m \theta}.
\label{FOU} 
\end{align}
For every $0<\dl<R<1$, the potential $V_\eps=\frac{1}{r^2}+\frac{3\rho_\eps^2-1}{\eps^2}$ is smooth and bounded on $A_{\dl, R}=\{ \dl<|x|<R  \}$. Since $u=G_{\textup{rad}}(\varphi^\eps f)$ solves the elliptic equation $\mathcal{L}_{\textup{rad}}u=\varphi^\eps f$ with smooth coefficients away from the vortex core, interior elliptic regularity and bootstrapping yield 
$G_{\textup{rad}}(\varphi^\eps f) \in C^\infty(A_{\dl,R})$.  Since $0<\dl<R<1$ are arbitrary,  $G_{\textup{rad}}(\varphi^\eps f) \in C^\infty(B_1 \setminus\{0\})$.
Hence, for every fixed $r \in (0,1)$, the map $\dr \to G_{\textup{rad}}(\varphi^\eps f)(r,\dr)$ is a smooth $2\pi$-periodic function of $\dr$, that is, $C^\infty(\mathbb{S}^1)$.  Therefore, the Fourier expansion \eqref{FOU} is justified for every $r\in (0,1)$.

Set
\begin{align}
v(r,\dr)\coloneqq \partial_{ \dr } G_{\textup{rad}}(\varphi^\eps f)(r,\theta)=\sum_{m\in \Z} im \cdot u_m(r) e^{im  \theta}= \sum_{ m\in \Z \setminus\{0\}}v_m(r) e^{im \theta}.   
\label{INS5}  
\end{align}
Notice that the angular derivative $\partial_{\theta}$ removes the zero mode $m=0$, which plays an important role later.
Since $\varphi^\eps=0$ when $|x|<\frac{\eps^\al}{2}$, we have the homogeneous equation $\mathcal{L}_{\textup{rad}}v=0$ inside $|x| <\frac{\eps^\al}{2}$:
\begin{align}
\mathcal{L}_{\textup{rad}}v=\mathcal{L}_{\textup{rad}} \big( G_{\textup{rad}}(\varphi^\eps  \partial_{\theta} f) \big)=\varphi^\eps \partial_{\theta} f=0 \quad \textup{in} \quad |x|<\frac{\eps^\al}{2}.
\label{INS6}
\end{align}
With $\mathcal{L}_{\textup{rad}}=-\Dl+\frac 1{r^2}+\frac{3\rho_\eps^2-1}{\eps^2}$ and $\Dl=\partial_r^2+\frac 1r \partial_r +\frac 1{r^2}\partial_\theta^2$, 
plugging $v=\sum_{m\neq 0}v_m(r) e^{im \dr}$ in \eqref{INS5} into $\mathcal{L}_{\textup{rad}} v=0$ in  \eqref{INS6} gives that each nonzero Fourier mode satisfies the homogeneous equation
\begin{align}
-v_m''-\frac 1r v_m'+\bigg(\frac{m^2+1}{r^2} +\frac{3\rho_\eps^2(r)-1}{\eps^2} \bigg)v_m=0,  \qquad 0<|r|<\frac{\eps^\al}{2}
\label{INS7}
\end{align}
for $m \neq 0$.

Recall that the model equation $-y_m''-\frac 1r y_m'+\frac{m^2+1}{r^2}y_m=0$ has two linearly independent solutions $r^{\sqrt{m^2+1}}$ and $r^{-\sqrt{m^2+1}}$. Hence, the general solution is 
\begin{align*}
y_m(r)=A r^{\sqrt{m^2+1}} +Br^{-\sqrt{m^2+1}}
\end{align*}
for some constants $A, B$. Since $v=G_{\textup{rad}}(\varphi^\eps \partial_\dr f) $ belongs to the quadratic-form domain of $\mathcal{L}_{\textup{rad}}=-\Dl+\frac{1}{r^2}+\frac{3\rho_\eps^2-1}{\eps^2}$, that is, $ v\in \{h\in H^1(B_1): \frac{h}{r} \in L^2(B_1) \}$, guaranteeing  $\jb{h, \mathcal{L}_{\textup{rad}}h }<\infty$, we have $\frac{v}{r} \in L^2(B_1)$. 
Hence, by Parseval's identity, each Fourier mode satisfies $\int_0^1 \frac{|v_m(r)|^2}{r^2} r dr <\infty$.
Therefore, the singular branch at $r=0$ is excluded, so that $B=0$.
Thus, among the two solutions,  only the branch $r^{\sqrt{m^2+1}}$ is admissible.
The value at $r=\frac{\eps^\al}{2}$ determines $A$, that is, $A=\frac{y_m (\eps^\al/2) }{(\eps^\al/2)^{\sqrt{m^2+1}} }$. Consequently, 
\begin{align*}
y_m(r)=  \bigg(  \frac{r}{\eps^\al/2}\bigg)^{\sqrt{m^2+1}}    y_m\Big(\frac {\eps^\al}2\Big).
\end{align*}
This shows that the value of $y_m$ is determined  by its boundary value at $r=\frac {\eps^\al}2$.

Regarding $v_m$ in \eqref{INS7}, $v_m $ is $\mathcal{L}_{\textup{rad}}$-harmonic.   Thus, $v_m$ is the  $\mathcal{L}_{\textup{rad}}$-harmonic extension of its boundary value at $r=\frac {\eps^\al}{2}$.
By Lemma~\ref{LEM:pcon}, the potential term in \eqref{INS7} satisfies
\begin{align}
\frac{m^2+1}{r^2}+\frac{3\rho_\eps^2-1}{\eps^2} \ge \frac{m^2+\frac 12}{r^2}.
\label{INS11} 
\end{align}
This gives the boundary to interior estimate 
\begin{align}
|v_m(r)|\les \bigg(  \frac{r}{\eps^\al/2}\bigg)^{\sqrt{m^2+1/2}}  \bigg|  v_m\Big(\frac {\eps^\al}2\Big) \bigg|.
\label{INS8}
\end{align}
Since $m\in \Z \setminus\{0\}$, $\sqrt{m^2+\frac 12} > 1$.  Hence all nonzero modes vanish faster than $r$. This, together with \eqref{INS8}, implies that the following is integrable near $r=0$
\begin{align}
\int_0^{ \frac{\eps^\al}{2}  }  \frac{|v_m(r)|^2}{r^3} dr \le \frac{ (\eps^\al/2)^{-2} }{2\sqrt{m^2+1/2}-2  } \bigg|  v_m\Big(\frac {\eps^\al}2\Big) \bigg|^2 \le c \eps^{-2\al } \bigg|  v_m\Big(\frac {\eps^\al}2\Big) \bigg|^2
\label{INS9}
\end{align}
for some constant $c>0$.

From $ \partial_\dr G_{\textup{rad}}(\varphi^\eps f)(x)= v(r,\dr)= \sum_{m \in \Z\setminus \{0\}  } v_m(r) e^{im \dr} $ and Parseval's identity, 
\begin{align}
\int_{|x|<\frac{\eps^\al}{2}} \frac{ | \partial_\dr G_{\textup{rad}}(\varphi^\eps f)(x) |^2   }{|x|^4} dx &=\int_0^{ \frac{\eps^\al}{2} } \int_0^{2\pi}   \frac{|v(r, \theta)|^2 }{r^4} r d \theta dr =  2\pi \sum_{m \neq 0} \int_0^{ \frac{\eps^\al}{2}  }  \frac{|v_m(r)|^2}{r^3} dr.
\label{INS1} 
\end{align}
By using \eqref{INS1}, \eqref{INS9}, and  Parseval's identity,
\begin{align}
\int_{|x|<\frac{\eps^\al}{2}} \frac{ | \partial_\dr G_{\textup{rad}}(\varphi^\eps f)(x) |^2   }{|x|^4} dx \le c \eps^{-2\al } \sum_{m \neq 0} \bigg|  v_m\Big(\frac {\eps^\al}2\Big) \bigg|^2 =c \eps^{-2\al} \int_{0}^{2\pi}   
\bigg|  v\Big(\frac {\eps^\al}2, \dr\Big) \bigg|^2 d\theta.
\label{INS3}
\end{align}
From \eqref{INS2}, we have $\sup_{|x|=\frac{\eps^\al}{2}}|\partial_{\theta}G_{\textup{rad}}(\varphi^\eps  f)(x)| \les \eps^2$. This, together with $\partial_\dr G_{\textup{rad}}(\varphi^\eps f)(x)= v(r,\dr)$, implies that $\sup_{\dr \in [0,2\pi]} \big|  v\big(\frac {\eps^\al}2, \dr\big) \big| \les \eps^2$. Using this with \eqref{INS3}, we obtain 
\begin{align*}
\Big\| \frac 1{r^2} \partial_\theta G_{\textup{rad}}(\varphi^\eps f) \Big\|_{L^2(|x| <   \eps^\al/2 )}^2 \les \eps^{-2\al} \cdot \eps^4=\eps^{4-2\al}.
\end{align*}
This completes the proof. 
\end{proof}

We are now ready to prove Proposition~\ref{PROP:G11}.
\begin{proof}[Proof of Proposition~\ref{PROP:G11}]
From \eqref{INS12}, we have 
\begin{align*}
\eps^{-2} \jb{  f\varphi^{\eps }, G_{ \textup{11}      }(f \varphi^{\eps })     }=
\eps^{-2}\jb{f\varphi^\eps, G_{\textup{rad}} f\varphi^\eps} + O(\eps^{2-2\al} \abs{\log \eps} ).
\end{align*}
Since $\eps^{-2}\jb{f\varphi^\eps, G_{\textup{rad}} f\varphi^\eps}=\frac 12 \| f\|_{L^2}^2+O(\eps^{2-2\al})+O(\eps^{2\al})$ from Proposition~\ref{PROP:rad}, we complete the proof. 
\end{proof}

\subsection{Correlation analysis: radial–angular interaction, part II}\label{SUBSEC:coup2}
In this subsection, we control the radial–angular interaction term in the expression for the resolvent $G_{22}$ in \eqref{G22}. Recall that 
\begin{align}
G_{22}=G_{\textup{ang}}+ G_{\textup{ang}} D G_{11} D^* G_{\textup{ang}}.
\label{AR72} 
\end{align}
where $D=\frac{2}{r^2} \partial_{\theta}$ and $D^*=-\frac{2}{r^2} \partial_{\theta}$. The main goal is to prove the following proposition.

\begin{proposition}\label{PROP:G22}
Let $f \in C^\infty_c(B_1)$ be a real-valued test function and let  $\varphi^{\eps}$
be the cutoff function defined in \eqref{cutoff}. Then 
\begin{align}
\jb{  f\varphi^{\eps }, G_{ \textup{22}      }(f \varphi^{\eps })     } \too  \jb{f, (-\Dl)^{-1}f }+\frac{1}{2\pi}\sum_{j=1}^2|\jb{f,q_j}|^2
\label{AR10} 
\end{align}
as $\eps \to 0$, where $q_1(r,\theta)=\big(\frac 1r-r\big)\sin \dr$ and $q_2(r,\dr)=-\big(\frac 1r-r \big)\cos \dr $. 
\end{proposition}

We postpone the proof until the end of Subsection~\ref{SUBSEC:tranfluct}. In this subsection, we only establish the error estimate in \eqref{AR10}; see \eqref{AR14} and Lemma~\ref{LEM:mge2}. The finite rank perturbation $q_1 Z_1+q_2 Z_2$,
where $Z_1,Z_2$ are independent Gaussian random variables with distribution $\mathcal{N}\big(0,\frac{1}{2\pi}\big)$, is treated in Subsection~\ref{SUBSEC:tranfluct}; see, in particular, Proposition~\ref{PROP:tranconv}.

\begin{remark} 
The second term $\frac 1{2\pi} \sum_{j=1}^2 |\jb{f,q_j}|^2$ in \eqref{AR10} represents a two-dimensional Gaussian fluctuation arising from fluctuations of the vortex location.  Recall that the renormalized energy $W(\xi)=-\pi \log(1-|\xi|^2)$, which determines the vortex location, has Hessian $\nb^2 W(0)=2\pi \Id_{2\times 2}$. Hence, 
\begin{align*}
\frac 1{2\pi} \sum_{j=1}^2 |\jb{f,q_j}|^2=\sum_{i,j=1}^2 (\nb^2 W(0))^{-1}_{ij} \jb{f,q_i} \jb{f,q_j}.
\end{align*}
Here the profiles $q_1, q_2$ are the limiting angular profiles as $\eps \to 0$. See also \eqref{AR20}.
\end{remark}

From the expression of $G_{22}$ in \eqref{G22}, we write  
\begin{align}
 \jb{  \varphi^\eps f, (G_{22}- G_{\textup{ang}} ) \varphi^\eps f  }&=
 \jb{  \varphi^\eps f,   G_{\textup{ang}} D G_{11} D^* G_{\textup{ang}}(\varphi^\eps f)    } \notag \\
&= \jb{  D^* G_{\textup{ang}}(\varphi^\eps f), G_{11} D^* G_{\textup{ang}}(\varphi^\eps f)    }.
\label{AR1}  
\end{align}
As in \eqref{INS5}, for every fixed $r>0$, $G_{\textup{ang}}(\varphi^\eps f)$ admits a Fourier expansion in $\dr$, $G_{\textup{ang}}(\varphi^\eps f)= \sum_{m \in \Z} v_m(r) e^{im \dr}  $ and so
\begin{align}
\Psi^\eps\coloneqq D G_{\textup{ang}}(\varphi^\eps f)=\frac{2}{r^2} \partial_{\theta} G_{\textup{ang}}(\varphi^\eps f)=\sum_{m \neq 0} \frac{2 i m}{r^2} v_m^\eps(r) e^{im \dr}.
\label{AR2}
\end{align}
Here $\partial_{\theta}$ removes the $m=0$ mode. 

The coefficients of the full linearized operator are radial, and its inverse preserves each Fourier sector. In particular, $G_{11}$ preserves every Fourier mode. Therefore,
$G_{11}\P_{|m|=1}\Psi^\eps$ contains only the modes $|m|=1$, while $G_{11}\P_{|m|\ge 2}\Psi^\eps$ contains only the modes $|m| \ge 2$: 
\begin{align}
\P_{|m|=1}\Psi^\eps=\sum_{|m|=1} \frac{2 i m}{r^2} v_m^\eps(r) e^{im \dr} \qquad \textup{and} \qquad 
\P_{|m|\ge 2}\Psi^\eps=\sum_{|m| \ge 2} \frac{2 i m}{r^2} v_m^\eps(r) e^{im \dr}.
\label{AR3} 
\end{align}
By Fourier orthogonality, $\jb{\P_{|m|=1}\Psi^\eps, G_{11} \P_{|m|\ge 2}\Psi^\eps  }=0$. This, together with \eqref{AR1} and \eqref{AR2}, implies  
\begin{align}
\jb{  \varphi^\eps f, (G_{22}- G_{\textup{ang}} ) \varphi^\eps f  }&=\jb{\Psi^\eps, G_{11} \Psi^\eps} \notag \\
&=\jb{ \P_{|m|=1}\Psi^\eps, G_{11} \P_{|m|=1}\Psi^\eps     }+ \jb{ \P_{|m| \ge 2}\Psi^\eps, G_{11} \P_{|m| \ge 2}\Psi^\eps     }.
\label{AR14}
\end{align}
The $m= \pm 1$ modes correspond to the two translation directions of the vortex position (see Remark~\ref{REM:sector1}). Later, the sector $\jb{ \P_{|m|=1}\Psi^\eps, G_{11} \P_{|m|=1}\Psi^\eps     }$  gives the finite-dimensional Gaussian fluctuation term $\frac{1}{2\pi} \sum_{j=1}^2|\jb{f,q_j}|^2$ in \eqref{AR10}.

In the following lemma, we show that the contribution from the Fourier sector $|m | \ge 2$ vanishes as $\eps \to 0$.

\begin{lemma}\label{LEM:mge2}
Let $ \P_{|m| \ge 2}\Psi^\eps$ be defined as in \eqref{AR3}. Then
\begin{align*}
|\jb{ \P_{|m| \ge 2}\Psi^\eps,  G_{11}     \P_{|m| \ge 2}\Psi^\eps }| \les \eps^{2-2\al}
\end{align*}
as $\eps \to 0$, where $0<\al<1$.
\end{lemma}

\begin{proof}
We first show that $G_{11}$ gives the $\eps^2$ gain for functions projected onto the Fourier sector $|m| \ge 2$
\begin{align*}
\| G_{11}     \P_{|m| \ge 2}\Psi^\eps  \|_{L^2} \les \eps^2 \| \P_{|m| \ge 2}\Psi^\eps\|_{L^2}. 
\end{align*}
In the Fourier-mode computations below, we work with the complexification of the real operator $\mathcal{L}_{u_\eps}$, using the Hermitian inner product for individual complex Fourier modes.
As in \eqref{FOU}, take a single Fourier mode: $a(r,\dr)=a_m(r) e^{im \dr} $ and $b(r,\dr)=b_m(r) e^{im \dr}$. Applying $\mathcal{L}_{u_\eps}$ preserves the Fourier mode $e^{im \dr}$. Indeed,
\begin{align*}
\mathcal{L}_{\textup{rad}}(a_m e^{im\dr} )&=\bigg[-a_m''-\frac 1r a_m' +\frac{m^2+1}{r^2} a_m  +\frac{3\rho_\eps^2-1}{\eps^2} a_m \bigg] e^{im \dr}\\
\mathcal{L}_{\textup{ang}}(b_m e^{im\dr} )&=\bigg[-b_m''-\frac 1r b_m' +\frac{m^2+1}{r^2} b_m  +\frac{\rho_\eps^2-1}{\eps^2} b_m \bigg] e^{im \dr}\\
D(b_m e^{im \dr})&=\frac{2im}{r^2} b_m e^{im\dr}, \qquad -D(a_m e^{im \dr})=-\frac{2im}{r^2} a_m e^{im\dr}. 
\end{align*}
Thus, the full $m$-th block  can be written as
\begin{align}
\begin{pmatrix}
-\partial_r^2  -\frac  1r \partial_r +\frac{3\rho_\eps^2-1}{\eps^2}  & 0  \\
0 &    -\partial_r^2  -\frac  1r \partial_r +\frac{\rho_\eps^2-1}{\eps^2}
\end{pmatrix}
+\frac 1{r^2} \begin{pmatrix}
m^2+1  &  2im  \\
-2im &    m^2+1
\end{pmatrix},
\label{AR4}
\end{align}
where the second matrix is only the angular-coupling part. Note that the second matrix $M_m=\frac 1{r^2} \begin{pmatrix}
m^2+1  &  2im  \\
-2im &    m^2+1
\end{pmatrix}$
has the eigenvalues $\ld_1^m(M_m)=\frac{(|m|-1)^2  }{r^2}   $ and $\ld_2^m(M_m)=\frac{(|m|+1)^2  }{r^2}$.
Using \eqref{AR4}, integration by parts, and the eigenvalue $\ld_1^m(M_m)$, we have that for $\phi_m=\begin{pmatrix}
a_m(r)e^{im \dr} \\ b_m(r) e^{im \dr}
\end{pmatrix}$, 
\begin{align}
\jb{\phi_m, \mathcal{L}_{u_\eps} \phi_m }_{L^2(B_1;\C^2)} &=2\pi \int_0^1  \bigg[ |a_m'|^2+ |b_m'|^2+\frac{3\rho_\eps^2-1}{\eps^2}|a_m|^2+ \frac{\rho_\eps^2-1}{\eps^2}|b_m|^2  \bigg] r dr \notag \\
&\hphantom{X}+2\pi\int_0^1  (\cj a_m, \cj b_m) M_m     \begin{pmatrix} a_m \\ b_m
\end{pmatrix} r dr \label{CB5} \\
&\ge 2\pi \int_0^1  \bigg[ |a_m'|^2+\bigg(\frac{(|m|-1)^2}{r^2}+ \frac{3\rho_\eps^2-1}{\eps^2})|a_m|^2  \bigg] r dr \notag \\
&\hphantom{X}+2\pi\int_0^1 \bigg[ |b_m'|^2+\bigg(\frac{(|m|-1)^2}{r^2}+ \frac{\rho_\eps^2-1}{\eps^2})|b_m|^2  \bigg] r dr.
\notag 
\end{align}
Using the condition $|m| \ge 2$, 
\begin{align}
\jb{\phi_m, \mathcal{L}_{u_\eps} \phi_m }_{L^2(B_1;\C^2)} \ge 2\pi \jb{ a_m, \mathcal{L}_{\textup{rad}}^{0} a_m    }_{L^2( (0,1), rdr )  }+2\pi \jb{ b_m, \mathcal{L}_{\textup{ang}}^{0} b_m    }_{L^2( (0,1), rdr )  },
\label{AR5} 
\end{align}
where the superscript $0$ indicates the zero Fourier block, 
that is, the restrictions of $\mathcal{L}_{\textup{rad}}$ and $\mathcal{L}_{\textup{ang}}$  to radial functions: 
\begin{align*}
\mathcal{L}_{\textup{rad}}^0=-\partial_r^2 -\frac 1r \partial_r + \frac 1{r^2}+\frac{3\rho_\eps^2-1}{\eps^2}  \qquad
\textup{and} \qquad \mathcal{L}_{\textup{ang}}^0=-\partial_r^2 -\frac 1r \partial_r + \frac 1{r^2}+\frac{\rho_\eps^2-1}{\eps^2}.
\end{align*}
Note that $\jb{a_m, \mathcal{L}_{\textup{rad}} a_m }=2\pi\jb{a_m, \mathcal{L}_{\textup{rad}}^0 a_m }_{L^2( rdr )} $ and $\jb{b_m, \mathcal{L}_{\textup{ang}} b_m }=2\pi\jb{b_m, \mathcal{L}_{\textup{ang}}^0 b_m }_{L^2( rdr )} $. This, together with \eqref{AR5}, the mass-gap $\mathcal{L}_{\textup{rad}}\ges \frac 1{\eps^2}$ from Lemma~\ref{LEM:massgap}, and the nonnegativity $\mathcal{L}_{\textup{ang}} \ge 0$, implies 
\begin{align}
\jb{\phi_m, \mathcal{L}_{u_\eps} \phi_m }_{L^2(B_1;\C^2)} \ge \frac{c}{\eps^2} \| a_m e^{im \dr} \|_{L^2}^2, \qquad |m| \ge 2
\label{AR6}
\end{align}
for some $c>0$, where $\phi_m=\begin{pmatrix}
a_m(r)e^{im \dr} \\ b_m(r) e^{im \dr}
\end{pmatrix}$.
Take the $m$-th Fourier sector of $\Psi^\eps$ in \eqref{AR3}, that is, $\Psi_m^\eps=\frac{2 i m}{r^2} v_m^\eps(r) e^{im \dr}$. Define $ \phi^*_m$  using $G_{u_\eps}$ and $\Psi^\eps_m$ by
\begin{align*}
\phi^*_m=\begin{pmatrix}
a_m^*(r)e^{im \dr} \\ b_m^*(r) e^{im \dr}
\end{pmatrix}
\coloneqq G_{u_\eps}\begin{pmatrix}
\Psi_m^\eps \\ 0
\end{pmatrix}.
\end{align*}
Then, $\mathcal{L}_{u_\eps} \phi_m^* =  \begin{pmatrix}
\Psi_m^\eps \\ 0
\end{pmatrix}$. This, together with \eqref{AR6}, implies 
\begin{align}
\frac{c}{\eps^2} \| a_m^* e^{im \dr} \|_{L^2}^2 \le \jb{\phi_m^*, \mathcal{L}_{u_\eps} \phi_m^*}_{L^2(B_1; \C^2)}=  \jb{a_m^* e^{im \dr},  \Psi_m^\eps  } \le \| a_m^* e^{im \dr} \|_{L^2} \| \Psi_m^\eps \|_{L^2}. 
\label{AR7}
\end{align}
Hence,  $\| a_m^* e^{im \dr} \|_{L^2} \les \eps^2  \| \Psi_m^\eps \|$.
From the expression of $G_{u_\eps}$ in \eqref{Inverse}, we have   $a_m^*(r)e^{im \dr}= G_{11} \Psi^\eps_m$. This, together with \eqref{AR7}, implies 
\begin{align}
\jb{\Psi_m^\eps, G_{11} \Psi_m^\eps }= \jb{\Psi_m^\eps, a_m^* e^{im \dr} } &\le \| a_m^* e^{im \dr} \|_{L^2} \| \Psi_m^\eps \|_{L^2} \les \eps^2 \| \Psi_m^\eps \|_{L^2}^2
\label{AR8} 
\end{align}
for $|m| \ge 2$.
We are now ready to sum over the higher modes. Since $G_{11}$ preserves each Fourier mode, when $m\neq n$, $\jb{  \Psi_m^\eps, G_{11} \Psi_n^\eps }=0$. This, together with \eqref{AR8}, implies 
\begin{align*}
\jb{ \P_{|m| \ge 2}\Psi^\eps,  G_{11}     \P_{|m| \ge 2}\Psi^\eps }=\sum_{|m| \ge 2} \jb{  \Psi_m^\eps, G_{11} \Psi_m^\eps }  \les \eps^2 \sum_{|m  | \ge 2} \| \Psi_m^\eps \|_{L^2}^2=\eps^2  \|  \P_{|m| \ge 2}\Psi^\eps\|_{L^2}^2.
\end{align*}
Combining Lemma~\ref{LEM:highmode}, $\jb{ \P_{|m| \ge 2}\Psi^\eps,  G_{11}     \P_{|m| \ge 2}\Psi^\eps } \les \eps^{2-2\al}$. This completes the proof.  
\end{proof}

We now present the proof of the following lemma, which was used in the final step of the proof of the previous lemma.

\begin{lemma}\label{LEM:highmode}
Let $ \P_{|m| \ge 2}\Psi^\eps$ be defined as in \eqref{AR3}. Then
\begin{align*}
\|  \P_{|m| \ge 2}\Psi^\eps\|_{L^2} \les \eps^{-\al},
\end{align*}
where $0<\al <1$.
\end{lemma}

\begin{proof}
Recall from \eqref{AR2} that $\Psi^\eps= \frac{2}{r^2} \partial_{\theta} G_{\textup{ang}}(\varphi^\eps f)$. Denoting $v=G_{\textup{ang}} (\varphi^\eps f)$, we have  $\jb{ \varphi^\eps f, v    }= \jb{\mathcal{ L}_{\textup{ang}}v, v  }$.
This, together with the ground-state transformation \eqref{GR5} applied to $\mathcal{L}_{\textup{ang}}(\rho_\eps \cdot \frac{v}{\rho_\eps})$ and integration by parts, gives 
\begin{align*}
\jb{ \varphi^\eps f, G_{\textup{ang}} (\varphi^\eps f)   }=\int_{B_1 } \rho_\eps^2 \bigg| \nb \bigg(   \frac{ G_{\textup{ang}} (\varphi^\eps f)  }{\rho_\eps}  \bigg)  \bigg|^2 dx.
\end{align*}
Since $\nb =e_r \partial_r+e_\theta \frac 1r \partial_{\theta} $ and $\partial_{\theta} \rho_\eps=0$, where $\rho_\eps$ is radial, we write 
\begin{align*}
\jb{ \varphi^\eps f, G_{\textup{ang}} \varphi^\eps f   }= \int_{B_1} \rho_\eps^2 \bigg|  \partial_r   \bigg( \frac{G_{\textup{ang}} (\varphi^\eps f)}{\rho_\eps}    \bigg)  \bigg|^2 dx+ \int_{B_1}  \frac{  | \partial_\dr G_{\textup{ang}} (\varphi^\eps f) |^2  }{r^2}   dx.
\end{align*}
This, together with Proposition~\ref{PROP:ang}, implies that $\int_{B_1}  \frac{  | \partial_\dr G_{\textup{ang}} (\varphi^\eps f) |^2  }{r^2}   dx \le \jb{ \varphi^\eps f, G_{\textup{ang}} \varphi^\eps f   } \le c$
for some $c>0$, independent of $\eps>0$. Hence 
\begin{align*}
\Big\| \frac{1}{r^2} \partial_{\dr} G_{\textup{ang}}(\varphi^\eps f)  \Big\|_{L^2(|x|  \ge \eps^\al /2 )}^2 \les \eps^{-2\al} \int_{B_1}  \frac{  | \partial_\dr G_{\textup{ang}} (\varphi^\eps f) |^2  }{r^2}   dx  \les \eps^{-2\al}.
\end{align*}
Since the spatial cutoff $|x| \ge \frac{\eps^\al}{2}$ is radial,
\begin{align*}
\|  \P_{|m| \ge 2}\Psi^\eps\|_{L^2(|x| \ge \eps^\al/2)}^2 &=  \Big\|  \P_{|m| \ge 2} \Big(\frac{2}{r^2} \partial_{\dr} G_{\textup{ang}}(\varphi^\eps f)  \Big) \Big\|_{L^2(|x|  \ge \eps^\al /2 )}^2\\
&\le \Big\| \frac{2}{r^2} \partial_{\dr} G_{\textup{ang}}(\varphi^\eps f)  \Big\|_{L^2(|x|  \ge \eps^\al /2 )}^2 \les \eps^{-2\al }.
\end{align*}
Notice that this estimate outside the core $|x| \ge \frac{\eps^\al}{2}$ does not  distinguish $|m|=1$ from $|m| \ge 2$. It controls all nonzero modes.

We now control the contribution from inside the core $|x|<\frac{\eps^\al}{2}$,  which requires the condition $|m | \ge 2$.  We mainly follow the proof of Lemma~\ref{LEM:in}.
Following the argument in \eqref{INS7}, with the angular operator $\mathcal{L}_{\textup{ang}}$,  each nonzero $m$-th Fourier mode $v_m$ of $ \partial_{\dr} G_{\textup{ang}}(\varphi^\eps f) $ satisfies 
\begin{align}
-v_m''-\frac 1r v_m'+\bigg(\frac{m^2+1}{r^2} +\frac{\rho_\eps^2(r)-1}{\eps^2} \bigg)v_m=0,  \qquad   0<|r|<\frac{\eps^\al}{2}
\end{align}
for $ m \neq 0 $.  As in Lemma~\ref{LEM:in}, once $v_m(\frac{\eps^\al}{2})$ is given,
the solution to the homogeneous equation on $0<r<\frac{\eps^\al}{2}$ is controlled. 
By Lemma~\ref{LEM:pcon}, $\frac{1}{r^2} +\frac{\rho_\eps^2-1}{\eps^2} \ge -\frac{2}{r^2} $.
Then we have 
\begin{align*}
\frac{m^2+1}{r^2} +\frac{\rho_\eps^2(r)-1}{\eps^2}  \ge \frac{m^2-2}{r^2}.
\end{align*}
Hence, the boundary-to-interior estimate gives
\begin{align*}
|v_m(r)|\les \bigg(  \frac{r}{\eps^\al/2}\bigg)^{\sqrt{m^2-2 }}  \bigg|  v_m\Big(\frac {\eps^\al}2\Big) \bigg|, \qquad 0<r<\frac {\eps^\al}2.
\end{align*}
Thanks to the condition $|m| \ge 2$, $\sqrt{m^2 - 2}\ge \sqrt{2}>1$. Hence, we have 
\begin{align}
\int_0^{\frac {\eps^\al}2 }  \frac{|v_m(r) |^2}{r^3} dr \les \frac{ |v_m(\tfrac {\eps^\al}2)|^2  }{(\tfrac {\eps^\al}{2})^{ 2\sqrt{m^2-2}}} \int_0^{\frac {\eps^\al}2} r^{2\sqrt{m^2-2 }-3 }dr \les \eps^{-2\al }  |v_m(\tfrac {\eps^\al}2)|^2.
\label{SF11} 
\end{align}
Using \eqref{GR1},
\begin{align*}
\frac{|  G_{\textup{ang}}(\varphi^\eps \partial_\dr f ) |(x)   }{\rho_\eps(x)} \le \E_x \bigg[  \int_0^{\tau_1}    \frac{ | \varphi^\eps \partial_\dr f(X_t^\eps) |  }{\rho_\eps(X_t^\eps) }  dt \bigg].
\end{align*}
On the support of $\varphi^\eps$, we have $r \ge \frac{\eps^\al}2$. Hence, for all sufficiently small $\eps>0$, $\rho_\eps(r) \ge \frac 12$ on $\supp \varphi^\eps$. Hence, 
\begin{align*}
|  G_{\textup{ang}}(\varphi^\eps \partial_\dr f )(x)|     \les \rho_\eps(x) \| \partial_\dr f \|_{L^\infty} \E_x[\tau_1] \les 1,
\end{align*} 
uniformly in $x$ and $\eps>0$, where we used Lemma~\ref{LEM:exit}. In particular, we have 
\begin{align*}
\sup_\dr |G_{\textup{ang}}(\varphi^\eps \partial_\dr f )(\tfrac{\eps^\al}{2}, \dr ) | \les 1.
\end{align*}
Using Parseval's theorem,
\begin{align*}
\sum_{m \neq 0} |v_m(\tfrac {\eps^\al}2)|^2 =\frac 1{2\pi} \int_0^{2\pi} |G_{\textup{ang}}(\varphi^\eps \partial_\dr f )(\tfrac{\eps^\al}{2}, \dr )|^2 d \dr \les 1.
\end{align*}
This, together with \eqref{SF11}, implies that 
\begin{align*}
\|  \P_{|m| \ge 2}\Psi^\eps\|_{L^2(|x| < \eps^\al/2)}^2 =8\pi \sum_{|m| \ge 2} \int_0^{\frac {\eps^\al}2 }  \frac{|v_m(r) |^2}{r^3} dr  \les \eps^{-2\al} \sum_{|m| \ge 2} |v_m(\tfrac {\eps^\al}2)|^2 \les \eps^{-2\al}. 
\end{align*}
This  completes the proof. 
\end{proof}


\subsection{Vortex center fluctuations and translation modes}\label{SUBSEC:tranfluct}

It remains to analyze the sector $|m|=1$ in \eqref{AR14}, which contains the two translation modes and gives rise to the vortex-location fluctuations: 
\begin{align*}
\jb{ \P_{|m|=1}\Psi^\eps, G_{11} \P_{|m|=1}\Psi^\eps     } \too \frac{1}{2\pi}\sum_{j=1}^2|\jb{f,q_j}|^2
\end{align*}
as $\eps \to 0$, where $q_1$ and $q_2$ are defined in Proposition~\ref{PROP:G22}.
Setting $F^\eps\coloneqq \begin{pmatrix} \P_{|m|=1}\Psi^\eps \\ 0 \end{pmatrix}$ and using the matrix representation of $\mathcal{L}_{u_\eps}^{-1}$ in \eqref{Inverse},
\begin{align}
\jb{ \P_{|m|=1}\Psi^\eps, G_{11} \P_{|m|=1}\Psi^\eps     }&=\jb{F^\eps, \mathcal{L}_{u_\eps}^{-1} F^\eps  }_{L^2(B_1;\R^2)}.
\label{AR37}
\end{align}
We take an orthonormal basis $\{E_{j,\eps}\}_{j \ge 1}$ of the $|m|=1$ sector such that
\begin{align}
\mathcal{L}_{u_\eps} E_{j,\eps}=\ld_{j,\eps}E_{j,\eps},
\label{AR11}
\end{align}
where the two small eigenvalues $\ld_{1,\eps}=\ld_{2,\eps} \to 0$  correspond to the translation directions (see Proposition~\ref{PROP:spec}). Let $\P_{\textup{tran}}$  be the orthogonal projection onto the subspace $\textup{span}_{\R}\{E_{1,\eps},  E_{2,\eps} \}$, and let $\P_{\textup{tran}}^\perp=\P_{|m|=1}-\P_{\textup{tran}}$. Using these projections, we decompose
\begin{align}
&\jb{F^\eps, \mathcal{L}_{u_\eps}^{-1} F^\eps  }_{L^2(B_1;\R^2)} \notag \\
&=\jb{\P_{\textup{tran}}F^\eps, \mathcal{L}_{u_\eps}^{-1} \P_{\textup{tran}} F^\eps  }_{L^2(B_1;\R^2)}+\jb{\P_{\textup{tran}}^\perp F^\eps, \mathcal{L}_{u_\eps}^{-1} \P_{\textup{tran}}^\perp F^\eps  }_{L^2(B_1;\R^2)}.
\label{AR73} 
\end{align}
By spectral decomposition,
\begin{align}
\jb{\P_{\textup{tran}}F^\eps, \mathcal{L}_{u_\eps}^{-1} \P_{\textup{tran}} F^\eps  }_{L^2(B_1;\R^2)}&=\sum_{j=1}^2  \frac{ |  \jb{F^\eps, E_{j,\eps} }_{L^2(B_1;\R^2)}  |^2  }{\ld_{j,\eps} } \label{AR12}\\
\jb{\P_{\textup{tran}}^\perp F^\eps, \mathcal{L}_{u_\eps}^{-1} \P_{\textup{tran}}^\perp F^\eps  }_{L^2(B_1;\R^2)}&=\sum_{j \ge 3}  \frac{ |  \jb{F^\eps, E_{j,\eps} }_{L^2(B_1;\R^2)}  |^2  }{\ld_{j,\eps} }.
\label{AR13}
\end{align}
In the following, we show that \eqref{AR12} converges to the vortex-location fluctuation term $\frac 1{2\pi}\sum_{j=1}^2 |\jb{f,q_j}|^2$, while \eqref{AR13} vanishes as $\eps \to 0$.


To study the vortex-location fluctuation, identifying $B_1$ with the unit disk in $\C$,  we introduce the following boundary-admissible family of degree-one vortex profiles centered at $\xi \in B_1$:
\begin{align}
\mathcal{V}_\xi^\eps(x)=\rho_{\eps,\xi}(x)e^{i \Phi_\xi(x) },
\label{vortexxi}
\end{align}
where
\begin{align}
\rho_{\eps,\xi}(x)&\coloneqq \rho_\eps(s_\xi(x)), \qquad s_{\xi}(x)=\bigg|\frac{x-\xi}{1- \cj {\xi}x }\bigg| \notag \\
\Phi_\xi(x)&\coloneqq \arg(x-\xi)+\arg(1-\cj {\xi} x).
\label{phase} 
\end{align}
In particular, $\rho_{\eps,0}(x)=\rho_\eps(r)$ and $\rho_{\eps,\xi}(x)=1$ on $\partial B_1$.  
The term $\textup{arg}(x-\xi)=\dr(x-\xi)$ is the natural phase of a degree-one vortex centered at $\xi$.  However, this phase alone does not satisfy the prescribed boundary condition on $\partial B_1$. The second term $\arg(1-\cj {\xi} x) $ is a harmonic phase correction in $B_1$ that restores the boundary condition. Indeed, for $|x|=1$, $e^{i \Phi_\xi(x) }=x=e^{i\dr}$. Thus, $\Phi_\xi$ represents the boundary-corrected phase of a vortex located at $\xi$. At the center $\xi=0$, we recover $\mathcal{V}_0^\eps=\rho_\eps(r)e^{i \dr}=u_\eps$.


\begin{remark} \label{REM:phase} 
The term $\textup{arg}(1-\cj \xi x) $ in \eqref{phase}, introduced to match the boundary condition $e^{i \dr}$ on $\partial B_1$, is the single-vortex analogue of the harmonic correction $h$ in Proposition~\ref{PROP:BBH1} for the multi-vortex case.   
\end{remark}

To study the two infinitesimal translation directions of the vortex, we differentiate $\mathcal{V}_\xi^\eps$ with respect to the vortex location $\xi=(\xi_1, \xi_2)$. Define $\tau_{j,\eps}\coloneqq \partial_{\xi_j} \mathcal{V}^\eps_\xi |_{\xi=0}$. Since $\mathcal{V}_0^\eps=\rho_\eps(r)e^{i \dr}=u_\eps$, 
\begin{align*}
\tau_{j,\eps}=e^{i \dr}\Big( \partial_{\xi_j} \rho_{\eps,\xi}|_{\xi=0}+i \rho_\eps \partial_{\xi_j} \Phi_{\xi} |_{\xi=0}    \Big).
\end{align*}
Thus, in the radial-angular coordinates,
\begin{align}
\tau_{j,\eps}=\begin{pmatrix}  \partial_{\xi_j} \rho_{\eps,\xi}|_{\xi=0} \\ \rho_\eps \partial_{\xi_j} \Phi_{\xi} |_{\xi=0}  \end{pmatrix}=\begin{pmatrix}  \partial_{\xi_j} \rho_{\eps,\xi}|_{\xi=0} \\ \rho_\eps q_j  \end{pmatrix},
\label{AR20} 
\end{align}
where
\begin{align*}
\partial_{\xi_1} \rho_{\eps,\xi}|_{\xi=0}(r,\dr)&=-(1-r^2)\rho_\eps'(r)\cos \dr, \qquad q_1(r,\dr) = \bigg( \frac 1r-r \bigg) \sin \dr \\
\partial_{\xi_2} \rho_{\eps,\xi}|_{\xi=0}(r,\dr)&=-(1-r^2)\rho_\eps'(r) \sin \dr, \qquad
q_2(r,\dr)= -\bigg( \frac 1r-r \bigg) \cos \dr. 
\end{align*}
Here $\partial_{\xi_j} \rho_{\eps,\xi}|_{\xi=0}$ describes the infinitesimal variations of the modulus profile.
Similarly, $q_1$ and $q_2$ describe the infinitesimal variations of the boundary-corrected phase $\Phi_\xi$ along the two translation directions. In particular, a straightforward calculation shows that
\begin{align}
\| \tau_{j,\eps} \|_{L^2(B_1;\R^2)}^2=\pi \abs{\log \eps}+O(1)
\label{AR24}
\end{align}
as $\eps \to 0$, where the leading logarithm comes from the angular component $\| \rho_\eps q_j\|_{L^2}^2=\pi \int_0^1 \frac{\rho_\eps(r)^2}{r} dr+O(1)$.
Since $\int_0^{2\pi} \sin \dr \cdot \cos \dr  \,  d  \dr=0$, it follows from \eqref{AR20} that 
\begin{align}
\jb{\tau_{1,\eps}, \tau_{2,\eps} }_{L^2(B_1;\R^2)}=0,
\label{AR34} 
\end{align}
Thus, the two tangent vectors are orthogonal.

Near the vortex core, we have $\rho_\eps'(r) \sim \frac 1\eps$ and $\frac{\rho_\eps(r)}{r} \sim \frac 1\eps$.  Away from the core,
$\rho_\eps'(r)$ becomes negligible, while the angular component satisfies 
$\frac{\rho_\eps(r)}{r} \sim \frac 1r$. Hence
\begin{align}
|\tau_{j,\eps}(x)| \les \begin{cases}
\frac 1\eps, \; \; r\les \eps \\
\frac 1r, \;  \; r \gg \eps
\end{cases}
\les w_\eps(x)^{-1},
\label{CB0} 
\end{align}
where $w_\eps(x)=\sqrt{\eps^2+|x|^2}$ is the weight introduced in \eqref{weight} to control the vortex-core growth of order $\eps^{-1}$.
\begin{remark} \label{REM:comp}
The infinitesimal translation directions of the degree one vortex $u_\eps=\rho_\eps(r)e^{i \dr}$ are given, in the radial-angular coordinates, by
\begin{align*}
\partial_{x_1} u_\eps=\begin{pmatrix}
\rho_\eps'(r)\cos \dr \\ -\frac{\rho_\eps(r)}{r}\sin \dr 
\end{pmatrix} \qquad \textup{and} \qquad \partial_{x_2} u_\eps=\begin{pmatrix}
\rho_\eps'(r)\sin \dr \\ \frac{\rho_\eps(r)}{r}\cos \dr. 
\end{pmatrix}
\end{align*}
Hence, by \eqref{AR20}, $\tau_{j,\eps}=-(1-r^2) \partial_{x_j} u_\eps $
for $j=1,2$. The factor $1-r^2$  reflects the fact that, on the unit disk $B_1$, one must translate the vortex through a boundary-preserving family, rather than by the planar translation alone. In particular, it forces the tangent vectors to vanish on $\partial B_1$, consistently with the Dirichlet boundary condition.

In particular, at the level of the angular component, multiplication by $-(1-r^2)$ transforms the singular profiles $-\frac{\sin \dr}{r}$ and $\frac{\cos \dr}{r}$ into $q_1$ and $q_2$. The
additional terms $-r \sin \dr$ and $r \cos \dr$ arise from differentiating the harmonic phase correction $\textup{arg}(1-\cj \xi x)$, thereby ensuring the Dirichlet boundary condition $q_1(1,\dr)=q_2(1,\dr)=0$.
\end{remark}

Before proving that \eqref{AR12} converges to $\frac{1}{2\pi}\sum_{j=1}^2|\jb{f,q_j}|^2$, we present the following lemma. 
\begin{lemma}\label{LEM:eigenvalue}
Let $\ld_{1,\eps},\ld_{2,\eps}$ be the first two eigenvalues in \eqref{AR11}. Then, as $\eps \to 0$,
\begin{align*}
\ld_{1,\eps}=\ld_{2,\eps}=\frac{2}{\abs{\log \eps}} \cdot (1+o_\eps(1))
\end{align*}
\end{lemma}

\begin{remark} 
Lemma~\ref{LEM:eigenvalue} gives the precise asymptotic behavior of the lowest eigenvalues and improves the previous estimate in Proposition~\ref{PROP:spec}, proved in \cite{Lin97, Lin00}, which only yields $0<\ld_{1,\eps}\les \frac {1}{\abs{\log \eps}}$. This precise asymptotic behavior, rather than merely an upper bound, is important in proving Theorem~\ref{THM:2}; see Lemma~\ref{LEM:approx} and Proposition~\ref{PROP:tranconv}.
\end{remark}

\begin{remark}
For the vortex family $\mathcal{V}_\xi^\eps$ centered at $\xi$ in \eqref{vortexxi}, the renormalized energy formally suggests, near $\xi=0$,
\begin{align}
E_\eps(\mathcal{V}_\xi^\eps) \approx \pi \abs{\log \eps}+W(\xi)+\g.
\label{OJ}
\end{align}
Since $\mathcal{V}^\eps_0=u_\eps$ is a critical point, that is, $\nb E_\eps(u_\eps)=0$,
\begin{align*}
\partial_{\xi_i} \partial_{\xi_j} E_\eps(\mathcal{V}_\xi^\eps) |_{\xi=0} =\jb{\tau_{i,\eps},  \mathcal{L}_{u_\eps}  \tau_{j,\eps} } \approx \partial_{\xi_i} \partial_{\xi_j} W(0)=2\pi \dl_{ij},
\end{align*}
where $\tau_{j,\eps}\coloneqq \partial_{\xi_j} \mathcal{V}^\eps_\xi |_{\xi=0}$ and $\nb^2 W(0)=2\pi \Id_{2\times 2}$. This, together with \eqref{AR24}, formally suggests that
\begin{align*}
\frac{\jb{\tau_{j,\eps},  \mathcal{L}_{u_\eps}  \tau_{j,\eps} }}{
\| \tau_{j,\eps} \|_{L^2}^2} \approx  \frac{2}{\abs{\log \eps}}.
\end{align*}
However, this argument is only heuristic, since the energy approximation \eqref{OJ} is not necessarily justified under two derivatives with respect to $\xi$. The proof below establishes the precise asymptotics.
\end{remark}

\begin{proof}
To obtain the precise upper bound, we first compute the quadratic energy of the translation tangent vectors $\tau_{j,\eps}$ directly. From Remark~\ref{REM:comp}, $\tau_{j,\eps}=-(1-r^2)  \partial_{x_j} u_\eps$ for $j=1,2$. Since $u_\eps$ is a critical point of $E_\eps$, differentiating the Euler–Lagrange equation gives
\begin{align*}
\mathcal{L}_{u_\eps} \partial_{x_j} u_\eps=0 \qquad \textup{in} \; B_1.
\end{align*}
Therefore, using $1-r^2=0$ on $\partial B_1$, integration by parts yields
\begin{align*}
\jb{\tau_{i,\eps},  \mathcal{L}_{u_\eps}  \tau_{j,\eps} }=\int_{B_1} |\nb (1-r^2)|^2 \partial_{x_j} u_\eps \cdot \partial_{x_i} u_\eps dx. 
\end{align*}
Since $|\nb (1-r^2)|^2=4r^2$ and $u_\eps(r,\dr)=\rho_\eps(r)e^{i\dr}$,  a direct angular integration gives
\begin{align*}
\jb{\tau_{i,\eps},  \mathcal{L}_{u_\eps}  \tau_{j,\eps} }= 4\pi \dl_{ij} \int_0^1 (r^3 \rho_\eps'(r)^2 +r \rho_\eps(r)^2 ) dr.
\end{align*}
By dominated convergence,  $\int_0^1 r \rho_\eps(r)^2 dr \to \frac 12$. Moreover, since $0 \le \rho_\eps'(r) \le \frac{\rho_\eps(r)}{r}$, we have 
\begin{align*}
0 \le \int_0^1 r^3 \rho_\eps'(r)^2 dr \le \int_0^1 r^2 \rho_\eps(r) \rho_\eps'(r)dr=\frac 12- \int_0^1 r \rho_\eps(r)^2 dr \to 0,
\end{align*}
where we used $\rho_\eps(1)=1$. Hence,
\begin{align}
\jb{\tau_{i,\eps},  \mathcal{L}_{u_\eps}  \tau_{j,\eps} }=2\pi \dl_{ij}+o_\eps(1).
\label{AR25}
\end{align}
Then, using \eqref{AR24} and \eqref{AR25}, the Rayleigh quotient is given by
\begin{align*}
\frac{\jb{\tau_{j,\eps},  \mathcal{L}_{u_\eps}  \tau_{j,\eps} }}{
\| \tau_{j,\eps} \|_{L^2}^2}=\frac{2\pi+o_\eps(1)}{\pi \abs{\log \eps}+O(1)}= \frac{2}{\abs{\log \eps}} \cdot (1+o_\eps(1)).
\end{align*}
Recall that, by the min–max principle, $\ld_{k,\eps}=\inf\limits_{\substack{\textup{dim}S=k }} \sup\limits_{\substack{0\neq v\in S  }}   \frac{\jb{v, \mathcal{L}_{u_\eps} v} }{\| v\|_{L^2}^2}$, where $\ld_{1,\eps}\le \ld_{2,\eps}\le \ld_{3,\eps},\cdots$. 
By taking $S=\textup{span}\{  \tau_{1,\eps}, \tau_{2,\eps}  \}$,
\begin{align}
\ld_{1,\eps}=\ld_{2,\eps} \le \frac{2}{\abs{\log \eps}} \cdot (1+o_\eps(1)).
\label{JP7} 
\end{align}
We next prove the lower bound. Recall the eigenfunction $\Psi_{1,\eps}=\begin{pmatrix}
A_\eps(r) \cos \dr  \\
-B_\eps(r) \sin \dr 
\end{pmatrix}$ from Proposition~\ref{PROP:spec}, with $A_\eps(1)=B_\eps(1)=0$. Then, the eigenvalue equation $\mathcal{L}_{u_\eps} \Psi_{1,\eps}=\ld_{1,\eps} \Psi_{1,\eps}$ gives 
\begin{align}
-A_\eps''-\frac 1r A_\eps'+\bigg(\frac 2{r^2}+\frac{3\rho_\eps^2-1}{\eps^2} \bigg)A_\eps-\frac{2}{r^2} B_\eps&=\ld_{1,\eps} A_\eps \notag \\
-B_\eps''-\frac 1r B_\eps'+\bigg(\frac 2{r^2}+\frac{\rho_\eps^2-1}{\eps^2} \bigg)B_\eps-\frac{2}{r^2} A_\eps&=\ld_{1,\eps} B_\eps.
\label{ODE1}
\end{align}
Recall from Remarks~\ref{REM:tran} and~\ref{REM:comp} that  
\begin{align*}
\mathcal{L}_{u_\eps}(\partial_{x_1}u_\eps)=0 \; \; \textup{in} \; \; B_1, \qquad \textup{and} \qquad  \partial_{x_1}u_\eps=e^{i\dr}(p_\eps(r) \cos \dr -i q_\eps(r) \sin \dr),
\end{align*}
where $p_\eps(r)=\rho_\eps'(r)$ and $q_\eps(r)=\frac{\rho_\eps(r)}{r}$. Using $\mathcal{L}_{u_\eps}(\partial_{x_1}u_\eps)=0$ in $B_1$ and $\partial_{x_1}u_\eps=\begin{pmatrix}p_\eps(r) \cos \dr \\ -q_\eps(r)\sin \dr 
\end{pmatrix}$, $(p_\eps, q_\eps)$ solves the eigenvalue equation \eqref{ODE1} with zero eigenvalue
\begin{align}
-p_\eps''-\frac 1r p_\eps'+\bigg(\frac 2{r^2}+\frac{3\rho_\eps^2-1}{\eps^2} \bigg)p_\eps-\frac{2}{r^2} q_\eps&=0, \notag \\
-q_\eps''-\frac 1r q_\eps'+\bigg(\frac 2{r^2}+\frac{\rho_\eps^2-1}{\eps^2} \bigg)q_\eps-\frac{2}{r^2} p_\eps&=0.
\label{ODE2}
\end{align}
Hence $(p_\eps, q_\eps)$ is the ground-state solution, but it is not an eigenfunction since it does not satisfy the zero Dirichlet boundary condition; $p_\eps(1)=\rho_\eps'(1) \neq 0$ and $q_\eps(1)=\rho_\eps(1)=1 $. We apply the ground-state transform\footnote{Recall from \eqref{origin} that near $r=0$, $\rho_\eps(r)=c_\eps r+O_\eps(r^3)$, $c_\eps>0$. Hence, as $r \to 0$, $p_\eps(r)=\rho_\eps'(r) \to c_\eps$ and $q_\eps(r)=\frac{\rho_\eps(r)}{r} \to c_\eps $. Thus, $p_\eps$ and $q_\eps$ extend continuously to $r=0$ with $p_\eps(0)=q_\eps(0)=c_\eps>0$. Consequently, the transformation $a_\eps\coloneqq \frac{A_\eps}{p_\eps}$ and $b_\eps\coloneqq \frac{B_\eps}{q_\eps}$ is nonsingular at the origin.}
\begin{align}
A_\eps(r)=p_\eps(r) a_\eps(r), \qquad \textup{and} \qquad B_\eps(r)=q_\eps(r) b_\eps(r).
\label{DEF} 
\end{align}
Note that 
\begin{align}
\jb{  \Psi_{1,\eps} , \mathcal{L}_{u_\eps} \Psi_{1,\eps}  }_{L^2(B_1;\R^2)} =\pi \int_0^1 r( A_\eps'^2 +B_\eps'^2)+\frac 2r(A_\eps-B_\eps)^2 +r \frac{3\rho_\eps^2-1}{\eps^2} A_\eps^2 +r \frac{\rho_\eps^2-1}{\eps^2} B_\eps^2 dr.
\label{ODE3}
\end{align}
Using \eqref{ODE2} together with integration by parts, the zeroth-order terms combine into a nonnegative square, reducing \eqref{ODE3} to the following nonnegative form
\begin{align}
\mathcal{Q}(\Psi_{1,\eps})\coloneqq \jb{  \Psi_{1,\eps} , \mathcal{L}_{u_\eps} \Psi_{1,\eps}  }_{L^2(B_1;\R^2)}=\pi \int_0^1\bigg[ rp_\eps^2 (a_\eps' )^2 + r q_\eps^2 (b_\eps')^2 +\frac{2p_\eps q_\eps}{r} (a_\eps-b_\eps )^2 \bigg] dr \ge 0,
\label{Q} 
\end{align}
where we used  $p_\eps(r)=\rho_\eps'(r)>0$ and $q_\eps(r)=\frac{\rho_\eps(r)}{r}>0$.
Also,
\begin{align}
\| \Psi_{1,\eps} \|_{L^2(B_1;\R^2)}^2=\pi \int_0^1 r p_\eps^2 a_\eps^2 dr+\pi \int_0^1 r q_\eps^2 b_\eps^2 dr=\I_1+\I_2.
\label{JP}
\end{align}
Here the radial part $\I_1$ contributes only $O(1)$, whereas the angular part $\I_2$ gives the desired $\abs{\log \eps}$ term, since $rq_\eps^2=\frac{\rho_\eps^2}{r}$.

Since $B_\eps(1)=0$ by the Dirichlet boundary condition  and $q_\eps(1)=\rho_\eps(1)=1$, it follows from \eqref{DEF} that $b_\eps(1)=0$. Hence $b_\eps(r)=-\int_r^1 b_\eps'(s)ds$ and so, by the weighted Cauchy–Schwarz,
\begin{align}
|b_\eps(r)|^2 \le \int_r^1 \frac{\rho_\eps^2(s)}{s} |b_\eps'(s)|^2 ds \cdot \int_r^1 \frac{s}{\rho_\eps^2(s)}ds.
\label{JP2}
\end{align}
Multiplying by $\frac{\rho_\eps^2}{r} $, integrating, and using \eqref{Q} together with $q_\eps(r)=\frac{\rho_\eps(r)}{r}$,
\begin{align}
\I_2=\pi \int_0^1 \frac{\rho_\eps^2(r)}{r} |b_\eps(r)|^2 dr \le \pi K_{\eps,2} \int_0^1 \frac{\rho_\eps^2(r)}{r} |b_\eps'(r)|^2 dr \le K_{\eps,2} \mathcal{Q}(\Psi_{1,\eps}),
\label{JP3} 
\end{align}
where $K_{\eps,2}\coloneqq  \int_0^1 \frac{\rho_\eps^2(r)}{r}\big(\int_r^1 \frac{s}{\rho_\eps^2(s)} ds\big) dr $. Since the vortex-core contribution is $O(1)$ and $\rho_\eps$ may be replaced by $1$ outside the core up to an $O(1)$ error, 
\begin{align}
K_{\eps,2}=\int_{R\eps}^1 \frac 1r \bigg(\int_r^1   s\, ds\bigg)dr+O_R(1)=\frac 12 \int_{R\eps}^1 \frac{1-r^2}{r}dr+O(1)=\frac 12 \abs{\log \eps}+O_R(1)
\label{JP4}
\end{align}
for some fixed large $R \ge 1$. Combining \eqref{JP3} and \eqref{JP4} yields 
\begin{align}
\I_2 \le \Big(\frac 12 \abs{\log \eps}+O(1)\Big) \mathcal{Q}(\Psi_{1,\eps}).
\label{JP5}
\end{align}
For the radial term $\I_1$ in \eqref{JP}, using $a_\eps=b_\eps+(a_\eps-b_\eps)$ and \eqref{Q},
\begin{align}
\I_1=\pi \int_0^1 r p_\eps^2 a_\eps^2 dr &\le 2\pi \int_0^1 rp_\eps^2 b_\eps^2 dr+ 2\pi \int_0^1 \frac{p_\eps q_\eps}{r}(a_\eps-b_\eps)^2dr\notag \\
& \le 2\pi \int_0^1 rp_\eps^2 b_\eps^2 dr+\mathcal{Q}(\Psi_{1,\eps}).
\label{HG8} 
\end{align} 
Since $b_\eps(1)=0$, following the same argument as in \eqref{JP2} and \eqref{JP3}, the weighted Cauchy–Schwarz inequality and Fubini's theorem yield 
\begin{align}
\int_0^1 rp_\eps^2 b_\eps^2 dr \le K_{\eps,1} \int_0^1 r q_\eps^2 (b_\eps')^2 dr \le K_{\eps,1} \mathcal{Q}(\Psi_{1,\eps}), 
\label{HG9}
\end{align}
where $K_{\eps,1}\coloneqq \int_0^1 \frac{s}{\rho_\eps^2(s)} \big( \int_0^s rp_\eps^2(r)dr \big) ds$. Using $p_\eps=\rho_\eps'$, $p_\eps \le q_\eps$\footnote{Since $p_\eps=\rho_\eps'=(r q_\eps)'=q_\eps+r q_\eps'$, where $q_\eps=\frac{\rho_\eps}{r}$, and $q_\eps' \le 0$, we obtain $p_\eps \le q_\eps$.}, and $q_\eps=\frac{\rho_\eps}{r}$,
\begin{align}
\int_0^s rp_\eps^2(r) dr \le \int_0^s  \rho_\eps(r) \rho_\eps'(r)dr=\frac 12 \rho_\eps^2(s). 
\label{CB18}
\end{align}
This implies that $K_{\eps, 1} \le \frac 14$. This, together with \eqref{HG8} and \eqref{HG9}, gives 
\begin{align}
\I_1 \le C \mathcal{Q}(\Psi_{1,\eps})
\label{JP6}
\end{align}
for some $C>0$. Combining \eqref{JP}, \eqref{JP5}, and \eqref{JP6} gives 
\begin{align*}
\I_1+\I_2=\| \Psi_{1,\eps} \|_{L^2}^2 \le \Big(\frac 12 \abs{\log \eps}+O(1)\Big) \mathcal{Q}(\Psi_{1,\eps}). 
\end{align*}
Since $\mathcal{Q}(\Psi_{1,\eps})=\jb{  \Psi_{1,\eps} , \mathcal{L}_{u_\eps} \Psi_{1,\eps}  }_{L^2(B_1;\R^2)}$ from \eqref{Q}, $\mathcal{L}_{u_\eps} \Psi_{1,\eps}=\ld_{1,\eps} \Psi_{1,\eps}$, and $\| \Psi_{1,\eps } \|_{L^2}=1 $, 
\begin{align*}
\ld_{1,\eps}=\ld_{2,\eps} \ge\frac{1}{\frac 12 \abs{\log \eps}+O(1)}=\frac{2}{\abs{\log \eps}}(1+o_\eps(1)).
\end{align*}
This, together with the upper bound \eqref{JP7}, completes the proof. 
\end{proof}

We now show that the normalized translation profiles 
$\frac{ \tau_{j,\eps} }{\| \tau_{j,\eps} \|_{L^2}}$ approximate  normalized eigenfunctions associated with the lowest eigenvalue $\ld_{1,\eps}=\ld_{2,\eps}$.


\begin{lemma}\label{LEM:approx}
Let $\mathcal{E}_\eps=\textup{span}\{  E_{1,\eps}, E_{2,\eps} \}$ be the eigenspace corresponding to the lowest eigenvalue $\ld_{1,\eps}=\ld_{2,\eps}$. Then, there exist eigenfunctions $E_{1,\eps}^*$, $E_{2,\eps}^{*} \in \mathcal{E}_\eps$ such that 
\begin{align*}
\| E_{1,\eps}^*\|_{L^2(B_1;\R^2)}=\|E_{2,\eps}^*\|_{L^2(B_1;\R^2)}=1, \qquad \jb{E_{1,\eps}^*, E_{2,\eps}^*}_{L^2(B_1;\R^2)}=0,
\end{align*}
and, for $j=1,2$,
\begin{align}
\| \tau_{j,\eps} \|_{L^2(B_1; \R^2)} \cdot \bigg\|    E_{j,\eps}^*- \frac{ \tau_{j,\eps} }{\| \tau_{j,\eps} \|_{L^2}}  \bigg\|_{L^2(B_1; \R^2)} \too 0 
\label{AR33}
\end{align}
as $\eps \to 0$, where  
$\| \tau_{j,\eps} \|_{L^2}^2=\pi \abs{\log \eps}+O(1)$ as in \eqref{AR24}.
\end{lemma}

\begin{remark} 
From \cite{Lin97, Lin00}, one can deduce that, after a suitable choice of normalized eigenfunctions,
\begin{align*}
\bigg\|    E_{j,\eps}^*- \frac{ \tau_{j,\eps} }{\| \tau_{j,\eps} \|_{L^2}}  \bigg\|_{L^2(B_1; \R^2)}=O(\abs{\log \eps}^{-\frac 12}) \too 0
\end{align*}
as $\eps \to 0$. However, this approximation is not sufficiently precise for the proof of our angular central limit theorem; see Proposition~\ref{PROP:tranconv}. We therefore sharpen this estimate from  $O(\abs{\log \eps}^{-\frac 12})$ to 
$o(\abs{\log \eps}^{-\frac 12})$, as stated in \eqref{AR33}.
\end{remark}

\begin{proof}
For $j=1,2$, we consider the following orthogonal projection
\begin{align}
\tau_{j,\eps}=\P_{\textup{tran}}\tau_{j,\eps} +R_{j,\eps},
\label{AR26} 
\end{align}
where 
\begin{align*}
\P_{\textup{tran}}\tau_{j,\eps}=\sum_{k=1}^2 \jb{\tau_{j,\eps}, E_{k,\eps} }_{L^2(B_1; \R^2)}E_{k,\eps}, \qquad \jb{R_{j,\eps}, E_{k,\eps} }_{L^2(B_1; \R^2)}=0
\end{align*}
for $k=1,2$. We first show that $\| \tau_{j,\eps}-\P_{\textup{tran}}\tau_{j,\eps} \|_{L^2(B_1;\R^2)} \to 0$ as $\eps \to 0$. Since $\P_{\textup{tran}}\tau_{j,\eps} \in \mathcal{E}_\eps$, $\mathcal{L}_{u_\eps} \P_{\textup{tran}}\tau_{j,\eps}= \ld_{1,\eps} \P_{\textup{tran}}\tau_{j,\eps}$. This, together with \eqref{AR26}, implies that 
\begin{align}
\jb{\tau_{j,\eps}, \mathcal{L}_{u_\eps}  \tau_{j,\eps} }=\ld_{1,\eps} \| \P_{\textup{tran}}\tau_{j,\eps}\|_{L^2(B_1;\R^2)}^2+\jb{ R_{j,\eps}, \mathcal{L}_{u_\eps} R_{j,\eps}   }_{L^2(B_1;\R^2)}.
\label{AR27} 
\end{align}
Also, from \eqref{AR26},
\begin{align}
\ld_{1,\eps} \| \tau_{j,\eps} \|_{L^2(B_1; \R^2)}^2= \ld_{1,\eps}\|\P_{\textup{tran}}\tau_{j,\eps} \|^2_{L^2(B_1;\R^2)}+ \ld_{1,\eps} \| R_{j,\eps} \|_{L^2(B_1;\R^2)}^2.
\label{AR28}
\end{align}
Subtracting \eqref{AR28} from \eqref{AR27},
\begin{align}
\jb{\tau_{j,\eps}, \mathcal{L}_{u_\eps}  \tau_{j,\eps} }-\ld_{1,\eps} \| \tau_{j,\eps} \|_{L^2(B_1; \R^2)}^2&=\jb{ R_{j,\eps}, \mathcal{L}_{u_\eps} R_{j,\eps}   }_{L^2(B_1;\R^2)}-\ld_{1,\eps} \| R_{j,\eps} \|_{L^2(B_1;\R^2)}^2 \notag \\
&\ge (c_0-\ld_{1,\eps})\| R_{j, \eps} \|_{L^2(B_1;\R^2)}^2 \notag \\
&\ge \frac{c_0}{2}\| R_{j, \eps} \|_{L^2(B_1;\R^2)}^2,
\label{AR29}
\end{align}
where we used $\jb{ R_{j,\eps}, \mathcal{L}_{u_\eps} R_{j,\eps}   }_{L^2(B_1;\R^2)} \ge c_0 \| R_{j, \eps} \|_{L^2(B_1;\R^2)}^2$ from Proposition~\ref{PROP:spec} and $\ld_{1,\eps}=O\big(\frac{1}{\abs{\log \eps}}\big)$. Since $\jb{\tau_{j,\eps}, \mathcal{L}_{u_\eps}  \tau_{j,\eps} }=2\pi+o_\eps(1)$ from \eqref{AR25}, and from Lemma~\ref{LEM:eigenvalue} and \eqref{AR24},  
\begin{align}
\ld_{1,\eps} \| \tau_{j,\eps} \|_{L^2(B_1; \R^2)}^2=\frac{2}{\abs{\log \eps}} \cdot(\pi\abs{\log \eps}+O(1)) \cdot(1+o_\eps(1))=2\pi+o_\eps(1),
\label{AR41} 
\end{align}
we have $\jb{\tau_{j,\eps}, \mathcal{L}_{u_\eps}  \tau_{j,\eps} }-\ld_{1,\eps} \| \tau_{j,\eps} \|_{L^2(B_1; \R^2)}^2 \to 0$ as $\eps \to 0$. This, together with \eqref{AR29}, implies 
\begin{align}
\| \tau_{j,\eps}-\P_{\textup{tran}}\tau_{j,\eps} \|_{L^2(B_1;\R^2)}=\| R_{j, \eps} \|_{L^2(B_1;\R^2)} \to 0 
\label{AR30}
\end{align}
as $\eps \to 0$. Set
\begin{align}
E_{j,\eps}^{*}\coloneqq  \frac{ \P_{\textup{tran}}  \tau_{j,\eps} }{\| \P_{\textup{tran}}\tau_{j,\eps}\|_{L^2(B_1;\R^2)}}. 
\label{AR31}
\end{align}
Since $\P_{\textup{tran}}  \tau_{j,\eps} \in \mathcal{E}_\eps$, this is an exact normalized eigenfunction corresponding to $\ld_{1,\eps}$. Thanks to \eqref{AR31} and \eqref{AR26},
\begin{align*}
\| \tau_{j,\eps} \|_{L^2(B_1; \R^2)} \cdot E_{j,\eps}^{*}- \tau_{j,\eps}=\Big(\| \tau_{j,\eps} \|_{L^2(B_1; \R^2)}-  \| \P_{\textup{tran}}\tau_{j,\eps}\|_{L^2(B_1;\R^2)}   \Big)E_{j,\eps}^{*} -R_{j,\eps}.
\end{align*}
This, together with  \eqref{AR30}, implies
\begin{align}
&\Big\|  \| \tau_{j,\eps} \|_{L^2(B_1; \R^2)} \cdot E_{j,\eps}^{*}- \tau_{j,\eps}    \Big\|_{L^2(B_1;\R^2)}^2 \notag \\
&= \Big|  \| \tau_{j,\eps} \|_{L^2(B_1; \R^2)}-  \| \P_{\textup{tran}}\tau_{j,\eps}\|_{L^2(B_1;\R^2)}  \Big|^2 +\| R_{j, \eps} \|_{L^2(B_1;\R^2)}^2  \to 0
\label{AR35}
\end{align}
as $\eps \to 0$. This shows \eqref{AR33}.

In order to obtain the orthogonality between $E_{1,\eps}^*$ and $E_{2,\eps}^*$, we apply the Gram–Schmidt process. Since $\jb{\tau_{1,\eps}, \tau_{2,\eps} }_{L^2(B_1;\R^2)}=0$ from \eqref{AR34}, using $\tau_{j,\eps}=\P_{\textup{tran}}\tau_{j,\eps} +R_{j,\eps}$ in \eqref{AR26}, we have 
\begin{align}
\jb{\P_{\textup{tran}}\tau_{1,\eps},  \P_{\textup{tran}}\tau_{2,\eps} }_{L^2(B_1;\R^2)}=-\jb{R_{1,\eps}, R_{2,\eps}}_{L^2(B_1;\R^2)} =o_\eps(1)
\label{AR36} 
\end{align}
as $\eps \to 0$, where in the last equality we used \eqref{AR35}.
Hence, the Gram–Schmidt correction term \eqref{AR36} tends to zero as $\eps \to 0$.
Therefore, the Gram–Schmidt process gives the same approximation as in \eqref{AR35}.
\end{proof}

We now control the part \eqref{AR12} projected onto the translation directions, giving rise to the two-dimensional Gaussian fluctuation of the vortex location.
\begin{proposition}\label{PROP:tranconv}
As $\eps \to 0$, we have 
\begin{align*}
\jb{\P_{\textup{tran}}F^\eps, \mathcal{L}_{u_\eps}^{-1} \P_{\textup{tran}} F^\eps  }_{L^2(B_1;\R^2)} \too \frac{1}{2\pi}\sum_{j=1}^2|\jb{f,q_j}|^2,
\end{align*}
where $q_1$ and $q_2$ are defined in \eqref{AR20}.
\end{proposition}

\begin{proof}
Since $E_{1,\eps}^*$ and $E_{2,\eps}^*$ in Lemma~\ref{LEM:approx} form an orthonormal basis of $\textup{span}\{E_{1,\eps}, E_{2,\eps}\}$, we write  
\begin{align*}
\jb{\P_{\textup{tran}}F^\eps, \mathcal{L}_{u_\eps}^{-1} \P_{\textup{tran}} F^\eps  }_{L^2(B_1;\R^2)}=\sum_{j=1}^2  \frac{ |  \jb{F^\eps, E_{j,\eps}^* }_{L^2(B_1;\R^2)}  |^2  }{\ld_{j,\eps} }.
\end{align*}
Denote the eigenfunctions by $E_{j,\eps}^*=\begin{pmatrix}a_{j,\eps}\\ b_{j,\eps} \end{pmatrix}$ in the radial-angular coordinates. Since $F^\eps=\begin{pmatrix} \P_{|m|=1}\Psi^\eps \\ 0 \end{pmatrix}$ from \eqref{AR37}, 
\begin{align}
\jb{\P_{\textup{tran}}F^\eps, \mathcal{L}_{u_\eps}^{-1} \P_{\textup{tran}} F^\eps  }_{L^2(B_1;\R^2)}=\sum_{j=1}^2   \frac{|\jb{ \P_{|m|=1}\Psi^\eps, a_{j,\eps}  }|^2 }{\ld_{j,\eps}}.
\label{AR45} 
\end{align}
Recall from \eqref{AR2} that $\Psi^\eps=D G_{\textup{ang}}(\varphi^\eps f)$. Since $E_{j,\eps}^*$ is an eigenfunction in the $|m|=1$ sector, we have  $\P_{|m|=1}a_{j,\eps}=a_{j,\eps}$. These facts, together with $\P^*_{|m|=1}=\P_{|m|=1}$ and $D^*=-D$, imply that 
\begin{align}
\jb{ \P_{|m|=1}\Psi^\eps, a_{j,\eps}  }=\jb{D G_{\textup{ang}}(\varphi^\eps f), a_{j,\eps}  }=\jb{ G_{\textup{ang}}(\varphi^\eps f), -D a_{j,\eps}  }.
\label{AR15}
\end{align}
From \eqref{Inverse}, the second component of the eigenvalue equation $\mathcal{L}_{u_\eps}E_{j,\eps}^*=\ld_{j,\eps}E_{j,\eps}^*$ is
\begin{align}
-D a_{j,\eps}+\mathcal{L}_{\textup{ang}}b_{j,\eps}=\ld_{j,\eps}b_{j,\eps}.
\label{AR16}
\end{align}
Combining \eqref{AR15} and \eqref{AR16} yields 
\begin{align}
\jb{ \P_{|m|=1}\Psi^\eps, a_{j,\eps}  }=\ld_{j,\eps} \jb{ G_{\textup{ang}}(f\varphi^\eps), b_{j,\eps}   }- \jb{f\varphi^\eps,   b_{j,\eps}    }.
\label{AR17}
\end{align}
Here $\jb{f\varphi^\eps,   b_{j,\eps}    }$ is the leading term, while the first term $\ld_{j,\eps} \jb{ G_{\textup{ang}}(f\varphi^\eps), b_{j,\eps}   }$ is an error term.

In the following, we first show that $\frac{ |\jb{f\varphi^\eps,   b_{j,\eps}    }|^2  }{\ld_{j,\eps}} \to \frac 1{2\pi}|\jb{f,q_j}|^2$ as $\eps \to 0$.  Taking the angular components of $E_{j,\eps}^*=\begin{pmatrix}a_{j,\eps}\\ b_{j,\eps} \end{pmatrix}$ and  $\tau_{j,\eps}=\begin{pmatrix}  \partial_{\xi_j} \rho_{\eps,\xi}|_{\xi=0} \\ \rho_\eps q_j  \end{pmatrix}$ in \eqref{AR20}, and using Lemma~\ref{LEM:approx},
\begin{align}
\Big\|  \| \tau_{j,\eps} \|_{L^2(B_1; \R^2)} \cdot  b_{j,\eps} - \rho_\eps q_j \Big\|_{L^2} \le 
\bigg\| \| \tau_{j,\eps} \|_{L^2(B_1; \R^2)} \cdot    E_{j,\eps}^*- \tau_{j,\eps}   \bigg\|_{L^2(B_1; \R^2)} \too 0 
\label{AR38}
\end{align}
as $\eps \to 0$. We decompose 
\begin{align*}
&\Big | \| \tau_{j,\eps} \|_{L^2(B_1; \R^2)} \cdot \jb{f \varphi^\eps, b_{j, \eps} } -\jb{f, q_j} \Big| \\
&\le \Big | \| \tau_{j,\eps} \|_{L^2(B_1; \R^2)} \cdot \jb{f \varphi^\eps, b_{j, \eps} } -\jb{f \varphi^\eps, \rho_\eps q_j} \Big| 
+|\jb{f \varphi^\eps (\rho_\eps-1) q_j}|  +| \jb{f (\varphi^\eps-1),  q_j}|.  
\end{align*}
Since  $\varphi^\eps=0$ for $r\le \frac{\eps^\al}{2}$, we only need to consider $r \ge \frac{\eps^\al}{2}$, where  $|1-\rho_\eps(r)|\les \frac{\eps^2}{r^2}$. This implies 
\begin{align}
|\jb{f \varphi^\eps (\rho_\eps-1) q_j}| \les \|f\|_{L^\infty} \cdot \eps^2 \int^1_{\eps^\al/2} \frac 1{r^2}\bigg(\frac 1r+r \bigg) rdr \les \eps^{2-\al},
\label{AR39}
\end{align}
where $|q_j(r,\dr)|\les \frac 1r+r$. Since $1-\varphi^\eps$ is supported in $r\le \eps^\al$, 
\begin{align}
| \jb{f (\varphi^\eps-1),  q_j}| \les \|f \|_{L^\infty} \int_0^{\eps^\al} \bigg( \frac 1r+r \bigg) rdr \les \eps^{\al}.
\label{AR40}
\end{align}
Combining \eqref{AR38}, \eqref{AR39}, and \eqref{AR40} yields 
\begin{align}
\Big | \| \tau_{j,\eps} \|_{L^2(B_1; \R^2)} \cdot \jb{f \varphi^\eps, b_{j, \eps} } -\jb{f, q_j} \Big|  \to 0
\label{AR42}
\end{align}
as $\eps \to 0$. Recall from \eqref{AR41} that $\ld_{j,\eps} \| \tau_{j,\eps} \|_{L^2(B_1; \R^2)}^2=2\pi+o_\eps(1)$ for $j=1,2$. This, together with \eqref{AR42}, implies that 
\begin{align}
\frac{ |\jb{f\varphi^\eps,   b_{j,\eps}    }|^2  }{\ld_{j,\eps}}= \frac{  |\jb{f\varphi^\eps,   b_{j,\eps}    }|^2  \cdot \| \tau_{j,\eps} \|_{L^2(B_1; \R^2)}^2    }{  \ld_{j,\eps}  \cdot  \| \tau_{j,\eps} \|_{L^2(B_1; \R^2)}^2 } \to \frac{1}{2\pi}  |\jb{f,q_j}|^2
\label{AR44}
\end{align}
as $\eps \to 0$.

We now control the term $\ld_{j,\eps} \jb{ G_{\textup{ang}}(f\varphi^\eps), b_{j,\eps}   } $ in \eqref{AR17}.
Note that  $\ld_{1,\eps}=\ld_{2,\eps}=O\big(\frac{1}{\abs{\log \eps}}\big)$ and $|\jb{ G_{\textup{ang}}(f\varphi^\eps), b_{j,\eps}   } | \les \| b_{j,\eps} \|_{L^2}\le \| E_{j,\eps}^* \|_{L^2(B_1;\R^2)}=1 $ from Lemma~\ref{LEM:massgap2}.
These estimates, together with \eqref{AR17} and $|\jb{f\varphi^\eps,   b_{j,\eps}    }|=O(\ld_{j,\eps}^{\frac 12} )$, imply that
\begin{align}
|\jb{ \P_{|m|=1}\Psi^\eps, a_{j,\eps}  }|^2=|\jb{f\varphi^\eps,   b_{j,\eps}    }|^2+O\bigg( \frac{1}{ \abs{\log \eps}^{\frac 32}   } \bigg).
\label{AR19}
\end{align}
Combining \eqref{AR45} and \eqref{AR19}, we have 
\begin{align}
\jb{\P_{\textup{tran}}F^\eps, \mathcal{L}_{u_\eps}^{-1} \P_{\textup{tran}} F^\eps  }_{L^2(B_1;\R^2)}= \sum_{j=1}^2 \frac{ |\jb{f\varphi^\eps,   b_{j,\eps}    }|^2  }{\ld_{j,\eps}}+O\bigg( \frac{1}{\abs{\log \eps}^{\frac 12} } \bigg).
\label{AR43}
\end{align}
Combining \eqref{AR43} and \eqref{AR44}, we complete the proof.
\end{proof}



In the following, we show that the term \eqref{AR13}, which is orthogonal to the translation directions in the $|m|=1$ sector, vanishes as $\eps \to 0$.

\begin{lemma}\label{LEM:m1perp}
Let $\P_{\textup{tran}}^\perp=\P_{|m|=1}-\P_{\textup{tran}}$ be the orthogonal projection in the $|m|=1$ sector in \eqref{AR13}. Then 
\begin{align}
\jb{\P_{\textup{tran}}^\perp F^\eps, \mathcal{L}_{u_\eps}^{-1} \P_{\textup{tran}}^\perp F^\eps  }_{L^2(B_1;\R^2)} \to 0
\label{AR48}
\end{align}
as $\eps \to 0$.

\end{lemma}

\begin{proof}

Recall from \eqref{Inverse} that 
\begin{align*}
\mathcal{L}_{u_\eps}\begin{pmatrix}
0 \\ G_{\textup{ang}}(\varphi^\eps f)
\end{pmatrix}= \begin{pmatrix}
DG_{\textup{ang}}(\varphi^\eps f) \\ \mathcal{L}_{\textup{ang}} G_{\textup{ang}}(\varphi^\eps f)
\end{pmatrix}=\begin{pmatrix}
\Psi^\eps \\ \varphi^\eps f
\end{pmatrix} 
\end{align*}
where $\Psi_\eps=DG_{\textup{ang}}(\varphi^\eps f)$ from \eqref{AR2}. 
Hence $\begin{pmatrix}
\Psi^\eps \\ 0
\end{pmatrix}=\mathcal{L}_{u_\eps}\begin{pmatrix}
0 \\ G_{\textup{ang}}(\varphi^\eps f)
\end{pmatrix}-\begin{pmatrix}
0 \\ \varphi^\eps f
\end{pmatrix}$.
Since the projections  commute with $\mathcal{L}_{u_\eps}$ (the $|m|=1$ sector is invariant under $\mathcal{L}_{u_\eps}$),
\begin{align}
\mathcal{L}_{u_\eps}^{-1} \P^\perp_{\textup{tran}} F^\eps= \P^\perp_{\textup{tran}}\begin{pmatrix}
0 \\ G_{\textup{ang}}(\varphi^\eps f)
\end{pmatrix}- \mathcal{L}_{u_\eps}^{-1} \P^\perp_{\textup{tran}}\begin{pmatrix}
0 \\ \varphi^\eps f
\end{pmatrix}.
\label{AR47}  
\end{align}
Plugging \eqref{AR47} into \eqref{AR48}, 
\begin{align}
\jb{\P_{\textup{tran}}^\perp F^\eps, \mathcal{L}_{u_\eps}^{-1} \P_{\textup{tran}}^\perp F^\eps  }_{L^2(B_1;\R^2)}=\I_{1,\eps}-2\I_{2,\eps}+\I_{3,\eps}
\label{AR50}
\end{align}
where
\begin{align}
\I_{1,\eps}&\coloneqq \bigg\langle \P_{\textup{tran}}^\perp \begin{pmatrix}
0 \\ G_{\textup{ang}}(\varphi^\eps f)
\end{pmatrix}, \mathcal{L}_{u_\eps} \P_{\textup{tran}}^\perp    \begin{pmatrix}
0 \\ G_{\textup{ang}}(\varphi^\eps f)
\end{pmatrix}    \bigg\rangle_{L^2(B_1;\R^2)} \label{AR51}\\
\I_{2,\eps}&\coloneqq \bigg\langle \P_{\textup{tran}}^\perp \begin{pmatrix}
0 \\ \varphi^\eps f
\end{pmatrix},  \P_{\textup{tran}}^\perp    \begin{pmatrix}
0 \\ G_{\textup{ang}}(\varphi^\eps f)
\end{pmatrix}    \bigg\rangle_{L^2(B_1;\R^2)}  \label{AR52}\\
\I_{3,\eps}&\coloneqq \bigg\langle \P_{\textup{tran}}^\perp \begin{pmatrix}
0 \\ \varphi^\eps f
\end{pmatrix}, \mathcal{L}_{u_\eps}^{-1} \P_{\textup{tran}}^\perp    \begin{pmatrix}
0 \\ \varphi^\eps f
\end{pmatrix}    \bigg\rangle_{L^2(B_1;\R^2)}.
\label{AR53}
\end{align}
In the following, we show that as $\eps \to 0$
\begin{align*}
\I_{j,\eps }  \to \jb{ \P_{|m|=1} f, (-\Dl)^{-1} \P_{|m|=1} f   } 
\end{align*}
for $j=1,2,3$. This, together with \eqref{AR50}, implies $\jb{\P_{\textup{tran}}^\perp F^\eps, \mathcal{L}_{u_\eps}^{-1} \P_{\textup{tran}}^\perp F^\eps  }_{L^2(B_1;\R^2)} \to 0$ as $\eps \to 0$.

We first control the term $\I_{1,\eps}$ in \eqref{AR51}.
Recall that  $\P_{\textup{tran}}\Psi= \sum_{j=1}^2 \jb{  \Psi, E_{j,\eps}  }_{L^2(B_1;\R^2)} E_{j,\eps}$, where $\mathcal{L}_{u_\eps}E_{j,\eps}=\ld_{j,\eps} E_{j,\eps}$ and $E_{j,\eps}=\begin{pmatrix}
a_{j, \eps} \\ b_{j, \eps}
\end{pmatrix}$.  Using this, together with $\P^\perp_{\textup{tran}}=\P_{|m|=1}-\P_{\textup{tran}}$,
\begin{align*}
\I_{1,\eps}=  \jb{ \P_{|m|=1} \varphi^\eps f, G_{\textup{ang}} \P_{|m|=1} (\varphi^\eps f)   }-\sum_{j=1}^2 \ld_{j,\eps} | \jb{   G_{\textup{ang}}(\varphi^\eps f), b_{j,\eps}     }  |^2.
\end{align*}
Using Proposition~\ref{PROP:ang}, $\ld_{1,\eps}=\ld_{2,\eps}=O\big(\frac{1}{\abs{\log \eps}}\big)$, and $| \jb{   G_{\textup{ang}}(\varphi^\eps f), b_{j,\eps}     }  | \les \| b_{j,\eps} \|_{L^2} \les 1$, we have 
\begin{align}
\I_{1,\eps}=\jb{ \P_{|m|=1} f, (-\Dl)^{-1} \P_{|m|=1} f   }+O\bigg(\frac{1}{\abs{\log \eps}} \bigg)
\label{AR69}
\end{align}
as $\eps \to 0$.

We next control the term $\I_{2,\eps}$ in \eqref{AR52}. Using $\P^\perp_{\textup{tran}}=\P_{|m|=1}-\P_{\textup{tran}}$
\begin{align*}
\I_{2,\eps}=\jb{ \P_{|m|=1} \varphi^\eps f, G_{\textup{ang}} \P_{|m|=1} (\varphi^\eps f)   } -\sum_{j=1}^2   \jb{ \varphi^\eps f, b_{j,\eps}  }  \jb{ G_{\textup{ang}}(\varphi^\eps f), b_{j,\eps}  }.
\end{align*}
Recall from \eqref{AR44} that
\begin{align}
|\jb{ \varphi^\eps f, b_{j,\eps}  }|=O( \ld_{j,\eps}^{\frac 12} )=O\bigg( \frac{1}{\sqrt{\abs{\log \eps}}}\bigg).
\label{AR49} 
\end{align}
Thanks to Proposition~\ref{PROP:ang} and \eqref{AR49},
\begin{align}
\I_{2,\eps}=\jb{ \P_{|m|=1} f, (-\Dl)^{-1} \P_{|m|=1} f   }+O\bigg( \frac{1}{\sqrt{\abs{\log \eps}}}\bigg)
\label{AR70}
\end{align}
as $\eps \to 0$.

We next control the term $\I_{3,\eps}$ in \eqref{AR53}. Set
\begin{align}
\begin{pmatrix}
a^\eps \\ b^\eps 
\end{pmatrix}\coloneqq \mathcal{L}_{u_\eps}^{-1} \P_{\textup{tran}}^\perp    \begin{pmatrix}
0 \\ \varphi^\eps f \end{pmatrix}.
\label{AR54}
\end{align}
Since $\P_{\textup{tran}}^\perp \P_{|m|=1} =\P_{\textup{tran}}^\perp$, 
we may insert $\P_{|m|=1}$ in front of  $\varphi^\eps f$ in \eqref{AR54}.
From \eqref{AR53},
\begin{align}
\I_{3,\eps}=\jb{\varphi^\eps f, b^\eps}
\label{AR68} 
\end{align}
In the following, we show that $b^\eps$ converges weakly to $(-\Dl)^{-1} \P_{|m|=1}f$ as $\eps \to 0$.

Since  $\P_{\textup{tran}}^\perp=\P_{|m|=1}-\P_{\textup{tran}}  $ removes the first two small eigenvalue directions, the uniform coercivity in Proposition~\ref{PROP:spec} and \eqref{AR54} yield
\begin{align}
\| a^\eps \|_{L^2}+\| b^\eps \|_{L^2} \les \| f\|_{L^2} \les 1,
\label{AR60}
\end{align} 
uniformly in $\eps$.  From \eqref{AR54}, the first and second component equations of
$\mathcal{L}_{u_\eps}\begin{pmatrix}
a^\eps \\ b^\eps 
\end{pmatrix}= \P_{\textup{tran}}^\perp    \begin{pmatrix}
0 \\   \P_{|m|=1}  \varphi^\eps f \end{pmatrix}
$ are
\begin{align}
\mathcal{L_{\textup{rad}}}a^\eps + D b^\eps&= -\sum_{j=1}^2 \jb{ \varphi^\eps f, b_{j,\eps}}a_{j,\eps}  \label{AR55} \\
D^* a^\eps +  \mathcal{L}_{\textup{ang}} b^\eps&=\P_{|m|=1}( \varphi^\eps f)-\sum_{j=1}^2 \jb{ \varphi^\eps f, b_{j,\eps}}b_{j,\eps},
\label{AR56}
\end{align}
where we used $\P_{|m|=1}b_{j,\eps}=b_{j,\eps}$. Using the first equation \eqref{AR55}, we first show that as $\eps \to 0$, $\| a^\eps \|_{L^2(r \ge 2\dl) } \le C_\dl \eps \to 0 $ for any $\dl>0$. Introduce a smooth radial cutoff 
\begin{align*}
\chi_\dl(r)=\begin{cases}
0, \quad r \le \dl \\
1, \quad r\ge 2\dl, 
\end{cases} \qquad \textup{and} \qquad |\nb \chi_\dl| \le C_\dl.
\end{align*}
Multiplying $\mathcal{L}_{\textup{rad}} a^\eps$ by $\chi_\dl^2 a^\eps$, integrating by parts, and using  $\frac{3\rho_\eps^2-1}{\eps^2} \ge \frac{c}{\eps^2}$ away from the core $r \ge \dl$, we obtain 
\begin{align}
\jb{ \mathcal{L}_{\textup{rad}} a^\eps,  \chi_\dl^2 a^\eps   } \ge \frac{c}{\eps^2} \| \chi_\dl a^\eps \|_{L^2}^2 -C_\dl \| a^\eps \|_{L^2}^2.
\label{AR57}
\end{align}
Since $b^\eps$ in \eqref{AR54} belongs to the $|m|=1$ sector, on each Fourier mode $m=\pm 1$,  
$D b^\eps=\pm \frac{2i}{r^2}b^\eps $. This implies 
\begin{align}
|\jb{ D b^\eps, \chi_\dl^2 a^\eps    } | & \le C_\dl \| b^\eps \|_{L^2} \| \chi_\dl a^\eps \|_{L^2} \le C_\dl \| \chi_\dl a^\eps \|_{L^2} \label{AR58}\\
\Big| \sum_{j=1}^2 \jb{ \varphi^\eps f, b_{j,\eps}} \jb{a_{j,\eps}, \chi_\dl^2 a^\eps } \Big| & \le  C \| \chi_\dl a^\eps \|_{L^2},
\label{AR59}
\end{align}
where we used  \eqref{AR60}, \eqref{AR49}, and $\| a_{j,\eps}\|_{L^2} \le 1$ since $\| E_{j,\eps}\|_{L^2}=1$.  Plugging \eqref{AR57}, \eqref{AR58}, and \eqref{AR59} into \eqref{AR55},  $\frac{c}{\eps^2}  \| \chi_\dl a^\eps \|_{L^2}^2 \le C_\dl+ C_\dl \| \chi_\dl a^\eps \|_{L^2} \les  C_\dl$,
where we used \eqref{AR60}. Since $\chi_\dl=1$ on $r \ge 2 \dl$,
\begin{align}
\| a^\eps \|_{L^2(r \ge 2\dl) } \le C_\dl \eps \to 0
\label{AR61} 
\end{align}
as $\eps \to 0$. Since $a^\eps$ in \eqref{AR54} belongs to the $|m|=1$ sector, on each Fourier mode $m=\pm 1$, $D a^\eps=\pm \frac{2i}{r^2}a^\eps $.
This, together with \eqref{AR61}, implies that 
\begin{align}
\| D a^\eps \|_{L^2(r \ge 2\dl) }\le C_\dl \| a^\eps \|_{L^2(r \ge 2\dl) }  \le C_\dl \eps \to 0
\label{AR63}
\end{align}
as $\eps \to 0$ for every fixed $\dl>0$.

We now use the second equation \eqref{AR56}.
Take a test function $\zeta \in C^\infty_c(B_1 \setminus \{0\}  )$. 
Then, for sufficiently small $\dl>0, \eta>0$, $\supp \zeta \subset \{ 2 \dl<r<1-\eta \}$. Testing \eqref{AR56} against $\zeta$, we obtain 
\begin{align}
-\jb{D a^\eps, \zeta}+\jb{ b^\eps,  -\Dl \zeta}+\jb{V_\eps b^\eps, \zeta   }=\jb{\P_{|m|=1}(\varphi^\eps f), \zeta }-\sum_{j=1}^2 \jb{ \varphi^\eps f, b_{j,\eps}}  \jb{b_{j,\eps},\zeta },
\label{AR62} 
\end{align}
where
$V_\eps(r)=\frac 1{r^2}+\frac{\rho_\eps^2-1}{\eps^2}$. Recall from \eqref{Approx} that $\rho_\eps(r)=1-\frac{\eps^2}{2r^2}+O(\frac{\eps^4}{r^4})$ away from zero and the boundary, which yields $\rho_\eps^2(r)=1-\frac{\eps^2}{r^2}+O(\frac{\eps^4}{r^4}) $. Therefore, 
\begin{align}
\sup_{x \in \supp \zeta }|V_\eps |=\sup_{x \in \supp \zeta }\bigg| \frac 1{|x|^2}+\frac{\rho_\eps^2(|x|)-1}{\eps^2} \bigg| \le C_\dl \eps^2 \to 0
\label{AR64}
\end{align}
as $\eps \to 0$. By the uniform bound \eqref{AR60}, after passing to a subsequence,
\begin{align}
b^\eps   \rightharpoonup   b  \quad \textup{weakly in $L^2(B_1)$}
\label{AR65}
\end{align}
as $\eps \to 0$ for some $b \in L^2(B_1)$.
Combining \eqref{AR62}, \eqref{AR63}, \eqref{AR64}, \eqref{AR65}, and \eqref{AR49},
\begin{align*}
\jb{b, -\Dl \zeta}=\jb{ \P_{|m|=1}f, \zeta }
\end{align*}
for every $\zeta \in C^\infty_c(B_1 \setminus\{0\} )$, where  we used $\| b_{j,\eps}\|_{L^2} \le 1$ since $\| E_{j,\eps}\|_{L^2}=1$. This shows that 
\begin{align*}
-\Dl b= \P_{|m|=1}f   \qquad \textup{in $B_1 \setminus \{0\}$}
\end{align*}
in the sense of distributions.

We now use the structure of $\P_{|m|=1}$  to determine the behavior at zero. Define
\begin{align}
w\coloneqq b-(-\Dl)^{-1}\P_{|m|=1}f.
\label{AR67} 
\end{align}
Then $-\Dl w=0$ in $B_1 \setminus \{0\}$ in the sense of distribution. By elliptic regularity,  $w \in C^\infty(B_1 \setminus \{0\})$. In particular, $w$ is a classical harmonic function on the punctured disk.
Since $w$ belongs to the $|m|=1$ sector, we can write $w(r, \dr)=c_{+}(r)e^{i \dr }+c_{-}(r)e^{-i\dr}$. Substituting this representation into $-\Dl w =0$ in $B_1 \setminus \{0\}$, we have  
\begin{align*}
-c_{\pm}''(r)-\frac{1}{r}c_{\pm}'(r)+\frac{1}{r^2} c_{\pm}(r)=0, \qquad 0<r<1.
\end{align*}
The general solutions of these ODEs are $c_{\pm}(r)=A_{\pm}r+\frac{B_{\pm}}{r} 
$ for some constants $A_{\pm}, B_{\pm}$. This implies that
\begin{align*}
w(r,\dr)=\bigg(A_{+}r+\frac{B_{+}}{r} \bigg) e^{ i \dr} +\bigg(A_{-}r+\frac{B_{-}}{r} \bigg)e^{-i \dr}, \qquad 0<r<1.
\end{align*}
Recall from \eqref{AR65} that $b \in L^2(B_1)$ and also $(-\Dl)^{-1} \P_{|m|=1}f \in L^2(B_1)$. Hence $w=b-(-\Dl)^{-1}\P_{|m|=1}f \in L^2(B_1)$. But, since $\frac 1r \notin L^2(B_1)$, we must have $B_{\pm}=0$.
Hence, 
\begin{align*}
w(r,\dr)=A_{+}re^{i\dr}+A_{-}re^{-i \dr},
\end{align*}
so the singularity at $0$ is removable. Moreover, under the Dirichlet boundary condition, $w(1,\dr)=0$ since both $b$ and $(-\Dl)^{-1} \P_{|m|=1}f$ vanish on $r=1$;
see \eqref{HG7} for the argument showing that the weak limit $b$ inherits the zero boundary trace from  $b^\eps|_{\partial B_1}=0$. Hence $A_{+}=A_{-}=0$. This implies that $w=0$ in $B_1$. Therefore, by \eqref{AR67}, we obtain 
\begin{align}
b=(-\Dl)^{-1}\P_{|m|=1}f \qquad \textup{in $B_1$}
\label{AR66} 
\end{align}
By \eqref{AR66}, since the limit in \eqref{AR65} is uniquely characterized as
$b=(-\Dl)^{-1}\P_{|m|=1}f$, every subsequence admits a further subsequence converging weakly to the same limit. Hence the whole family $b^\eps$ converges weakly to $(-\Dl)^{-1}\P_{|m|=1}f$ in $L^2(B_1)$. Hence, from \eqref{AR68},
\begin{align}
\I_{3,\eps}=\jb{\varphi^\eps f, b^\eps} \to \jb{f, (-\Dl)^{-1}\P_{|m|=1}f }
\label{AR71}
\end{align}
as $\eps \to 0$. Since $(-\Dl)^{-1}\P_{|m|=1}f$ belongs to the $|m|=1$ sector, 
\begin{align*}
\jb{f, (-\Dl)^{-1}\P_{|m|=1}f }=\jb{\P_{|m|=1} f, (-\Dl)^{-1}\P_{|m|=1}f }.
\end{align*}
It remains to show that the weak limit $b$ has zero trace on $\partial B_1$, since, in general, weak convergence  in $L^2$ does not preserve boundary traces. We perform the same energy estimate as in \eqref{AR62}.
Let $\chi$ be a smooth radial cutoff such that $\chi=0$ on $r \le \frac 12$ and $\chi=1$ on $r \ge \frac 34$. On $\supp \chi$, the potential $\frac 1{r^2}+\frac{\rho_\eps^2-1}{\eps^2}$ is uniformly bounded by \eqref{approx}. Also, since $a^\eps$ belongs to the $|m|=1$ sector, $\| D^* a^\eps \|_{L^2(\supp \chi)} \les \| a^\eps \|_{L^2}$. Testing \eqref{AR56} against $\chi^2 b^\eps$ as in \eqref{AR62} and using \eqref{AR60} therefore yields
\begin{align}
\sup_{\eps >0}\| \chi b^\eps \|_{H^1}<\infty. 
\label{HG7} 
\end{align}
Hence, after passing to a further subsequence, $\chi b^\eps \rightharpoonup \chi b $ weakly in $H^1$. Since the trace operator $\textup{Tr}:H^1(B_1)  \to H^{\frac 12}(\partial B_1)$ is continuous, $\textup{Tr}(\chi b^\eps) \rightharpoonup \textup{Tr}(\chi b)$ in $H^{\frac 12}(\partial B_1)$. Since $\textup{Tr}(\chi b^\eps)=\chi|_{\partial B_1}\textup{Tr}(b^\eps)=0$, $0=\textup{Tr}(\chi b)= \textup{Tr}( b)$, that is, $b|_{\partial B_1}=0$.

Combining \eqref{AR50}, \eqref{AR69}, \eqref{AR70},  and \eqref{AR71}, we complete the proof. 
\end{proof}

We are now ready to conclude this subsection by proving Proposition~\ref{PROP:G22}.

\begin{proof}[Proof of Proposition~\ref{PROP:G22}]
From \eqref{AR72} and \eqref{AR14},
\begin{align*}
&\jb{  f\varphi^{\eps }, G_{ \textup{22}      }(f \varphi^{\eps })     }\\
&=
\jb{\varphi^\eps f, G_{\textup{ang}}\varphi^\eps f }+\jb{ \P_{|m|=1}\Psi^\eps, G_{11} \P_{|m|=1}\Psi^\eps     }+ \jb{ \P_{|m| \ge 2}\Psi^\eps, G_{11} \P_{|m| \ge 2}\Psi^\eps     }.
\end{align*}
Using \eqref{AR37}, \eqref{AR73}, Propositions~\ref{PROP:ang} and~\ref{PROP:tranconv}, and Lemmas~\ref{LEM:m1perp} and~\ref{LEM:mge2},
\begin{align*}
\jb{  f\varphi^{\eps }, G_{ \textup{22}      }(f \varphi^{\eps })     } \too  \jb{f, (-\Dl)^{-1}f }+\frac{1}{2\pi}\sum_{j=1}^2|\jb{f,q_j}|^2.
\end{align*}
This completes the proof. 
\end{proof}

\section{Nonlinear stability of the vortex}\label{SUBSEC:vortexgeometry}


In this section, we make finer use of the geometry of the degree-one vortex, in particular the radial-angular decomposition and the spectral properties of $\mathcal{L}_{u_\eps}$, to establish the nonlinear stability of the vortex in Lemmas~\ref{LEM:nonlinsta} and~\ref{LEM:Qenergygap}. These estimates will play a crucial role in controlling the Gibbs density in the next section. As mentioned in the introduction, they may also be of independent interest from the viewpoint of PDE and the calculus of variations.

To prove the nonlinear stability of the vortex, we first establish the following $H^1$-coercivity estimate. This estimate will also play an important role in deriving moment bounds for the Gaussian fluctuation field and in controlling the $\eps$-dependent blow-up of the covariance in Subsection~\ref{SUBSEC:reduction}.

\begin{lemma}\label{LEM:coercivity}
Let $\P_{|m| \neq 1}$ denote the Fourier projection onto the modes $m \neq \pm 1$ as in \eqref{AR3}. Then\footnote{Here and below, unless otherwise specified, the inner product is understood to be taken in $L^2(B_1;\R^2)$.}
\begin{equ}[e:coercLog]
\jb{ \P_{|m| \neq 1}g, \mathcal{L}_{u_\eps} \P_{|m| \neq 1}g   } \ges \frac{1}{\abs{\log \eps}^2} \| \P_{|m| \neq 1 } g\|_{H^1}^2.
\end{equ}
\end{lemma}

\begin{remark} 
Using $\mathcal{L}_{u_\eps}=-\Dl+B_{u_\eps}$ with $B_{u_\eps} \ge -\eps^{-2} \Id_{2\times 2}$ or \eqref{WE4}, we can obtain 
\begin{align}
\jb{g, \mathcal{L}_{u_\eps} g } \ges \frac{\eps^2}{\abs{\log \eps}} \| g\|_{H^1}^2 \qquad \textup{or} \qquad \jb{g, \mathcal{L}_{u_\eps} g } \ges \frac{1}{\abs{\log \eps}} \| w_\eps g\|_{H^1}^2,
\label{BR0} 
\end{align}
where $w_\eps(x)=\sqrt{\eps^2+|x|^2}$ is the weight introduced in \eqref{weight} to control the vortex-core growth of order $\eps^{-1}$; see Remark~\ref{REM:weight}. As explained in Remark~\ref{REM:weight} and \eqref{CB0}, the $\eps^{-1}$ peak near the vortex core is reflected in the translation tangent fields $\tau_{j,\eps}$ in \eqref{AR20}, which lie in the Fourier sector $|m|=1$. Thus, after removing the $|m|=1$ sector, one expects an improved coercivity estimate without the $\eps$-loss and the weight $w_\eps$ appearing in \eqref{BR0}.
\end{remark}

\begin{proof}
As in \eqref{AR4} and \eqref{CB5}, the restriction of $\mathcal{L}_{u_\eps}$ to the $m$-th Fourier sector can be written as follows. For $h_m=(a_m(r), b_m(r))e^{im \dr}$, we have
\begin{align}
\jb{h_m, \mathcal{L}_{u_\eps} h_m }=\jb{a_m, \mathcal{L}_{\textup{rad}}^0 a_m }+\jb{b_m, \mathcal{L}_{\textup{ang}}^0 b_m }+ \int \frac 1{r^2} (\cj a_m, \cj b_m) 
\begin{pmatrix}
m^2  &  2im  \\
-2im &    m^2
\end{pmatrix} 
\begin{pmatrix}
a_m \\ b_m
\end{pmatrix}dx,
\label{CB6} 
\end{align}
where $\mathcal{L}_{\textup{rad}}^0=-\partial_r^2 -\frac 1r \partial_r + \frac 1{r^2}+\frac{3\rho_\eps^2-1}{\eps^2}$ and $\mathcal{L}_{\textup{ang}}^0=-\partial_r^2 -\frac 1r \partial_r + \frac 1{r^2}+\frac{\rho_\eps^2-1}{\eps^2}$. 
For the $m=0$ block with $h_0(r)=(a_0(r), b_0(r))$,
\begin{align}
\jb{h_0, \mathcal{L}_{u_\eps} h_0 }=\jb{a_0, \mathcal{L}_{\textup{rad}}^0 a_0 }+\jb{b_0, \mathcal{L}_{\textup{ang}}^0 b_0 }.
\label{CB10} 
\end{align}
Furthermore, the $H^1$ norm of a radial function is given by
\begin{align}
\| \nb h_0 \|_{L^2}^2=2\pi \int_0^1 \Big( |a_0'|^2+ \frac{|a_0|^2}{r^2} +|b_0'|^2+\frac{|b_0|^2}{r^2}  \Big) r dr.
\label{CB8}
\end{align}
In order to obtain the bound \eqref{e:coercLog}, it then remains to show that
\begin{align}
\int_0^1  \Big(|a_0'|^2 +\frac{|a_0|^2}{r^2} \Big)r dr \les \jb{a_0, \mathcal{L}^0_{\textup{rad}} a_0 }, \qquad \int_0^1  \Big(|b_0'|^2 +\frac{|b_0|^2}{r^2} \Big)r dr \les \abs{\log \eps}^2 \jb{b_0, \mathcal{L}^0_{\textup{ang}} b_0 }, 
\label{CB9}
\end{align}
which will be proven below. Combining \eqref{CB8}, \eqref{CB9} and \eqref{CB10} then yields 
\begin{align}
\| \nb h_0\|_{L^2}^2 \les \abs{\log \eps}^2 \jb{h_0, \mathcal{L}_{u_\eps}h_0}\;,
\label{CB7} 
\end{align}
which proves the bound for the $m=0$ sector. 

Before proving \eqref{CB9}, we first complete the proof for the case $|m| \ge 2$ using the result \eqref{CB9}. 
Taking $h_m=(a_m(r), b_m(r))e^{im \dr}$, we have
\begin{align*}
&\| \nb h_m \|_{L^2}^2\\
&=2\pi \int_0^1 \Big( |a_m'|^2+ \frac{|a_m|^2}{r^2} +|b_m'|^2+\frac{|b_m|^2}{r^2}  \Big) r dr+ \int \frac 1{r^2} (\cj a_m, \cj b_m) 
\begin{pmatrix}
m^2  &  2im  \\
-2im &    m^2
\end{pmatrix} 
\begin{pmatrix}
a_m \\ b_m
\end{pmatrix}dx.
\end{align*}
Since the $2\times 2$ Hermitian matrix appearing in the second term has eigenvalues $m^2 \pm 2|m|$, it is positive 
semidefinite whenever $|m|\ge 2$. Hence, combining this with \eqref{CB9} and \eqref{CB6}, we obtain, for $|m|\ge 2$,
\begin{align*}
\| \nb h_m \|_{L^2}^2 &\les \abs{\log \eps}^2\big( \jb{a_m, \mathcal{L}_{\textup{rad}}^0 a_m }+\jb{b_m, \mathcal{L}_{\textup{ang}}^0 b_m } \big)+\int \frac 1{r^2} (\cj a_m, \cj b_m) 
\begin{pmatrix}
m^2  &  2im  \\
-2im &    m^2
\end{pmatrix} 
\begin{pmatrix}
a_m \\ b_m
\end{pmatrix}dx\\
&\les \abs{\log \eps}^2  \jb{h_m, \mathcal{L}_{u_\eps} h_m }\;,
\end{align*}
which completes the proof of \eqref{e:coercLog}, so it remains to prove \eqref{CB9}. 

Since $\mathcal{L}_{\textup{rad}}^0=-\partial_r^2 -\frac 1r \partial_r + \frac 1{r^2}+\frac{3\rho_\eps^2-1}{\eps^2}$ and $\frac 1{r^2}+\frac{3\rho_\eps^2-1}{\eps^2} \ge \frac 1{2r^2} $ by Lemma~\ref{LEM:pcon},
\begin{align*}
\jb{a_0, \mathcal{L}^0_{\textup{rad}} a_0 } \ge \int_0^1  \Big(|a_0'|^2 +\frac{|a_0|^2}{2r^2} \Big)r dr\;,
\end{align*}
implying the first bound in \eqref{CB9}.
Regarding the second bound, the ground-state transform of Lemma~\ref{LEM:Gtransform} with $z(r)\coloneqq \frac{b_0(r)}{\rho_\eps(r)}$, $0<r\le 1$, yields\footnote{The following argument is first carried out for $ b_0\in C_c^\infty((0,1))$ and then extended to the quadratic form domain by density. See also Lemma~\ref{LEM:massgap2}.}
\begin{equ}
\jb{b_0, \mathcal{L}^0_{\textup{ang}} b_0 }=2\pi \int_0^1 \rho_\eps(r)^2 |z'(r)|^2 r dr,
\label{CB13}
\end{equ}
where $z(1)=0$ since $b_0(1)=0$ and $\rho_\eps(1)=1$.
Since $z(1)=0$, as in \eqref{JP2} and \eqref{JP3},  applying the weighted Hardy inequality\footnote{This follows directly from $z(r)=-\int_r^1 z'(s)ds$ and the weighted Cauchy-Schwarz inequality.} with positive weights $u$ and $v$ yields  
\begin{align*}
\int_0^1 |z(r)|^2 u(r) dr \les B \int_0^1 |z'(r)|^2 v(r)dr,
\end{align*}
where $B\coloneqq \sup_{0<t<1}\big( \int_0^t u(r) dr \big) \big(\int_t^1 \frac{dr}{v(r)} \big) <\infty$. With the weights $u(r)= \frac{\rho_\eps(r)^2}{r} $ and $v(r)=r\rho_\eps(r)^2$,
\begin{align}
\int_0^1    \frac{\rho_\eps(r)^2 }{r} |z(r)|^2 dr \les \abs{\log \eps}^2 \int_0^1 \rho_\eps(r)^2 |z'(r)|^2 r dr,
\label{CB12}  
\end{align}
where $B_\eps=\sup_{0<t<1}\big( \int_0^t \frac{\rho_\eps(r)^2}{r} dr \big) \big(\int_t^1 \frac{dr}{r \rho_\eps(r)^2} \big) \les \abs{\log \eps}^2$.
Here $B_\eps \les \abs{\log \eps}^2$ follows from the vortex-profile estimates
$\rho_\eps(r ) \sim \frac r\eps $ for $r \les \eps$ and $\rho_\eps(r) \sim 1$ for $r \gg \eps$. Combining $b_0=\rho_\eps z$, \eqref{CB12}, and \eqref{CB13} gives 
\begin{align}
\int_0^1 \frac{ |b_0(r)|^2 }{r^2} r dr =\int_0^1 \frac{\rho_\eps(r)^2 }{r}|z(r)|^2 dr \les \abs{\log \eps}^2 \jb{b_0, \mathcal{L}_{\textup{ang}}^0 b_0 }.
\label{CB17}
\end{align}
We now control the part $\int_0^1 |b_0'|^2 rdr$ in \eqref{CB9}. Since $b_0'=\rho_\eps' z+ \rho_\eps z'$, 
\begin{align}
\int_0^1 |b_0'(r)|^2 r dr \les \int _0^1  (\rho_\eps'(r))^2 |z(r)|^2 r dr+ \int_0^1 \rho_\eps(r)^2 |z'(r)|^2 rdr.
\label{CB14} 
\end{align}
Using $\rho_\eps'(r) \les \frac{\rho_\eps(r)}{r}$ as in \eqref{CB18}, which implies $(\rho_\eps')^2 r \les \frac{\rho_\eps^2}{r}$, we obtain 
\begin{align}
\int _0^1  (\rho_\eps'(r))^2 |z(r)|^2 r dr \les \int_0^1 \frac{\rho_\eps(r)^2}{r}|z(r)|^2 dr  \les \abs{\log \eps}^2 \int_0^1 \rho_\eps(r)^2 |z'(r)|^2 r dr,
\label{CB15}
\end{align}
where in the last line we used \eqref{CB12}. Combining \eqref{CB14}, \eqref{CB15}, and \eqref{CB13} yields
\begin{align}
\int_0^1 |b_0'(r)|^2 r dr \les \abs{\log \eps}^2 \jb{b_0, \mathcal{L}_{\textup{ang}}^0 b_0 }.
\label{CB16}
\end{align} 
By \eqref{CB17} and \eqref{CB16}, we complete the proof of \eqref{CB9}. 
\end{proof}

In the following lemma, we establish a nonlinear stability for the vortex $u_\eps$ in the $H^{-\eta}$ topology. Since  $\nb  E_\eps(u_\eps)=0$ and $\nb^2 E_\eps(u_\eps)=\mathcal{L}_{u_\eps}$,  the Taylor expansion of $E_\eps$ at $u_\eps$ gives
\begin{align}
E_\eps(u_\eps+h)-E_\eps(u_\eps)&=\frac 12 \jb{h, \mathcal{L}_{u_\eps } h   }+\frac 1{\eps^2} \int u_\eps \cdot |h|^2h dx+\frac 1{4\eps^2} \int |h|^4 dx.
\label{SC1}
\end{align}
The only non-coercive contribution is the cubic term $\int u_\eps \cdot |h|^2h dx$, which has no definite sign. The key point is, when $h$ is sufficiently small in $H^{-\eta}$, this cubic term can be treated perturbatively and absorbed by the positive quadratic and quartic terms. This yields the following local nonlinear stability estimate.
\begin{lemma}\label{LEM:nonlinsta}
Let $0<\eta \ll 1 $. Fix $c=c_\eta>0$ sufficiently small and set  
\begin{align}
\dl_\eps=c \cdot \eps^{2+4\eta} \abs{\log \eps}^{-2} 
\label{JA1} 
\end{align}
Then there exists $\eps_0>0$ such that if $h \in H^1$ satisfies   $\| h \|_{H^{-\eta}}\le  \dl_\eps$, then
\begin{align}
E_\eps(u_\eps+h)-E_\eps(u_\eps) \ge \frac 14 \jb{h, \mathcal{L}_{u_\eps}h }+\frac{1}{4\eps^2}\| h\|_{L^4}^4
\label{SC0} 
\end{align}
for every $0<\eps<\eps_0$.
\end{lemma}

\begin{remark} 
Known nonlinear stability results in \cite{GPS22} for the degree-one vortex are formulated in the $H^1$-topology, which is too strong for our Gaussian measure setting, where the fluctuation fields have regularity below $L^2$. Lemma~\ref{LEM:nonlinsta} provides instead a nonlinear stability in $H^{-\eta}$, on the quantified scale $\dl_\eps$ for which the cubic term is perturbative.

The power $\eps^2$ in the localization scale $\dl_\eps$ of Lemma~\ref{LEM:nonlinsta} is essentially optimal for an estimate of the form \eqref{SC0}. Indeed, consider $h=\mathcal{V}_\xi^\eps-u_\eps$, where $\mathcal{V}_\xi^\eps$ is defined in \eqref{vortexxi}, with $\eps^2 \ll |\xi| \ll \eps$. This example  shows that the nonlinear coercivity estimate \eqref{SC0} cannot hold if the localization radius satisfies $\dl_\eps \gg \eps^2$.
\end{remark}

\begin{proof}
In order to prove \eqref{SC0}, we exploit the smallness of $h$ in $H^{-\eta}$ to treat the non-sign-definite cubic term $\frac 1{\eps^2} \int u_\eps \cdot |h|^2h dx$ in \eqref{SC1} as a perturbation. In the following, we prove 
\begin{align}
\bigg| \frac 1{\eps^2} \int u_\eps  \cdot h |h|^2 dx \bigg| \le \frac 18  \jb{h, \mathcal{L}_{u_\eps } h   }
\label{SC2}
\end{align}
under $\| h \|_{H^{-\eta}} \le \dl_\eps$. Then, combining \eqref{SC1} and \eqref{SC2}, we prove Lemma~\ref{LEM:nonlinsta}. It remains to prove \eqref{SC2}.

To exploit the symmetry of the centered vortex $u_\eps$, we decompose $h$ into its even and odd parts with respect to the reflection $x \mapsto -x$. Namely, write
\begin{align*}
h=h_{\textup{even}}+h_{\textup{odd}},
\end{align*}
where
\begin{align*}
h_{\textup{even}}(x)=\frac{h(x)+h(-x)}{2}, \qquad  h_{\textup{odd}}(x)=\frac{h(x)-h(-x)}{2}.
\end{align*}
Then $h_{\textup{even}}(-x)=h_{\textup{even}}(x)$ and $h_{\textup{odd}}(-x)=-h_{\textup{odd}}(x)$. Since $u_\eps(-x)=-u_\eps(x)$, both $|u_\eps|^2$ and $u_\eps \otimes u_\eps$ are even. Hence $\mathcal{L}_{u_\eps}$ 
\begin{align*}
\mathcal{L}_{u_\eps}=-\Dl -\frac{1}{\eps^2} (1-|u_\eps|^2) \Id_{2\times 2}+\frac{2}{\eps^2}(u_\eps \otimes u_\eps )
\end{align*}
does not mix the even and odd parts. In other words, $\mathcal{L}_{u_\eps} h_{\textup{even}}$ is even and $\mathcal{L}_{u_\eps} h_{\textup{odd}}$ is odd. Consequently, 
\begin{align}
\jb{h, \mathcal{L}_{u_\eps} h}=\jb{ h_{\textup{even}}, \mathcal{L}_{u_\eps} h_{\textup{even}} } +\jb{ h_{\textup{odd}}, \mathcal{L}_{u_\eps} h_{\textup{odd}} },
\label{SC7}
\end{align}
where the mixed terms vanish by symmetry  $\jb{ h_{\textup{even}}, \mathcal{L}_{u_\eps} h_{\textup{odd}} }=\jb{ h_{\textup{odd}}, \mathcal{L}_{u_\eps} h_{\textup{even}} }=0 $. Moreover, since the symmetry $x \mapsto -x $ preserves $B_1$ and commutes with the Dirichlet Laplacian $-\Dl$, we have 
\begin{align}
\| h_{\textup{even}} \|_{H^{-\eta}}, \| h_{\textup{odd}} \|_{H^{-\eta}} \le \| h\|_{H^{-\eta}}.
\label{SC8}
\end{align}
The key advantage of the odd component is that it contains no $|m|=1$ Fourier modes. Indeed, writing $h_{\textup{odd}}$ in radial-angular coordinates in \eqref{PRO1} as
\begin{align*}
h_{\textup{odd}}(r,\dr)=a_{\textup{odd}}(r,\dr) 
\mathbf{e}_{\textup{rad}}^{u_\eps}(\dr)+b_{\textup{odd}}(r,\dr) 
\mathbf{e}_{\textup{ang}}^{u_\eps}(\dr),
\end{align*}
we have 
\begin{align*}
\mathbf{e}_{\textup{rad}}^{u_\eps}(\dr+\pi)=-\mathbf{e}_{\textup{rad}}^{u_\eps}(\dr), \qquad \mathbf{e}_{\textup{ang}}^{u_\eps}(\dr+\pi)=-\mathbf{e}_{\textup{ang}}^{u_\eps}(\dr).
\end{align*}
Since $h_{\textup{odd}}(-x)=-h_{\textup{odd}}(x)$, the two minus signs cancel, yielding 
\begin{align*}
a_{\textup{odd}}(r,\dr+\pi)=a_{\textup{odd}}(r,\dr), \qquad b_{\textup{odd}}(r,\dr+\pi)=b_{\textup{odd}}(r,\dr).
\end{align*}
Thus, $a_{\textup{odd}}$ and $b_{\textup{odd}}$ are $\pi$-periodic in $\dr$, and hence their Fourier expansions contain only even modes $m \in 2\Z$. In particular,
$\P_{|m|=1} h_{\textup{odd}}=0$, where $\P_{|m|=1}$ denotes the projection onto the Fourier modes $\pm 1$.
We can therefore apply Lemma~\ref{LEM:coercivity} directly to $h_{\textup{odd}}$ to obtain 
\begin{align}
\| h_{\textup{odd}} \|_{H^1}^2 \les \abs{\log \eps}^2 \jb{ h_{\textup{odd}},  \mathcal{L}_{u_\eps} h_{\textup{odd}}  }.
\label{SC5}
\end{align}
Regarding the even part $h_{\textup{even}}$, from Proposition~\ref{PROP:spec}, Lemma~\ref{LEM:eigenvalue}, and \eqref{BR0},
\begin{align*}
\| h_{\textup{even}} \|_{L^2} &\les \abs{\log \eps}^{\frac 12}\jb{ h_{\textup{even}},  \mathcal{L}_{u_\eps} h_{\textup{even}}  }^{\frac 12}\\
 \| h_{\textup{even}} \|_{H^1} &\les \eps^{-1} \abs{\log \eps}^{\frac 12}\jb{ h_{\textup{even}},  \mathcal{L}_{u_\eps} h_{\textup{even}}  }^{\frac 12}. 
\end{align*}
Since $0<2\eta<1$, Sobolev interpolation gives 
\begin{align}
\| h_{\textup{even}} \|_{H^{2\eta}} \les \| h_{\textup{even}} \|_{L^2}^{1-2\eta} \| h_{\textup{even}} \|_{H^1}^{2\eta} \les \eps^{-2\eta} \abs{\log \eps}^{\frac 12} \jb{h, \mathcal{L}_{u_\eps}h}^{\frac 12}.
\label{SC6}
\end{align}
We now exploit the even/odd decomposition in the cubic term. Since $u_\eps$ is odd, we have that $u_\eps \cdot h_{\textup{even}}$ is odd, $u_\eps \cdot h_{\textup{odd}}$ is even, and $|h_{\textup{even}}|^2, |h_{\textup{odd}}|^2$ are even. The odd terms vanish upon integration over the symmetric domain $B_1$. Thus, by cancellation,
\begin{align}
\int u_\eps \cdot h |h|^2 dx&=\int (u_\eps \cdot h_{\textup{odd}}) |h_{\textup{even}}|^2dx  +\int (u_\eps \cdot h_{\textup{odd}}) |h_{\textup{odd}}|^2dx   +2 \int (u_\eps \cdot h_{\textup{even}} ) (h_{\textup{even}} \cdot h_{\textup{odd}})dx.
\label{SC3} 
\end{align}
In particular, every non-vanishing contribution contains at least one factor of $h_{\textup{odd}}$. Before estimating the three terms above, we record the multiplication estimates. For the vortex profile $u_\eps$, we have $\| u_\eps \|_{L^\infty} \le 1$ and $\| \nb u_\eps \|_{L^\infty} \les \eps^{-1} $. Since $0<2\eta<1$,  interpolation yields\footnote{Here and below, $C^{2\eta}=C^{2\eta}(\cj B_1)$ denotes the usual H\"older space, not the Dirichlet spectral Besov space.}
\begin{align*}
\| u_\eps \|_{C^{2\eta}} \les \| u_\eps \|_{L^\infty}^{1-2\eta}  \| \nb u_\eps \|_{L^\infty}^{2\eta} \les \eps^{-2\eta}.
\end{align*}
Also, using $\| fg \|_{H^{\eta}} \les \| f\|_{H^{2\eta}} \|g \|_{H^1}$ and the fact that  multiplication by a $C^{2\eta}$ function is bounded on $H^{\eta}$, 
\begin{align}
\| u_\eps fg \|_{H^{\eta}} \les \eps^{-2\eta} \| f\|_{H^{2\eta}} \| g\|_{H^1}.
\label{SC4}
\end{align}
We now estimate the three terms in \eqref{SC3} by $H^{-\eta}$ and $H^{\eta}$ duality. Using \eqref{SC4}, \eqref{SC5}, and \eqref{SC6} together with \eqref{SC7} and \eqref{SC8},
\begin{align}
\bigg| \int (u_\eps \cdot h_{\textup{odd}}) |h_{\textup{even}}|^2dx \bigg| &\les \| h_{\textup{even}} \|_{H^{-\eta}} \| u_\eps h_{\textup{odd}} h_{\textup{even}} \|_{H^{\eta}} \notag \\
&\les \eps^{-2\eta} \| h\|_{H^{-\eta}}  \| h_{\textup{even}} \|_{H^{2\eta}} \| h_{\textup{odd}} \|_{H^1} \notag \\
&\les \eps^{-4\eta} \abs{\log \eps}^{\frac 32} \| h\|_{H^{-\eta}} \jb{h, \mathcal{L}_{u_\eps}h }.
\label{SC9} 
\end{align} 
Proceeding in the same way, we obtain
\begin{align}
\bigg| \int (u_\eps \cdot h_{\textup{odd}}) |h_{\textup{odd}}|^2dx \bigg| &\les  \eps^{-4\eta} \abs{\log \eps}^{2} \| h\|_{H^{-\eta}} \jb{h, \mathcal{L}_{u_\eps}h }  \notag \\
\bigg| \int (u_\eps \cdot h_{\textup{even}} ) (h_{\textup{even}} \cdot h_{\textup{odd}})dx \bigg| &\les \eps^{-4\eta} \abs{\log \eps}^{\frac 32} \| h\|_{H^{-\eta}} \jb{h, \mathcal{L}_{u_\eps}h }.
\label{SC10}
\end{align}
Combining \eqref{SC3}, \eqref{SC9}, and \eqref{SC10}, 
\begin{align*}
\bigg| \frac 1{\eps^2} \int u_\eps  \cdot h |h|^2 dx \bigg| \les \eps^{-2-4\eta}\abs{\log \eps}^2 \| h \|_{H^{-\eta}} \jb{h, \mathcal{L}_{u_\eps } h   }  \le \frac 18 \jb{h, \mathcal{L}_{u_\eps } h   },
\end{align*}
where we used $\| h\|_{H^{-\eta}} \le \dl_\eps$. This completes the proof of \eqref{SC2}.
\end{proof}

The following lemma provides a quantitative form of stability of the degree-one vortex. 
\begin{lemma}\label{LEM:Qenergygap}
Let $0<\eta \ll 1$ and let $\dl_\eps$ be as in Lemma~\ref{LEM:nonlinsta}. There exist $\eps_0>0$ and $c_0>0$ such that if $h \in H^1$ satisfies   $\| h \|_{H^{-\eta}} \ge  \dl_\eps$, then
\begin{align*}
E_\eps(u_\eps+h)-E_\eps(u_\eps) \ge c_0 \dl_\eps^2
\end{align*}
for every $0<\eps<\eps_0$.
\end{lemma}

\begin{remark} 
In contrast to a qualitative stability statement in Lemma~\ref{LEM:STABILITY}, Lemma~\ref{LEM:Qenergygap} gives a quantitative energy cost for moving away from the degree-one vortex $u_\eps$: a deviation of size at least $\dl_\eps$ in $H^{-\eta}$ incurs an energy cost of at least order $\dl_\eps^2$. 
\end{remark}


\begin{proof}
We first establish the linear stability \eqref{SC16}  in $H^{-\eta}$.
Using Lemma~\ref{LEM:approx} together with $\| \tau_{j,\eps}\|_{L^2}^2=\pi \abs{\log \eps}+O(1)$ in \eqref{AR24} and $\| f\|_{H^{-\eta}} \les \| f\|_{L^2}$, we obtain 
\begin{align}
\bigg\|  E_{j,\eps}^{*} -\frac{ \tau_{j,\eps}  }{\| \tau_{j,\eps} \|_{L^2}}    \bigg\|_{H^{-\eta}}=o(\abs{\log \eps}^{-\frac 12}),
\label{SC11}
\end{align}
where $E_{j,\eps}^{*}$, $j=1,2$ are the $L^2$-normalized translation eigenfunctions corresponding to the eigenvalues $\ld_{1,\eps}=\ld_{2,\eps}=\frac{2}{\abs{\log \eps}}(1+o_\eps(1))$ in Lemma~\ref{LEM:eigenvalue}. 
Recall from \eqref{CB0} that $| \tau_{j,\eps}(x) | \les (\eps^2+|x|^2)^{-\frac 12}$. 
Choose $p<2$ sufficiently close to $2$ so that $L^p \hookrightarrow H^{-\eta}$. Then
\begin{align}
\| \tau_{j,\eps} \|_{H^{-\eta}} \les \| \tau_{j,\eps} \|_{L^p} \les \bigg( \int_0^1 (\eps^2+r^2)^{-p/2}   rdr  \bigg)^{\frac 1p} \les 1
\label{SC12}
\end{align}
since $p<2$. Hence, combining \eqref{SC11}, \eqref{SC12}, and $\| \tau_{j,\eps}\|_{L^2}^2 \sim \pi \abs{\log \eps}$ yields 
\begin{align}
\| E_{j,\eps}^{*} \|_{H^{-\eta}} \le \bigg\|  \frac{\tau_{j,\eps}}{\| \tau_{j,\eps} \|_{L^2} }  \bigg\|_{H^{-\eta }}+
\bigg\|  E_{j,\eps}^{*} -\frac{ \tau_{j,\eps}  }{\| \tau_{j,\eps} \|_{L^2}}    \bigg\|_{H^{-\eta}} \les \abs{\log \eps}^{-\frac 12}.
\label{SC13}
\end{align}
Recall from \eqref{AR73} that $\P_{\textup{tran}}$ is the projection onto the span of the two lowest eigenfunctions. Thus, $h=\P_{\textup{tran}}h +(\Id-\P_{\textup{tran}})h$ and $\P_{\textup{tran}}h= \sum_{j=1}^2 \jb{h, E_{j,\eps}^{*} }E_{j,\eps}^{*}$.
Regarding the translation-orthogonal part, Proposition~\ref{PROP:spec} gives 
\begin{align}
\| (\Id-\P_{\textup{tran}})h \|_{H^{-\eta}}^2 \le \| (\Id-\P_{\textup{tran}})h \|_{L^2 }^2 \les \jb{ (\Id-\P_{\textup{tran}})h, \mathcal{L}_{u_\eps} (\Id-\P_{\textup{tran}})h        }.  
\label{SC14}
\end{align}
Using \eqref{SC13}, we have $\| \P_{\textup{tran}}h \|_{H^{-\eta}} \les \sum_{j=1}^2 |\jb{h, E_{j,\eps}^{*} }| \abs{\log \eps}^{-\frac 12} $. This, together with Cauchy–Schwarz, gives  
\begin{align}
\| \P_{\textup{tran}}h \|_{H^{-\eta}}^2 \les \abs{\log \eps}^{-1} \sum_{j=1}^2 |\jb{h, E_{j,\eps}^{*} }|^2 \les  \sum_{j=1}^2 \ld_{j,\eps} |\jb{h, E_{j,\eps}^{*} }|^2=\jb{\P_{\textup{tran}}h, \mathcal{L}_{u_\eps}  \P_{\textup{tran}}h },
\label{SC15}
\end{align}
where we used $\ld_{1,\eps}=\ld_{2,\eps}=\frac{2}{\abs{\log \eps}}(1+o_\eps(1))$ in Lemma~\ref{LEM:eigenvalue}. Combining \eqref{SC14} and \eqref{SC15} yields 
\begin{align}
 \jb{h, \mathcal{L}_{u_\eps}  h} \ges \| h\|_{H^{-\eta}}^2.
\label{SC16} 
\end{align}
Hence, we obtain uniform coercivity in $H^{-\eta}$, with no $\abs{\log \eps}$ loss\footnote{The crude estimate based solely on Proposition~\ref{PROP:spec} incurs a
$\abs{\log \eps}$ loss. Here, we refine this estimate using Lemmas~\ref{LEM:approx} and~\ref{LEM:eigenvalue}.}.

We next consider the following constrained minimization problem:
\begin{align}
\inf_{\substack{h \in H^1 \\ \| h\|_{H^{-\eta}    } \ge \dl_\eps  }} \big( E_\eps(u_\eps+h )-E_\eps(u_\eps) \big).
\label{SC17} 
\end{align}
Choose a minimizing sequence $\{h_n\}_{n \ge 1}$ for \eqref{SC17}, so that 
\begin{align*}
\| h_n \|_{H^{-\eta}} \ge \dl_\eps, \qquad  E_\eps(u_\eps+h_n)-E_\eps(u_\eps) \too \inf_{\substack{h \in H^1 \\ \| h\|_{H^{-\eta}    } \ge \dl_\eps  }} \big( E_\eps(u_\eps+h )-E_\eps(u_\eps) \big).
\end{align*}
Since $\{h_n\}_{n \ge 1}$ is a minimizing sequence, $E_\eps(u_\eps+h_n)$ is uniformly bounded in $n$ for each fixed $\eps>0$.
Hence,  $\{h_n\}_{n \ge 1}$ is bounded in $H^1$. Passing to a subsequence, we have
$h_n \rightharpoonup h^*$ weakly in $H^1$. By the compact embeddings, $\| h_n-h^*\|_{L^4} \to 0$ and $\| h_n-h^*\|_{H^{-\eta}} \to 0$. In particular, since $\| h_n \|_{H^{-\eta} } \ge \dl_\eps$, 
\begin{align}
\| h^* \|_{H^{-\eta}}=\lim_{n\to \infty}\| h_n \|_{H^{-\eta}} \ge \dl_\eps.
\label{SC19}
\end{align}
Thus, $h^*$ is admissible for the constrained problem \eqref{SC17}. Moreover, we show that $h^*$ attains the infimum in \eqref{SC17}. Indeed, by the weak lower semicontinuity of the Dirichlet energy and the strong $L^4$ convergence,
\begin{align*}
E_\eps(u_\eps+h^* )-E_\eps(u_\eps) \le \liminf_{n \to \infty} \big( E_\eps(u_\eps+h_n )-E_\eps(u_\eps)  \big).
\end{align*}
Since $\{h_n\}$ is a minimizing sequence for \eqref{SC17}, the right-hand side is equal to the infimum in \eqref{SC17}. On the other hand, since
$h^*$ is admissible for \eqref{SC17}, we have  $ 
\eqref{SC17} \le E_\eps(u_\eps+h^* )-E_\eps(u_\eps)$. Therefore,
\begin{align*}
E_\eps(u_\eps+h^*)-E_\eps(u_\eps)=\inf_{\substack{h \in H^1 \\ \| h\|_{H^{-\eta}    } \ge \dl_\eps  }} \big( E_\eps(u_\eps+h )-E_\eps(u_\eps) \big).
\end{align*}
Therefore, $h^*$ is a minimizer of \eqref{SC17}.

In the following, we prove $\| h^* \|_{H^{-\eta}}=\dl_\eps$. Suppose, for contradiction, that $h^*$ lies in the interior of the admissible set, that is,
\begin{align}
\| h^* \|_{H^{-\eta}}>\dl_\eps.
\label{SC18} 
\end{align}
Thus every sufficiently small $H^1$ perturbation $h^*+\varphi$ remains strictly inside the admissible set, that is, $\| h^* +\varphi \|_{H^{-\eta}}>\dl_\eps$.
Since $h^*$ minimizes the constrained problem \eqref{SC17}, it is therefore a local minimizer of the functional $h \mapsto E_\eps(u_\eps+h )-E_\eps(u_\eps)$. Consequently, $\nb E_\eps(u_\eps+h^*)=0$. Thus, $u_\eps+h^*$ is a critical point of $E_\eps$.
By the uniqueness of the critical point for all sufficiently small $\eps$, established in \cite[Corollary 1.5]{PR00}, we obtain $u_\eps+h^*=u_\eps$, that is, $h^*=0$. This contradicts $\| h^* \|_{H^{-\eta}}>\dl_\eps>0$  from \eqref{SC18}.
Therefore,  $\| h^* \|_{H^{-\eta}}=\dl_\eps$. Since the minimizer $h^*$ satisfies $\| h^* \|_{H^{-\eta}}=\dl_\eps$, 
Lemma~\ref{LEM:nonlinsta} applies. Combining this with \eqref{SC16}, we obtain
\begin{align*}
\inf_{\substack{h \in H^1 \\ \| h\|_{H^{-\eta}    } \ge \dl_\eps  }} \big( E_\eps(u_\eps+h )-E_\eps(u_\eps) \big)&=E_\eps(u_\eps+h^*)-E_\eps(u_\eps) \ge \frac 14 \jb{h^*, \mathcal{L}_{u_\eps} h^* } \ge c \| h^* \|_{H^{-\eta}}^2=c \dl_\eps^2
\end{align*}
for some $c>0$, independent of $\eps>0$. This completes the proof. 
\end{proof}




\section{Gaussian reduction of the fluctuation measure}\label{SEC:DET}

The main goal of this section is to show that the analysis of the radial and angular central limit theorems in Theorem~\ref{THM:2} can be reduced to the study of the Gaussian measure $\mu^\perp_{u_\eps}$ in \eqref{FDET}.
The following proposition shows that we can reduce the analysis of the fluctuation measures to the study of the Gaussian measure $\mu^\perp_{u_\eps}$ with covariance operator $\mathcal{L}_{u_\eps}^{-1}$.
\begin{proposition}\label{PROP:lowCLT}
Let $\be_\eps \ge \eps^{-8-} $.  Then, for every bounded continuous functional $F$,
\begin{align}
\lim_{\eps \to 0} \bigg( \int F\Big(   \sqrt{\be_\eps} \big(\phi- u_\eps \big)  \Big) \rho_{\eps,\beta_\eps}(d\phi)
- \int F(v) \mu^\perp_{u_\eps}(dv) \bigg)=0,
\label{LCLT4}
\end{align}
where $\mu_{u_\eps}^\perp$ is the Gaussian measure with covariance operator $\mathcal{L}_{u_\eps}^{-1}$. Here, the convergence is uniform over bounded continuous functionals satisfying $\| F\|_{L^\infty} \le 1$.
\end{proposition}

We postpone the proof until the last subsection. In order to take the limit $\eps \to 0$ in Proposition~\ref{PROP:lowCLT}, we need to track the growth rates of the Gaussian fluctuation field and the behavior of its covariance near the vortex core, as studied in Subsection~\ref{SUBSEC:reduction}, and combine these estimates with the nonlinear stability of the vortex established in Section~\ref{SUBSEC:vortexgeometry}; see Subsection~\ref{SUBSEC:controlGibbs}.

A key difficulty is that several stochastic objects exhibit an $\eps$-dependent blow-up near the vortex core. We therefore quantify this singular growth, together with the corresponding growth of the covariance, and use these estimates to control the Gibbs density in the limit $\eps \to 0$.

\subsection{Coordinate change}\label{SUBSEC:COORD}

Thanks to the concentration of the measure established in Theorem~\ref{THM:1} (or Corollary~\ref{COR:LDPsingle}), we can restrict the functional integral to a neighborhood of the vortex $u_\eps$ as follows:
\begin{align}
\int F\big(\sqrt{\be_\eps} (\phi- u_\eps )    \big) \rho_{\eps,\be_\eps }(d\phi)
=\int_{ \{ \| \phi-u_\eps \|_{H^{-\eta}}<\dl   \}   } F\big(\sqrt{\be_\eps} (\phi- u_\eps )    \big) \rho_{\eps,\be_\eps}(d\phi)+O( e^{-c(\dl) \be_\eps} ).
\label{DEC0} 
\end{align}
In the following, we introduce the new coordinate $v$ around $u_\eps$ by writing
\begin{align}
\phi=u_\eps+\be_\eps^{-\frac 12 }v,
\label{coordinate} 
\end{align}
with $\| \be_\eps^{-\frac 12} v\|_{H^{-\eta}}<\dl$. We then rewrite the functional integral \eqref{DEC0} around the vortex $u_\eps$ in terms of the fluctuation coordinate $v$.

\begin{lemma}\label{LEM:changecoord}
Let $F$ be a bounded continuous functional. Then
\begin{align} 
&\int_{ \{ \| \phi-u_\eps \|_{H^{-\eta}}<\dl   \}   } F\big(\sqrt{\be_\eps} (\phi- u_\eps )    \big) \rho_{\eps,\be_\eps}(d\phi) \notag \\
&= Z_{\eps,\be_\eps,\dl }^{-1} \int_{ \{  \| \be_\eps^{-\frac 12} v \|_{H^{-\eta}}<\dl      \}  } F(v) e^{  -\mathcal{R}_{\eps,\be_\eps}(v, u_\eps ) -\mathcal{J}_\eps(v, u_\eps)    }     \mu^\perp (dv) \cdot (1+o_\eps(1)) ,
\label{disinteg}
\end{align}
where $\mu^\perp$ is the free field with covariance\footnote{Subject to zero Dirichlet boundary conditions.} $(-\Dl)^{-1}$. Here $\mathcal{R}_{\eps,\be_\eps}$ is the higher-order error term
\begin{align}
\mathcal{R}_{\eps,\be_\eps}(v, u_\eps )&= \frac{\be^{-1}_\eps }{4 \eps^2} \int_{ B_1} \Wick{|v|^4} dx+\frac{\be^{-\frac 12}_\eps }{\eps^2} \Re \int_{B_1 } :\! |v|^2 v \!:  \cj{u_\eps } dx,
\label{Rerror}
\end{align}
$\mathcal{J}_\eps(v, u_\eps)$ is the quadratic expression\footnote{This term will be used in the transformation of the Gaussian measure $\mu^\perp$ to $\mu^\perp_{u_\eps}$. See Lemma~\ref{LEM:trans}} in $v$
\begin{align}
\mathcal{J}_\eps(v, u_\eps)=\frac 1{\eps^2} \int_{B_1 } \Big(\frac 12|u_\eps|^2 \Wick{|v|^2} + \Wick{ ( \Re ( \cj u_\eps v) \big)^2 } -\frac 12 \Wick{|v|^2} \Big) dx,
\label{Jqua}
\end{align}
and in \eqref{disinteg}, $Z_{\eps,\be_\eps, \dl}=\int_{ \{  \| \be_\eps^{-\frac 12} v \|_{H^{-\eta}}<\dl      \}  } e^{  -\mathcal{R}_{\eps,\be_\eps}(v, u_\eps ) -\mathcal{J}_\eps(v, u_\eps)    }     \mu^\perp (dv)$. 


\end{lemma}

\begin{proof}
Using $\rho_{\eps, \be_\eps}(\{  \| \phi-u_\eps \|_{H^{-\eta}}<\dl   \})=1+O(e^{-c(\dl)\be_\eps })$, 
\begin{align*}
\int_{ \{ \| \phi-u_\eps \|_{H^{-\eta}}<\dl   \}   } F\big(\sqrt{\be_\eps} (\phi- u_\eps )    \big) \rho_{\eps,\be_\eps}(d\phi)=(1+o_\eps(1)) \frac{Z[F]}{Z[1]}, 
\end{align*}
where $Z[F]$ is defined in \eqref{CG17}. In the coordinates $\phi=u_\eps+\be_\eps^{-\frac 12}v$, we apply the Cameron–Martin theorem to rewrite the functional integral in \eqref{disinteg} as follows
\begin{align}
Z[F]&\coloneqq \int_{ \{  \| \phi-u_\eps \|_{H^{-\eta}}<\dl   \}   } F\big(\sqrt{\be_\eps} (\phi-u_\eps )    \big) e^{ -\frac{\be_\eps}{\eps^2} \mathcal{V}(\phi)}   \mu_{\be_\eps}(d\phi) \label{CG17}  \\
&=  \int_{ \{  \| \be_\eps^{-\frac 12} v \|_{H^{-\eta}}<\dl      \} } F(v)  e^{   -\frac{\be_\eps}{\eps^2} \mathcal{V}( u_\eps +\be_\eps^{-\frac 12} v )  -\frac{\be_\eps}{2} \|  \nb  u_\eps  \|_{L^2}^2 +\frac{\be_\eps}{2} \| \nb h_g \|_{L^2}^2     -\be_\eps \jb{ (-\Dl) u_\eps, \be_\eps^{-\frac 12}v      }   } \mu^\perp (dv), 
\label{ASP00}
\end{align}
where $\mu^\perp$ is the free field with covariance  $(-\Dl)^{-1}$. Expanding the quartic and quadratic terms in the potential $\mathcal{V}$ in \eqref{RENP}, we write 
\begin{align*}
\mathcal{V}(u_\eps +\be_\eps^{-\frac 12} v )=\mathcal{V}_{1}(v,u_\eps; \be_\eps)+\mathcal{V}_{2}(v, u_\eps; \be_\eps),
\end{align*}
where
\begin{align}
\mathcal{V}_{1}(v, u_\eps; \be_\eps)&\coloneqq \frac{\be_\eps^{-2}}4 \int_{B_1 } \Wick{|v|^4} dx+ \be_\eps^{-\frac 32} \Re \int_{ B_1 } :\! |v|^2 v \!:  \cj { u_\eps }  dx \notag \\
&\hphantom{X} + \be_\eps^{-1} \int_{ B_1 } \Big(  \frac 12|u_\eps|^2 \Wick{|v|^2} + \Wick{( \Re ( \cj u_\eps v) \big)^2 }    \Big) dx  \notag   \notag  \\
&\hphantom{X} + \be_\eps^{-\frac 12} \int_{ B_1 }  |u_\eps|^2 \Re(\cj{ u_\eps } v )  dx+ \frac 14\int_{ B_1 }  |u_\eps|^4 dx  
\label{ASP0}
\end{align} 
and
\begin{align}
\mathcal{V}_{2}(v, u_\eps; \be_\eps  )&=-\frac{\be_\eps^{-1} }{2} \int_{B_1 } \Wick{|v|^2} dx-\be_\eps^{-\frac 12}   \int_{B_1 } \Re( v  \cj {u_\eps} ) dx -\frac 12 \int_{ B_1 } |u_\eps|^2 dx+\frac 14\int_{B_1 }  dx.
\label{ASP1}
\end{align}
By plugging \eqref{ASP0} and \eqref{ASP1} into \eqref{ASP00}, 
\begin{align}
&Z[F]=  \int_{  \{  \| \be_\eps^{-\frac 12} v \|_{H^{-\eta}}<\dl      \} } F(v)  e^{ -\be_\eps E_\eps (u_\eps)  +\frac{\be_\eps}{2} \| \nb h_g \|_{L^2}^2  -\be_\eps \jb{ \nb E_\eps(u_\eps), \be_\eps^{-\frac 12}v    }  -\mathcal{R}_{\eps,\be_\eps }(v, u_\eps ) -\mathcal{J}_\eps(v, u_\eps)     }             \mu^\perp(dv)
\label{ASP3} 
\end{align}
where   
\begin{align}
\nb E_\eps(u_\eps)&=-\Dl u_\eps -\frac{1}{\eps^2} (1-|u_\eps|^2) u_\eps \notag \\
\mathcal{R}_{\eps,\be_\eps}(v, u_\eps )&= \frac{\be^{-1}_\eps }{4 \eps^2} \int_{B_1} \Wick{|v|^4} dx+\frac{\be^{-\frac 12}_\eps }{\eps^2} \Re \int_{B_1 } :\! |v|^2 v \!:  \cj{u_\eps } dx  \label{Rhigh} \\
\mathcal{J}_\eps(v, u_\eps)&= \frac 1{\eps^2} \int_{B_1} \Big(\frac 12|u_\eps|^2 \Wick{|v|^2} + \Wick{ ( \Re ( \cj u_\eps v) \big)^2 } -\frac 12 \Wick{|v|^2} \Big) dx.
\label{energyexpan} 
\end{align}
We can take the factor $e^{-\be_\eps E_\eps(u_\eps) +\frac{\be_\eps}{2} \| \nb h_g \|_{L^2}^2}$ outside the $\mu^\perp(dv)$ integral in \eqref{ASP3}.
Since the partition function 
$Z[1]$ (in the case $F=1$) includes the same energy factors $E_\eps(u_\eps)$ and $\| \nb h_g\|_{L^2}^2$, these common terms cancel in the ratio $\frac{Z[F]}{Z[1]}$.
Therefore, in the following, we ignore the term $e^{-\be_\eps E_\eps(u_\eps) +\frac{\be_\eps}{2} \| \nb h_g \|_{L^2}^2}$.
Since the vortex $u_\eps$ is a critical point, it satisfies the Ginzburg--Landau equation
\begin{align}
\nb E_\eps(u_\eps)&=-\Dl u_\eps -\frac{1}{\eps^2} (1-|u_\eps|^2) u_\eps=0.
\label{ASP5}
\end{align}
Hence, from \eqref{ASP3} and \eqref{ASP5}, we obtain  
\begin{align}
\int_{  \{  \| \be_\eps^{-\frac 12} v \|_{H^{-\eta}}<\dl      \}    } F(v)   e^{  -\mathcal{R}_{\eps,\be_\eps}(v, u_\eps )   -\mathcal{J}_\eps(v, u_\eps)     }     \mu^\perp(dv) .
\label{ASP6}
\end{align}
This completes the proof of Lemma~\ref{LEM:changecoord}.
\end{proof}

Recall that $\mu^\perp$ and $\mu_{u_\eps}^\perp$ are Gaussian measures with covariance operators $(-\Dl)^{-1}$ and $\mathcal{L}_{u_\eps}^{-1}$, respectively. 
By combining $e^{-\mathcal{J}_\eps(v,u_\eps) }$ and  $\mu^\perp$ in \eqref{disinteg}, we transform the base Gaussian measure $\mu^\perp$ into $\mu^\perp_{u_\eps}$.
Since we change the Gaussian reference measure from $\mu^\perp$ to $\mu^\perp_{u_\eps}$,  we need to rewrite the original Wick powers in terms of those associated with the new Gaussian measure $\mu^\perp_{u_\eps}$. Identifying $\C$ with $\R^2$, we define the covariance matrices
\begin{align}
\s_{N}(x)\coloneqq\E_{\mu^\perp}[v_N(x) \otimes v_N(x)], \qquad 
\s_{N,\eps}(x)\coloneqq\E_{\mu^\perp_{u_\eps}}[v_N(x) \otimes v_N(x)]
\label{HG11} 
\end{align} 
and
\begin{align}
D_{\eps,N}(x) \coloneqq \s_{N,\eps}(x)-\s_{N}(x). 
\label{diffcov} 
\end{align}
Note that $\s_N$ is diagonal, since the two real components are independent under the free Gaussian measure $\mu^\perp$,  whereas $\s_{N,\eps}$ is not diagonal due to the coupling induced by $\mathcal{L}_{u_\eps}=-\Dl+B_{u_\eps}$ in \eqref{defBe}.  Consequently, $D_{\eps,N}$ generally has nonzero off-diagonal entries. In Lemma~\ref{LEM:diff} below, we show that both $\s_N(x)$ and $\s_{N,\eps}(x)$ exhibit logarithmic divergences $\log N$ as $N \to \infty$ at each fixed interior point $x$, but this common divergence cancels in $D_{\eps,N}(x)$ as $N \to \infty$. 
The original Wick powers can then be expressed in terms of the Wick powers associated with $\mu^\perp_{u_\eps}$ as follows 
\begin{align}
\Wick{|v_N|^2}&=\Wick{|v_N|^2}_\eps+\textup{Tr}(D_{\eps,N})\notag \\
\Wick{|v_N|^2v_N}&=\Wick{|v_N|^2v_N}_\eps+ \big[  (\textup{Tr} D_{\eps,N} )\Id_{2 \times 2} +2D_{\eps,N}    \big]v_N \notag \\
\Wick{|v_N|^4}&= \Wick{|v_N|^4}_\eps +2(\textup{Tr}D_{\eps,N}) \Wick{|v_N|^2}_\eps +4 \Wick{v_N^\mathrm{T} D_{\eps,N} v_N }_\eps \notag \\
&\hphantom{X}+(\textup{Tr}D_{\eps,N} )^2+2 \textup{Tr}(D_{\eps,N}^2),
\label{HG10} 
\end{align}
where $\Wick{v_N^\mathrm{T} D_{\eps,N} v_N}_\eps= \Wick{v_N^\mathrm{T} D_{\eps,N} v_N}-\textup{Tr}(D_{\eps,N}^2)$. Here, Wick powers without a subscript are taken with respect to the original Gaussian measure $\mu^\perp$, whereas the subscript $\eps$ denotes Wick ordering with respect to the new Gaussian measure $\mu^\perp_{u_\eps}$.
In \eqref{HG10}, each Wick power with respect to the new base Gaussian measure $\mu^\perp_{u_\eps}$ converges as $N\to\infty$. Thus, in order to pass to the limit $N\to\infty$ in \eqref{HG10}, it remains to show that the difference $D_{\eps,N}$ of the covariance matrices in \eqref{diffcov} also has a well-defined limit as $N\to\infty$.

\begin{lemma}\label{LEM:diff}
Let $D_{\eps,N}=\s_{N,\eps}-\s_{N}$ denote the difference between the covariance matrices defined in \eqref{diffcov}. For each fixed $\eps>0$
\begin{align}
\sup_{N \ge 1}\|D_{\eps,N}\|_{L^\infty(B_1; \R^{2\times 2} )} \les_\eps 1.
\label{HG14}
\end{align}
Furthermore, $\lim_{N\to \infty} \| D_{\eps,N}- D_{\eps} \|_{L^\infty(B_1; \R^{2\times 2})}=0$,
where\footnote{$
(D_\eps(x))_{ij}$ is well-defined since $\mathcal{L}_{u_\eps}^{-1}\dl_x$, $(-\Dl)^{-1}\dl_x \in L^2$ and $B_{u_\eps } \in L^\infty$   }, for $1\le i,j \le 2$,
\begin{align}
(D_\eps(x))_{ij}=-\jb{ \mathcal{L}_{u_\eps}^{-1} (\dl_x e_i), B_{u_\eps}  (-\Dl)^{-1}     (\dl_x e_j)  }_{L^2(B_1;\R^2)}.
\label{SS14}
\end{align}
Here $e_1, e_2$ denote the standard basis vectors of $\R^2$. 
\end{lemma}

\begin{proof}
Recall from \eqref{HG11} that 
\begin{align*}
(\s_N(x) )_{ij}&=\jb{\P_N(\dl_x e_i), (-\Dl)^{-1} \P_N(\dl_x e_j) }_{L^2(B_1;\R^2)}\\
(\s_{N,\eps}(x) )_{ij}&=\jb{\P_N(\dl_x e_i), \mathcal{L}_{u_\eps}^{-1} \P_N(\dl_x e_j) }_{L^2(B_1;\R^2)}.
\end{align*}
By the resolvent identity, $\mathcal{L}_{u_\eps}^{-1}-(-\Dl)^{-1}=- \mathcal{L}_{u_\eps}^{-1}  B_{u_\eps} (-\Dl)^{-1}$ since $\mathcal{L}_{u_\eps}=-\Dl+B_{u_\eps}$. Hence 
\begin{align}
(D_{\eps,N}(x))_{ij}&=\jb{\P_N(\dl_x e_i), (\mathcal{L}_{u_\eps}^{-1}-(-\Dl)^{-1} )      \P_N(\dl_x e_j)  }_{L^2(B_1;\R^2)} \notag \\
&=-\jb{ \mathcal{L}_{u_\eps}^{-1} \P_N(\dl_x e_i), B_{u_\eps}  (-\Dl)^{-1}     \P_N(\dl_x e_j)  }_{L^2(B_1;\R^2)}.
\label{HG15}
\end{align}
Recall the regularity estimates for the delta distribution 
\begin{align}
\sup_{N \ge 1} \sup_{x \in B_1} \| \P_N \dl_x \|_{H^{-1-\eta}}<\infty \qquad \textup{and} \qquad 
\sup_{x \in B_1} \| (\Id- \P_N) \dl_x \|_{H^{-1-\eta}}^2 \les N^{-\eta}. \label{HG13}
\end{align}
By elliptic regularity, $(-\Dl)^{-1}: H^{-1-\eta} \to H^{1-\eta} \hookrightarrow L^2$ and $\mathcal{L}_{u_\eps}^{-1}: H^{-1-\eta} \to H^{1-\eta} \hookrightarrow L^2$, where 
the operator norm of $\mathcal{L}_{u_\eps}^{-1}$ may depend on $\eps$. This, together with \eqref{HG13}, implies that
\begin{align*}
\sup_{x\in B_1}|(D_{\eps,N}(x))_{ij}| \le \| B_{u_\eps }\|_{L^\infty} \|  \mathcal{L}_{u_\eps}^{-1} \P_N(\dl_x e_i)\|_{L^2} \|  (-\Dl)^{-1}     \P_N(\dl_x e_j)  \|_{L^2} \le C_\eps 
\end{align*}
for some $C_\eps$ depending only on $\eps>0$. This completes the proof of \eqref{HG14}.

Using \eqref{HG15}, we write 
\begin{align*}
(D_{\eps,N}(x))_{ij}-(D_{\eps}(x))_{ij}&= -\jb{  \mathcal{L}_{u_\eps}^{-1}(\P_N \dl_x-\dl_x) e_i, B_{u_\eps} (-\Dl)^{-1} \P_N \dl_x e_j    }\\
&\hphantom{X}-\jb{  \mathcal{L}_{u_\eps}^{-1}\dl_x e_i, B_{u_\eps} (-\Dl)^{-1} (\P_N \dl_x-\dl_x) e_j    }.
\end{align*}
By elliptic regularity and \eqref{HG13}, we obtain $\sup_{x\in B_1 }|(D_{\eps,N}(x))_{ij}-(D_{\eps}(x))_{ij}|\les _\eps N^{-\frac \eta2}$.
This completes the proof. 
\end{proof}

\begin{remark} 
Lemma~\ref{LEM:diff} shows that  although the diagonal values $\mathcal{L}_{u_\eps}^{-1}(x,x), (-\Dl)^{-1}(x,x)$ of each Green function are logarithmically divergent in two dimensions, their difference $D_\eps(x)=\big( \mathcal{L}_{u_\eps}^{-1}-(-\Dl)^{-1} \big)(x,x)$ is well defined, since the common ultraviolet singularity cancels.

However, Lemma~\ref{LEM:diff} only controls the ultraviolet divergence as $N \to \infty$ and does not provide any quantitative information on the dependence on $\eps$. To pass to the limit $\eps \to 0$, we therefore need to study both the $\eps$-dependent growth of $D_\eps$ and its matrix structure. This requires finer information on the vortex geometry developed in Sections~\ref{SEC:RACLT} and~\ref{SUBSEC:vortexgeometry}; see Lemma~\ref{LEM:Deps}.
\end{remark}

Accordingly, by \eqref{HG10} and Lemma~\ref{LEM:diff}, we can pass to the limit $N \to \infty$  in \eqref{HG10}. Furthermore,  we rewrite the higher-order error term $\mathcal{R}_{\eps, \be_\eps }$ in \eqref{Rerror} in terms of the Wick powers associated with the new Gaussian reference measure $\mu^\perp_{u_\eps}$. Substituting \eqref{HG10} into $\mathcal{R}_{\eps,\be_\eps}$ in \eqref{Rerror}, we obtain  
\begin{align}
\mathcal{R}_{\eps, \be_\eps }(v,u_\eps)=\wt{ {\mathcal{R}} }_{\eps, \be_\eps }(v,u_\eps)+\mathcal{E}_{\eps, \be_\eps}(v,u_\eps),
\label{HG18}
\end{align}
where\footnote{Under the identification $\C\simeq \R^2$ described in Remark~\ref{REM:R2C}, we freely identify the inner product $\Re(\bar v w)$ on $\C$ with the Euclidean inner product $v\cdot w$ on $\R^2$, whenever there is no ambiguity.} 
\begin{align}
\wt{ \mathcal{R} }_{\eps,\be_\eps}(v, u_\eps ) &= \frac{\be^{-1}_\eps }{4 \eps^2} \int_{ B_1} \Wick{|v|^4}_\eps dx+\frac{\be^{-\frac 12}_\eps }{\eps^2}  \int_{B_1 } :\! |v|^2 v \!:_\eps  \cdot u_\eps  dx,
\label{HG16} 
\end{align}
and the remaining lower-order term $\mathcal{E}_{\eps,\be_\eps}=\mathcal{E}_{\eps,\be_\eps}^{(1)}+\mathcal{E}_{\eps,\be_\eps}^{(2)}$ is given by 
\begin{align}
\mathcal{E}_{\eps,\be_\eps}^{(1)}&=\frac{\be^{-1}_\eps }{4 \eps^2}\int_{B_1} \big[ 2 (\textup{Tr} D_{\eps}) \Wick{|v|^2}_\eps +4 \Wick{v^\mathrm{T} D_{\eps} v  }_\eps +(\textup{Tr} D_\eps )^2 +2 \textup{Tr}(D_\eps^2)  \big] dx \notag  \\
\mathcal{E}_{\eps,\be_\eps}^{(2)}&=\frac{\be^{-\frac 12}_\eps }{\eps^2} \int_{B_1}   \Big(\big[ (\textup{Tr} D_\eps )\Id_{2\times 2}+2 D_{\eps} \big]u_\eps \Big) \cdot v dx.
\label{HG17}
\end{align}
In the following lemma, we absorb the factor $e^{-\mathcal{J}_\eps(v,u_\eps) }$ into   $\mu^\perp$ in \eqref{disinteg},  thereby changing the reference Gaussian measure from $\mu^\perp$ to $\mu^\perp_{u_\eps}$.

\begin{lemma}\label{LEM:trans}
Let $F$ be a bounded continuous functional. Then
\begin{align*}
&\int_{ \{  \| \be_\eps^{-\frac 12} v \|_{H^{-\eta}}<\dl      \}  } F(v) e^{  -\mathcal{R}_{\eps,\be_\eps}(v, u_\eps ) -\mathcal{J}_\eps(v, u_\eps)    }     \mu^\perp (dv)\\
& =  \int_{  \{  \| \be_\eps^{-\frac 12} v \|_{H^{-\eta}}<\dl      \}    } F(v) 
e^{-\wt{ {\mathcal{R}} }_{\eps, \be_\eps }(v,u_\eps)-\mathcal{E}_{\eps, \be_\eps}(v,u_\eps)} \mu^\perp_{u_\eps} (dv) \cdot  \omega_{u_\eps}, 
\end{align*}
Here, 
$\mathcal{J}_\eps$ is defined in \eqref{Jqua}, while 
$\omega_{u_\eps}$ arises from the change of Gaussian measure from $e^{ -\mathcal{J}_\eps(v,u_\eps)  } \mu^\perp$ to $\mu_{u_\eps}^\perp$ in Lemma~\ref{LEM:redet}. 
Moreover, $\wt {\mathcal{R}}_{\eps,\be_\eps}$ and $\mathcal{E}_{\eps, \be_\eps }$ are defined in \eqref{HG16} and \eqref{HG17}, respectively.

\end{lemma}

\begin{proof}

By taking the ultraviolet limit $N \to \infty$,
\begin{align}
&\int_{ \{  \| \be_\eps^{-\frac 12} v \|_{H^{-\eta}}<\dl      \}  } F(v) e^{  -\mathcal{R}_{\eps,\be_\eps}(v, u_\eps ) -\mathcal{J}_\eps(v, u_\eps)    }     \mu^\perp (dv)  \notag \\
&= \lim_{N \to \infty}   \int_{  \{  \| \be_\eps^{-\frac 12} v_N \|_{H^{-\eta}}<\dl      \} } F(v_N)      e^{ -\mathcal{R}_{\eps,\be_\eps}(v_N, u_\eps )    -\mathcal{J}_\eps(v_N, u_\eps)    }   \mu^\perp(dv_N), 
\label{ASP9} 
\end{align}
where, to pass to the limit $N\to \infty$, we used the $L^p$-integrability of the $\Phi^4_2$-measure for $1\le p <\infty$; see Proposition~\ref{PROP:Gibbs} and \cite{Nelson, OTh}.

We now analyze the quadratic term in \eqref{Jqua}. Expanding the expression,
\begin{align}
\mathcal{J}_\eps(v_N, u_\eps)&=\frac 1{2\eps^2} \int_{B_1 } \Big( |u_\eps|^2  |v_N|^2  +2( \Re ( \cj u_\eps v_N) \big)^2 -  |v_N|^2  \Big) dx \label{ASP7} \\
&\hphantom{X}- \frac 1{2\eps^2}\int_{B_1} |u_\eps|^2 \cdot \<tadpole>^*_N(x) dx-\frac{1}{\eps^2} \int_{B_1} \E\big[\Re ( \cj u_\eps v_N) \big)^2 \big]  dx +\frac 1{2\eps^2} \int_{B_1} \<tadpole>^*_N(x) dx, \label{ASP8}
\end{align}
where $\<tadpole>^*_N(x)=\E_{\mu^\perp}[|v_N(x)|^2]$. From the definition of $B_{u_\eps}$ in \eqref{defBe},
\begin{align}
\eqref{ASP7}=\frac 1{2\eps^2} \int_{B_1 } \Big(  \big(|u_\eps|^2-1 \big)|v_N|^2+ 
 2\big( \Re ( \cj{u_\eps}   v_N)    \big)^2 \Big)  dx=\frac 12 \jb{B_{u_\eps} v_N, v_N }.
\label{CHUV1}
\end{align}
Since\footnote{The factor $2$ comes from the real and imaginary parts.} $\<tadpole>^*_N(x)=2\sum_{j=1}^N \frac{ |e_j(x)|^2}{\ld_j}$ and $\E\big[\Re ( \cj u_\eps v_N) \big)^2 \big] =|u_\eps|^2 \sum_{j=1}^N  \frac{|e_j(x)|^2}{\ld_j}$,
\begin{align}
\eqref{ASP8}=-\frac{2}{\eps^2} \sum_{j=1}^N \frac{1}{\ld_j} \int_{B_1 } \big( |u_\eps|^2-\tfrac 12  \big) |e_j(x)|^2 dx=-\frac 12 \textup{Tr}\big(( -\Dl_N )^{-1}  B_{u_\eps, N}  \big),
\label{ASP11}
\end{align}
where we used Lemma~\ref{LEM:DET0} in the second equality. Combining \eqref{CHUV1} and \eqref{ASP11},  the quadratic term $e^{-\mathcal{J}_\eps(v_N, u_\eps)} \mu^\perp(dv_N)$ in \eqref{ASP9}, expressed in terms of $v_N$, becomes 
\begin{align}
&\exp\Big\{ -\mathcal{J}_\eps(v_N, u_\eps)    \Big\} \mu^\perp (dv_N) \notag \\
&= \exp\Big\{ \frac 12  \textup{Tr}\big(( -\Dl_N )^{-1}  B_{u_\eps, N}  \big)        \Big \}   \exp\Big\{ -\frac 12 \jb{ B_{u_\eps}v_N, v_N }  \Big\} \mu^\perp(dv_N)\notag \\
&= \o_{u_{\eps},N }  \cdot \wt \mu^\perp_{u_\eps,N} (dv_N),
\label{ASP10}
\end{align}
where in the last line we used \eqref{FDET}, \eqref{RENDET}, and Lemma~\ref{LEM:redet}.
Here $\wt \mu^\perp_{u_\eps,N}\coloneqq \mathcal{N}(0, (\P_N \mathcal{L}_{u_\eps} \P_N )^{-1}    )$
is the Gaussian measure on $\P_N L^2$. Passing to the limit $N\to \infty$, we recover the Gaussian measure $\mu^\perp_{u_\eps}$ with covariance $\mathcal{L}_{u_\eps}^{-1}$.
Again, by Lemma~\ref{LEM:redet},  $\o_{u_\eps,N} \to \o_{u_\eps}$ as $N \to \infty$.
Also, for each fixed $\eps>0$, the $L^1(\mu^\perp)$ convergence of $e^{-\J_\eps(v_N, u_\eps)}$ follows from the convergence of the Wick-ordered quadratic terms and a uniform-in-$N$ $L^p(\mu^\perp)$ bound for some $p>1$.
 This, together with \eqref{ASP9}, \eqref{ASP10} and \eqref{HG18}, implies that
\begin{align*}
\eqref{ASP9}=  \int_{  \{  \| \be_\eps^{-\frac 12} v \|_{H^{-\eta}}<\dl      \}    } F(v) 
e^{-\wt{ {\mathcal{R}} }_{\eps, \be_\eps }(v,u_\eps)-\mathcal{E}_{\eps, \be_\eps}(v,u_\eps)} \mu^\perp_{u_\eps} (dv) \cdot  \omega_{u_\eps}.
\end{align*}
This completes the proof of Lemma~\ref{LEM:trans}.
\end{proof}

\subsection{Fluctuation-field size and covariance estimates}\label{SUBSEC:reduction}

Before studying the limit $\eps \to 0$, we first identify an appropriate norm for measuring the typical size of fields under the new Gaussian measure $\mu^\perp_{u_\eps}$. Recall that the usual H\"older norm $C^{-\eta}$ provides the natural scale for measuring the typical size of fields under the Gaussian measure $\mu^\perp$ with covariance $(-\Dl)^{-1}$. 
A key difference under the new Gaussian measure $\mu^\perp_{u_\eps}$ is that the typical size of the fluctuation field now depends strongly on the spatial location $x$; see Lemma~\ref{LEM:Fernique}. In particular, it develops an $\eps$-dependent peak near the vortex core,  whose spatial scale is described by $w_\eps(x)^{-1}$, where 
\begin{align}
w_\eps(x)\coloneqq \sqrt{\eps^2+|x|^2}.
\label{weight} 
\end{align}
Thus, the peak reaches order $\eps^{-1}$ inside the vortex core and decreases away from the core. We therefore introduce the weight $w_\eps$ to compensate for this spatially inhomogeneous fluctuation scale.
\begin{remark} \label{REM:weight}
The origin of the weight $w_\eps$  can already be seen from the near-zero translation directions of the operator $\mathcal{L}_{u_\eps}$, as described in Remarks~\ref{REM:tran} and~\ref{REM:comp}. Indeed, the translation tangent fields $\tau_{j,\eps}$, $j=1,2$, defined in \eqref{AR20}, exhibit the singular spatial behavior $|\tau_{j,\eps}(x)|\les w_\eps(x)^{-1}$; see \eqref{CB0}. In particular, these directions exhibit an $\eps$-dependent peak of order $\eps^{-1}$ near the vortex core.
\end{remark}


Let $v$ be a Gaussian random field with law $\mu^\perp_{u_\eps}$. We collect $v$ and its Wick products into the enhanced random field
\begin{align}
\mathbb{V}=\mathbb{V}[v]\coloneqq (v, \; \Wick{|v|^2}_\eps  \;,  \; \Wick{v \otimes v }_\eps    ,\; \Wick{|v|^2 v }_\eps  \;, \; \Wick{|v|^4}_\eps ).
\label{SS13}
\end{align}
We measure its size by
\begin{align*}
\VVert{\mathbb{V}[v] }_{\eta, w_\eps }&\coloneqq  \| w_\eps v \|_{C^{-\eta}} +\| w_\eps^2 \; \Wick{|v|^2}_\eps \|_{C^{-2\eta}}^{\frac 12}+\| w_\eps^2 \; \Wick{ v \otimes v}_\eps \|_{C^{-2\eta}}^{\frac 12} \\
&\hphantom{X} +\| w_\eps^3 \; \Wick{|v|^2 v}_\eps  \|_{C^{-3\eta}}^{\frac 13}+\| w_\eps^4 \; \Wick{|v|^4}_\eps \|_{C^{-4\eta}}^{\frac 14}.
\end{align*}
The following Fernique-type estimate controls the size of this enhanced random field.
\begin{lemma}\label{LEM:Fernique}
For $0<\eta \ll 1$, there exist  $\eps_0 \in (0,1)$ and $c=c_{\eta}>0$ such that 
\begin{align}
\sup_{0<\eps<\eps_0}\E_{\mu^\perp_{u_\eps}} \bigg[   \exp\Big\{ \frac{c_\eta}{\abs{\log \eps}}  \VVert{\mathbb{V}[v] }_{\eta, w_\eps}^2       \Big\}  \bigg] \les_{\eta}  1.
\label{SS12} 
\end{align}
In particular, for any $\kappa>0$,
\begin{align}
\mu_{u_\eps}^\perp(\mathcal{G}_{\eps,1}^c) \les_{\eta} e^{-c_\eta \eps^{-2\kappa}}  \to 0,
\label{BD2}
\end{align}
as $\eps \to 0$, where $\mathcal{G}_{\eps,1}\coloneqq \big\{  \VVert{\mathbb{V}[v] }_{\eta, w_\eps} \le  \sqrt{\abs{\log \eps}} \eps^{-\kappa}   \big \}$. Furthermore, for any finite $p \ge 1$,
\begin{align}
&\Big( \E_{\mu^\perp_{u_\eps}} \big[ \| w_\eps v\|_{C^{-\eta}}^p \big] \Big)^{\frac 1p} \les \sqrt{p} \abs{\log \eps}^\frac{1}{2}  \notag \\
&\Big( \E_{\mu^\perp_{u_\eps}} \big[ \| w_\eps^2 \; \Wick{|v|^2}_\eps \|_{C^{-2\eta}}^p + \| w_\eps^2 \; \Wick{v \otimes v}_\eps \|_{C^{-2\eta}}^p \big] \Big)^{\frac 1p} \les p \abs{\log \eps}  \notag \\
&\Big( \E_{\mu^\perp_{u_\eps}} \big[ \| w_\eps^3 \; \Wick{|v|^2v}_\eps \|_{C^{-3\eta}}^p \big] \Big)^{\frac 1p} \les p^{\frac 32} \abs{\log \eps}^\frac{3}{2}  \notag \\
&\Big( \E_{\mu^\perp_{u_\eps}} \big[ \| w_\eps^4 \; \Wick{|v|^4}_\eps \|_{C^{-4\eta}}^p \big] \Big)^{\frac 1p} \les p^{2} \abs{\log \eps}^2 .
\label{moment} 
\end{align}
\end{lemma}


\begin{proof}
Recall from \eqref{defBe} that $\mathcal{L}_{u_\eps}=-\Dl+B_{u_\eps}$ and 
$B_{u_\eps}= -\frac{1}{\eps^2} (1-|u_\eps|^2) \Id_{2\times 2}+\frac{2}{\eps^2}(u_\eps \otimes u_\eps )$.
Since $u_\eps \otimes u_\eps $ is positive semidefinite, $B_{u_\eps} \ge -\frac{1-\rho_\eps^2}{\eps^2}\Id_{2\times 2}$. Moreover,
\begin{align*}
\frac{1-\rho_\eps(r)^2}{\eps^2} \les \begin{cases}
\eps^{-2}, \; r \les \eps \\
r^{-2}, \; r \gg \eps,
\end{cases}
\end{align*} 
where the second bound follows from $1-\rho_\eps(r)\les \frac{\eps^2}{r^2}$ in \eqref{approx}. This implies that 
\begin{align}
\frac{1-\rho_\eps(r)^2}{\eps^2} \les \frac{1}{\eps^2+r^2}=\frac{1}{w_\eps(r)^2}.
\label{WE1} 
\end{align}
Since $w_\eps(r) \les 1$, we may choose $c_0>0$ sufficiently small so that $c_0 w_\eps \le \frac 12$. Set   $\eta_\eps=c_0 w_\eps$ and $\zeta_\eps=(1-\eta_\eps^2)^{\frac 12}$. Then 
\begin{align}
\eta_\eps^2+\zeta_\eps^2=1, \qquad |\nb \eta_\eps|+|\nb \zeta_\eps| \les 1,
\end{align}
uniformly in $\eps>0$. Then, with $\eta_\eps$ and $\zeta_\eps$,
\begin{align*}
\jb{\eta_\eps h, \mathcal{L}_{u_\eps} (\eta_\eps h)   }+\jb{\zeta_\eps h, \mathcal{L}_{u_\eps} (\zeta_\eps h)   }=\jb{h, \mathcal{L}_{u_\eps}h }+\int (|\nb \eta_\eps|^2+ |\nb \zeta_\eps|^2 )|h|^2 dx,
\end{align*}
where, here and below, the inner product and the $L^2$ norm  are understood in $L^2(B_1;\R^2)$. Since $\mathcal{L}_{u_\eps}>0$,
\begin{align}
\jb{\eta_\eps h, \mathcal{L}_{u_\eps} (\eta_\eps h)   } \les \jb{h, \mathcal{L}_{u_\eps}h }+\| h\|_{L^2}^2.
\label{WE2} 
\end{align}
Moreover, using $\mathcal{L}_{u_\eps}=-\Dl+B_{u_\eps}$, $B_{u_\eps} \ge -\frac{1-\rho_\eps^2}{\eps^2}\Id_{2\times 2}$, and \eqref{WE1}, 
\begin{align}
\jb{\eta_\eps h, \mathcal{L}_{u_\eps} (\eta_\eps h)   } \ge \| \nb (\eta_\eps h)\|_{L^2}^2 -\int \frac{c}{w_\eps^2} |\eta_\eps h|^2 dx  \ge \| \nb (\eta_\eps h)\|_{L^2}^2 -c \| h\|_{L^2}^2. 
\label{WE3}
\end{align}
Combining \eqref{WE2} and \eqref{WE3}, 
\begin{align*}
\| \nb (w_\eps h)\|_{L^2}^2 \les \jb{h, \mathcal{L}_{u_\eps}h }+\| h\|_{L^2}^2.
\end{align*} 
By the spectral properties of $\mathcal{L}_{u_\eps}$ from Proposition~\ref{PROP:spec} and Lemma~\ref{LEM:eigenvalue},
$\jb{h, \mathcal{L}_{u_\eps}   h} \ge \frac{c}{\abs{\log \eps}} \| h\|_{L^2}^2$. Hence
\begin{align}
\| w_\eps h\|_{H^1}^2 \les |\log \eps |\jb{h, \mathcal{L}_{u_\eps}h },
\label{WE4}
\end{align}
where we used $\| \nb v \|_{L^2} \sim \| v \|_{H^1}$ since our $H^1$ is the zero-Dirichlet Sobolev space.
Using the variational characterization and \eqref{WE4}, for any $f \in H^{-1}$,
 \begin{align*}
\jb{w_\eps f, \mathcal{L}_{u_\eps}^{-1} w_\eps f  }=\sup_{h \neq 0} \frac{ |\jb{w_\eps f,h} |^2  }{\jb{h, \mathcal{L}_{u_\eps}   h} } \qquad \textup{and} \qquad 
|\jb{f, w_\eps h} |^2 \les  \|f \|_{H^{-1}}^{2} \abs{\log \eps}   \jb{h, \mathcal{L}_{u_\eps}h  }. 
\end{align*}
Hence,  
\begin{align}
\E_{\mu^\perp_{u_\eps} } |\jb{w_\eps v,f} |^2=\jb{w_\eps f, \mathcal{L}_{u_\eps}^{-1}w_\eps f } \les \abs{\log \eps}  \| f\|_{H^{-1}}^2.
\label{SS9}
\end{align}
Recall from \eqref{Kernel} that the Littlewood--Paley block $\Dl_j$ admits the kernel representation 
\begin{align*}
\Dl_j v(x)= \sum_{\al=1}^2 \jb{v, K_j (x,\cdot) \bf e_{\al} } \bf e_\al,
\end{align*}
where $K_j(x,y)= \sum_{n \ge 1} \chi(2^{-j} \sqrt{\ld_n} )e_n(x) e_n(y)$ and $\bf e_1, \bf e_2$ denote the standard basis vectors of $\R^2$.  Then, by the covariance estimate \eqref{SS9},
\begin{align}
\E_{\mu^\perp_{u_\eps}}\big[ |\Dl_j (w_\eps v)(x) |^2\big]=\sum_{\al=1}^2 \E_{\mu^\perp_{u_\eps}}\big[ |\jb{ w_\eps v , K_j(x,\cdot) \textbf {e}_\al} |^2\big] &\les \abs{\log \eps} \sum_{\al=1}^2  \| K_j(x,\cdot)   \textbf {e}_\al  \|_{H^{-1}}^2 \notag \\
& \les \abs{\log \eps} \| K_j(x, \cdot) \|_{H^{-1}}^2.
\label{SS10}
\end{align}
Since $K_j(x,\cdot)$ is spectrally supported on $\ld_n \sim 2^{2j}$,  
\begin{align*}
\| K_{j}(x,\cdot) \|_{H^{-1}}^2 \les 2^{-2j} \| K_j(x,\cdot)\|_{L^2}^2 \les 2^{-2 j} \cdot 2^{2j}\sim 1, 
\end{align*}
where  we used the local Weyl bound $\sup_{x\in B_1} \sum_{\ld_n\sim 2^{2j}} |e_n(x)|^2 \les 2^{2j}$. This, together with \eqref{SS10} and Gaussian hypercontractivity, implies 
\begin{align}
\sup_{x\in B_1}  \big( \E_{\mu^\perp_{u_\eps}}| \Dl_j (w_\eps v)(x)  |^p \big)^\frac 1p \les \sqrt{p} \abs{\log \eps}^{\frac 12}
\label{CB3}
\end{align}
for every $p \ge 2$. By Minkowski's inequality, $\big( \E_{\mu^\perp_{u_\eps}}\| \Dl_j (w_\eps v) \|_{L^r}^p \big)^\frac 1p \les \sqrt{p} \abs{\log \eps}^{\frac 12} $ for $p \ge r$. Using the Bernstein inequality $\| \Dl_j f\|_{L^\infty} \les 2^{2j/r} \|\Dl_j f\|_{L^r} $,
\begin{align}
\Big( \E_{\mu^\perp_{u_\eps}} \big[ \| \Dl_j (w_\eps v)\|_{L^\infty}^p \big] \Big)^\frac 1p \les \sqrt{p} \abs{\log \eps}^{\frac 12} 2^{2j/r}.
\label{CB4}
\end{align}
Since $\| w_\eps v\|_{C^{-\eta}}= \sup_{j \ge -1} 2^{-\eta j}\| \Dl_j (w_\eps v)\|_{L^\infty}$,
\begin{align}
\Big( \E_{\mu^\perp_{u_\eps}} \big[ \|  w_\eps v\|_{C^{-\eta}}^p \big] \Big)^\frac 1p \les \sqrt{p} \abs{\log \eps}^{\frac 12} \sum_{j \ge -1}2^{-(\eta-2/r)j} \les \sqrt{p} \abs{\log \eps}^{\frac 12},
\label{SS11} 
\end{align}
provided $\eta>\frac{2}{r}$ and $r$ is  chosen sufficiently large. Hence, \eqref{SS11} yields a Fernique estimate for the component $\|w_\eps v\|_{C^{-\eta}}$   in \eqref{SS12}.

The same argument applies to the higher-order Wick powers. Indeed, by Wick's theorem and Gaussian hypercontractivity on the $k$-th homogeneous Wiener chaos, for $k=2,3,4$,
\begin{align*}
\Big( \E_{\mu^\perp_{u_\eps}} \big[ \VVert{\mathbb{V}[v] }_{\eta, w_\eps}
^p \big] \Big)^\frac 1p  \les \sqrt{p} \abs{\log \eps}^{\frac 12},
\end{align*}
where $\VVert{\mathbb{V}[v] }_{\eta, w_\eps}$ is defined in \eqref{SS13}. This completes the proof.
\end{proof}

\begin{remark} 
The strongest spatial growth of the fluctuation field under $\mu^\perp_{u_\eps}$ occurs near the vortex core and is of order $w_\eps^{-1}$. Thus, we correspondingly assign one factor of $w_\eps$ to each factor of $v$ in the weighted norms. Since $w_\eps \sim \eps$ in the core, working instead with the unweighted H\"older norms would cost essentially one additional factor of $\eps^{-1}$ for each factor of $v$.
Hence a chaos of order $k$  incurs the additional loss $\eps^{-k}$ appearing in the unweighted counterpart of \eqref{moment}. 
\end{remark}

The cubic chaos below, appearing in \eqref{HG16} and \eqref{WE10}, has an additional structure that allows us to improve the generic weighted estimate above \eqref{moment}. In particular, the radial structure together with the projection onto the zero Fourier mode yields one additional gain of $w_\eps$,
so that only two powers of $w_\eps$, rather than three, are enough to control this term.
\begin{lemma}\label{LEM:cubic}
Let $0<\eta \ll 1$. For any finite $p \ge 1$, we have 
\begin{align*}
\bigg(\E_{\mu^\perp_{u_\eps}}   \Big\|  w_\eps^2 \P_{m=0}( \mathbf{e}_{\textup{rad}}^{u_\eps} \cdot  \Wick{|v|^2v}_\eps    )  \Big\|_{C^{-3\eta}}^p \bigg)^{\frac 1p} \les p^{\frac 32} \abs{\log \eps}^2.
\end{align*}
Here $\P_{m=0}$ denotes the projection onto the zero Fourier mode,
\begin{align*}
\P_{m=0}f(r)\coloneqq \frac{1}{2\pi} \int_0^{2\pi} f(r,\dr) d \dr,
\end{align*}
and $\mathbf{e}_{\textup{rad}}^{u_\eps}=\frac{u_\eps}{|u_\eps|}$ is the radial direction of the vortex $u_\eps$ explained in \eqref{PRO1}. In particular, for any $\kappa>0$,
\begin{align}
\mu_{u_\eps}^\perp(\mathcal{G}_{\eps,2}^c) \les_{\eta} e^{-c_\eta \eps^{-2\kappa}}  \to 0,
\label{WE9}
\end{align}
as $\eps \to 0$, where $\mathcal{G}_{\eps,2}\coloneqq \Big\{ \big\|  w_\eps^2 \P_{m=0}( \mathbf{e}_{\textup{rad}}^{u_\eps} \cdot  \Wick{|v|^2v}_\eps    )  \big\|_{C^{-3\eta}} \le \abs{\log \eps}^2 \eps^{-3\kappa}   \Big \}$.
\end{lemma}

\begin{remark} 
The proof of Lemma~\ref{LEM:cubic} requires a finer use of the vortex geometry in Section~\ref{SEC:RACLT}. The resulting one-weight gain, compared with the generic cubic estimate \eqref{moment}, is essential for preserving the  scaling $\be_\eps \ge \eps^{-4-}$. A cruder use of the generic cubic estimate would lead to the stronger condition $\be_\eps \ge \eps^{-10-}$; see Remark~\ref{REM:cubic}.
\end{remark}

\begin{proof}[Proof of Lemma~\ref{LEM:cubic}]
It suffices to prove 
\begin{align}
\bigg(\E_{\mu^\perp_{u_\eps}}   \Big\|  w_\eps^2 \P_{m=0}( \mathbf{e}_{\textup{rad}}^{u_\eps} \cdot  \Wick{|v|^2v}_\eps    )  \Big\|_{C^{-3\eta}}^p \bigg)^{\frac 1p} \les p^{\frac 32} \abs{\log \eps}^2,
\end{align}
which yields \eqref{WE9}. 
By the zero-mode projection $\P_{m=0}$, every cubic term contributing to the zero mode contains at least one factor in the sector $|m| \neq 1$. Indeed, if all three factors belonged to the sector $|m|=1$, their angular frequencies would satisfy $m_1,m_2, m_3 \in \{-1,1\}$,  whereas the zero-mode condition requires $m_1+m_2+m_3=0$. This is impossible, since $m_1+m_2+m_3 \in \{-3,-1,1,3\}$.

We may therefore treat one factor in each contributing cubic monomial using the covariance estimate on the sector $|m| \neq 1$ from Lemma~\ref{LEM:coercivity}
\begin{align}
\| \P_{|m| \neq 1 } h\|_{H^1}^2 \les \abs{\log \eps}^2 \jb{ \P_{|m| \neq 1}h, \mathcal{L}_{u_\eps} \P_{|m| \neq 1}h   },
\label{MK1}
\end{align}
while the remaining two factors are controlled by the weighted covariance estimate from \eqref{SS9}
\begin{align}
w_\eps \mathcal{L}_{u_\eps}^{-1} w_\eps \les \abs{\log \eps} (-\Dl)^{-1}.
\label{CB2}
\end{align}
Using the variational characterization and \eqref{MK1},
 \begin{align*}
&\jb{\P_{|m| \neq 1 } f, \mathcal{L}_{u_\eps}^{-1} \P_{|m| \neq 1 } f  }=\sup_{\substack{v \neq 0\\ v=\P_{|m| \neq 1}v }} \frac{ |\jb{\P_{|m| \neq 1 } f,v} |^2  }{\jb{v, \mathcal{L}_{u_\eps}   v} }\\ 
&|\jb{f, \P_{|m| \neq 1 } v} |^2 \les  \|f \|_{H^{-1}}^{2} \abs{\log \eps}^2   \jb{\P_{|m| \neq 1 } v, \mathcal{L}_{u_\eps} \P_{|m| \neq 1 } v  }. 
\end{align*}
Consequently,
\begin{align}
\E_{\mu^\perp_{u_\eps} }\big[ |\jb{ \P_{|m| \neq 1}v, f} |^2 \big]=\jb{\P_{|m| \neq 1 } f, \mathcal{L}_{u_\eps}^{-1} \P_{|m| \neq 1 } f  }  \les |\log \eps |^2  \| f\|_{H^{-1}}^2.
\end{align}
This, together with \eqref{SS9}, implies that
\begin{align}
\P_{|m| \neq 1 } \mathcal{L}_{u_\eps}^{-1} \P_{|m| \neq 1 } \les \abs{\log \eps}^2 (-\Dl)^{-1}. 
\label{CB1}  
\end{align}
By Wick's theorem, each term in the second moment of the cubic chaos is a product of three covariance factors. We therefore apply the unweighted covariance estimate \eqref{CB1} to the factor with $\P_{|m| \neq 1}$ and the weighted covariance estimate \eqref{CB2} to the remaining two factors. Consequently,
\begin{align*}
\sup_{x\in B_1} \E_{\mu^\perp_{u_\eps} }\big[ | \Dl_j F_\eps(x)|^2 \big] \les \abs{\log \eps}^4 (1+j)^2, \qquad F_\eps =w_\eps^2 \P_{m=0}( \mathbf{e}_{\textup{rad}}^{u_\eps} \cdot  \Wick{|v|^2v}_\eps),   
\end{align*}
where $\Dl_j$ denotes the Littlewood--Paley projection defined in \eqref{SS10}, so that $\Dl_j F_\eps(x)=\jb{F_\eps, K_j(x,\cdot)}$.
The remaining part follows by applying hypercontractivity and Bernstein's inequality, as in \eqref{CB3}, \eqref{CB4} and \eqref{SS11}.
\end{proof}

Recall that  $D_\eps(x)= \big( \mathcal{L}_{u_\eps}^{-1}-(-\Dl)^{-1} \big)(x,x)$ is the difference between the covariance matrices in Lemma~\ref{LEM:diff} and \eqref{diffcov}, which arises when changing the Wick powers with respect to the new Gaussian measure $\mu^\perp_{u_\eps}$. 
To study the limit $\eps \to 0$, we investigate the growth rate and structure of
$D_\eps$ as $\eps \to 0$.
\begin{lemma}\label{LEM:Deps}
Let $0<\eta \ll 1$. Then,  we have the following:
\begin{itemize}
\item[\textup{(i)}] As $\eps \to 0$,
\begin{align}
\| D_{\eps} \|_{ B_{1,1}^{2\eta} (B_1; \R^{2\times 2}) }\les \eps^{-2\eta- }, \qquad \| D_\eps \|_{L^2(B_1; \R^{2\times 2} ) } \les \eps^{-1-}.
\label{WE17}
\end{align}

\item[\textup{(ii)}] $D_\eps$ is diagonal in the radial-angular frame. More precisely, for $x \neq 0$,
\begin{align}
D_\eps(x)=d_{\textup{rad}, \eps}(|x|) \mathbf{e}_{\textup{rad}}^{u_\eps}(x)  \otimes \mathbf{e}_{\textup{rad}}^{u_\eps}(x)+d_{\textup{ang}, \eps }(|x|)    \mathbf{e}_{\textup{ang}}^{u_\eps}(x) \otimes \mathbf{e}_{\textup{ang}}^{u_\eps}(x)
\label{CK5} 
\end{align}
for some radial $d_{\textup{rad}, \eps}$ and $d_{\textup{ang}, \eps}$, where\footnote{$\mathbf{e}_{\textup{rad}}^{u_\eps}$ and $\mathbf{e}_{\textup{ang}}^{u_\eps}$ are the radial and angular directions of the vortex $u_\eps$ explained in \eqref{PRO1}.} 
$\mathbf{e}_{\textup{rad}}^{u_\eps}=\frac{u_\eps}{|u_\eps|}$ and $\mathbf{e}_{\textup{ang}}^{u_\eps}=i\mathbf{e}_{\textup{rad}}^{u_\eps}$.

\item[\textup{(iii)}] Set $\al_\eps(x)\coloneqq   \big[ (\textup{Tr} D_\eps(x) )\Id_{2\times 2}+2 D_{\eps}(x) \big] u_\eps(x)   $ in \eqref{HG17}. Then
\begin{align}
\al_\eps(x)=\rho_\eps(|x|)(3d_{\textup{rad}, \eps}(|x|) +d_{\textup{ang}, \eps}(|x|)   )\mathbf{e}_{\textup{rad}}^{u_\eps}(x).
\label{WE6} 
\end{align}
Moreover, 
\begin{align}
\jb{\al_\eps, \mathcal{L}_{u_\eps}^{-1} \al_\eps  }_{L^2(B_1;\R^2)} \les \eps^2 \| \al _\eps \|_{L^2}^2.
\label{WE5}
\end{align}
\end{itemize}
\end{lemma}

\begin{remark} 
The proof of Lemma~\ref{LEM:Deps} also requires a finer use of the vortex geometry in Section~\ref{SEC:RACLT}, where the radial-angular decomposition and the spectral properties of $\mathcal{L}_{u_\eps}$ are developed.  In particular, since $\al_\eps$ in \eqref{WE6} lies entirely in the radial direction of the vortex, we can exploit the much stronger radial mass gap  $\mathcal{L}_{\textup{rad}} \ges \eps^{-2}$ from Lemma~\ref{LEM:massgap}. Here $\mathcal{L}_{\textup{rad}}$ is the component of the linearized operator $\mathcal{L}_{u_\eps}$ along the radial direction of the vortex, defined in \eqref{RRcoord}. This yields the $\eps^2$ gain in \eqref{WE5}.
This radial structure is crucial for preserving the scaling $\be_\eps \ge \eps^{-4-}$. 
\end{remark}

\begin{proof}[Proof of Lemma~\ref{LEM:Deps}]
We first prove \eqref{WE17}. It suffices to prove  
\begin{align}
\| D_\eps \|_{L^1} \les \abs{\log \eps}^3, \qquad \| \nb D_\eps \|_{L^1} \les \eps^{-1} \abs{\log \eps}^3, 
\label{CK16}
\end{align}
where  $D_\eps(x)=\big( \mathcal{L}_{u_\eps}^{-1}-(-\Dl)^{-1} \big)(x,x)$.
Then, using $\| f\|_{B_{1,1}^s} \les \| f\|_{L^1}^{1-s} \| f\|_{W^{1,1}}^s+\| f\|_{L^1}$ for the $B^{2\eta}_{1,1}$ estimate,  and the Sobolev embedding $W^{1,1} \hookrightarrow L^2$ in 2D for the $L^2$ estimate, we obtain the desired bounds in \eqref{WE17}  
\begin{align}
\| D_\eps \|_{ B^{2\eta}_{1,1} } \les \eps^{-2\eta-}, \qquad \| D_\eps \|_{L^2} \les \eps^{-1-}.
\end{align}
Hence, we now focus on proving \eqref{CK16}. For positive operators $\mathcal{L}_{u_\eps}^{-1}$ and $(-\Dl)^{-1}$, $\mathcal{L}_{u_\eps}^{-1}=\int_0^\infty e^{-t \mathcal{L}_{u_\eps} } dt$ and $(-\Dl)^{-1}=\int_0^\infty e^{t \Dl} dt$.
Denoting the  heat kernels of $e^{-t \mathcal{L}_{u_\eps} }$ and $e^{t\Dl}$ by $K_\eps$ and $K$, respectively, we write
\begin{align}
\mathcal{L}_{u_\eps}^{-1}(x,y)-(-\Dl)^{-1}(x,y)=\int_0^\infty \big(K_\eps(t,x,y)-K(t,x,y) \big) dt.
\label{CJ10} 
\end{align}
Although both Green kernels have logarithmic diagonal singularities in two dimensions, their difference is well defined by Lemma~\ref{LEM:diff}. Hence,
\begin{align*}
D_\eps(x)&=\big( \mathcal{L}_{u_\eps}^{-1}-(-\Dl)^{-1} \big)(x,x)=\int_0^\infty (K_\eps-K)(t,x,x)dt.
\end{align*}
Then,
\begin{align}
D_\eps(x)&=\int_0^{\eps^2} (K_\eps-K)(t;x,x)dt+\int_{\eps^2}^\infty K_\eps(t;x,x)dt-\int_{\eps^2}^\infty K(t;x,x)dt \notag \\
&=\I_1+\I_2-\I_3,
\label{CJ1}
\end{align}
where the two heat kernels are kept together for $0<t<\eps^2$ to preserve the cancellation of the ultraviolet singularity\footnote{
Since $\mathcal{L}_{u_\eps}=-\Dl+B_{u_\eps}$ has the same principal part as $-\Dl$, both heat kernels have the same leading diagonal singularity 
$K_\eps(t,x,x)$, $K(t,x,x) \sim \frac{1}{4\pi t} \Id_{2\times 2}$ as $t \to 0$.
Consequently, their diagonal integrals diverge logarithmically at $t=0$ when considered separately.}  as $ t \to 0$, whereas for $t \ge \eps^2$ no such singularity is present and they can be treated separately; see \eqref{CJ11} and \eqref{CJ12} for the estimates motivating the cutoff at $\eps^2$. Since the heat kernels admit the spectral representations
\begin{align*}
K_\eps(t,x,y)=\sum_{j\ge 1} e^{-t \ld_{j,\eps}} E_{j,\eps }(x) \otimes E_{j,\eps }(y), \qquad K(t,x,y)=\sum_{j\ge 1} e^{-t \mu_{j}} e_j(x) \otimes e_j(y),
\end{align*}
where\footnote{Here $\{E_{j,\eps}\}_{j \ge 1}$ and $\{e_j\}_{j \ge 1}$ are $L^2(B_1;\R^2)$-orthonormal eigenbases of $\mathcal{L}_{u_\eps}$ and $-\Dl$, respectively.} $\mathcal{L}_{u_\eps} E_{j,\eps}=\ld_{j,\eps} E_{j,\eps} $ with $\| E_{j,\eps}\|_{L^2}=1$ and $-\Dl e_j= \mu_j e_j$ with $\| e_j \|_{L^2}=1$,  
\begin{align}
\I_2= \sum_{j=1}^\infty  \frac{e^{-\eps^2 \ld_{j,\eps} }}{ \ld_{j,\eps} } E_{j,\eps}(x) \otimes E_{j,\eps}(x), \qquad \I_3= \sum_{j=1}^\infty  \frac{e^{-\eps^2 \mu_{j } }}{ \mu_{j } } e_j(x) \otimes e_j(x). 
\label{CJ2}
\end{align}
Hence, estimating $\I_2$ and $\I_3$  reduces to estimating the corresponding spectral sums. Using the 2D Weyl law $\mu_j \sim j$ together with $\| \nb e_j \|_{L^2}^2=\mu_j \| e_j\|_{L^2}^2=\mu_j$,
\begin{align}
\| \I_3\|_{L^1} &\le \sum_{j=1}^\infty  \frac{e^{-\eps^2 \mu_{j} }}{ \mu_{j} } \| e_j\|_{L^2}^2 \les \sum_{j=1}^\infty \frac{ e^{-c \eps^2 j}  }{j} \sim \abs{\log \eps} \notag \\
\| \nb \I_3\|_{L^1} &\les \sum_{j=1}^\infty  \frac{e^{-\eps^2 \mu_{j} }}{ \mu_{j} } \| e_j\|_{L^2} \| \nb e_j\|_{L^2} \les \sum_{j=1}^\infty \frac{ e^{-c \eps^2 j}} {\sqrt{j}} \les \eps^{-1}, 
\label{CKK10} 
\end{align}
where the leading orders come from $\sum_{ j \les \eps^{-2}}  j^{-1} \sim \log(\eps^{-2})$ and $\sum_{j \les \eps^{-2}} j^{-\frac 12} \sim \eps^{-1} $, while the contributions from $j \gg \eps^{-2}$ are suppressed by the exponential decay.
This proves \eqref{CK16} for $\I_3$.


We now study $\I_2$ in \eqref{CJ1} and \eqref{CJ2}. 
By the spectral decomposition into Fourier sectors and translation modes established in Remark~\ref{REM:sector1} and Lemmas~\ref{LEM:eigenvalue},~\ref{LEM:coercivity}, we write
\begin{align}
\| \I_2\|_{L^1} &\le \sum_{j =1}^\infty  \frac{e^{-\eps^2 \ld_{j,\eps} }}{ \ld_{j,\eps} }=S^{\textup{tran}}_{|m|=1}+S^{\perp \textup{tran}}_{|m|=1}+S_{|m| \neq 1} \notag \\
\| \nb \I_2\|_{L^1} & \les\sum_{j =1}^\infty  \frac{e^{-\eps^2 \ld_{j,\eps} }}{ \ld_{j,\eps} } \| \nb E_{j,\eps} \|_{L^2}=\J^{\textup{tran}}_{ |m|=1}+\J^{\perp \textup{tran}}_{ |m|=1}+\J_{ |m| \neq 1},
\label{CJ3} 
\end{align}
where the three terms correspond to the two translation modes in the $|m|=1$ sector, the remaining $|m|=1$ modes, and the $|m| \neq 1$ modes; see \eqref{CJ4}, \eqref{CJ7}, and \eqref{CJ8}.

We first control the translation modes $S^{\textup{tran}}_{|m|=1}$ and $\J^{\textup{tran}}_{ |m|=1}$. Recall from Lemma~\ref{LEM:eigenvalue} that $\ld_\eps=\ld_{1,\eps}=\ld_{2,\eps}=\frac{2}{\abs{\log \eps}}(1+o_\eps(1))$.
Also,  from \eqref{defBe}, $\mathcal{L}_{u_\eps}=-\Dl+B_{u_\eps}$ and $B_{u_\eps}\ge -\eps^{-2}\Id_{2\times 2}$. Then, we have  $\ld_{j,\eps}= \jb{E_{j,\eps}, \mathcal{L}_{u_\eps } E_{j,\eps} } \ge \| \nb E_{j,\eps} \|_{L^2}^2-\eps^{-2} \|E_{j,\eps} \|_{L^2}^2 $. Hence  
\begin{align}
\| \nb E_{j,\eps} \|_{L^2} \les \ld_{j,\eps}^{\frac 12}+ \eps^{-1}.
\label{CK18} 
\end{align} 
This implies that 
\begin{align}
S^{\textup{tran}}_{|m|=1} = \sum_{j=1}^2   \frac{ e^{-\eps^2 \ld_\eps}    }{\ld_\eps} \les \abs{\log \eps}, \qquad \J^{\textup{tran}}_{ |m|=1} = \sum_{j=1}^2 \frac{ e^{-\eps^2 \ld_\eps}    }{\ld_\eps}  \| \nb E_j\|_{L^2} \les \eps^{-1} \abs{\log \eps}.
\label{CJ4}
\end{align}
We next estimate the contribution $S_{|m| \neq 1}$ and $\J_{ |m| \neq 1}$ in \eqref{CJ3}. Recall from Lemma~\ref{LEM:coercivity} that $\jb{h, \mathcal{L}_{u_\eps} h } \ges \frac{1}{\abs{\log \eps}^2} \| h\|_{H^1}^2$ for $h= \P_{|m| \neq 1}h$. Ordering the eigenvalues of $\mathcal{L}_{u_\eps }$ restricted to the $|m| \neq 1$ sectors increasingly as $\ld_{k,\eps}^{ \neq 1}$, the min-max principle yields
\begin{align}
\ld_{k,\eps}^{ \neq 1} \ges \frac{\mu_k}{\abs{\log \eps}^2}\sim \frac{k}{\abs{\log \eps}^2},
\label{CJ5}  
\end{align}
where $\mu_k$ denotes the $k$-th eigenvalue of $-\Dl$ and $\mu_k \sim k$ thanks to the 2D Weyl law. Using again Lemma~\ref{LEM:coercivity} for $E_{k,\eps}= \P_{|m| \neq 1}E_{k,\eps}$, we have $\ld_{k,\eps}^{ \neq 1}=\jb{E_{k,\eps}, \mathcal{L}_{u_\eps} E_{k,\eps} } \ges \abs{\log \eps}^{-2} \| E_{k,\eps} \|_{H^1}^2
$. This shows
\begin{align}
\| \nb E_{k,\eps} \|_{L^2} \les \abs{\log \eps} \sqrt{\ld_{k,\eps}^{ \neq 1}}.
\label{CJ6}
\end{align}
Using \eqref{CJ5}, $\sum_{k \ge 1} \frac{e^{-ak} }{k} \sim |\log a|$, and \eqref{CJ6},
\begin{align}
S_{|m| \neq 1}&=\sum_{k \ge 1} \frac{ e^{-\eps^2  \ld_{k,\eps}^{ \neq 1}}  }{\ld_{k,\eps}^{ \neq 1}}  \les  \abs{\log \eps}^2 \sum_{k \ge 1}  \frac{ e^{-c \eps^2 k/\abs{\log \eps}^2}   }{k} \les \abs{\log \eps}^3   \notag \\
\mathcal{J}_{|m| \neq 1}&=\sum_{k \ge 1} \frac{ e^{-\eps^2  \ld_{k,\eps}^{ \neq 1}}  }{\ld_{k,\eps}^{ \neq 1}} \| \nb E_{k,\eps} \|_{L^2} \les \abs{\log \eps}^2 \sum_{k \ge 1}  \frac{ e^{-c \eps^2 k/\abs{\log \eps}^2}   }{\sqrt{k}}\les \eps^{-1}\abs{\log \eps}^3,
\label{CJ7} 
\end{align}
where in the last line we used $\sum_{k \ge 1}  k^{-\frac 12} e^{-ak} \les a^{-1/2}$ with $a=\eps^2/\abs{\log \eps}^2$. We next estimate the contribution $S_{|m| = 1}^{\perp \textup{tran}}$ and $\J_{ |m| = 1}^{\perp \textup{tran}}$ in \eqref{CJ3}.
Ordering the eigenvalues of $\mathcal{L}_{u_\eps}$ restricted to the non-translation part of the $|m|=1$ sector increasingly as $\ld_{j,\eps}^{=1}$, $j \ge 1$, Proposition~\ref{PROP:spec} yields 
\begin{align*}
\ld_{j,\eps}^{=1} \ge c_0, \qquad j \ge 1,
\end{align*}
uniformly in $\eps>0$ for some $c_0>0$. The uniform spectral gap alone, however, is not sufficient to sum over the infinitely many modes. We therefore first decompose the spectrum into dyadic intervals
\begin{align}
2^{\ell} c_0 \le \ld_{j,\eps}^{=1} < 2^{\ell +1}c_0, \qquad \ell\ge 0.
\label{CJ9}
\end{align}
By Lemma~\ref{LEM:counting}, the number of eigenvalues $\ld_{j,\eps}^{=1} $ in the $\ell$-th interval is bounded by
\begin{align}
\#\big\{ j\ge 1: 2^{\ell}c_0  \le   \ld_{j,\eps}^{=1}< 2^{\ell+1}c_0  \big\}\les 1+\abs{\log \eps}+2^{\frac{\ell}{2}}.
\label{CK17} 
\end{align}
Using the dyadic decomposition \eqref{CJ9}, the counting estimate \eqref{CK17}, and $\| \nb E_{j,\eps}^{=1} \|_{L^2}\les \sqrt{\ld_{j,\eps}^{=1} } +\eps^{-1}$ from \eqref{CK18}, we obtain
\begin{align}
S^{\perp \textup{tran}}_{|m|=1}&=\sum_{j=1}^\infty \frac{e^{-\eps^2 \ld_{j,\eps}^{=1} } }{\ld_{j,\eps}^{=1}}  \les \sum_{\ell \ge 0}  \frac{ e^{-c \eps^2 2^{\ell}}   }{2^{\ell}}\big( \abs{\log \eps}+  2^{\ell /2} \big) \les \abs{\log \eps},  \notag  \\
\J^{\perp \textup{tran}}_{|m|=1}&= \sum_{j=1}^\infty \frac{e^{-\eps^2 \ld_{j,\eps}^{=1} } }{\ld_{j,\eps}^{=1}} \Big(\sqrt{\ld_{j,\eps}^{=1} } +\eps^{-1}\Big)
\notag \\
& \les \sum_{\ell \ge 0}  e^{-c \eps^2 2^{\ell}} 2^{-\ell /2} \big( \abs{\log \eps}+  2^{\ell /2} \big)    + \eps^{-1 } \abs{\log \eps} \les \eps^{-1 } \abs{\log \eps}, 
\label{CJ8}
\end{align}
where we used $\sum_{\ell \ge 0}e^{-c \eps^2 2^{\ell} } \les \abs{\log \eps} $. Combining \eqref{CJ3}, \eqref{CJ4}, \eqref{CJ7} and \eqref{CJ8}, we prove \eqref{CK16} for $\I_2$, that is,
\begin{align}
\| \I_2 \|_{L^1} \les \abs{\log \eps}^3, \qquad \| \nb \I_2 \|_{L^1} \les \eps^{-1} \abs{\log \eps}^3. 
\label{CJ15}
\end{align}
We now study $\I_1$ in \eqref{CJ1}. Recall that $e^{-t \mathcal{L}_{u_\eps} }- e^{t\Dl}=-\int_0^t e^{(t-s)\Dl } B_{u_\eps} e^{-s\mathcal{L}_{u_\eps}} $, where $\mathcal{L}_{u_\eps}=-\Dl+B_{u_\eps}$. At the level of heat kernels, this gives
\begin{align}
K_\eps(t,x,y)-K(t,x,y)=-\int_0^t  \int_{B_1} K(t-s,x,z)B_{u_\eps}(z)K_\eps(s,z,y)dzds,
\label{CJ13}
\end{align}
where $K_\eps$ and $K$ are the heat kernels introduced in \eqref{CJ10}. Recall the heat kernel estimates
\begin{align}
&|K(t,x,z) | \les t^{-1} e^{-c|x-z|^2/t} \notag \\ 
&|K_\eps(t,x,y)| \les e^{ct \|B_{u_\eps}\|_{L^\infty} } t^{-1} e^{-c|x-y|^2/t} \notag \\
&|\nb_x K(t,x,z) | +|\nb_z K(t,x,z) | \les t^{-3/2} e^{-c|x-z|^2/t}.
\label{CJ11} 
\end{align}
Since $\| B_{u_\eps} \|_{L^\infty} \les \eps^{-2} $, we have $e^{ct \| B_{u_\eps} \|_{L^\infty}} \les e^{ct/\eps^2}$. Hence 
\begin{align}
|K_\eps(t,x,y)| \les  t^{-1} e^{-c|x-y|^2/t}, \qquad t \le \eps^2.
\label{CJ12}
\end{align}
Combining \eqref{CJ13}, \eqref{CJ11} and \eqref{CJ12},
\begin{align}
| (K_\eps-K)(t,x,x) | \les \eps^{-2} \int_0^t  \int_{B_1} \Big( \frac 1{t-s}e^{-c\frac{|x-z|^2}{t-s} } \Big) \Big(\frac 1s  e^{-c \frac{|z-x|^2}{s}  } \Big) dzds  \les \eps^{-2} \int_0^t \frac 1t ds \les \eps^{-2}. 
\label{CJ14}  
\end{align}
This implies that
\begin{align}
\| \I_1 \|_{L^1} \le \int_0^{\eps^2} \| (K_\eps-K)(t,\cdot, \cdot)\|_{L^1}dt \les \eps^{-2} \cdot \eps^{2}=1.
\label{CJ16}
\end{align}
To estimate $\| \nb I_1 \|_{L^1}$, in addition to \eqref{CJ13}, we use the reverse-order Duhamel identity $e^{-t \mathcal{L}_{u_\eps} }- e^{t\Dl}=-\int_0^t e^{-(t-s)\mathcal{L}_{u_\eps} } B_{u_\eps} e^{s\Dl}$, which, at the level of heat kernels, gives
\begin{align*}
K_\eps(t,x,y)-K(t,x,y)=-\int_0^t  \int_{B_1} K_\eps(t-s,x,z)B_{u_\eps}(z)K(s,z,y)dzds.
\end{align*}
In this representation, the $y$-derivative $\nb_y$ falls only on the free heat kernel $K$, while in \eqref{CJ13} the $x$-derivative $\nb_x$ falls only on $K$. Thus, using the gradient estimate in \eqref{CJ11} for the free heat kernel in both cases, we obtain the desired bound for $\nb \I_1$, following \eqref{CJ14},
\begin{align*}
|\nb_x (K_\eps-K)(t,x,x) | \les \eps^{-2}t^{-\frac 12}, \qquad |\nb_y (K_\eps-K)(t,x,x) | \les \eps^{-2}t^{-\frac 12}. 
\end{align*}
This implies that
\begin{align}
\| \nb \I_1 \|_{L^1} \les \int_0^{\eps^2} \eps^{-2} t^{-\frac 12}dt=2\eps^{-1}.
\label{CJ17}
\end{align}
Since $D_\eps=\I_1+\I_2-\I_3$ from \eqref{CJ1}, combining \eqref{CKK10}, \eqref{CJ15}, \eqref{CJ16}, and \eqref{CJ17},
\begin{align*}
\| D_\eps \|_{L^1} \les \abs{\log \eps}^3, \qquad \| \nb D_\eps \|_{L^1} \les \eps^{-1} \abs{\log \eps}^3.
\end{align*}
This completes the proof of \eqref{CK16}.

We now prove \eqref{CK5}. Note that the vortex $u_\eps(x)=\rho_\eps(x)e^{i\dr}$ is rotation-equivariant. More precisely, for every $\al$, letting $R_\al$ denote the rotation by angle $\al$, $u_\eps(R_\al x)= R_\al  u_\eps(x) $. Consequently, the potential $B_{u_\eps}$ in \eqref{defBe1} is also rotation-equivariant: $B_{u_\eps}(R_\al x)=R_\al B_{u_\eps}(x) R_\al^\mathrm{T}  $. Since the Dirichlet Laplacian is rotation invariant, both $\mathcal{L}_{u_\eps}=-\Dl+B_{u_\eps}$ and $\mathcal{L}_{u_\eps}^{-1}$ are rotation-equivariant, that is,
$G_{u_\eps}(R_\al x, R_\al y)=R_\al G_{u_\eps}(x,y) R_\al^{\mathrm{T}}$.
The Dirichlet covariance $(-\Dl)^{-1}$ has the same symmetry. Hence, the covariance difference $D_\eps=\s_\eps-\s$ introduced in \eqref{diffcov} and Lemma~\ref{LEM:diff} is rotation-equivariant as well; namely,
\begin{align}
D_\eps(R_\dr x)=R_{\dr} D_\eps(x) R_\dr^{\mathrm{T}}.
\label{CK0} 
\end{align}
For $x=(r,\dr)$, we have $x=R_\dr (r,0)$. Hence, by \eqref{CK0}, 
\begin{align}
D_\eps(r,\dr)= R_\dr D_\eps(r,0)R_\dr^{\mathrm{T}}, 
\label{CK1}
\end{align}
where $D_\eps(r,0)=\begin{pmatrix}
a(r) & c(r) \\
c(r) & b(r)
\end{pmatrix}$  for some radial $a, b, c$.
For the degree one vortex $u_\eps=\rho_\eps(r)e^{i \dr}$, identifying $\C \simeq \R^2$, we have   $\mathbf{e}_{\textup{rad}}^{u_\eps}=\frac{u_\eps}{|u_\eps|}=(\cos \dr, \sin \dr)$. Hence, $\mathbf{e}_{\textup{rad}}^{u_\eps}(x)=R_\dr e_1$ and  $\mathbf{e}_{\textup{ang}}^{u_\eps}=R_\dr e_2=(-\sin \dr, \cos \dr)$, where $e_1, e_2$ are the standard basis vectors of $\R^2$. Thus, 
$R_\dr=(\mathbf{e}_{\textup{rad}}^{u_\eps}, \mathbf{e}_{\textup{ang}}^{u_\eps})$ 
is the change of basis matrix from the radial-angular moving frame to the Cartesian frame.
Therefore, the matrix representing $D_\eps(r,\dr)$ in the radial-angular moving frame is $D_\eps^{\textup{moving}}(r,\dr)= R_\dr^\mathrm{T} D_{\eps}(r,\dr )R_\dr$.
Combining this with \eqref{CK1}, we obtain
\begin{align}
D_\eps^{\textup{moving}}(r,\dr)=D_\eps(r,0)=\begin{pmatrix}
a(r) & c(r) \\
c(r) & b(r)
\end{pmatrix}.
\label{CK4}
\end{align}
We now show that $c(r)=0$. For the reflection
$S=\begin{pmatrix}1 &0 \\ 0 & -1
\end{pmatrix}$ across the $x$-axis, the vortex $u_\eps$ is also equivariant, namely,
$u_\eps(Sx)=Su_\eps(x)$. Therefore, by the same argument as in \eqref{CK0}, the covariances inherit the same equivariance, and hence
\begin{align}
D_\eps(Sx)=S D_\eps(x)S^{\mathrm{T}}.
\label{CK2}
\end{align}
Since the reflection $S$ across the \(x\)-axis fixes $(r,0)$, that is, $S(r,0)=(r,0)$, we have 
\begin{align}
D_\eps(S(r,0))=D_\eps(r,0)=\begin{pmatrix}
a(r) & c(r) \\
c(r) & b(r)
\end{pmatrix}  \qquad \textup{and} \qquad S D_\eps(r, 0)S^{\mathrm{T}}=\begin{pmatrix}
a(r) & -c(r) \\
-c(r) & b(r)
\end{pmatrix}.
\label{CK3}
\end{align}
Combining \eqref{CK2} and \eqref{CK3} yields $c(r)=0$. Therefore, from \eqref{CK4}, $D_\eps^{\textup{moving}}(r,\dr)=\begin{pmatrix}
a(r) & 0 \\
0 & b(r)
\end{pmatrix}$, that is,
\begin{align*}
D_\eps(x)=d_{\textup{rad}, \eps}(|x|) \mathbf{e}_{\textup{rad}}^{u_\eps}(x)  \otimes \mathbf{e}_{\textup{rad}}^{u_\eps}(x)+d_{\textup{ang}, \eps }(|x|)    \mathbf{e}_{\textup{ang}}^{u_\eps}(x) \otimes \mathbf{e}_{\textup{ang}}^{u_\eps}(x),
\end{align*}
setting $a(r)=d_{\textup{rad}, \eps}(|x|)$ and $b(r)=d_{\textup{ang}, \eps }(|x|)$. This proves \eqref{CK5}.

We now prove \eqref{WE6} and \eqref{WE5}. Recall that $\al_\eps(x)\coloneqq   \big[ (\textup{Tr} D_\eps(x) )\Id_{2\times 2}+2 D_{\eps}(x) \big]  u_\eps(x) $. Since $\textup{Tr}D_\eps=d_{\textup{rad}}+d_{\textup{ang}}$ and $u_\eps=\rho_\eps(r) \mathbf{e}_{\textup{rad}}^{u_\eps}$, in radial-angular coordinates
\begin{align}
\al_\eps(x)=\Big( \rho_\eps(|x|)\big(3d_{\textup{rad}}(|x|)+d_{\textup{ang}}(|x|) \big), 0    \Big)=(a_\eps(|x|), 0). 
\label{CK6} 
\end{align}
This proves \eqref{WE6}. Note that $\al_\eps(x)$ in \eqref{CK6} lies in the $m=0$ Fourier sector and has only a radial component in radial-angular coordinates. Recall from \eqref{AR4} or \eqref{CB6} that 
\begin{align*}
\mathcal{L}_{u_\eps} |_{m=0}=\begin{pmatrix}
\mathcal{L}_{\textup{rad}} &0 \\
0 & \mathcal{L}_{\textup{ang}}
\end{pmatrix}
\end{align*}
since $\partial_\dr=0$ in the $m=0$ sector. Since $\al_\eps=(a_\eps, 0)$ from \eqref{CK6}, $\mathcal{L}_{u_\eps}^{-1} \al_\eps=\begin{pmatrix} \mathcal{L}_{\textup{rad}}^{-1} a_\eps \\ 0
\end{pmatrix}$.
Hence, by the radial mass gap in Lemma~\ref{LEM:massgap},
\begin{align*}
\jb{\al_\eps, \mathcal{L}_{u_\eps}^{-1} \al_\eps }_{L^2(B_1;\R^2)}=\jb{a_\eps, \mathcal{L}_{\textup{rad}}^{-1} a_\eps }  \les \eps^2 \| a_\eps \|_{L^2}^2=\eps^2 \| \al_\eps\|_{L^2}^2.
\end{align*}
This proves \eqref{WE5}.
\end{proof}

Recall that in \eqref{CK17} we used a counting estimate for the non-translation eigenvalues in the $|m|=1$ sector. Writing $\{ \ld_{j,\eps}^{=1} \}_{j \ge 1}$ for these eigenvalues arranged in increasing order, Proposition~\ref{PROP:spec} gives $\ld_{j,\eps}^{=1}  \ge c_0>0$. We now establish the counting estimate used there.
\begin{lemma}\label{LEM:counting}
For every $\Ld \ge c_0$,
\begin{align*}
\# \big\{ j \ge 1: \ld_{j,\eps}^{=1} \le \Ld  \big\} \les 1+\abs{\log \eps} +\sqrt{\Ld}.
\end{align*}
\end{lemma}
\begin{proof}
Recall from \eqref{AR4} that the $m$-th block of $\mathcal{L}_{u_\eps}$ is
\begin{align*}
\mathcal{L}_{u_\eps}^{(m)}\coloneqq 
\begin{pmatrix}
-\partial_r^2  -\frac  1r \partial_r +\frac{3\rho_\eps^2-1}{\eps^2}  & 0  \\
0 &    -\partial_r^2  -\frac  1r \partial_r +\frac{\rho_\eps^2-1}{\eps^2}
\end{pmatrix}
+\frac 1{r^2} \begin{pmatrix}
m^2+1  &  2im  \\
-2im &    m^2+1
\end{pmatrix}.
\end{align*}
The second matrix has eigenvalues
$\frac{(|m|-1)^2  }{r^2}   $ and $\frac{(|m|+1)^2  }{r^2}$. In the $|m|=1$ sector, these reduce to $0$ and $\frac 4{r^2}$. Hence, the angular coupling part is positive semidefinite.  Furthermore, from \eqref{WE1}, $\frac{1-\rho_\eps(r)^2}{\eps^2} \les \frac{1}{\eps^2+r^2}$. Hence, in the quadratic-form sense, the $|m|=1$ block is bounded from below by two copies of $H_\eps\coloneqq -\partial_r^2-\frac 1r \partial_r-\frac{C}{\eps^2+r^2} $ for some $C>0$, that is,
\begin{align*}
\mathcal{L}_{u_\eps}^{(|m|=1)} \ge H_\eps \oplus H_\eps.
\end{align*}
Let $\mu_{j, \eps }$ denote the eigenvalues of $H_\eps \oplus H_\eps$, ordered increasingly. Then, the min-max principle gives $\ld_{j,\eps}^{=1} \ge \mu_{j,\eps}$. This implies
\begin{align}
\# \big\{ j : \ld_{j,\eps}^{=1} \le \Ld  \big\} \le \# \big\{ j : \mu_{j,\eps} \le \Ld  \big\}.
\label{CJ18}
\end{align}
Using the Neumann bracketing argument \cite[XIII.15]{RS78}, the eigenvalue counting function in $\Ld$ for $H_\eps$ satisfies
\begin{align}
\# \big\{ j : \mu_{j,\eps} \le \Ld  \big\} \les 2 \bigg( 1+\int_0^1 \sqrt{\Ld+\frac {C}{\eps^2+r^2} } dr  \bigg) \les 1+\sqrt{\Ld}+\abs{\log \eps}.
\label{CJ19}
\end{align}
Here the $\sqrt{\Ld}$ term reflects the usual eigenvalue counting for the radial kinetic part $-\partial_r^2-\frac 1r \partial_r$, while the additional $\abs{\log \eps}$ contribution comes from the negative potential.  Combining \eqref{CJ18} and \eqref{CJ19}, we complete the proof. 
\end{proof}

Using the eigenvalue counting estimate in Lemma~\ref{LEM:counting}, we obtain an improved unweighted Gaussian tail estimate directly in $H^{-\eta}$, rather than passing through the $C^{-\eta}$ norm. 
\begin{lemma}\label{LEM:tail}
Let $\be_\eps\ge \eps^{-4-}$ and $\dl_\eps$ be as in Lemma~\ref{LEM:nonlinsta}. Then,
\begin{align*}
\mu^\perp_{u_\eps}\Big\{  \| \be_\eps^{-\frac 12} v \|_{H^{-\eta}}  \ge \dl_\eps  \Big\}\les \exp\Big\{ -c   \frac{\be_\eps \dl_\eps^2}{\abs{\log \eps}^2}\Big\} \to 0
\end{align*}
as $\eps \to 0$, where $c>0$ is independent of $\eps>0$.
\end{lemma}
\begin{proof}
In the following we first show that 
\begin{align}
\E_{\mu^\perp_{u_\eps}} \| v\|_{H^{-\eta}}^2 \les \abs{\log \eps}^2.
\label{JA9}
\end{align}
Note that 
\begin{align}
\E_{\mu^\perp_{u_\eps}} \| v\|_{H^{-\eta}}^2 =\textup{Tr}\big( (-\Dl)^{-\frac{\eta}{2}}  \mathcal{L}_{u_\eps}^{-1} (-\Dl)^{-\frac{\eta}{2}}  \big)=\sum_{j=1}^\infty  \frac{ \| E_{j,\eps} \|_{H^{-\eta}}^2 }{\ld_{j,\eps}},
\label{JA10}
\end{align}
where $E_{j,\eps}$ and $\ld_{j,\eps}$ denote the corresponding $L^2$-normalized eigenfunctions and eigenvalues, respectively. We first consider the Fourier sector $|m| \neq 1$. The $H^1$-coercivity in Lemma~\ref{LEM:coercivity} shows $\mathcal{L}_{u_\eps} \ges \abs{\log \eps}^{-2} (-\Dl)$, which implies $\mathcal{L}_{u_\eps}^{-1} \les \abs{\log \eps}^2 (-\Dl)^{-1}
$ on $|m| \neq 1$. Hence, in the sector $|m| \neq 1$,
\begin{align}
\E \| \P_{|m| \neq 1} v\|_{H^{-\eta}}^2 \les \abs{\log \eps}^2 \textup{Tr}\big( (-\Dl)^{-1-\eta} \big) \les \abs{\log \eps}^2,
\label{JA11}
\end{align}
where we used $\textup{Tr}\big( (-\Dl)^{-1-\eta} \big)<\infty$ in 2D. In the $|m|=1$ sector, Lemma~\ref{LEM:eigenvalue} implies that the two lowest modes $j=1,2$ satisfy 
\begin{align}
\sum_{j=1}^2  \frac{ \| E_{j,\eps} \|_{H^{-\eta}}^2 }{\ld_{j,\eps}} \les \sum_{j=1}^2 \frac{   \| E_{j,\eps} \|_{L^2}^2  }{\abs{\log \eps}^{-1}} \les \abs{\log \eps}.
\label{JA12}
\end{align}
We now consider the non-translation modes in the $|m|=1$ sector, namely, the modes other than $j=1,2$. Ordering the eigenvalues of $\mathcal{L}_{u_\eps}$ restricted to the non-translation part of the $|m|=1$ sector increasingly as $\ld_{j,\eps}^{=1}$, $j \ge 1$, Proposition~\ref{PROP:spec} yields $\ld_{j,\eps}^{=1} \ge c_0$ uniformly in $\eps>0$ for some $c_0>0$. By Lemma~\ref{LEM:counting}, for each dyadic shell we have
\begin{align*}
\#\big\{j: 2^k c_0 \le \ld_{j,\eps}^{=1}< 2^{k+1}c_0 \big\} \les 1+\abs{\log \eps}+2^{k/2}.
\end{align*}
This implies that
\begin{align}
\sum_{j=1}^\infty  \frac{ \| E_{j,\eps} \|_{H^{-\eta}}^2 }{\ld^{=1}_{j,\eps}}&=\sum_{k \ge 0} \sum_{\substack{j:\\  2^k c_0 \le \ld_{j,\eps}^{=1}< 2^{k+1}c_0} } \frac{ \| E_{j,\eps} \|_{H^{-\eta}}^2 }{\ld^{=1}_{j,\eps}} \notag \\
& \les \sum_{k \ge 0}2^{-k}(1+\abs{\log \eps}+2^{k/2}) \les \abs{\log \eps}.
\label{JA13}
\end{align}
Combining \eqref{JA10}, \eqref{JA11}, \eqref{JA12}, and \eqref{JA13}, we prove \eqref{JA9}.

Hence, by the standard Gaussian exponential integrability estimate, there exists $c>0$ such that 
\begin{align*}
\E_{\mu^\perp_{u_\eps}} \bigg[ \exp\Big\{  \frac{c}{\abs{\log \eps}^2} \| v\|_{H^{-\eta}}^2 \Big\}  \bigg] \les 1,
\end{align*}
uniformly for all sufficiently small $\eps>0$. Consequently, Markov's inequality yields 
\begin{align*}
\mu^\perp_{u_\eps}\Big\{  \| \be_\eps^{-\frac 12} v \|_{H^{-\eta}}  \ge \dl_\eps  \Big\} \les \exp\Big\{ -c   \frac{\be_\eps \dl_\eps^2}{\abs{\log \eps}^2}\Big\} 
\end{align*}
for all sufficiently small \(\varepsilon\). Finally, writing $\be_\eps \ge \eps^{-4-\s}$, the choice $\dl_\eps=c_\eta \eps^{2+4\eta} \abs{\log \eps}^{-2} $ from Lemma~\ref{LEM:nonlinsta} yields $\be_\eps \dl_\eps^2 \abs{\log \eps}^{-2} \ges \eps^{-\s+8\eta}\abs{\log \eps}^{-6} \to \infty$ provided\footnote{Throughout the paper,
the positive margin $\s$ in the inverse-temperature
assumptions is fixed first, and the auxiliary regularity
exponent $\eta>0$ is then chosen sufficiently small
depending on $\sigma$. In particular, we take
$0<\eta \ll \s$.} $\s > 8\eta$. This completes the proof. 
\end{proof}

\begin{remark} 
We record a crude unweighted estimate in $H^{-\eta}$. Following the same argument as in Lemma~\ref{LEM:Fernique}, but without the weight $w_\eps$, we obtain 
\begin{align*}
\sup_{0<\eps<\eps_0}\E_{\mu^\perp_{u_\eps}} \bigg[   \exp\Big\{ c_\eta \frac{ \eps^{2-2\eta+} }{\abs{\log \eps}}  \|v \|_{H^{-\eta} }^2      \Big\}  \bigg] \les_{\eta}  1.
\end{align*}
Consequently, for every fixed $\dl>0$,
\begin{align*}
\mu^\perp_{u_\eps} \big( \| \be_\eps^{-\frac 12} v\|_{H^{-\eta}} \ge \dl     \big) \les \exp\Big\{ -c \be_\eps \g_\eps^2 \dl^2 \Big\} \to 0
\end{align*}
as $\eps \to 0$ under $\be_\eps \ge \eps^{-4-}$, where $\g_\eps=\frac{\eps^{1-\eta+}}{\sqrt{\abs{\log \eps}}}$. This estimate is sufficient when the radius $\dl>0 $ is fixed. It is, however, too crude for the quantified shrinking radius $\dl_\eps $ used in Lemma~\ref{LEM:nonlinsta}.
\end{remark}

\subsection{Control of the Gibbs density}\label{SUBSEC:controlGibbs}
We are now ready to control the higher-order error term $\mathcal{R}_{\eps, \be_\eps}=\wt{ {\mathcal{R}} }_{\eps, \be_\eps }+\mathcal{E}_{\eps, \be_\eps}$ appearing in Lemma~\ref{LEM:changecoord} and \eqref{HG18}. Based on \eqref{BD2} and \eqref{WE9}, we define the following event capturing the typical size of the Gaussian field $v$ under $\mu^\perp_{u_\eps}$:
\begin{align}
\mathcal{G}_\eps\coloneqq \mathcal{G}_{\eps,1} \cap \mathcal{G}_{\eps,2},
\label{WE22} 
\end{align}
where $\mathcal{G}_{\eps,1}$ and $\mathcal{G}_{\eps,2}$ are defined in \eqref{BD2} and \eqref{WE9}. In the following lemma, we control the higher-order error term on the typical event $\mathcal{G}_\eps$.
\begin{lemma}\label{LEM:LCLT0}
Let  $\be_\eps \ge \eps^{-4-}$. Then 
\begin{align}
\J_{1, \eps}\coloneqq \int_{   \mathcal{G}_\eps    } 
\big| e^{-\wt{ {\mathcal{R}} }_{\eps, \be_\eps }(v,u_\eps)-\mathcal{E}_{\eps, \be_\eps}(v,u_\eps)} -1 \big|  \mu^\perp_{u_\eps} (dv)  \to 0
\label{BD0} 
\end{align}
as $\eps \to 0$. 
\end{lemma}


\begin{proof}
Recall from \eqref{HG16} that $\wt{ \mathcal{R} }_{\eps,\be_\eps}(v, u_\eps ) = \frac{\be^{-1}_\eps }{4 \eps^2} \int_{ B_1} \Wick{|v|^4}_\eps dx+\frac{\be^{-\frac 12}_\eps }{\eps^2}  \int_{B_1 } :\! |v|^2 v \!:_\eps  \cdot u_\eps  dx$. We first control the quartic term. By the duality between $B_{1,1}^\eta$ and $C^{-\eta}$, on the set $\mathcal{G}_\eps$ 
\begin{align}
\bigg| \frac{\be^{-1}_\eps }{4 \eps^2} \int_{ B_1} \Wick{|v|^4}_\eps dx \bigg| &\les \be_\eps^{-1}\eps^{-2} \| w_\eps^4 \Wick{|v|^4}_\eps \|_{C^{-4\eta}} \| w_\eps^{-4} \|_{B^{4\eta}_{1,1} } \notag \\
&\les \be_\eps^{-1}\eps^{-2} \abs{\log \eps}^2 \eps^{-4\kappa} \| w_\eps^{-4} \|_{B^{4\eta}_{1,1} }.
\label{WE7} 
\end{align}
Since $w_\eps(x)=\sqrt{\eps^2+|x|^2}$ in \eqref{weight} satisfies $\| w_\eps^{-4} \|_{L^1}\sim \eps^{-2}$ and $\| \nb  w_\eps^{-4}\|_{L^1} \sim \eps^{-3}$,
the interpolation inequality $\| f\|_{B_{1,1}^s} \les \| f\|_{L^1}^{1-s} \| f\|_{W^{1,1}}^s+\| f\|_{L^1}$ gives 
\begin{align}
\| w_\eps^{-4} \|_{ B_{1,1}^{4\eta}  }\les (\eps^{-2})^{1-4\eta} (\eps^{-3})^{4\eta}=\eps^{-2-4\eta}.
\label{WE8}
\end{align}
Combining \eqref{WE7}, \eqref{WE8}, and $\be_\eps \ge \eps^{-4-\s}$ yields that on the set $\mathcal{G}_\eps$
\begin{align}
\bigg| \frac{\be^{-1}_\eps }{4 \eps^2} \int_{ B_1} \Wick{|v|^4}_\eps dx \bigg| \les \eps^{2+\s} \abs{\log \eps}^2 \eps^{-4\kappa} \eps^{-2-4\eta} \les \eps^{\s-4\eta-4\kappa}\abs{\log \eps}^2 \to 0
\label{WE14}
\end{align}
as $\eps \to 0$, choosing $\s>4\eta+4\kappa$.

We now control the cubic term. Since $u_\eps(x)=\rho_\eps(|x|) \mathbf{e}_{\textup{rad}}^{u_\eps}(x)   $, where $\mathbf{e}_{\textup{rad}}^{u_\eps}=\frac{u_\eps}{|u_\eps|}$,
\begin{align}
\frac{\be^{-\frac 12}_\eps }{\eps^2}  \int_{B_1 } u_\eps \cdot :\! |v|^2 v \!:_\eps  dx&=\frac{2\pi\be^{-\frac 12}_\eps }{\eps^2}  \int_0^1 \rho_\eps(r) \P_{m=0}\big[  \mathbf{e}_{\textup{rad}}^{u_\eps} \cdot \Wick{|v|^2v}_\eps  \big](r) rdr \notag \\
&=\frac{\be^{-\frac 12}_\eps }{\eps^2} \jb{ w_\eps^2 \P_{m=0}\big[  \mathbf{e}_{\textup{rad}}^{u_\eps} \cdot \Wick{|v|^2v}_\eps  \big],  w_\eps^{-2}\rho_\eps    },
\label{WE10} 
\end{align}
where $\P_{m=0}$ is the projection onto the zero Fourier mode $\P_{m=0}f(r)\coloneqq \frac{1}{2\pi} \int_0^{2\pi} f(r,\dr) d \dr$. Then Besov duality gives that on the set $\mathcal{G}_\eps$,
\begin{align}
\bigg| \frac{\be^{-\frac 12}_\eps }{\eps^2}  \int_{B_1 } u_\eps \cdot :\! |v|^2 v \!:_\eps  dx \bigg| &\les \frac{\be^{-\frac 12}_\eps }{\eps^2} \bigg\| w_\eps^2 \P_{m=0}\big[  \mathbf{e}_{\textup{rad}}^{u_\eps} \cdot \Wick{|v|^2v}_\eps  \big] \bigg\|_{C^{-3\eta}} \| w_\eps^{-2} \rho_\eps \|_{B_{1,1}^{3\eta} } \notag \\
&\les \be_\eps^{-\frac 12} \eps^{-2} \abs{\log \eps}^2 \eps^{-3\kappa} \| w_\eps^{-2} \rho_\eps \|_{B_{1,1}^{3\eta} }.
\label{WE11} 
\end{align}
Since $w_\eps(x)=\sqrt{\eps^2+|x|^2}$ in \eqref{weight} satisfies $\| w_\eps^{-2} \rho_\eps \|_{L^1}\les \abs{\log \eps}$ and $\| w_\eps^{-2} \rho_\eps \|_{W^{1,1}}\les \eps^{-1}$, the interpolation inequality as in \eqref{WE8} gives
\begin{align}
\| w_\eps^{-2} \rho_\eps \|_{B_{1,1}^{3\eta}}\les \eps^{-3\eta}\abs{\log \eps}.
\label{WE12}
\end{align}
Combining \eqref{WE11}, \eqref{WE12}, and $\be_\eps \ge \eps^{-4-\s}$ yields that on the set $\mathcal{G}_\eps$
\begin{align}
\bigg| \frac{\be^{-\frac 12}_\eps }{\eps^2}  \int_{B_1 } u_\eps \cdot :\! |v|^2 v \!:_\eps  dx \bigg| \les \eps^{\frac \s2} \abs{\log \eps}^2 \eps^{-3\kappa} \eps^{-3\eta} \abs{\log \eps} \les \eps^{\frac \s2-3\kappa-3\eta}\abs{\log \eps}^3 \to 0
\label{WE13} 
\end{align}
as $\eps \to 0$, choosing $\s>6\eta+6\kappa$. Hence, by \eqref{WE14} and \eqref{WE13}, on the set $\mathcal{G}_\eps$,
\begin{align}
|\wt{ \mathcal{R} }_{\eps,\be_\eps}(v, u_\eps )| \to 0
\label{WE21}
\end{align}
as $\eps \to 0$.

We now control the lower order term $\mathcal{E}_{\eps,\be_\eps}$.
Recall from \eqref{HG17} that $\mathcal{E}_{\eps,\be_\eps}=\mathcal{E}_{\eps,\be_\eps}^{(1)}+\mathcal{E}_{\eps,\be_\eps}^{(2)}$. We first control $\mathcal{E}_{\eps,\be_\eps}^{(1)}$. Besov duality and \eqref{WE17} give that on the set $\mathcal{G}_\eps$,
\begin{align}
|\mathcal{E}_{\eps,\be_\eps}^{(1)}|& \les \frac{\be_\eps^{-1}}{\eps^2 }\bigg( \| w_\eps^{-2} D_\eps \|_{B_{1,1}^{2\eta} } \Big( \|w_\eps^2 \; \Wick{|v|^2}_\eps\|_{C^{-2\eta}}  +\|w_\eps^2 \; \Wick{v \otimes v}_\eps\|_{C^{-2\eta}}       \Big) + \|D_\eps\|_{L^2}^2 \bigg) \notag \\
&\les \frac{\be_\eps^{-1}}{\eps^2 } \Big(\| w_\eps^{-2} D_\eps \|_{B_{1,1}^{2\eta} } \abs{\log \eps} \eps^{-2\kappa}  + \eps^{-2-\kappa} \Big)
\label{WE18} 
\end{align}
for arbitrarily small $\kappa>0$. From \eqref{CK16} and $\| w_\eps^{-2} \|_{L^\infty} \les \eps^{-2}  $, we have 
\begin{align*}
\| w_\eps^{-2} D_\eps \|_{L^1 } &\les \eps^{-2} \abs{\log \eps}^3 \\
\| \nb (w_\eps^{-2} D_\eps ) \|_{L^1} & \les \| \nb w_\eps^{-2} \|_{L^\infty} \| D_\eps \|_{L^1}+ \|w_\eps^{-2} \|_{L^\infty} \| \nb D_\eps \|_{L^1} \les \eps^{-3} \abs{\log \eps}^3,
\end{align*}
where we used $\| \nb w_\eps^{-2} \|_{L^\infty} \les \eps^{-3}$. Hence, by interpolation, 
\begin{align}
\| w_\eps^{-2} D_\eps \|_{B_{1,1}^{2\eta}} \les \| w_\eps^{-2} D_\eps \|_{L^1}^{1-2\eta} \| w_\eps^{-2} D_\eps \|_{W^{1,1}}^{2\eta}+ \| w_\eps^{-2} D_\eps \|_{L^1} \les \eps^{-2-2\eta} \abs{\log \eps}^3.
\label{WE19}
\end{align}
Combining \eqref{WE18}, \eqref{WE19}, and $\be_\eps \ge \eps^{-4-\s}$ yields that on the set $\mathcal{G}_\eps$
\begin{align}
|\mathcal{E}_{\eps,\be_\eps}^{(1)}| \les \be_\eps^{-1} \eps^{-2}\big( \eps^{-2-2\eta-2\kappa}\abs{\log \eps}^4+\eps^{-2-\kappa} \big) \les \eps^{\s-2\eta-2\kappa}\abs{\log \eps}^4 \to 0
\label{WE20}  
\end{align}
as $\eps \to 0$, choosing $\s>2\eta+2\kappa$.

We next control $\mathcal{E}_{\eps,\be_\eps}^{(2)}$. Recall from \eqref{HG17} that under $\mu^\perp_{u_\eps}$,
\begin{align}
Z_\eps(v)=\mathcal{E}_{\eps,\be_\eps}^{(2)}(v,u_\eps)=  \be_\eps^{-\frac 12} \eps^{-2} \jb{\al_\eps, v},
\label{SS2}
\end{align}
where $\al_\eps(x)\coloneqq   \big[ (\textup{Tr} D_\eps(x) )\Id_{2\times 2}+2 D_{\eps}(x) \big] u_\eps(x)   $. Then $Z_\eps \sim \mathcal{N}(0, \s_\eps^2)$, where\footnote{Here and below, when no confusion can arise, 
$\jb{\cdot, \cdot}$ denotes the inner product in $L^2(B_1;\R^2)$.}
\begin{align}
\s_\eps^2=\E_{\mu^\perp_{u_\eps}}\big[ |Z_\eps(v)|^2 \big]= \be_\eps^{-1 } \eps^{-4} \jb{\al_\eps, \mathcal{L}_{u_\eps }^{-1} \al_\eps }.
\label{WE15} 
\end{align} 
From Lemma~\ref{LEM:Deps} and $\al_\eps(x)\coloneqq   \big[ (\textup{Tr} D_\eps(x) )\Id_{2\times 2}+2 D_{\eps}(x) \big] u_\eps(x) $,
\begin{align}
\jb{\al_\eps, \mathcal{L}_{u_\eps}^{-1} \al_\eps  } \les \eps^2 \| \al _\eps \|_{L^2}^2 \les \eps^2 \| D_\eps \|_{L^2}^2 \les \eps^{-\kappa}
\label{WE16}
\end{align}
for arbitrarily small $\kappa>0$. Combining \eqref{WE15}, \eqref{WE16}, and $\be_\eps \ge \eps^{-4-\s}$,
\begin{align}
\s_\eps^2 \les \be_\eps^{-1 } \eps^{-4} \eps^{-\kappa} \les \eps^{\s-\kappa} \to 0
\label{SS5}
\end{align}
as $\eps \to 0$, choosing $\s>\kappa$.

Using the mean value theorem together with $\mathcal{E}_{\eps,\be_\eps}=\mathcal{E}_{\eps,\be_\eps}^{(1)}+\mathcal{E}_{\eps,\be_\eps}^{(2)}$ from \eqref{HG17},
\begin{align}
\big| e^{-\wt{ {\mathcal{R}} }_{\eps, \be_\eps }-\mathcal{E}_{\eps, \be_\eps}} -1 \big|\le \big(|\wt{ {\mathcal{R}} }_{\eps, \be_\eps }|+|\mathcal{E}_{\eps, \be_\eps}^{(1)}|+|\mathcal{E}_{\eps, \be_\eps}^{(2)}| \big) \cdot e^{|\wt{ {\mathcal{R}} }_{\eps, \be_\eps }|+|\mathcal{E}_{\eps, \be_\eps}^{(1)}|+|\mathcal{E}_{\eps, \be_\eps}^{(2)}|}.
\label{SS4}
\end{align}
This, together with \eqref{WE21}, \eqref{WE20}, and $\mathcal{E}_{\eps, \be_\eps}^{(2)}=Z_\eps$ from \eqref{SS2}, implies 
\begin{align*}
\J_{1,\eps}\les e^{\eps^{0+}}  \int_{\mathcal{G}_\eps} (\eps^{0+ }   +|Z_\eps(v)|  ) e^{|Z_\eps(v)|} \mu^\perp_{u_\eps}(dv),
\end{align*}
where under $\mu_{u_\eps}^\perp$, $Z_\eps(v) \sim \mathcal{N}(0,\s_\eps^2)$. Since $\E_{\mu_{u_\eps}^\perp} \big[ e^{|Z_\eps(v)|} \big] \le 2 e^{\s_\eps^2 /2}$ and $\E_{\mu_{u_\eps}^\perp} \big[ |Z_\eps| e^{|Z_\eps(v)|} \big]\les \s_\eps e^{\s_\eps^2}$, this, together with \eqref{SS4} and \eqref{SS5}, gives 
\begin{align*}
\J_{1,\eps } \les \eps^{0+}+ \s_\eps \to 0
\end{align*}
as $\eps \to 0$. This completes the proof. 
\end{proof}

\begin{remark} \label{REM:cubic}
The zero-mode structure used in \eqref{WE11} is essential for reaching the scale $\be_\eps \ge \eps^{-4-}$. A direct weighted duality gives
\begin{align*}
\bigg|\frac{\be^{-\frac 12}_\eps }{\eps^2}  \int_{B_1 } u_\eps \cdot :\! |v|^2 v \!:_\eps  dx \bigg| \les \frac{\be_\eps^{-\frac 12}}{\eps^2} \| w_\eps^3 \; \Wick{|v|^2v}_\eps \|_{C^{-3\eta}} \| w_\eps^{-3} u_\eps \|_{B_{1,1}^{3\eta} }.
\end{align*}
If one were to use directly the generic cubic moment estimate in \eqref{moment}, then on $\mathcal{G}_\eps$,  $\| w_\eps^3 \; \Wick{|v|^2v}_\eps \|_{C^{-3\eta}} \les \abs{\log \eps}^{\frac 32} \eps^{-3\kappa}$. Since $\| w_\eps^{-3} u_\eps \|_{B_{1,1}^{3\eta} } \les \eps^{-3-}$, we have 
\begin{align*}
\bigg|\frac{\be^{-\frac 12}_\eps }{\eps^2}  \int_{B_1 } u_\eps \cdot :\! |v|^2 v \!:_\eps  dx \bigg| \les  \be_\eps^{-\frac 12} \eps^{-5-3\kappa-}\abs{\log \eps}^{\frac 32}.
\end{align*} 
Thus this crude argument would require $\be_\eps \ge \eps^{-10-}$. In contrast, the zero-angular mode structure in \eqref{WE11} allows us to place only two factors of $w_\eps$ on the cubic chaos, which is crucial for closing the argument at $\be_\eps \ge \eps^{-4-}$.
\end{remark}

We next control the higher-order error term on the complement of the typical event
$\mathcal{G}_\eps$ defined in \eqref{WE22}, that is, on $\mathcal{G}_\eps^c$.
Recall that $\mathcal{R}_{\eps, \be_\eps}=\wt{ {\mathcal{R}} }_{\eps, \be_\eps }+\mathcal{E}_{\eps, \be_\eps}$ in Lemma~\ref{LEM:changecoord} and \eqref{HG18}.
\begin{lemma}\label{LEM:outsidegood}
Let  $\be_\eps \ge \eps^{-4-}$. Then 
\begin{align}
\J_{2,\eps}\coloneqq \int_{  \{  \| \be_\eps^{-\frac 12} v \|_{H^{-\eta}}<\dl_\eps      \} \cap \mathcal{G}_\eps^c    }  e^{-\wt{ {\mathcal{R}} }_{\eps, \be_\eps }(v,u_\eps)-\mathcal{E}_{\eps, \be_\eps}(v,u_\eps)}   \mu^\perp_{u_\eps} (dv) \to 0
\label{BD1}
\end{align}
as $\eps \to 0$, where $\dl_\eps$ is as in Lemma~\ref{LEM:nonlinsta}.   
\end{lemma}

\begin{proof}
Using the Cauchy–Schwarz inequality, 
\begin{align*}
\J_{2,\eps} \les  \bigg(\int_{  \{  \| \be_\eps^{-\frac 12} v \|_{H^{-\eta}}<\dl_\eps      \}     }  e^{-2\wt{ {\mathcal{R}} }_{\eps, \be_\eps }(v,u_\eps)-2\mathcal{E}_{\eps, \be_\eps}(v,u_\eps)}   \mu^\perp_{u_\eps} (dv)
\bigg)^{\frac 12} \mu^\perp_{u_\eps}(\mathcal{G}_\eps^c )^{\frac 12}.
\end{align*}
From  \eqref{BD2}, \eqref{WE9}, and \eqref{WE22}, $\mu^\perp_{u_\eps}(\mathcal{G}_\eps^c ) \les  e^{-c_\eta \eps^{-2\kappa}}  \to 0
$  as $\eps \to 0$. Hence it suffices to prove that 
\begin{align}
\mathcal{Z}_{\eps,\dl_\eps}\coloneqq \int_{  \{  \| \be_\eps^{-\frac 12} v \|_{H^{-\eta}}<\dl_\eps      \}     }  e^{-2\wt{ {\mathcal{R}} }_{\eps, \be_\eps }(v,u_\eps)-2\mathcal{E}_{\eps, \be_\eps}(v,u_\eps)}   \mu^\perp_{u_\eps} (dv) \les 1,
\label{CK22}
\end{align}
uniformly in $\eps >0$. To handle the restriction to $A_{\eps,\dl_\eps}=\{  \| \be_\eps^{-\frac 12} v \|_{ H^{-\eta} }<\dl_\eps  \}$ in \eqref{CK22}, we introduce the bounded continuous penalty function
\begin{align}
\Psi_{\eps,\dl_\eps}(v)\coloneqq \Big( \| \be_\eps^{-\frac 12}  v  \|_{H^{-\eta}} -\dl_\eps \Big)^2_{+} \wedge 1,
\label{CK23} 
\end{align}
where $x_{+}\coloneqq \max\{x,0\}$. Since $\Psi_{\eps,\dl_\eps}(\phi)=0$  for every  $\phi \in A_{\eps,\dl_\eps}$, we have  for any $M_\eps>0$, $\ind_{ A_{\eps,\dl_\eps}   }(\phi) \le e^{-\be_\eps  M_\eps  \Psi_{\eps,\dl_\eps}(\phi)  }$, where $M_\eps$ will be chosen later in \eqref{CK26}. Then, from the definition of $\mathcal{Z}_{\eps,\dl_\eps}$ in \eqref{CK22},
\begin{align}
\mathcal{Z}_{\eps,\dl_\eps}\le \wt{ \mathcal{Z}}_{\eps,\dl_\eps }= \int e^{-2\wt{ {\mathcal{R}} }_{\eps, \be_\eps }(v,u_\eps)-2\mathcal{E}_{\eps, \be_\eps}(v,u_\eps) -M_\eps \be_\eps \Psi_{\eps,\dl_\eps }(v)  } \mu_{u_\eps}^\perp(dv).
\label{JA8}  
\end{align}
Applying the Bou\'e–Dupuis formula from \cite{BD}, as in Lemma~\ref{LEM:VARGA}, to the Gaussian measure $\mu^\perp_{u_\eps}$ with covariance $\mathcal{L}_{u_\eps}^{-1}$,
\begin{align}
&-\log 
\wt{ \mathcal{Z}}_{\eps,\dl_\eps} \notag \\
&\ge \inf_{ W\in \mathbb{H}^1 } \E \bigg[ 2 \wt{ {\mathcal{R}} }_{\eps, \be_\eps }(Y_\eps+W, u_\eps)+2 \mathcal{E}_{\eps, \be_\eps}(Y_\eps+W, u_\eps)+M_\eps \be_\eps \Psi_{\eps,\dl_\eps}(Y_\eps+W) + \frac 12\jb{W, \mathcal{L}_{u_\eps} W }  \bigg].
\label{CG16}
\end{align}  
Here, as in \eqref{CG14}, $\mathbb{H}^1$ denotes the space of $H^1$-valued random variables, while $\Law(Y_\eps)=\mu^\perp_{u_\eps}$. Separating out from \eqref{CG16} the pure drift terms involving only $W$, and collecting the remaining mixed terms including $Y_\eps$ and $W$, 
\begin{align}
&2\wt{ {\mathcal{R}} }_{\eps, \be_\eps }(Y_\eps+W, u_\eps) +2\mathcal{E}_{\eps, \be_\eps}(Y_\eps+W, u_\eps)   +\frac 12 \jb{W, \mathcal{L}_{u_\eps}W } +M_\eps \be_\eps \Psi_{\eps,\dl_\eps}(Y_\eps+W) \notag \\
&=\frac{2 \be_\eps^{-\frac 12} }{\eps^2} \int u_\eps \cdot W |W|^2 dx+ \frac{\be_\eps^{-1} }{2\eps^2} \int |W|^4 dx  +\frac 12 \jb{W, \mathcal{L}_{u_\eps} W  }  \notag \\
&\hphantom{X} +  2\bigg(\sum_{j=1}^4 \M_j+\sum_{j=0}^2 \mathcal{E}^{(1)}_j+\sum_{j=0}^1 \mathcal{E}^{(2)}_j \bigg)+M_\eps \be_\eps \Psi_{\eps,\dl_\eps}(Y_\eps+W), 
\label{CK8}
\end{align}
where, according to the number of $Y_\eps$ factors, $\wt{ \mathcal{R} }_{\eps, \be_\eps }$ in \eqref{HG16} is decomposed into
\begin{align}   
\M_1&= \frac{ \be_\eps^{\frac 12}  }{\eps^2} \int Y_\eps \cdot \Big[ u_\eps | \be_\eps^{-\frac 12}  W |^2 +\big(2u_\eps \cdot \be_\eps^{-\frac 12}  W+ |\be_\eps^{-\frac 12}  W|^2  \big) \be_\eps^{-\frac 12}  W \Big]dx \notag \\
\M_2&=\frac{1}{\eps^2} \int \Big[ \big(u_\eps \cdot \be_\eps^{-\frac 12}  W  +\frac 12|\be_\eps^{-\frac 12}  W|^2\big)\Wick{|Y_\eps|^2}_\eps \notag \\
&\hphantom{XXXX} +2 u_\eps \cdot (  \Wick{Y_\eps \otimes Y_\eps}_\eps    )\be_\eps^{-\frac 12}  W+\be_\eps^{-\frac 12}  W \cdot ( \Wick{Y_\eps \otimes Y_\eps }_\eps ) \be_\eps^{-\frac 12}  W      \Big] dx  \notag \\
\M_3&= \frac{\be_\eps^{-\frac 12 } }{\eps^2} \int \big(u_\eps+ \be_\eps^{-\frac 12} W \big) \cdot \Wick{|Y_\eps|^2Y_\eps}_\eps dx \notag \\ 
\M_4&= \frac{\be_\eps^{-1} }{4\eps^2} \int \Wick{|Y_\eps|^4}_\eps dx
\label{CK10} 
\end{align}
and, similarly,  $\mathcal{E}_{\eps, \be_\eps }=\mathcal{E}_{\eps, \be_\eps }^{(1)}+\mathcal{E}_{\eps, \be_\eps }^{(2)}$ in \eqref{HG17} is further decomposed as 
\begin{align}
\mathcal{E}_{0}^{(1)}&=\frac{\be_\eps^{-1} }{4\eps^2} \int \big[ (\textup{Tr} D_\eps )^2 + 2\textup{Tr}(D_\eps^2) \big] dx +\frac{\be_\eps^{-1}}{2\eps^2} \int W \cdot \big( (\textup{Tr} D_\eps)\Id_{2\times 2}+2D_\eps \big) W dx  \notag \\
\mathcal{E}_{1}^{(1)}&= \frac{\be_\eps^{-1} }{\eps^2} \int \big( (\textup{Tr} D_\eps)\Id_{2\times 2}+2D_\eps \big)   Y_\eps \cdot W dx  \notag \\
\mathcal{E}_{2}^{(1)}&=\frac{\be_\eps^{-1} }{4\eps^2} \int \Big[ 2(\textup{Tr}  D_\eps) \Wick{|Y_\eps|^2}_\eps +4 \Wick{Y_\eps^{\mathrm{T}}  D_\eps Y_\eps  }_\eps \Big] dx  \notag \\
\mathcal{E}_{0}^{(2)}&= \frac{\be_\eps^{-\frac 12} }{\eps^2} \int \big( (\textup{Tr} D_\eps)\Id_{2\times 2}+2D_\eps \big)  u_\eps \cdot W dx \notag \\
\mathcal{E}_{1}^{(2)}&= \frac{\be_\eps^{-\frac 12} }{\eps^2} \int \big( (\textup{Tr} D_\eps)\Id_{2\times 2}+2D_\eps \big)  u_\eps \cdot Y_\eps dx.
\label{CK11}
\end{align}
Note that $\E[\M_4]=\E[ \mathcal{E}_{2}^{(1)}  ]=\E[ \mathcal{E}_{1}^{(2)}  ]=0 $ and
\begin{align}
\E\bigg[ \int u_\eps  \cdot \Wick{|Y_\eps|^2Y_\eps}_\eps dx\bigg]=0, \qquad  \int \big[ (\textup{Tr} D_\eps )^2 + 2\textup{Tr}(D_\eps^2) \big] dx \ge 0.
\label{CK21} 
\end{align}
Hence, these terms can be neglected in \eqref{CG16}.

In the following, we control the pure drift terms involving only $W$ using the penalty function  $\Psi_{\eps, \dl_\eps}$ in \eqref{CK8}
\begin{align}
&\frac{2 \be_\eps^{-\frac 12} }{\eps^2} \int u_\eps \cdot W |W|^2 dx+ \frac{\be_\eps^{-1} }{2\eps^2} \int |W|^4 dx  +\frac 12 \jb{W, \mathcal{L}_{u_\eps} W  } +M_\eps \be_\eps \Psi_{\eps,\dl_\eps}(Y_\eps+W) \notag \\
&=\be_\eps \J_\eps(W)+M_\eps \be_\eps \Psi_{\eps,\dl_\eps}(Y_\eps+W),
\label{JA6} 
\end{align}
where
\begin{align}
\J_\eps(W)\coloneqq \frac{2  }{\eps^2} \int u_\eps \cdot \be_\eps^{-\frac 12}W |\be_\eps^{-\frac 12}W|^2 dx+ \frac{1 }{2\eps^2} \int |\be_\eps^{-\frac 12}W|^4 dx  +\frac 12 \jb{\be_\eps^{-\frac 12}W, \mathcal{L}_{u_\eps} \be_\eps^{-\frac 12}W  }.
\label{CK25} 
\end{align}
We first consider the case $\| \be_\eps^{-\frac 12}W \|_{H^{-\eta}} \le 3\dl_\eps $.
Recall the cubic estimate \eqref{SC2} from the proof of Lemma~\ref{LEM:nonlinsta}. By choosing \(c_\eta>0\) in the definition \eqref{JA1} of $\dl_\eps$ sufficiently small so that, whenever $\| \be_\eps^{-\frac 12}W \|_{H^{-\eta}} \le 3\dl_\eps $,
\begin{align*}
\bigg| \frac{1  }{\eps^2} \int u_\eps \cdot \be_\eps^{-\frac 12}W |\be_\eps^{-\frac 12}W|^2 dx \bigg|  \le \frac{1}{8} \jb{\be_\eps^{-\frac 12}W, \mathcal{L}_{u_\eps} \be_\eps^{-\frac 12}W   }.
\end{align*}
This, together with $\Psi_{\eps, \dl_\eps } \ge 0$ in \eqref{CK23}, implies 
\begin{align}
\be_\eps \J_\eps(W)+M_\eps \be_\eps \Psi_{\eps,\dl_\eps}(Y_\eps+W) \ge \frac 14 \jb{W, \mathcal{L}_{u_\eps} W}+\frac{\be_\eps^{-1} }{2 \eps^2}\| W\|_{L^4}^4,
\label{JA3}
\end{align}
Here, the penalty function $\Psi_{\eps,\dl_\eps}$ plays no role, since the drift $W$ 
already satisfies the required smallness condition $\| \be_\eps^{-\frac 12}W \|_{H^{-\eta}} \le 3\dl_\eps $.

We now consider the case $\| \be_\eps^{-\frac 12}W \|_{H^{-\eta}} > 3\dl_\eps $. Using Young's inequality $2|a|^3 \le \frac 14 |a|^4+C$ for some $C>0$, we estimate
$\J_\eps(W)$ in \eqref{CK25} as follows
\begin{align}
\be_\eps \J_\eps(W) \ge  \frac 12 \jb{W, \mathcal{L}_{u_\eps} W  } +\frac{ \be_\eps^{-1}}{4 \eps^2} \| W\|_{L^4}^4-C\be_\eps \eps^{-2}.
\label{CK24} 
\end{align}
To control the term $C \be_\eps \eps^{-2}$ in \eqref{CK24}, we use the penalty function $\Psi_{\eps,\dl_\eps}$.  On the typical-size event $\| \be_\eps^{-1/2} Y_\eps \|_{H^{-\eta} } \le \dl_\eps $, we have  
\begin{align*}
\| \be_\eps^{-1/2}(Y_\eps+W) \|_{H^{-\eta}} \ge \| \be_\eps^{-1/2} W \|_{H^{-\eta }} -\| \be_\eps^{- 1/2} Y_\eps  \|_{H^{-\eta}} \ge 3\dl_\eps-\dl_\eps=2\dl_\eps. 
\end{align*}
Hence, from \eqref{CK23}, 
\begin{align}
\Psi_{\eps,\dl_\eps}(Y_\eps+W)=\Big( \| \be_\eps^{-1/2} (Y_\eps+W)  \|_{H^{-\eta}} -\dl_\eps \Big)^2_{+} \wedge 1 \ge \dl_\eps^2.
\label{JA2}
\end{align}
By choosing $M_\eps=A \eps^{-2} \dl_\eps^{-2}$, where $A \gg 1$, and using \eqref{JA2}, 
\begin{align}
\be_\eps M_\eps  \Psi_{\eps,\dl_\eps}(Y_\eps+W) \ge A \be_\eps \eps^{-2}.
\label{CK26}
\end{align}
Since $A \gg C$, combining \eqref{CK24} and \eqref{CK26} yields that 
\begin{align}
\be_\eps \J_\eps(W)+M_\eps \be_\eps \Psi_{\eps,\dl_\eps}(Y_\eps+W) \ge \frac 12 \jb{W, \mathcal{L}_{u_\eps} W}+\frac{\be_\eps^{-1} }{4 \eps^2}\| W\|_{L^4}^4
\label{JA4}
\end{align}
on the sets  $\{ \| \be_\eps^{-\frac 12}W \|_{H^{-\eta}} > 3\dl_\eps \} $ and $ \{ \| \be_\eps^{-1/2} Y_\eps \|_{H^{-\eta} } \le \dl_\eps \} $. 
Here, we use the penalty term $\Psi_{\eps, \dl_\eps}$, since the drift $W$ lies outside the restricted region.

It remains to consider the region $\{ \| \be_\eps^{-1/2} Y_\eps \|_{H^{-\eta} } > \dl_\eps \} $ which is the large-deviation event. Since no quantitative lower bound on the penalty term is available in this region, we fall back on the general estimate \eqref{CK24}, which gives
\begin{align}
\be_\eps \J_\eps(W)+M_\eps \be_\eps \Psi_{\eps,\dl_\eps}(Y_\eps+W)  \ge  \frac 12 \jb{W, \mathcal{L}_{u_\eps} W  } +\frac{ \be_\eps^{-1}}{4 \eps^2} \| W\|_{L^4}^4-C\be_\eps \eps^{-2}
\label{JA5}
\end{align}
on the set $\{ \| \be_\eps^{-1/2} Y_\eps \|_{H^{-\eta} } > \dl_\eps \} $.

Hence, for all $Y_\eps$ and $W$, combining \eqref{JA3}, \eqref{JA4}, and \eqref{JA5} yields
\begin{align}
\be_\eps \J_\eps(W)+M_\eps \be_\eps \Psi_{\eps,\dl_\eps}(Y_\eps+W)  \ge  \frac 14 \jb{W, \mathcal{L}_{u_\eps} W  } +\frac{ \be_\eps^{-1}}{4 \eps^2} \| W\|_{L^4}^4-C\be_\eps \eps^{-2} \ind_{  \{ \| \be_\eps^{-1/2} Y_\eps \|_{H^{-\eta} } > \dl_\eps \}  }.
\label{JA7}
\end{align}
Hence, from \eqref{CG16}, \eqref{CK8}, \eqref{JA6}, \eqref{JA7}, and Lemma~\ref{LEM:mixed}, we have 
\begin{align*}
&-\log 
\wt{ \mathcal{Z}}_{\eps,\dl_\eps}\\
& \ge \inf_{ W\in \mathbb{H}^1 } (1-\zeta) \E \bigg[ \frac 14 \jb{W, \mathcal{L}_{u_\eps} W  } +\frac{ \be_\eps^{-1}}{4 \eps^2} \| W\|_{L^4}^4   \bigg]-o_\eps(1)-C \be_\eps \eps^{-2}\PP\Big\{ \| \be_\eps^{-1/2} Y_\eps \|_{H^{-\eta} } > \dl_\eps  \Big\}\\
&\ge -o_\eps(1)-e^{-c  \frac{\be_\eps \dl_\eps^2}{\abs{\log \eps}^{2}}  } \ge -o_\eps(1),
\end{align*}
where in the last line, we used the large deviation estimate in Lemma~\ref{LEM:tail}. This, together with \eqref{JA8}, proves \eqref{CK22}.
\end{proof}

We present the lemma showing that the mixed terms $\M_j, \mathcal{E}^{(1)}_j, \mathcal{E}^{(2)}_j$ involving $Y_\eps$ and $W$ appearing
in \eqref{CK10} and \eqref{CK11} can be controlled by the coercive quadratic and quartic terms.


\begin{lemma}\label{LEM:mixed}
Let $\be_\eps \ge \eps^{-4-}$ and $\zeta>0$. Then there exists $c_\zeta>0$ such that 
\begin{align*}
\sum_{j=1}^3 |\M_j|+\sum_{j=0}^1 |\mathcal{E}^{(1)}_j|+ |\mathcal{E}^{(2)}_0| 
 \le   \zeta \Big(  \jb{W, \mathcal{L}_{u_\eps} W }+\frac{\be_\eps^{-1}}{\eps^2} \| W \|_{L^4}^4    \Big) + c_\zeta \cdot r_\eps,
\end{align*}
where $\E[r_\eps] \to 0$ uniformly in $W$ as $\eps \to 0$.
\end{lemma}

\begin{proof}
Define 
\begin{align*}
F_\eps(Y_\eps)=\int u_\eps \cdot \Wick{|Y_\eps|^2 Y_\eps}_\eps dx.
\end{align*}
Let $\mathcal{H}_\eps$ denote the Cameron--Martin space associated with $\mu^\perp_{u_\eps}$, equipped with the Cameron–Martin norm
\begin{align}
\| W \|_{\mathcal{H}_\eps}^2=\jb{W, \mathcal{L}_{u_\eps} W }.
\label{CMnorm}
\end{align}
Taking the directional derivative of $F_\eps$ along a Cameron--Martin direction $W \in \mathcal{H}_\eps$,
\begin{align}
DF_\eps(Y_\eps)[W]&=\frac{d}{dt} F_\eps(Y_\eps+t W ) \bigg|_{t=0}=\int \Big[(u_\eps \cdot W) \Wick{|Y_\eps|^2}_\eps  +2 u_\eps \cdot (\Wick{Y_\eps \otimes Y_\eps}_\eps) W  \Big] dx \notag \\
D^2F_\eps(Y_\eps)[W,W]&=\frac{d^2}{dt^2} F_\eps(Y_\eps+t W ) \bigg|_{t=0}=2\int Y_\eps \cdot \big(  u_\eps |W|^2 +2 (u_\eps \cdot W) W\big) dx.
\label{CM7}
\end{align}
This, together with the definitions of $\M_j$ in \eqref{CK10}, yields the following decomposition into contributions from the cubic and quartic interactions:
\begin{align}
\M_1&= \frac{\be_\eps^{-\frac 12}}{2\eps^2} D^2 F_\eps(Y_\eps)[W,W]+ \frac{\be_\eps^{-1} }{\eps^2} \int (Y_\eps \cdot W) |W|^2 dx  \notag \\
\M_2&=\frac{\be_\eps^{-\frac 12} }{\eps^2} DF_\eps(Y_\eps)[W]+\frac{\be_\eps^{-1} }{\eps^2} \int \Big( \frac 12 |W|^2 \Wick{|Y_\eps|^2}_\eps +W \cdot (\Wick{Y_\eps \otimes Y_\eps }_\eps) W  \Big) dx   \notag \\
\M_3&= \frac{\be_\eps^{-\frac 12} }{\eps^2} F_\eps(Y_\eps) + \frac{\be_\eps^{-1} }{\eps^2} \int W \cdot \Wick{|Y_\eps|^2 Y_\eps}_\eps dx.
\label{CM4} 
\end{align}
We first control the cubic terms $\be_\eps^{-\frac 12} \eps^{-2} DF_\eps(Y_\eps)[W]$ and $\be_\eps^{-\frac 12} \eps^{-2} F_\eps(Y_\eps)$ in \eqref{CM4}. By duality with respect to the Cameron--Martin norm in \eqref{CMnorm}
\begin{align*}
|D F_\eps( Y_\eps)[W] | \le \| DF_\eps(Y_\eps) \|_{\mathcal{H}^*_\eps } \| W \|_{\mathcal{H}_\eps}=\| DF_\eps(Y_\eps) \|_{\mathcal{H}^*_\eps } \jb{W, \mathcal{L}_{u_\eps} W }^{\frac 12},
\end{align*} 
where  $\| DF_\eps(Y_\eps) \|_{\mathcal{H}_\eps^* }=\sup_{ \| W \|_{\mathcal{H}_\eps } \le 1 } |DF_\eps(Y_\eps)[W] | $. Then, Young's inequality gives that 
\begin{align}
\frac{\be_\eps^{-\frac 12} }{\eps^2}| DF_\eps(Y_\eps)[W]  | \le \zeta \jb{W, \mathcal{L}_{u_\eps}  W} +\frac{\be_\eps^{-1}}{4\zeta \eps^4} \| D F_\eps(Y_\eps) \|_{\mathcal{H}_\eps^* }^2 
\label{CM3} 
\end{align}
for any $\zeta>0$. Since $F_\eps(Y_\eps)$ belongs to the third homogeneous Wiener chaos,
\begin{align}
\E \| DF_\eps(Y_\eps) \|_{\mathcal{H}^*_\eps }^2=3 \E |F_\eps(Y_\eps) |^2.
\label{CM1} 
\end{align}
This identity follows from the differentiation and orthogonality properties of Hermite polynomials on the third homogeneous Wiener chaos; see \cite[Section~5.4, Proposition~5.28]{Hai26}. Moreover, by Lemma~\ref{LEM:cubic} together with \eqref{WE10} and \eqref{WE12},
\begin{align}
\E |F_\eps(Y_\eps) |^2 \les \E \bigg[   \Big\|  w_\eps^2 \P_{m=0}\big( \mathbf{e}_{\textup{rad}}^{u_\eps} \cdot  \Wick{|Y_\eps|^2 Y_\eps}_\eps    \big)  \Big\|_{C^{-3\eta}}^2 \bigg]    \cdot \| w_\eps^{-2} \rho_\eps \|_{B_{1,1}^{3\eta} }^2 \les \eps^{-6\eta} \abs{\log \eps}^6.
\label{CM2}
\end{align}
From \eqref{CM1} and \eqref{CM2},
\begin{align*}
\frac{\be_\eps^{-1}}{4\zeta \eps^4} \E \| D F_\eps(Y_\eps) \|_{\mathcal{H}_\eps^* }^2 \les \zeta^{-1} \be_\eps^{-1} \eps^{-4-6\eta}|\log \eps|^6 \les \zeta^{-1} \eps^{\s-6\eta} \abs{ \log \eps}^6 \to 0,
\end{align*}
where $\be_\eps \ge \eps^{-4-\s}$ and choose $6\eta<\s$.  Combining this with \eqref{CM3}, for every $\zeta>0$
\begin{align*}
\be_\eps^{-\frac 12} \eps^{-2} | DF_\eps(Y_\eps)[W]  | \le \zeta \jb{W, \mathcal{L}_{u_\eps}  W} + c_\zeta \cdot r_{1,\eps},
\end{align*}
where $c_\zeta>0$ and $r_{1,\eps}= \be_\eps^{-1} \eps^{-4} \| D F_\eps(Y_\eps) \|_{\mathcal{H}_\eps^* }^2 $. The remainder $r_{1,\eps}$ is independent of $W$ and satisfies $\E [r_{1,\eps}] \les \eps^{\s-6\eta} \abs{\log \eps}^6$.  The remaining cubic term $\be_\eps^{-\frac 12} \eps^{-2} F_\eps(Y_\eps)$ follows directly from \eqref{CM2}. Indeed, by Cauchy--Schwarz,
\begin{align*}
\be_{\eps}^{-\frac 12} \eps^{-2} \E |F_\eps(Y_\eps)| \les \eps^{\s/2-3\eta} \abs{\log \eps}^3 \to 0,
\end{align*}
where we used $6\eta<\s$.

We now control the cubic term $\be_\eps^{-\frac 12}\eps^{-2} D^2 F_\eps(Y_\eps)[W,W] $ in \eqref{CM4}. By the definition of the Hilbert--Schmidt norm and the Cauchy--Schwarz inequality,
\begin{align*}
\be_\eps^{-\frac 12} \eps^{-2} | D^2 F_\eps (Y_\eps)[W,W]   | \le \be_\eps^{-\frac 12} \eps^{-2} \| D^2 F_\eps(Y_\eps) \|_{\textup{HS}}\jb{W,\mathcal{L}_{u_\eps}  W},
\end{align*}
where $\| D^2 F_\eps(Y_\eps) \|_{\textup{HS}}^2=\sum_{i, j \ge 1}|D^2 F_\eps(Y_\eps)[h_i, h_j] |^2$ and $\{h_j\}_{j \ge 1}$ is an orthonormal basis of the Cameron–Martin space.  Since $F_\eps(Y_\eps)$ belongs to the third homogeneous Wiener chaos,
\begin{align*}
\E\| D^2 F_\eps(Y_\eps) \|_{\textup{HS}}^2=6\E|F_\eps(Y_\eps) |^2 \les \eps^{-6\eta}\abs{\log \eps}^6,
\end{align*}
where we used \eqref{CM2}. Hence, using $\be_\eps \ge \eps^{-4-\s}$ and Gaussian hypercontractivity, we have that for any finite $p \ge 2$
\begin{align}
\big(\E |R_\eps|^p \big)^{\frac 1p} \les \eps^{\s/2-3\eta}\abs{\log \eps}^3,   \qquad R_\eps:=\be_\eps^{-\frac 12} \eps^{-2} \| D^2 F_\eps(Y_\eps) \|_{\textup{HS}}.
\label{CM5} 
\end{align}
Then
\begin{align*}
\be_\eps^{-\frac 12} \eps^{-2} | D^2 F_\eps (Y_\eps)[W,W]   | \le R_\eps \jb{W, \mathcal{L}_{u_\eps} W},
\end{align*}
where $R_\eps$ is a random constant with $R_\eps \to 0$ in $L^p(\mathbb{P})$. We consider the two cases $\{ R_\eps \le \zeta \}$ and $\{R_\eps > \zeta \}$. For the case $\{ R_\eps \le \zeta \}$, 
\begin{align}
\be_\eps^{-\frac 12} \eps^{-2} | D^2 F_\eps (Y_\eps)[W,W]   |  \le \zeta \jb{W, \mathcal{L}_{u_\eps} W}.
\label{CM6} 
\end{align}
We now study the case $\{R_\eps > \zeta \}$. Recall that $w_\eps(x)=(\eps^2+|x|^2)^{\frac 12}$. Then $\| w_\eps^{-1} u_\eps \|_{L^2} \les |\log \eps|^{\frac 12}$ and $\|w_\eps^{-1} u_\eps \|_{L^\infty}+ \| \nb(w_\eps^{-1} u_\eps )    \|_{L^2} \les \eps^{-1}$. Using the coercivity bound \eqref{BR0}, 
\begin{align*}
\| \nb W \|_{L^2} \les \eps^{-1} |\log \eps|^{\frac 12} \jb{W, \mathcal{L}_{u_\eps} W }^{\frac 12}.
\end{align*}
Hence, H\"older's inequality and the product rule give 
\begin{align*}
\| w_\eps^{-1} \big( u_\eps |W|^2 +2(u_\eps \cdot W)W \big) \|_{L^1 } &\les |\log \eps|^{\frac 12} \| W \|_{L^4}^2 \\
\big\| \nb \big( w_\eps^{-1} \big( u_\eps |W|^2 +2(u_\eps \cdot W)W \big) \big) \big\|_{L^1 } &\les  \eps^{-1} \| W \|_{L^4}^2+\eps^{-2} |\log \eps|^{\frac 12} \| W \|_{L^4} \jb{W, \mathcal{L}_{u_\eps} W }^{\frac 12}.
\end{align*}
Interpolating between $L^1$ and $W^{1,1}$,
\begin{align}
\| w_\eps^{-1} \big( u_\eps |W|^2 +2(u_\eps \cdot W)W \big) \|_{B^{\eta}_{1,1} } \les \eps^{-2\eta} |\log \eps|^{\frac 12}\Big( \| W \|_{L^4}^2 + \| W \|_{L^4}^{2-\eta} \jb{W, \mathcal{L}_{u_\eps} W }^{\frac \eta2} \Big).
\label{CM8}
\end{align}
Therefore, Besov duality with \eqref{CM7} and \eqref{CM8} yields
\begin{align*}
\be_\eps^{-\frac 12} \eps^{-2} | D^2 F_\eps (Y_\eps)[W,W]   | \les \be_\eps^{-\frac 12} \eps^{-2-2\eta} |\log \eps|^{\frac 12} \| w_\eps Y_\eps \|_{C^{-\eta}} \Big( \| W \|_{L^4}^2 + \| W \|_{L^4}^{2-\eta} \jb{W, \mathcal{L}_{u_\eps} W }^{\frac \eta2} \Big).
\end{align*}
Applying Young's inequality and using $\be_\eps \ge \eps^{-4-\s}$,
\begin{align*}
\be_\eps^{-\frac 12} \eps^{-2} | D^2 F_\eps (Y_\eps)[W,W]   |\le \zeta \Big(  \jb{W, \mathcal{L}_{u_\eps} W }+\frac{\be_\eps^{-1}}{\eps^2} \| W \|_{L^4}^4    \Big)+ c_\zeta \eps^{-2-4\eta} \abs{\log \eps}^2\big(1+ \|w_\eps Y_\eps \|_{C^{-\eta}}^{4/(2-\eta)} \big)
\end{align*}
for some $c_\zeta>0$. Combining this bound on $\{R_\eps >\zeta\}$ with \eqref{CM6} on $\{R_\eps \le \zeta\}$, we conclude that 
\begin{align*}
\be_\eps^{-\frac 12} \eps^{-2} | D^2 F_\eps (Y_\eps)[W,W]   | \le \zeta \Big(  \jb{W, \mathcal{L}_{u_\eps} W }+\frac{\be_\eps^{-1}}{\eps^2} \| W \|_{L^4}^4    \Big) + c_\zeta \cdot r_{2,\eps},
\end{align*}
where
\begin{align*}
r_{2,\eps}= \eps^{-2-4\eta} \abs{\log \eps}^2\big(1+ \|w_\eps Y_\eps \|_{C^{-\eta}}^{4/(2-\eta)} \big) \ind_{  \{ R_\eps >\zeta  \}  }.
\end{align*}
It remains to show that $\E[r_{2,\eps}] \to 0$ as $\eps \to 0$. By Lemma~\ref{LEM:Fernique}, $\| w_\eps Y_\eps \|_{C^{-\eta}}  $ has moments of every finite order, bounded by the powers of $\abs{\log \eps}^{\frac 12}$. Moreover, the moment estimate~\eqref{CM5} implies, for every finite \(p\ge2\),
\begin{align*}
\mathbb{P}\big\{ R_\eps > \zeta \big\} \les_{p,\zeta} \eps^{2p(\s/2 -3\eta) } |\log \eps|^{6p}.
\end{align*}
Thus, by Cauchy--Schwarz,
\begin{align*}
\E[r_{2,\eps}] \les_{p,\zeta}    \eps^{-2 -4\eta +p(\s/2-3\eta)} |\log \eps|^c \to 0
\end{align*}
as $\eps \to 0$, provided $p$ is chosen sufficiently large. The remainder $r_{2,\eps}$  depends only on $Y_\eps$, and hence the resulting estimate holds uniformly over all $W$.

It remains to control the quartic terms in \eqref{CM4}. These are finite sums of the form
\begin{align*}
\be_\eps^{-1} \eps^{-2} \int \Wick{Y_\eps^k}_\eps W^{4-k} dx, \qquad k=1,2,3.
\end{align*}
Here, we slightly abuse notation to represent all the products of real components.
By H\"older's inequality, the interpolation inequality in \eqref{WE8}, and the coercivity \eqref{BR0}, we obtain
\begin{align*}
\| w_\eps^{-k} W^{4-k} \|_{ B_{1,1}^{k\eta} } \les \eps^{-k/2-k\eta} \| W \|_{L^4}^{4-k} +\eps^{-k/2-3k\eta/2} |\log \eps|^{k \eta/2} \| W \|_{L^4}^{4-k-k\eta} \jb{W, \mathcal{L}_{u_\eps}  W}^{k\eta/2}.  
\end{align*}
Combining this estimate with Besov duality, Lemma~\ref{LEM:Fernique}, and Young's inequality, we have 
\begin{align*}
\be_\eps^{-1} \eps^{-2} \bigg| \int \Wick{Y_\eps^k}_\eps W^{4-k} dx \bigg| \le \zeta \Big(  \jb{W, \mathcal{L}_{u_\eps} W }+\frac{\be_\eps^{-1}}{\eps^2} \| W \|_{L^4}^4    \Big) + c_\zeta \cdot r_{3,\eps}
\end{align*}
under $\be_\eps \ge \eps^{-4-}$, where $r_{3,\eps}$  depends only on $Y_\eps$ and satisfies $\E[r_{3,\eps}] \les \eps^{\s-4\eta}\abs{\log \eps}^c \to 0     $.

We now control $\mathcal{E}_0^{(1)}$, $\mathcal{E}_1^{(1)}$, and $\mathcal{E}_0^{(2)}$ in \eqref{CK11}. For $\mathcal{E}_0^{(1)}$, H\"older's and Young's inequalities, together with $\| D_\eps \|_{L^2} \les \eps^{-1-\eta}$ from Lemma~\ref{LEM:Deps}, give
\begin{align*}
|\mathcal{E}_0^{(1)} | \les \be_\eps^{-1} \eps^{-2}\big(\| D_\eps \|_{L^2}^2+ \| D_\eps \|_{L^2} \| W \|_{L^4}^2 \big)&\le \zeta \be_\eps^{-1}\eps^{-2} \| W \|_{L^4}^4 +c_\zeta \be_\eps^{-1}\eps^{-2} \| D_\eps \|_{L^2}^2\\
&\le \zeta \be_\eps^{-1}\eps^{-2} \| W \|_{L^4}^4 +c_\zeta \eps^{\s-2\eta},
\end{align*}
where we used $\be_\eps\ge \eps^{-4-\s}$. Next, we consider $\mathcal{E}_1^{(1)}$. Observe that
\begin{align*}
D \mathcal{E}_2^{(1)}(Y_\eps)[W]= \be_\eps^{-1} \eps^{-2} \int W \cdot \big((\textup{Tr})(D_\eps)\Id_{2\times 2}+2D_\eps \big) Y_\eps dx=\mathcal{E}_{1}^{(1)}.
\end{align*}
Then, Cameron–Martin duality and Young's inequality give 
\begin{align*}
|\mathcal{E}_1^{(1)}| \le \zeta \jb{W,\mathcal{L}_{u_\eps} W}+(4\zeta)^{-1} \| 
D \mathcal{E}_2^{(1)}(Y_\eps) \|_{\mathcal{H}_\eps^*}^2.
\end{align*}
Since $\mathcal{E}_2^{(1)}(Y_\eps)$ belongs to the second homogeneous Wiener chaos, $\E \| 
D \mathcal{E}_2^{(1)}(Y_\eps) \|_{\mathcal{H}_\eps^*}^2=2 \E |\mathcal{E}_2^{(1)}(Y_\eps) |^2$.
Moreover, Lemma~\ref{LEM:Fernique} and \eqref{WE19}, together with Besov duality, imply
\begin{align*}
\E \| 
D \mathcal{E}_2^{(1)}(Y_\eps) \|_{\mathcal{H}_\eps^*}^2=2 \E |\mathcal{E}_2^{(1)}(Y_\eps) |^2 \les \be_\eps^{-2} \eps^{-4} \| w_\eps^{-2} D_\eps \|^2_{B_{1,1}^{2\eta}} \abs{\log \eps}^2 \les \be_\eps^{-2} \eps^{-8-4 \eta}\abs{\log \eps}^8 \to 0
\end{align*}
under $\be_\eps \ge \eps^{-4-\s}$. We finally control $\mathcal{E}_0^{(2)}$. By Cauchy--Schwarz and Young's inequalities,
\begin{align*}
|\mathcal{E}_0^{(2)} | = \be_\eps^{-\frac 12} \eps^{-2} |\jb{\al_\eps, W }| \le \zeta \jb{W, \mathcal{L}_{u_\eps} W}+c_\zeta \be_\eps^{-1}\eps^{-4}\jb{\al_\eps, \mathcal{L}_{u_\eps}^{-1} \al_\eps },
\end{align*}
where $\al_\eps(x)\coloneqq   \big[ (\textup{Tr} D_\eps(x) )\Id_{2\times 2}+2 D_{\eps}(x) \big] u_\eps(x)   $ from \eqref{WE6}. By \eqref{WE15} and \eqref{SS5}, the remainder goes to zero under $\be_\eps \ge \eps^{-4-\s}$. This completes the proof.
\end{proof}

Combining Lemmas~\ref{LEM:LCLT0} and~\ref{LEM:outsidegood}, we complete the control of 
the higher-order error term $\mathcal{R}_{\eps, \be_\eps}=\wt{ {\mathcal{R}} }_{\eps, \be_\eps }+\mathcal{E}_{\eps, \be_\eps}$ appearing in Lemma~\ref{LEM:changecoord} and \eqref{HG18}.
\begin{lemma}\label{LEM:highdensity}
Let  $\be_\eps \ge \eps^{-4-}$ and let $\dl_\eps$ be as in Lemma~\ref{LEM:nonlinsta}.
Then 
\begin{align*}
\lim_{\eps \to 0} \int_{  \{  \| \be_\eps^{-\frac 12} v \|_{H^{-\eta}}<\dl_\eps      \}    } 
\big| e^{-\wt{ {\mathcal{R}} }_{\eps, \be_\eps }(v,u_\eps)-\mathcal{E}_{\eps, \be_\eps}(v,u_\eps)} -1 \big|  \mu^\perp_{u_\eps} (dv)=0,
\end{align*}
where $\wt{ {\mathcal{R}} }_{\eps, \be_\eps }$, $\mathcal{E}_{\eps, \be_\eps}$ are defined  in \eqref{HG18}.
\end{lemma}
\begin{proof}
Using Lemmas~\ref{LEM:LCLT0} and~\ref{LEM:outsidegood}, the definition
$\mathcal{G}_\eps\coloneqq \mathcal{G}_{\eps,1} \cap \mathcal{G}_{\eps,2}$ in \eqref{WE22}, together with \eqref{BD2} and \eqref{WE9},
\begin{align*}
\int_{  \{  \| \be_\eps^{-\frac 12} v \|_{H^{-\eta}}<\dl_\eps      \}    } 
\big| e^{-\wt{ {\mathcal{R}} }_{\eps, \be_\eps }(v,u_\eps)-\mathcal{E}_{\eps, \be_\eps}(v,u_\eps)} -1 \big|  \mu^\perp_{u_\eps} (dv) \le \J_{1,\eps}+\J_{2,\eps}+e^{-c \eps^{-2\kappa} }  \to 0
\end{align*}
as $\eps \to 0$. This completes the proof. 
\end{proof}

\subsection{Quantified concentration of the Gibbs measure}
In Theorem~\ref{THM:1} and Corollary~\ref{COR:LDPsingle}, the distance from the vortex is fixed at a constant scale $\dl>0$. In this subsection, using the nonlinear stability of $u_\eps$, we obtain a quantitative refinement of these concentration results at the shrinking scale $\dl_\eps \to 0$.

\begin{proposition}\label{PROP:QLDP}
Let $\be_\eps \ge \eps^{-8-}$ and let $\dl_\eps$ be as in Lemma~\ref{LEM:nonlinsta}. Then 
\begin{align*}
\rho_{\eps, \beta_\eps} \big( \{  \| \phi-u_\eps \|_{H^{-\eta}} \ge \dl_\eps   \}  \big) \les e^{-c \be_\eps \dl_\eps^2} \to 0
\end{align*}
as $\eps \to 0$, where $c>0$ is independent of $\eps>0$.
\end{proposition}

As emphasized above, $\dl_\eps \to 0$ represents the shrinking scale considered here. Furthermore, Lemma~\ref{LEM:Qenergygap} allows us to quantify the corresponding large-deviation cost at order $\dl_\eps^2$, compared with the qualitative energy cost $c(\dl)$ in Theorem~\ref{THM:1}.

\begin{remark}\label{REM:QLDP}
In the proof of Theorem~\ref{THM:1}, in particular in \eqref{JA14} and \eqref{SF8}, the main part is to control the largest error term, namely the first-chaos term of order $\be_\eps^{-\frac 12} \eps^{-2}$. For the qualitative concentration result, it is sufficient to show that the resulting error vanishes as $\eps \to 0$. In Proposition~\ref{PROP:QLDP}, however, we work at the quantified energy scale $\dl_\eps^2$ provided by Lemma~\ref{LEM:Qenergygap}. Therefore, the error terms must be controlled more precisely relative to this energy cost; namely, we require
\begin{align*}
\dl_\eps^2 \gg \textup{error size}
\end{align*}
as in \eqref{SF9}. This competition between the quantified energy cost and the error terms leads to the stronger condition $\be_\eps \ge \eps^{-8-}$. Here we note that a direct application of the previous error estimates in \eqref{SF8} and \eqref{JA20} would require the stronger condition $\be_\eps \ge \eps^{-10-}$. To avoid this loss, in the following Lemma~\ref{LEM:error}, we improve the error estimates \eqref{SF8} and \eqref{JA20} in the regime where the drift $W$ is energetically close to the global minimizer $u_\eps$, exploiting the specific structure of the degree-one vortex. See also \eqref{SF6}.
\end{remark}

Before proving the quantified concentration result at the scale $\dl_\eps$, we derive a refined error estimate for $W$ that is energetically close to the global minimizer $u_\eps$. Recall that, for $Q=1$, $u_\eps$ was proved in \cite{CLWY26} to be a global minimizer of $E_\eps$.
\begin{lemma}\label{LEM:error}
If
\begin{align*}
0\le E_\eps(W) -E_\eps(u_\eps)\le 1,
\end{align*}
then
\begin{align*}
\| (|W|^2-1)W \|_{L^1} \les \eps^2 \abs{\log \eps} +\eps \sqrt{E_\eps(W)-E_\eps(u_\eps)},
\end{align*}
where $W$  belongs to the admissible class for the energy minimization.
\end{lemma}

\begin{remark} 
Compared with the estimate $\| (|W|^2-1)W \|_{L^1} \les \eps (1+E_\eps(W))^{\frac 34}$ in  \eqref{SF8}, Lemma~\ref{LEM:error} provides a more precise estimate when $W$ is energetically close to the minimizer. For the centered vortex $W=u_\eps$, it is well known from the vortex-profile asymptotics \eqref{approx} and \eqref{Approx} that $\| (|u_\eps|^2-1) u_\eps \|_{L^1} \les \eps^2 \abs{\log \eps}$. Lemma~\ref{LEM:error} extends this estimate to configurations whose energy is close to the minimum, with an additional error controlled by the energy gap.
\end{remark}

\begin{proof}
To improve the estimate $\| (|W|^2-1)W \|_{L^1} \les \eps (1+E_\eps(W))^{\frac 34}$ in  \eqref{SF8}, we exploit the structure of the degree-one vortex $u_\eps$. We first consider the case $|W| \le 1$. Motivated by the fact that the potential energy favors unit modulus, we introduce the following truncated radial stretching of $W$ 
\begin{align*}
W_t(x)=\frac{ \sqrt{1+t} W(x)   }{\max\{  1, \sqrt{1+t}|W(x)|  \} }, \qquad t>0.
\end{align*}
This deformation increases the modulus towards $1$. 
Since $W_t|_{ \partial B_1 }=\frac{\sqrt{1+t} g }{\sqrt{1+t}}=g $,  $W_t$ satisfies the boundary condition and is therefore admissible. By plugging $W_t$ into the energy $E_\eps$
\begin{align}
E_\eps(W_t) \le E_\eps(W) +\frac t2 \| \nb W\|_{L^2}^2 -\frac{t}{2\eps^2} \int_{B_1} (1-|W|^2)|W|^2 dx+\frac {t^2}{4\eps^2} \int_{B_1} |W|^4 dx.
\label{JA24}
\end{align}
Since $u_\eps$ is a global minimizer of $E_\eps$ as proved in \cite{CLWY26} and $W_t$ is admissible, we have $E_\eps(u_\eps) \le E_\eps(W_t)$. This, together with \eqref{JA24}, implies 
\begin{align}
\int_{B_1} (1-|W|^2) |W|^2 dx \le \frac{2\eps^2}{t}( E_\eps(W)-E_\eps(u_\eps) ) + \eps^2 \| \nb W \|_{L^2}^2 +\frac t2\int_{B_1}|W|^4 dx.
\label{JA25}
\end{align}
Since $|W| \le 1$, the last term is bounded by $\frac {\pi t}2$. By optimizing \eqref{JA25} with respect to $t$, we choose $t=\eps \sqrt{ E_\eps(W)-E_\eps(u_\eps)  }$ when $E_\eps(W)>E_\eps(u_\eps)$. When equality holds, we simply let $t \to 0$ in \eqref{JA25}. Since $\| \nb W \|_{L^2}^2 \le 2 E_\eps(W)$,
\begin{align*}
\int_{B_1} (1-|W|^2) |W|^2 dx \les \eps \sqrt{ E_\eps(W)-E_\eps(u_\eps)  } +\eps^2 E_\eps(W).
\end{align*}
Since $|W| \le 1$ and $1-|W|^2=(1-|W|^2)|W|^2+(1-|W|^2)^2 $, we have 
\begin{align}
\| (|W|^2-1) W \|_{L^1} &\le \int (1-|W|^2)|W|^2 dx +4\eps^2 E_\eps(W) \notag \\ 
&\les \eps^2 E_\eps(W) +\eps \sqrt{E_\eps(W)-E_\eps(u_\eps) }. \label{JA26} 
\end{align}
Since $E_\eps(W) \le  E_\eps(u_\eps)+1 \les \abs{\log \eps}$, we complete the proof for the case $|W| \le 1$.

We now consider a general admissible $W$. Define $\ft W (x)\coloneqq \frac{W(x)}{\max\{1, |W(x)|\}  }$. Then
\begin{align*}
\ft W=W \quad \textup{on} \; \{|W| \le 1\}, \qquad |\ft W|=1 \quad \textup{on} \; \{|W|>1\}. 
\end{align*}
Moreover, the radial projection onto the closed unit disk is 1-Lipschitz, and hence $\| \nb \ft W \|_{L^2} \le \| \nb W \|_{L^2}$. Therefore,
\begin{align*}
E_\eps(W)-E_\eps(\ft W) \ge \frac {1}{4\eps^2} \int_{  \{|W| >1 \} } (|W|^2-1)^2 dx.
\end{align*}
Since $u_\eps$ is a global minimizer and $\ft W$ is admissible, $E_\eps(\ft W) \ge E_\eps(u_\eps)$. Hence we obtain 
\begin{align}
\frac 1{4\eps^2} \int_{  \{ |W|>1 \} } (|W|^2-1)^2 dx \le E_\eps(W)-E_\eps(u_\eps).
\label{JA27} 
\end{align}
To estimate $\| (|W|^2-1)W\|_{L^1}$, we split the integral over the regions $\{|W| \le 1 \}$ and $\{|W|>1\}$. For the case $\{|W| \le 1 \}$, we use \eqref{JA26}. Hence it suffices to consider the case $\{|W|>1\}$. Note that
\begin{align*}
\int_{ \{ |W|>1\} } (|W|^2-1)|W| dx \le  \bigg( \int_{ \{|W|>1 \} } (|W|^2-1)^2 dx  \bigg)^{\frac 12} \bigg( \int_{ \{|W|>1\} } |W|^2 dx \bigg)^{\frac 12}.
\end{align*}
For the first factor, we use \eqref{JA27}. For the second factor, using \eqref{JA27},
\begin{align*}
 \int_{ \{|W|>1\} } |W|^2 dx  \les 1+\bigg( \int_{ \{|W|>1 \} } (|W|^2-1)^2 dx  \bigg)^{\frac 12} \les 1+ \eps \sqrt{ E_\eps(W)- E_\eps(u_\eps)  } \les 1,
\end{align*}
where we used the condition $E_\eps(W)-E_\eps(u_\eps) \le 1$. This completes the proof.
\end{proof}

We are now ready to prove Proposition~\ref{PROP:QLDP}.

\begin{proof}[Proof of Proposition~\ref{PROP:QLDP}]
The argument follows the same lines as Proposition~\ref{PROP:freeEne} and Lemma~\ref{LEM:uppfree}, except that we use the following refined estimate for the leading error term. Using Lemma~\ref{LEM:error}, we control the largest error term of order $\be_\eps^{-\frac 12} \eps^{-2}$ in \eqref{JA14} as follows. 
We first consider the case $0\le E_\eps(W) -E_\eps(u_\eps)\le 1,
$ as in Lemma~\ref{LEM:error}. Then $E_\eps(W)\le E_\eps(u_\eps)+1 \les \abs{\log \eps}$.
This, together with \eqref{SF10}, implies
\begin{align*}
\| \nb \big( (|W|^2-1)     W \big) \|_{L^1} \les (1+ \|W \|_{L^4}^2)\| \nb W \|_{L^2} \les  \abs{\log \eps}.
\end{align*}
Using this and Lemma~\ref{LEM:error} together with the interpolation  $\| f\|_{B_{1,1}^\eta} \les \| f\|_{L^1}^{1-\eta} \| \nb f\|_{L^1}^\eta+\| f\|_{L^1}$ gives
\begin{align*}
\| (|W|^2-1)W \|_{B^{\eta}_{1,1} } \les \abs{\log \eps} \Big[ \eps^{2-2\eta} +\eps^{1-\eta} \big( E_\eps(W)-E_\eps(u_\eps) \big)^{\frac{1-\eta}{2}}   \Big].
\end{align*}
Using the duality between $B_{1,1}^{\eta}$ and $C^{-\eta}$, the preceding estimate, and Young's inequality,
\begin{align}
\bigg| \frac{\be_\eps^{-\frac 12} }{\eps^2}  \int_{B_1} (|W|^2-1)Y_1 \cj W dx \bigg| &\les   \| Y_1\|_{C^{-\eta}}\abs{\log \eps} \Big[ \be_\eps^{-\frac 12} \eps^{-2\eta} +\be_\eps^{-\frac 12}\eps^{-1-\eta} \big( E_\eps(W)-E_\eps(u_\eps) \big)^{\frac{1-\eta}{2}}   \Big]  \notag \\
&\le \frac 18 \big( E_\eps(W)-E_\eps(u_\eps) \big)+ \abs{\log \eps}\be_\eps^{-\frac 12}\eps^{-2\eta}  \| Y_1 \|_{C^{-\eta}} \notag \\
&\hphantom{X}+C \be_\eps^{-\frac{1}{1+\eta}} \eps^{-2} \abs{\log \eps}^{\frac{2}{1+\eta}} \| Y_1 \|_{C^{-\eta}}^{\frac{2}{1+\eta}}.
\label{JA22} 
\end{align}
We now consider the case $E_\eps(W) -E_\eps(u_\eps)>1$. In this case
\begin{align*}
1+E_\eps(W) &\le E_\eps(W)-E_\eps(u_\eps) + \big(1+E_\eps(u_\eps) \big)\big(E_\eps(W)-E_\eps(u_\eps) \big) \les |\log \eps | \big(E_\eps(W)-E_\eps(u_\eps) \big).
\end{align*}
This, together with \eqref{JA20}, gives 
\begin{align}
\bigg| \frac{\be_\eps^{-\frac 12} }{\eps^2}  \int_{\O} (|W|^2-1)Y_1 \cj W dx \bigg| &\les \be_\eps^{-\frac 12} \eps^{-2} \| Y_1\|_{C^{-\eta}} \eps^{1-\eta} (1+E_\eps(W))^{\frac{3+\eta}{4}} \notag \\
&\les \be_\eps^{-\frac 12} \eps^{-1-\eta} \abs{\log \eps}^{\frac{3+\eta}{4}} \| Y_1 \|_{C^{-\eta}} \big(E_\eps(W)-E_\eps(u_\eps) \big)^{\frac{3+\eta}{4}} \notag  \\
&\les \frac 18 \big( E_\eps(W)-E_\eps(u_\eps) \big)+C \be_\eps^{-\frac{1}{1+\eta}} \eps^{-2}  \abs{\log \eps}^{\frac{3+\eta}{1-\eta}} \| Y_1\|_{C^{-\eta}}^{\frac{4}{1-\eta}},
\label{JA23} 
\end{align}
where in the last line we used Young's inequality and $(\be_\eps^{-\frac 12} \eps^{-1-\eta})^{\frac{4}{1-\eta}} \le \be_\eps^{-\frac{1}{1+\eta}} \eps^{-2}$.
Combining \eqref{JA22}, \eqref{JA23}, and the moment estimates (Lemma~\ref{LEM:moment}),
\begin{align}
\E \bigg| \frac{\be_\eps^{-\frac 12} }{\eps^2}   \int_{B_1 } (|W|^2-1)Y_1 \cj W dx \bigg |  \le \frac 18 \E\big[   E_\eps(W)- E_\eps(u_\eps) \big] +C \abs{\log \eps}^C \Big(\be_\eps^{-\frac 12} \eps^{-2\eta} +\be_\eps^{-\frac{1}{1+\eta}} \eps^{-2}  \Big) 
\label{SF6}.
\end{align}
This shows that, compared with the error estimate \eqref{JA20}, which carries the factor $\be_\eps^{-\frac 12} \eps^{-1-\eta}$, we gain an additional factor of $\eps^{1-\eta}$ from $\be_\eps^{-\frac 12} \eps^{-2\eta}$.

The remaining second- and third-order chaos terms in \eqref{JA14} can be controlled, as in \eqref{JA18}, by
\begin{align}
C \be_\eps^{-1} \eps^{-2}\big(1+ \E[E_\eps(W) ]  \big)
\label{SF5} 
\end{align}
We now rewrite \eqref{SF5} in terms of the energy difference as in \eqref{SF6}. Note that
\begin{align*}
1+E_\eps(W) = E_\eps(W)- E_\eps(u_\eps) +(1+E_\eps(u_\eps))
\end{align*}
Since $C\be_\eps^{-1} \eps^{-2} \le \frac 18$ and $E_\eps(u_\eps ) \les \abs{\log \eps}$, 
\begin{align}
C\be_\eps^{-1} \eps^{-2}\big(1+ \E[E_\eps(W) ] \big)&\le \frac 18  \E\big[ E_\eps(W)- E_\eps(u_\eps) \big]+C \be_\eps^{-1} \eps^{-2}(1+\abs{\log \eps} ). 
\label{SF7} 
\end{align}
Since $\be_\eps \ge 1$, we have  $\be_\eps^{-1} \eps^{-2} \le  \be_\eps^{-\frac{1}{1+\eta}} \eps^{-2} $. Hence, this error term in \eqref{SF7} can be absorbed into the error term in \eqref{SF6}. Combining \eqref{SF6}, \eqref{SF7}, and \eqref{LAP6} gives 
\begin{align}
\E\bigg[  -\frac{1}{\eps^2} \mathcal{V}(\be_\eps^{-\frac 12}Y_1+W )-\frac{1}{2} \| \nb W \|_{L^2_x}^2  \bigg] &\le -\E\big[ E_\eps(W) \big]+\frac 14 \E\big[ E_\eps(W)-E_\eps(u_\eps) \big] \notag \\
&\hphantom{X}+C \abs{\log \eps}^C \Big(\be_\eps^{-\frac 12} \eps^{-2\eta} +\be_\eps^{-\frac{1}{1+\eta}} \eps^{-2}  \Big).
\label{SF4}
\end{align}
Note that 
\begin{align*}
-E_\eps(W) +\frac 14\big( E_\eps(W)-E_\eps(u_\eps)  \big)&=-\frac 12 E_\eps(W)-\frac 12 E_\eps(u_\eps)-\frac 14 \big( E_\eps(W)- E_\eps(u_\eps) \big)\\
& \le -\frac 12 E_\eps(W)-\frac 12 E_\eps(u_\eps),
\end{align*}
where, in the last line, we used $E_\eps(W) \ge E_\eps(u_\eps)$, since, for $Q=1$, $u_\eps$ is a global minimizer of $E_\eps$, as proved in \cite{CLWY26}. This, together with \eqref{SF4}, gives 
\begin{align*}
\E\bigg[  -\frac{1}{\eps^2} \mathcal{V}(\be_\eps^{-\frac 12}Y_1+W )-\frac{1}{2} \| \nb W \|_{L^2_x}^2  \bigg] &\le -\frac 12 \E\big[E_\eps(W) \big]-\frac 12 E_\eps(u_\eps) \\
&\hphantom{X} +C \abs{\log \eps}^C \Big(\be_\eps^{-\frac 12} \eps^{-2\eta} +\be_\eps^{-\frac{1}{1+\eta}} \eps^{-2}  \Big).
\end{align*}
Repeating the argument leading to \eqref{HG5} with the modified error term, we obtain
\begin{align}
\be_\eps^{-1} \log Z_{\eps, \be_\eps}[A_{\eps, \dl_\eps}] \le & \sup_{ W \in h_g+  \mathbb{H}^1 } \E\Big[-\tfrac 12 E_\eps(W)-M  \Psi_{\eps,\dl_\eps }(\be_\eps^{-\frac 12}Y_1+W ) \Big] \notag \\
&\hphantom{X}-\tfrac 12 E_\eps(u_\eps)+\tfrac 12 \| \nb h_g\|_{L^2}^2+C \abs{\log \eps}^C \Big(\be_\eps^{-\frac 12} \eps^{-2\eta} +\be_\eps^{-\frac{1}{1+\eta}} \eps^{-2}  \Big), 
\end{align}
where $\Psi_{\eps, \dl_\eps}(\phi)=(\dl_\eps -\| \phi -u_\eps \|_{H^{-\eta}} )_{+}^2$ is a penalty function, which vanishes on
$\{\|\phi-u_\eps\|_{H^{-\eta}}\ge\dl_\eps\}$.
Hence, proceeding in the same way as in \eqref{SF3}, we obtain
\begin{align*}
&\be_\eps^{-1} \log Z_{\eps, \be_\eps}[A_{\eps, \dl_\eps}]\\
& \le  -E_\eps(u_\eps)+\tfrac 12 \| \nb h_g \|_{L^2}^2 -c \dl_\eps^2  +C \abs{\log \eps}^C \Big(\be_\eps^{-\frac 12} \eps^{-2\eta} +\be_\eps^{-\frac{1}{1+\eta}} \eps^{-2}  \Big), 
\end{align*}
where the quantified energy-gap cost $\dl_\eps^2$ comes from Lemma~\ref{LEM:Qenergygap}, replacing the qualitative cost $c(\dl)$ in \eqref{SF3} from Lemma~\ref{LEM:STABILITY}.
From \eqref{LAP15}, $\be_\eps^{-1} \log Z_{\eps, \be_\eps }\ge - E_\eps(u_\eps)+\frac 12 \| \nb h_g\|_{L^2}^2$.  Cancelling the common terms $-E_\eps(u_\eps)+\tfrac 12 \| \nb h_g \|_{L^2}^2$, 
\begin{align}
\be_\eps^{-1 } \log  \rho_{\eps, \be_\eps}(A_{\eps,\dl_\eps})&=\be_\eps^{-1} \log Z_{\eps, \be_\eps}[A_{\eps, \dl_\eps}] -\be_\eps^{-1} \log Z_{\eps, \be_\eps} \notag \\
&\le -c \dl_\eps^2 + C \abs{\log \eps}^C \Big(\be_\eps^{-\frac 12} \eps^{-2\eta} +\be_\eps^{-\frac{1}{1+\eta}} \eps^{-2}  \Big).
\label{SF2} 
\end{align}
Under the condition $\be_\eps \ge \eps^{-8-}$ and $\dl_\eps=c \cdot \eps^{2+4\eta} \abs{\log \eps}^{-2}$, 
\begin{align}
\dl_\eps^2 \gg  \abs{\log \eps}^C \Big(\be_\eps^{-\frac 12} \eps^{-2\eta} +\be_\eps^{-\frac{1}{1+\eta}} \eps^{-2}  \Big).
\label{SF9}
\end{align}
Since the negative term $-c  \dl_\eps^2$ dominates the remaining contributions in the exponent \eqref{SF2}, the probability tends to zero exponentially
\begin{align*}
\rho_{\eps, \beta_\eps} \big( \{  \| \phi-u_\eps \|_{H^{-\eta}} \ge \dl_\eps   \}  \big) \les \exp\Big\{  -c \be_\eps \dl_\eps^2  \Big\}.
\end{align*}
This completes the proof.
\end{proof}

\subsection{Proof of Proposition~\ref{PROP:lowCLT}}

We conclude this section by presenting its main result, Proposition~\ref{PROP:lowCLT}.
\begin{proof}[Proof of Proposition~\ref{PROP:lowCLT}]
It follows from \eqref{DEC0}, together with Proposition~\ref{PROP:QLDP} and Lemmas~\ref{LEM:changecoord} and~\ref{LEM:trans}, that
\begin{align}
\int F\big(\sqrt{\be_\eps} (\phi- u_\eps )    \big) \rho_{\eps,\be_\eps}(d\phi)= \frac{      
\mathcal{F}_{\eps,\beta_\eps, F}(u_\eps)      }{       \mathcal{F}_{\eps,\beta_\eps, 1}(u_\eps)       }\cdot (1+o_\eps(1))+O(e^{-c \be_\eps \dl_\eps^2 }),
\label{LCLT00} 
\end{align}
where
\begin{align}
\mathcal{F}_{\eps,\beta_\eps, F}(u_\eps)\coloneqq  \int_{  \{  \| \be_\eps^{-\frac 12} v \|_{H^{-\eta}}<\dl_\eps      \}    } F(v) 
e^{-\wt{ {\mathcal{R}} }_{\eps, \be_\eps }(v,u_\eps)-\mathcal{E}_{\eps, \be_\eps}(v,u_\eps)} \mu^\perp_{u_\eps} (dv) \cdot  \omega_{u_\eps}.
\label{SNU3}  
\end{align}
Thanks to Lemmas~\ref{LEM:highdensity} and~\ref{LEM:tail},
\begin{align}
&\bigg| \int_{  \{  \| \be_\eps^{-\frac 12} v \|_{H^{-\eta}}< \dl_\eps      \}    } 
F(v) e^{-\wt{ {\mathcal{R}} }_{\eps, \be_\eps }(v,u_\eps)-\mathcal{E}_{\eps, \be_\eps}(v,u_\eps)}  \mu^\perp_{u_\eps} (dv) - \int F(v) \mu^\perp_{u_\eps}(dv) \bigg| \notag \\
&\le \| F\|_{L^\infty} \int_{  \{  \| \be_\eps^{-\frac 12} v \|_{H^{-\eta}}< \dl_\eps       \}    } |e^{-\wt{ {\mathcal{R}} }_{\eps, \be_\eps }(v,u_\eps)-\mathcal{E}_{\eps, \be_\eps}(v,u_\eps)}-1| \, \mu^\perp_{u_\eps} (dv) \notag \\
&\hphantom{X}+ \| F\|_{L^\infty}\mu^\perp_{u_\eps}\big(\{  \| \be_\eps^{-\frac 12} v \|_{H^{-\eta}} \ge \dl_\eps      \} \big) \to 0
\label{HG19} 
\end{align} 
as $\eps \to 0$. Using \eqref{HG19} and \eqref{LCLT00}, we obtain the desired result.
\end{proof}


\section{Radial and angular central limit theorems: proof of Theorem~\ref{THM:2}}\label{SEC:CLT}

In this section, we prove the main theorem of this paper, Theorem~\ref{THM:2}, using the correlation scaling limits established in Propositions~\ref{PROP:G11} and~\ref{PROP:G22}. 

The radial $X_{\textup{rad} }^{\eps, \be_\eps}$ and angular $X_{\textup{ang} }^{\eps, \be_\eps}$ fluctuation  fields,  tested against a test function
$f \in C^{\infty}_c(B_1)$, are defined by 
\begin{align}
X_{\textup{rad} }^{\eps, \be_\eps}(\phi, f)&\coloneqq \frac{\sqrt{\be_\eps}}{\eps}\jb{\Pi^{ u_\eps }_{ \textup{rad}  }(\phi- u_\eps ), f } \label{RADF} \\
X_{\textup{ang} }^{\eps, \be_\eps}(\phi, f)&\coloneqq \sqrt{\be_\eps} \jb{\Pi^{ u_\eps }_{ \textup{ang}  }(\phi-u_\eps ), f },
\label{RADF1}
\end{align}
where $\Pi^{ u_\eps }_{ \textup{rad}  }$ and $\Pi^{ u_\eps }_{ \textup{ang}  }$ are the radial and angular projections defined in \eqref{PRO5}. 
Before proving Theorem~\ref{THM:2}, we first establish the convergence of the characteristic functions using the scaling limits of the correlations in Propositions~\ref{PROP:G11} and~\ref{PROP:G22}.

\begin{proposition}\label{PROP:CHA}
Let $\be_\eps \ge \eps^{-8-}$ and $f \in C^\infty_c(B_1)$ be a real-valued test function. Then
\begin{align}
\lim_{\eps \to 0} \int e^{i X_{\eps, \be_\eps}^{\textup{rad}}(\phi, f) }   d\rho_{\eps, \be_\eps}(\phi)&=e^{-\frac 14 \jb{f,f} }\label{RA1}\\
\lim_{\eps \to 0} \int e^{i X_{\eps, \be_\eps}^{\textup{ang}}(\phi, f) }   d\rho_{\eps, \be_\eps}(\phi)&=e^{-\frac 12 \jb{f, (-\Dl)^{-1}f } -\frac 1{4\pi} \sum_{j=1}^2 |\jb{f,q_j}|^2 },
\label{RA2}
\end{align}
where $q_1$ and $q_2$ are defined in Proposition~\ref{PROP:G22}.


\end{proposition}

\begin{proof}

Using Proposition~\ref{PROP:lowCLT}, we have
\begin{align}
\lim_{\eps \to 0} \int F\bigg(   \frac{ \sqrt{\beta_\eps}}{\eps} 
\Pi^{ u_\eps }_{ \textup{rad}  }\big(\phi-u_\eps \big)  \bigg) \rho_{\eps,\beta_\eps}(d\phi)&= \lim_{\eps \to 0}    \int F( \eps^{-1} \Pi^{ u_\eps}_{ \textup{rad}  }  v) \mu^\perp_{u_\eps}(dv)  \label{HG6} \\
\lim_{\eps \to 0} \int F\Big(   \sqrt{\be_\eps}    
\Pi^{ u_\eps  }_{ \textup{ang}  }\big(\phi-u_\eps \big)  \Big) \rho_{\eps,\beta_\eps}(d\phi)&= \lim_{\eps \to 0}    \int F(  \Pi^{ u_\eps}_{ \textup{ang}  }  v) \mu^\perp_{u_\eps}(dv),
\label{RCLT7} 
\end{align}
where $\Pi^{ u_\eps }_{ \textup{rad}  }$ and $\Pi^{ u_\eps }_{ \textup{ang}  }$ are the radial and angular projections defined in \eqref{PRO5}. 
Since the error estimate in Proposition~\ref{PROP:lowCLT} and \eqref{HG19} is uniform over bounded continuous functionals $F$ with $\|F \|_{L^\infty} \le 1$, and $\| e^{i X_{\eps, \be_\eps}^{\textup{rad}}(\phi, f) }  \|_{L^\infty}=1$, uniformly in $\eps>0$, applying \eqref{HG6} yields
\begin{align}
\lim_{\eps \to 0} \int e^{i X_{\eps, \be_\eps}^{\textup{rad}}(\phi, f) }   d \rho_{\eps, \be_\eps} (\phi) =\lim_{\eps \to 0} \int  e^{i\jb{  \Pi^{u_\eps}_{\textup{rad}}v , \eps^{-1} f   }   }     \mu^\perp_{u_\eps}(dv). \label{RCLT4} 
\end{align} 
Here  $L_f(v)\coloneqq \jb{  \Pi^{u_\eps}_{\textup{rad}}v , \eps^{-1} f   }$
is (real)-linear in $v$ and so $L_f(v)$ is a centered Gaussian random variable. Therefore, we have
\begin{align}
\E_{\mu^\perp_{u_\eps}}\Big[ e^{i L_f(v) } \Big]=e^{ -\frac {1}2 \E_{\mu^\perp_{u_\eps}}\big[ |L_f(v)|^2 \big]      }.
\label{RCLT14} 
\end{align}
From the definition of $\Pi^{u_\eps}_{\textup{rad}}$  in \eqref{PRO5}, \eqref{PRO3}, \eqref{RAc}, and \eqref{inversematrix},
\begin{align}
\E_{\mu^\perp_{u_\eps}}\big[ |L_f(v)|^2 \big] &= \eps^{-2} \int_{B_1} \int_{B_1} (f\varphi^{\eps })(x) (f\varphi^{\eps })(y) \mathbf{e}_{\textup{rad}}^{u_\eps}(x)^{\textup{T}}  \cdot  G_{u_\eps}(x,y)  \mathbf{e}_{\textup{rad}}^{u_\eps}(y)    dx dy  \notag \\
&= \eps^{-2} \jb{  f \varphi^\eps, G_{11} (f \varphi^\eps )  } \too \frac 12 \| f\|_{L^2}^2
\label{RCLT6} 
\end{align}
as $\eps \to 0$, where in the last step we used Proposition~\ref{PROP:G11}. Combining \eqref{RCLT4}, \eqref{RCLT14}, and \eqref{RCLT6} yields 
\begin{align*}
\lim_{\eps \to 0} \int e^{i X_{\eps, \be_\eps}^{\textup{rad}}(\phi, f) }   d \rho_{\eps, \be_\eps} (\phi)=e^{-\frac 14 \jb{f, f} }.
\end{align*}
Following the same steps for $X_{\textup{ang} }^{\eps, \be_\eps}$ and using Proposition~\ref{PROP:G22}, 
\begin{align*}
\lim_{\eps \to 0} \int e^{i X_{\eps, \be_\eps}^{\textup{ang}}(\phi, f) }   d\rho_{\eps, \be_\eps}(\phi)=e^{-\frac 12 \jb{f, (-\Dl)^{-1}f } -\frac 1{4\pi} \sum_{j=1}^2 |\jb{f,q_j}|^2 }.
\end{align*}
This completes the proof. 
\end{proof}

We are now ready to prove Theorem~\ref{THM:2}.

\begin{proof}[Proof of Theorem~\ref{THM:2}]
By Proposition~\ref{PROP:CHA}, for every $f \in C_c^\infty(B_1)$, the characteristic functionals of the radial and angular fluctuation measures \eqref{RA1} and \eqref{RA2} converge respectively to $e^{-\frac 14 \jb{f,f} }$ and $e^{-\frac 12 \jb{f, (-\Dl)^{-1}f } -\frac 1{4\pi} \sum_{j=1}^2 |\jb{f,q_j}|^2 }$. These are the characteristic functionals of $\ld$ and $\nu$, where $\ld=\Law(\mathcal{W})$ is the centered white noise measure with covariance kernel $\frac 12 \dl(x-y)$
\begin{align*}
\ld=\Law(\mathcal{W})
\end{align*} 
and $\nu$ is the law of the massless free field with additional vortex-location fluctuations
\begin{align*}
\nu=\Law\big( \Phi+ Z_1q_1+ Z_2q_2  \big),
\end{align*}
where $\Phi$ is the massless free field with covariance $(-\Dl)^{-1}$, $Z_1, Z_2 \sim \mathcal{N}\big(0, \frac 1{2\pi} \big)$ are independent Gaussian random variables, independent of $\Phi$, and $q_1, q_2$ are the limiting angular profiles defined in Proposition~\ref{PROP:G22}. Hence, by the L\'evy continuity theorem on $\mathcal{D}=C_c^\infty(B_1)$, the corresponding probability measures converge weakly on $\mathcal{D}'$. Consequently, 
\begin{align*}
\lim_{\eps \to 0} \int F\bigg(   \frac{ \sqrt{\beta_\eps}}{\eps} 
\Pi^{ u_\eps }_{ \textup{rad}  }\big(\phi-u_\eps \big)  \bigg) \rho_{\eps,\beta_\eps}(d\phi)&=\int F(\phi) \ld(d\phi) \\
\lim_{\eps \to 0} \int F\Big(   \sqrt{\be_\eps}    
\Pi^{ u_\eps  }_{ \textup{ang}  }\big(\phi- u_\eps \big)  \Big) \rho_{\eps,\beta_\eps}(d\phi)&= \int F(\phi) \nu (d\phi)
\end{align*}
for every bounded and continuous functional $F$ on $\mathcal{D}'$.

We now establish the joint convergence of the three fluctuation components and their independence. Define
\begin{align*}
\mathcal{W}_{\eps}\coloneqq  \eps^{-1} \Pi_{\textup{rad}}^{u_\eps}v, \qquad \Phi_\eps\coloneqq \Pi_{\textup{ang}}^{u_\eps}(\Id-\P_{\textup{tran}})v, \qquad Z_{j,\eps}\coloneqq \sqrt{  \frac{\ld_{j,\eps} }{2\pi} } \jb{v, E_{j,\eps}^* }
\end{align*}
for $j=1,2$, where $v$ is distributed according to the measure $\mu^\perp_{u_\eps}$. Here $\P_{\textup{tran}}$ denotes the spectral projection onto the eigenspace spanned by the two lowest eigenfunctions $E_{j,\eps}^*=\begin{pmatrix}a_{j,\eps} \\ b_{j,\eps}
\end{pmatrix}$  in Lemma~\ref{LEM:approx}. Propositions~\ref{PROP:G11} and~\ref{PROP:G22}, together with \eqref{AR44}, give 
\begin{align}
\E_{\mu^\perp_{u_\eps} } \big[  |\jb{ \mathcal{W}_\eps,  f }|^2 \big]&=\eps^{-2} \jb{\varphi^\eps f, G_{11} (\varphi^\eps f) }  \to \tfrac 12 \| f\|_{L^2}^2 \notag \\
\E_{\mu^\perp_{u_\eps} } \big[  |\jb{\Phi_\eps,  g }|^2 \big]&= \jb{\varphi^\eps g, G_{22}(\varphi^\eps g)  }- \sum_{j=1}^2  \frac{ | \jb{\varphi^\eps g, b_{j,\eps} } |^2  }{\ld_{j,\eps}} \to   \jb{g, (-\Dl)^{-1}  g }  \notag \\
\E_{\mu^\perp_{u_\eps}   } \big[  Z_{i,\eps} Z_{j,\eps} \big]&=\frac{\sqrt{\ld_{i,\eps} \ld_{j,\eps} } }{2\pi} \jb{ E_{i, \eps}^*, \mathcal{L}_{u_\eps}^{-1} E_{j,\eps}^{*}  }=\frac{\dl_{ij}}{2\pi}
\label{CC6} 
\end{align}
for every $f, g \in C^\infty_c(B_1)$, where we used 
\begin{align*}
\jb{ \Pi^{u_\eps}_{\textup{ang}} v, g   }=\jb{ \Phi_\eps, g }+ \sum_{j=1}^2  \sqrt{\frac{2\pi}{\ld_{j,\eps}}} \jb{ \varphi^\eps g, b_{j,\eps} }Z_{j,\eps}.
\end{align*}  
We now control the cross-correlations among the three components. Since $\P_{\textup{tran}}$ is a spectral projection of $\mathcal{L}_{u_\eps}$, it commutes with $\mathcal{L}_{u_\eps}^{-1}$. Hence $(\Id-\P_{\textup{tran}}) \mathcal{L}_{u_\eps}^{-1} \P_{\textup{tran}}=0 $.
Since $\Phi_\eps$ depends only on $(\Id-\P_\textup{tran} )v$, whereas  $Z_{j,\eps}$ depends only  on  $\P_{\textup{tran}}v$, we have  
\begin{align}
\E_{\mu^\perp_{u_\eps} } \big[  \jb{\Phi_\eps, g} Z_{j,\eps}   \big]=0, \qquad j=1,2. 
\label{CC4} 
\end{align}
By the Gaussian covariance identity,
\begin{align*}
\E_{\mu^\perp_{u_\eps}  } \big[  \jb{ \mathcal{W}_\eps, f  }  Z_{j,\eps} \big]=\frac{ \jb{\varphi^\eps f, a_{j,\eps} } }{\eps   \sqrt{2\pi \ld_{j,\eps}}  }.
\end{align*}
By the block representation of $\mathcal{L}_{u_\eps}$ in \eqref{Inverse}, we have  $\mathcal{L}_{u_\eps} \begin{pmatrix}
G_{\textup{rad}}(\varphi^\eps f) \\ 0
\end{pmatrix} = \begin{pmatrix}
\varphi^\eps f \\ D^* G_{\textup{rad}} (\varphi^\eps f)
\end{pmatrix} $.
Taking the inner product with $E_{j,\eps}^*$ and using self-adjointness,
\begin{align}
\jb{ \varphi^\eps f, a_{j,\eps} }+\jb{D^* G_{\textup{rad}} (\varphi^\eps f), b_{j,\eps}  }=\ld_{j,\eps} \jb{  G_{\textup{rad}}(\varphi^\eps f), a_{j,\eps}  }.
\label{SF12}
\end{align}
Recall  from Lemmas~\ref{LEM:massgap},~\ref{LEM:out}, and~\ref{LEM:in} that
\begin{align}
\| G_{\textup{rad}} \|_{L^2 \to L^2 } \les \eps^2,  \qquad \| D^* G_{\textup{rad}} (\varphi^\eps f) \|_{L^2} \les \eps^{2-\al}
\label{SF13} 
\end{align}
and $\| a_{j,\eps } \|_{L^2}, \| b_{j,\eps } \|_{L^2} \le \| E_{j,\eps}^* \|_{L^2}=1$. This, together with \eqref{SF12}, gives
\begin{align*}
|\jb{ \varphi^\eps f, a_{j,\eps} } | \le \ld_{j,\eps} \| G_{\textup{rad}}(\varphi^\eps f) \|_{L^2} \| a_{j,\eps} \|_{L^2} + \| D^* G_{\textup{rad}}(\varphi^\eps f) \|_{L^2} \| b_{j,\eps} \|_{L^2} \les \ld_{j,\eps} \eps^2 +\eps^{2-\al}.
\end{align*}
Hence, we obtain 
\begin{align}
|\E_{\mu^\perp_{u_\eps}  } \big[  \jb{ \mathcal{W}_\eps, f  }  Z_{j,\eps} \big]| \les \frac{\eps}{\sqrt{\abs{\log \eps}}} +\eps^{1-\al} \sqrt{\abs{\log \eps}} \to 0,
\label{CC3} 
\end{align}
where we used $\ld_{j,\eps} \sim \abs{\log \eps}^{-1}$ from Lemma~\ref{LEM:eigenvalue}. 
By the Gaussian covariance identity,
\begin{align}
\E_{\mu^\perp_{u_\eps}}\big[  \jb{ \mathcal{W}_\eps,  f } \jb{ \Pi^{u_\eps}_{\textup{ang}}v, g   }  \big]=\eps^{-1}  \jb{ \varphi^\eps f, G_{12}(\varphi^\eps g)  }.
\label{CC1}
\end{align}
By the block representation of $\mathcal{L}_{u_\eps}$ in \eqref{Inverse}, $\mathcal{L}_{u_\eps}^{-1}\begin{pmatrix} 0 \\ \varphi^\eps g
\end{pmatrix}= \begin{pmatrix}
G_{12}(\varphi^\eps g) \\ G_{22} (\varphi^\eps g)
\end{pmatrix}   $. By the same self-adjointness argument as in the derivation of \eqref{SF12},
\begin{align*}
\jb{\varphi^\eps f, G_{12} (\varphi^\eps g)  }=-\jb{ D^* G_{\textup{rad}}(\varphi^\eps f ), G_{22} (\varphi^\eps g) }.
\end{align*}
This, together with \eqref{SF13}, implies 
\begin{align}
|\eps^{-1 } \jb{\varphi^\eps f, G_{12} (\varphi^\eps g)  }| \le \eps^{-1} \| D^* G_{\textup{rad}}(\varphi^\eps f) \|_{L^2} \| G_{22} (\varphi^\eps g) \|_{L^2} \les \eps^{1-\al} |\log \eps | \to 0,
\label{CC2}
\end{align}
where we used  $\| G_{22} \|_{L^2 \to L^2} \les \abs{\log \eps}$. Combining \eqref{CC1}, \eqref{CC2}, and \eqref{CC3} gives 
\begin{align}
\E_{\mu^\perp_{u_\eps}}\big[  \jb{ \mathcal{W}_\eps,  f } \jb{ \Phi_\eps , g   }  \big]= 
\E_{\mu^\perp_{u_\eps}}\big[  \jb{ \mathcal{W}_\eps,  f } \jb{ \Pi^{u_\eps}_{\textup{ang}}v, g   }  \big] - \sum_{j=1}^2  \sqrt{\frac{2\pi}{\ld_{j,\eps}}} \jb{\varphi^\eps g, b_{j,\eps} }  \E_{\mu^\perp_{u_\eps}  } \big[  \jb{ \mathcal{W}_\eps, f  }  Z_{j,\eps} \big] \to 0
\label{CC5}
\end{align}
as $\eps \to 0$, where $\sqrt{\frac{2\pi}{\ld_{j,\eps}}} \jb{ \varphi^\eps g, b_{j,\eps} } \to  \jb{g, q_{j}}$ by \eqref{AR41} and \eqref{AR42}.

Using the correlation decay estimates \eqref{CC4}, \eqref{CC3},  and \eqref{CC5} with \eqref{CC6},  
\begin{align*}
\textup{Var}\Big( \jb{\mathcal{W}_\eps, f }+\jb{\Phi_\eps, g}+\sum_{j=1}^2 t_j Z_{j,\eps} \Big) \to \tfrac 12 \| f\|_{L^2}^2 +\jb{g, (-\Dl)^{-1} g }+\frac{t_1^2+t_2^2}{2\pi},
\end{align*}
where $t_j \in \R$. This implies that the joint characteristic function under $\mu^\perp_{u_\eps}$ converges
\begin{align*}
\E_{\mu^\perp_{u_\eps} } \Big[ e^{i \jb{\mathcal{W}_\eps, f }+ i \jb{\Phi_\eps, g} +i \sum_{j=1}^2 t_j Z_{j,\eps}      }   \Big]  \to e^{-\frac 14 \| f\|_{L^2}^2 -\frac 12 \jb{g, (-\Dl)^{-1} g } -\frac{t_1^2 +  t_2^2  }{4\pi} }
\end{align*}
as $\eps \to 0$. By the Gaussian reduction in Proposition~\ref{PROP:lowCLT}, the same convergence holds for the corresponding joint characteristic functionals under $\rho_{\eps, \be_\eps}$. In particular, using the angular decomposition following \eqref{CC6}, we obtain
\begin{align*}
\E_{\rho_{\eps, \be_\eps}} \Big[  e^{i X_{\textup{rad} }^{\eps, \be_\eps}(\phi, f)+ i X_{\textup{ang} }^{\eps, \be_\eps}(\phi, g) }  \Big] \to e^{-\frac 14 \| f\|_{L^2}^2 -\frac 12 \jb{g, (-\Dl)^{-1} g } -\frac 1{4\pi} \sum_{j=1}^2 |\jb{g, q_j}|^2 } 
\end{align*}
as $\eps \to 0$. Applying the L\'evy continuity theorem yields the joint convergence in \eqref{CC8}, with limiting law $\ld \otimes \nu$.  The joint Gaussian limit obtained above also shows that $\mathcal{W}, \Phi, Z_1, Z_2$ are mutually independent.
\end{proof}

\appendix

\section{Auxiliary estimates for vortex profiles and linearized operators}\label{SEC:Appendix}

In this appendix, we establish spectral gap estimates for the radial $\mathcal{L}_{\textup{rad}}$ and angular $\mathcal{L}_{\textup{ang}}$ operators in \eqref{RRcoord} and \eqref{AAcoord}, respectively, subject to zero Dirichlet boundary conditions on $B_1$. We also establish the quantitative comparison \eqref{appox1} between the radial profile $\rho_\eps$ and the rescaled whole-plane profile $\rho(\cdot/\eps)$.

We first control the potential parts in $\mathcal{L}_{\textup{rad}}$ and $\mathcal{L}_{\textup{ang}}$ before proving the mass gap for the operators. 
\begin{lemma}\label{LEM:pcon}
For every $\eps>0$ and $0<r\le 1$, we have 
\begin{align}
\frac{1}{r^2}+\frac{3\rho_\eps^2(r)-1}{\eps^2} \ge \frac 1{2r^2}, \qquad \qquad \frac{1}{r^2}+\frac{\rho_\eps(r)^2-1}{\eps^2} \ge -\frac{2}{r^2}.
\label{potential} 
\end{align}
\end{lemma}

\begin{proof}
We first establish an explicit lower bound
\begin{align}
\rho_\eps(r) \ge \frac{r}{\sqrt{r^2 +4\eps^2  }}\coloneqq \underline{\rho_\eps}(r), \qquad 0\le r \le 1,
\label{subsol}
\end{align}
by comparing $\rho_\eps$ with a subsolution $\underline{\rho_\eps}(r)$ of the profile equation $-\rho_\eps'' -\frac 1r  \rho_\eps' +\frac 1{r^2} \rho_\eps=\frac 1{\eps^2}(1-\rho_\eps^2)\rho_\eps$.
The choice of $\underline{\rho_\eps}$ is motivated by the linear vanishing of $\rho_\eps$ near the origin and its approach to $1$ away from the vortex core.  A direct calculation gives
\begin{align}
F_\eps(\underline{\rho_\eps})=-\underline{\rho_\eps}''-\frac 1r  \underline{\rho_\eps}' + \frac 1{r^2} \underline{\rho_\eps}-\frac{1 }{\eps^2}(1-\underline{\rho_\eps}^2)\underline{\rho_\eps}=-\frac{3r^3}{(r^2+4\eps^2)^{5/2}}<0
\label{Subsol} 
\end{align}
for $0<r<1$. Hence, $\underline{\rho_\eps}$ is a strict subsolution of the equation. We next justify the comparison between $\underline{\rho_\eps}$ and $\rho_\eps$. Set
\begin{align}
q(r)\coloneqq \frac{\underline{\rho_\eps}(r)}{\rho_\eps(r)}, \qquad 0< r\le 1.
\label{ratio}
\end{align}
Recall from \eqref{origin} that $\rho_\eps(r)=c_\eps r+O_\eps(r^3)$. Hence $q$ in \eqref{ratio} extends continuously to $r=0$.   The key observation is that $q$ cannot attain a maximum greater than $1$. Indeed, since $q(1)=\frac{1}{\sqrt{1+4\eps^2}}<1$, if $q(r)>1$ for some $r \in (0,1)$, then $q$ must attain a maximum greater than $1$ at some $r_0 \in [0,1) $. We show that such a maximum cannot exist.

To see this, using $F_\eps(\rho_\eps)=0$ and \eqref{Subsol}, we obtain\footnote{This identity follows by substituting $\underline{\rho_\eps}=q \rho_\eps$ into $F_\eps(\underline{\rho_\eps})$, subtracting $qF_\eps(\rho_\eps)=0$, and multiplying by $r\rho_\eps$. The factor $r\rho_\eps$ is chosen so that the terms involving $q'$ and $q''$ combine into $
-(r \rho_\eps^2  q')^{'}$.}
\begin{align*}
(r \rho_\eps^2  q')^{'}=\frac{r}{\eps^2} \rho_\eps^4 q(q^2-1)-r \rho_\eps F_\eps(\underline{\rho_\eps}).
\end{align*}
This, together with $F_\eps(\underline{\rho_\eps})<0$, implies that when $q>1$
\begin{align}
(r \rho_\eps^2  q')^{'}>0.
\label{SP} 
\end{align}
Suppose now that $q$ attains a maximum greater than $1$ at some $r_0 \in (0,1)$. Then $q'(r_0)=0$ and $q''(r_0) \le 0$. Then 
\begin{align*}
(r \rho_\eps^2 q')'(r_0)=r_0 \rho_\eps(r_0)^2 q''(r_0 ) \le 0,
\end{align*} 
which contradicts the strict positivity above \eqref{SP}. Thus, $q$ cannot attain a maximum greater than $1$ in $(0,1)$. 
It remains to rule out the possibility of such a maximum at $r=0$. Suppose that $q(0)>1$. By continuity, $q>1$ near the origin. Then, as in \eqref{SP}, $(r \rho_\eps^2  q')^{'}>0$. This implies that $r \rho_\eps^2  q'$ is strictly increasing near $r=0$.  On the other hand, since both $\rho_\eps$ and $\underline{\rho_\eps}$ vanish linearly at the origin,
\begin{align*}
r \rho_\eps^2  q'=r(\rho_\eps \underline{\rho_\eps}'- \underline{\rho_\eps} \rho_\eps'  ) \to 0
\end{align*}
as $r \to 0$.
Therefore, $r \rho_\eps^2  q'>0$, and hence $q'>0$, for sufficiently small $r>0$. Thus, $q$ increases away from the origin, contradicting the assumption that $r=0$ is a maximum.  We conclude that $q \le 1$ on $[0,1]$, proving \eqref{subsol}.

We are now ready to prove the first inequality in \eqref{potential}.  Using \eqref{subsol}, we obtain 
\begin{align}
r^2\bigg(\frac 1{r^2}  +\frac{3\rho_\eps^2(r)-1}{\eps^2} \bigg)-\frac 12 \ge \frac{4r^4-7r^2 \eps^2 +4\eps^4 }{ 2\eps^2 (r^2 +4\eps^2  )  }.
\label{INS10} 
\end{align}
Since $4r^4-7r^2 \eps^2 +4\eps^4 =4(r^2-\frac 78 \eps^2)^2+\frac{15}{16} \eps^4>0 $, this implies that the right-hand side
of \eqref{INS10} is positive, thus completing the proof.

For the second inequality in~\eqref{potential}, set 
$q(r)\coloneqq \frac{r^2}{\eps^2}(1-\rho_\eps(r)^2) $, $0\le r \le 1$. Rewriting \eqref{subsol}, we obtain $r^2(1-\rho_\eps(r)^2 ) \le 4\eps^2 \rho_\eps(r)^2$ and hence $q(r) \le 4 \rho_\eps(r)^2$. Since $q(0)=q(1)=0$ and $q(r)>0$ for all sufficiently small $r>0$, $q(r)$ attains its positive maximum $M=q(r_0)$ at some $r_0 \in (0,1)$. Using $q'(r_0)=0$, we have $r_0 \rho_\eps(r_0) \rho_\eps'(r_0)=1-\rho_\eps(r_0)^2 $. Differentiating $q$ twice
\begin{align*}
q''(r_0)=\frac{2r_0}{\eps^2}\Big( -3\rho_\eps(r_0) \rho_\eps'(r_0)-r_0\big(\rho_\eps'(r_0)^2+ \rho_\eps(r_0)\rho_\eps''(r_0) \big) \Big).
\end{align*}
Using $r_0 \rho_\eps(r_0) \rho_\eps'(r_0)=1-\rho_\eps(r_0)^2$ together with $F_\eps(\rho_\eps)=0$,
\begin{align*}
0 \ge q''(r_0)=\frac{2}{\eps^2 \rho_\eps(r_0)^2}(M \rho_\eps(r_0)^4 -1 ).
\end{align*}
Thus, $M \rho_\eps(r_0)^4 \le 1$. Since $M=q(r_0 ) \le 4 \rho_\eps(r_0)^2$, it follows that $M^3 \le M 16 \rho_\eps(r_0)^4 \le 16$. Consequently, $q(r) \le M \le 16^{1/3}<3$. Hence 
\begin{align*}
\frac 1{r^2}+\frac{\rho_\eps(r)^2-1 }{\eps^2}=\frac{1-q(r)}{r^2} \ge \frac{1-16^{1/3}}{r^2} > -\frac{2}{r^2}.
\end{align*}  
This proves the second inequality.
\end{proof}

Using  Lemma~\ref{LEM:pcon}, we establish a mass gap estimate for the radial operator $\mathcal{L}_{\textup{rad}}$.
\begin{lemma}\label{LEM:massgap}
Let $\mathcal{L}_{\textup{rad}}=-\Dl+\frac 1{r^2} +\frac{3\rho_\eps^2-1}{\eps^2} $. Then, for some $c>0$ independent of $\eps>0$,  
we have $\mathcal{L}_{\textup{rad}}\ge \frac{c}{\eps^2} \Id$
in the quadratic-form sense.
\end{lemma}

\begin{proof}
Since the Laplacian is negative definite, it suffices to show that  $\frac 1{r^2}+\frac{3 \rho_\eps^2(r)-1}{\eps^2} \ge \frac{c}{\eps^2}$, uniformly over $0<r \le 1$. For $0<r \le \min\{ R\eps, 1\}$, where $R>0$ is chosen sufficiently large, Lemma~\ref{LEM:pcon} gives 
\begin{align*}
\frac{1}{r^2} +\frac{3 \rho_\eps^2(r)-1}{\eps^2} \ge \frac{1}{2r^2} \ge \frac{1}{2 R^2 \eps^2}.
\end{align*}
On the remaining region $R\eps \le r \le 1$, the profile $\rho_\eps$ satisfies $1-\rho_\eps(r) \les \frac{\eps^2}{r^2} \le \frac{c_0}{R^2} $
for some constants $c_0>0$. Choose $R$ large enough that $\frac{c_0}{R^2} \le \frac 14$. This gives $\rho_\eps(r) \ge \frac 34$ and so $3\rho_\eps^2(r)-1 \ge \frac {11}{16}$ for $r \ge R \eps$. Hence  
\begin{align*}
\frac{1}{r^2} +\frac{3 \rho_\eps^2(r)-1}{\eps^2} \ge \frac{11}{16 \eps^2}
\end{align*}
for $r \ge R \eps$. This completes the proof. 
\end{proof}

We now establish a coercivity estimate for the angular operator $\mathcal{L}_{\textup{ang}}$.


\begin{lemma} \label{LEM:massgap2}
Let $\mathcal{L}_{\textup{ang}}=-\Dl+\frac 1{r^2} +\frac{\rho_\eps^2-1}{\eps^2} $. Then, there exists $c>0$, independent of $\eps$, such that 
$\mathcal{L}_{\textup{ang}}\ge c \Id$ 
in the quadratic-form sense.

\end{lemma}

\begin{proof}

It suffices to prove the estimate for $h \in C^\infty_c(B_1\setminus \{0\} )$ since this space is dense in the quadratic-form domain $\{h\in H_0^1(B_1): \frac{h}{r}\in L^2(B_1) \}$ of $\mathcal{L}_{\textup{ang}}$.
For such $h$, define $v\coloneqq \frac{h}{\rho_\eps}$. Since $\rho_\eps>0$ on $B_1 \setminus \{0\}$, this is well defined.  

Recall from Lemma~\ref{LEM:Gtransform} that $\mathcal{L}_{\textup{ang}} \rho_\eps=0$.
Then, using the ground state transform \eqref{GR5} gives
\begin{align}
\jb{h, \mathcal{L}_{\textup{ang}} h }=\int_{B_1} \rho_\eps^2 |\nb v|^2 dx.
\label{AR46} 
\end{align}
Since $h=0$ on $r=1$ and $\rho_\eps(1)=1$, we have $v(1,\dr)=0$. Hence, $v(r,\dr)=-\int_r^1 \partial_s v(s,\dr) ds$.   Since $\rho_\eps$ is increasing,
\begin{align*}
|v(r,\dr)|^2 \le \bigg(  \int^1_r  \rho_\eps(s)^2 |\partial_s v|^2 s ds  \bigg) \bigg( \int_r^1 \frac{ds}{\rho_\eps(s)^2 s }  \bigg)\le \frac{\log(1/r) }{\rho_\eps(r)^2} \int_r^1 \rho_\eps(s)^2  |\partial_s v|^2 s ds.
\end{align*}
Since $|\partial_s v| \le |\nabla v|$, it follows that
\begin{equ}
\rho_\eps(r)^2 r \int_0^{2\pi} |v(r,\dr)|^2\,d\dr \le r\log(1/r) \int_{B_1} \rho_\eps^2  |\nabla v|^2 dx\;,
\end{equ}
and the claimed uniform Poincaré inequality follows (with $c=4$) by integrating both sides over $r$.
\end{proof}

\begin{remark}

The uniform spectral gap for the angular operator $\mathcal{L}_{\textup{ang}}$ in Lemma~\ref{LEM:massgap2}  is specific to the bounded domain setting with zero Dirichlet boundary condition.
In contrast, on $\R^2$, the corresponding angular operator does not admit a positive  gap; see \cite[Proposition 6.1]{PP24} for the co-rotational case.  In the present Dirichlet setting, the whole plane resonant direction is not admissible, since it does not satisfy the zero Dirichlet boundary condition.

\end{remark}

We now present the proof of the approximation in \eqref{appox1}.

\begin{lemma}\label{LEM:APP}
There exist constants $c, \eps_0>0$ such that for every $0<\eps<\eps_0$,
\begin{align*}
0 \le \rho_\eps(r)-\rho(\tfrac r\eps)\les \eps^2 e^{-c(1-r)/\eps  }, \qquad 0 \le r \le 1.
\end{align*}
Moreover, writing $c_\eps=\rho_\eps'(0)$ and $c_{*}=\rho'(0)$, we have $0 \le c_\eps- \frac{c_*}{\eps} \les \eps e^{-c/\eps}$.
\end{lemma}

\begin{proof}
Define $a_\eps(r)\coloneqq \frac{\rho_\eps(r) }{\rho(r/\eps)}-1$ for $ 0 < r \le 1$. Recall that $\rho$ and $\rho_\eps$ satisfy 
\begin{align*}
-\rho'' -\frac 1r  \rho' +\frac 1{r^2} \rho=(1-\rho^2)\rho \qquad \textup{and} \qquad -\rho_\eps'' -\frac 1r  \rho_\eps' +\frac 1{r^2} \rho_\eps=\frac 1{\eps^2}(1-\rho_\eps^2)\rho_\eps. 
\end{align*}
In particular, $\rho_\eps(r)$ and $\rho(r/\eps)$ satisfy the same equation. Writing $\rho_\eps(r)=\rho(r/\eps)(1+a_\eps(r))$ and subtracting the equations, we obtain
\begin{align}
\big( r \rho(r/\eps)^2 a_\eps'(r)   \big)'=\frac{r}{\eps^2} \rho(r/\eps)^4 (1+a_\eps)(2+a_\eps) a_\eps.
\label{AP} 
\end{align}
The expansions of the radial profiles near the origin imply that $a_\eps$ extends smoothly to $r=0$, with $a_\eps'(0)=0$. Moreover, since $\rho_\eps(1)=1$, the asymptotic expansion of $\rho$  yields
\begin{align*}
a_\eps(1)=\frac{1}{\rho(1/\eps)}-1=\frac{\eps^2}{2}+O(\eps^4).
\end{align*}
By the maximum principle applied to \eqref{AP}, we obtain $a_\eps \ge 0$.
    Integrating \eqref{AP} from $0$ to $r$ then yields $a_\eps' \ge 0$. Consequently,
\begin{align*}
0 \le a_\eps(r) \le a_\eps(1) \les \eps^2, \qquad 0 \le r \le 1.
\end{align*}
We next establish exponential decay by constructing a supersolution of the equation
\begin{align}
-a_\eps''-\bigg(\frac 1r+\frac 2\eps  \frac{\rho'(r/\eps)}{\rho(r/\eps)} \bigg) a_\eps' +\frac{\rho(r/\eps)^2}{\eps^2} (1+a_\eps )(2+a_\eps) a_\eps =0.
\label{AP1}
\end{align}
For this purpose, we estimate the first-order coefficient from above and the zeroth-order coefficient from below. Since $\rho$ is strictly increasing and satisfies $0<\rho'(r)<\rho(r)/r$ from \cite[Lemma 3.1]{PR00}, we have, for $\eps \le r \le 1$,
\begin{align}
0< \frac 1{r}+\frac{2}{\eps} \frac{\rho'(r/\eps)}{\rho(r/\eps)} \le \frac 3\eps \qquad \textup{and} \qquad \frac{\rho(r/\eps)^2}{\eps^2}(1+a_\eps)(2+a_\eps) \ge  \frac{2\rho(1)^2}{\eps^2}.
\label{AP2} 
\end{align}
Choose $c>0$ sufficiently small so that $c^2+3c< 2\rho(1)^2$. Then
\begin{align*}
b_\eps(r)\coloneqq a_\eps(1) \frac{\cosh\big(c(r-\eps)/\eps \big) }{\cosh\big(c(1-\eps)/\eps \big)}
\end{align*}
is a supersolution of the above equation \eqref{AP1} on $[\eps, 1]$, as follows directly from \eqref{AP2}. Since the supersolution satisfies the boundary conditions $b_\eps(1)=a_\eps(1)$ and $0=b_\eps'(\eps) \le a_\eps'(\eps)$, the comparison principle yields an upper bound for $a_\eps$:
 \begin{align*}
0 \le a_\eps(r) \le a_\eps(1) \frac{\cosh\big(c(r-\eps)/\eps \big) }{\cosh\big(c(1-\eps)/\eps \big)} \les \eps^2  e^{-c(1-r)/\eps  }, \qquad \eps \le r \le 1.
\end{align*}
By monotonicity, the same estimate holds for $0 \le r \le \eps$, after enlarging the implicit constant. Thus, $0 \le a_\eps(r) \les  \eps^2 e^{-c(1-r)/\eps  }$, $0 \le r \le 1$. Since $0 \le  \rho \le 1$, we have that $0 \le \rho_\eps(r)-\rho(\tfrac r\eps)= \rho(\tfrac r\eps) a_\eps(r) \les \eps^2 e^{-c(1-r)/\eps  }$. Finally, the expansions of the radial profiles near the origin give
\begin{align*}
a_\eps(0)=\lim_{r \to 0}\bigg(\frac{\rho_\eps(r)}{\rho(r/\eps)} -1 \bigg)= \frac{\eps c_\eps }{c_{*}}-1.
\end{align*}
Hence, $0 \le  \frac{\eps c_\eps }{c_{*}}-1 \les \eps^2 e^{-c/\eps}$, thus completing the proof. 
\end{proof}

\addtocontents{toc}{\protect\setcounter{tocdepth}{-1}}

\bibliography{GL_3}

@article {Abri57,
    AUTHOR = {Abrikosov, A. A.},
     TITLE = {On the Magnetic Properties of Superconductors of the Second Group},
   JOURNAL = {Soviet Physics JETP},
  FJOURNAL = {Soviet Physics. JETP. A translation of Zh.
              \`Eksperimental\cprime no\u i\ i Teoretichesko\u i\ Fiziki of
              the USSR},
    VOLUME = {32/5},
      YEAR = {1957},
      url = {https://jetp.ras.ru/cgi-bin/dn/e_005_06_1174.pdf},
     PAGES = {1174--1182 (1442--1452 \v Z. Eksper. Teoret. Fiz.)},
}

@article {GL58,
    AUTHOR = {Ginzburg, V. L. and Pitaevski{\u i}, L. P.},
     TITLE = {On the theory of superfluidity},
   JOURNAL = {Soviet Physics JETP},
  FJOURNAL = {Soviet Physics. JETP. A translation of Zh.
              \`Eksperimental\cprime no\u i\ i Teoretichesko\u i\ Fiziki of
              the USSR},
    VOLUME = {34/7},
      YEAR = {1958},
      url = {https://jetp.ras.ru/cgi-bin/dn/e_007_05_0858.pdf},
     PAGES = {858--861 (1240--1245 \v Z. Eksper. Teoret. Fiz.)},
}

@article {Kametaka,
    AUTHOR = {Kametaka, Yoshinori},
     TITLE = {On a nonlinear {B}essel equation},
   JOURNAL = {Publ. Res. Inst. Math. Sci.},
  FJOURNAL = {Kyoto University. Research Institute for Mathematical
              Sciences. Publications},
    VOLUME = {8},
      YEAR = {1972},
     PAGES = {151--200},
      ISSN = {0034-5318,1663-4926},
   MRCLASS = {34B15 (78.34)},
  MRNUMBER = {320421},
MRREVIEWER = {F.\ Odeh},
       DOI = {10.2977/prims/1195193231},
       URL = {https://doi.org/10.2977/prims/1195193231},
}

@article {AHM11,
    AUTHOR = {Ameur, Yacin and Hedenmalm, H{\aa}kan and Makarov, Nikolai},
     TITLE = {Fluctuations of eigenvalues of random normal matrices},
   JOURNAL = {Duke Math. J.},
  FJOURNAL = {Duke Mathematical Journal},
    VOLUME = {159},
      YEAR = {2011},
    NUMBER = {1},
     PAGES = {31--81},
      ISSN = {0012-7094},
  MRNUMBER = {2817648},
       DOI = {10.1215/00127094-1384782},
       URL = {https://doi.org/10.1215/00127094-1384782},
    eprint = {0807.0375},
}

@article {AHM15,
    AUTHOR = {Ameur, Yacin and Hedenmalm, H{\aa}kan and Makarov, Nikolai},
     TITLE = {Random normal matrices and {W}ard identities},
   JOURNAL = {Ann. Probab.},
  FJOURNAL = {The Annals of Probability},
    VOLUME = {43},
      YEAR = {2015},
    NUMBER = {3},
     PAGES = {1157--1201},
      ISSN = {0091-1798},
   MRCLASS = {60B20 (15B52 46E22)},
  MRNUMBER = {3342661},
       DOI = {10.1214/13-AOP885},
       URL = {https://doi.org/10.1214/13-AOP885},
    eprint = {1109.5941},
}

@article{BSS26,
  author  = {Barashkov, Nikolay and Seong, Kihoon and Sosoe, Philippe},
  title   = {Phase Transition in Grand Canonical {$\Phi^3_2$} Measure at Critical Chemical Potential},
  journal = {Comm. Math. Phys.},
  volume  = {407},
  number  = {7},
  pages   = {Paper No. 147, 45},
  year    = {2026},
  doi     = {10.1007/s00220-026-05676-4},
}

@article{BDMP95,
  author  = {Brassesco, Stella and De Masi, Anna and Presutti, Errico},
  title   = {Brownian fluctuations of the interface in the {$D=1$} {Ginzburg-Landau} equation with noise},
  journal = {Ann. Inst. H. Poincar\'e Probab. Statist.},
  volume  = {31},
  number  = {1},
  pages   = {81--118},
  year    = {1995},
  url     = {https://numdam.org/item/AIHPB_1995__31_1_81_0/}
}

@article {BjoernSky,
    AUTHOR = {Bringmann, Bjoern and Cao, Sky},
     TITLE = {A para-controlled approach to the stochastic {Y}ang-{M}ills
              equation in two dimensions},
   JOURNAL = {Mem. Amer. Math. Soc.},
  FJOURNAL = {Memoirs of the American Mathematical Society},
    VOLUME = {319},
      YEAR = {2026},
    NUMBER = {1624},
     PAGES = {v+125},
      ISSN = {0065-9266,1947-6221},
      ISBN = {978-1-4704-8002-8; 978-1-4704-8671-6},
   MRCLASS = {60H17 (35K05 60H15 81T13)},
  MRNUMBER = {5075978},
       DOI = {10.1090/memo/1624},
       URL = {https://doi.org/10.1090/memo/1624},
}

@article {AbelianHiggsI,
    AUTHOR = {Brydges, David and Fr\"ohlich, J\"urg and Seiler, Erhard},
     TITLE = {On the construction of quantized gauge fields. {I}. {G}eneral
              results},
   JOURNAL = {Ann. Physics},
  FJOURNAL = {Annals of Physics},
    VOLUME = {121},
      YEAR = {1979},
    NUMBER = {1-2},
     PAGES = {227--284},
      ISSN = {0003-4916,1096-035X},
   MRCLASS = {81E10},
  MRNUMBER = {548176},
MRREVIEWER = {Thomas\ Spencer},
       DOI = {10.1016/0003-4916(79)90098-8},
       URL = {https://doi.org/10.1016/0003-4916(79)90098-8},
}

@article {AbelianHiggsII,
    AUTHOR = {Brydges, David C. and Fr\"ohlich, J\"urg and Seiler, Erhard},
     TITLE = {Construction of quantised gauge fields. {II}. {C}onvergence of
              the lattice approximation},
   JOURNAL = {Comm. Math. Phys.},
  FJOURNAL = {Communications in Mathematical Physics},
    VOLUME = {71},
      YEAR = {1980},
    NUMBER = {2},
     PAGES = {159--205},
      ISSN = {0010-3616,1432-0916},
   MRCLASS = {81E10 (81E25)},
  MRNUMBER = {560346},
MRREVIEWER = {Thomas\ Spencer},
       URL = {http://projecteuclid.org/euclid.cmp/1103907454},
}

@article {AbelianHiggsIII,
    AUTHOR = {Brydges, David C. and Fr\"ohlich, J\"urg and Seiler, Erhard},
     TITLE = {On the construction of quantized gauge fields. {III}. {T}he
              two-dimensional abelian {H}iggs model without cutoffs},
   JOURNAL = {Comm. Math. Phys.},
  FJOURNAL = {Communications in Mathematical Physics},
    VOLUME = {79},
      YEAR = {1981},
    NUMBER = {3},
     PAGES = {353--399},
      ISSN = {0010-3616,1432-0916},
   MRCLASS = {81E10 (81E25)},
  MRNUMBER = {627058},
MRREVIEWER = {Thomas\ Spencer},
       URL = {http://projecteuclid.org/euclid.cmp/1103909055},
}

@article{BBNY19,
  author  = {Bauerschmidt, Roland and Bourgade, Paul
             and Nikula, Miika and Yau, Horng-Tzer},
  title   = {The two-dimensional Coulomb plasma:
             quasi-free approximation and central limit theorem},
  journal = {Adv. Theor. Math. Phys.},
  volume  = {23},
  number  = {4},
  pages   = {841--1002},
  year    = {2019},
  doi     = {10.4310/ATMP.2019.v23.n4.a1}
}

@article{BCCKM26,
  author = {Barashkov, Nikolay and Chandra, Ajay and Chevyrev, Ilya and Koller, Andreas and Mohamed, Abdulwahab},
  title = {A variational approach for the {2D} {Abelian} {Yang--Mills--Higgs} measure},
     journal={arXiv preprint},
     eprint={2609.21972},
     archivePrefix={arXiv}, 
      primaryClass={math.PR},
      url={https://arxiv.org/abs/2609.21972}, 
}

@article {BG,
    AUTHOR = {Barashkov, N. and Gubinelli, M.},
     TITLE = {A variational method for {$\Phi^4_3$}},
   JOURNAL = {Duke Math. J.},
  FJOURNAL = {Duke Mathematical Journal},
    VOLUME = {169},
      YEAR = {2020},
    NUMBER = {17},
     PAGES = {3339--3415},
      ISSN = {0012-7094,1547-7398},
   MRCLASS = {81T08 (60B10 60L40 93E20)},
  MRNUMBER = {4173157},
MRREVIEWER = {Jiang\ Lun\ Wu},
       DOI = {10.1215/00127094-2020-0029},
       URL = {https://doi.org/10.1215/00127094-2020-0029},
    eprint = {1805.10814},
}

@article {BBG,
    AUTHOR = {Bertini, Lorenzo and Butt\`a, Paolo and Di Ges\`u, Giacomo},
     TITLE = {Asymptotics of the {$\phi ^4_1$} measure in the sharp
              interface limit},
   JOURNAL = {Arch. Ration. Mech. Anal.},
  FJOURNAL = {Archive for Rational Mechanics and Analysis},
    VOLUME = {249},
      YEAR = {2025},
    NUMBER = {5},
     PAGES = {Paper No. 60, 48},
      ISSN = {0003-9527,1432-0673},
   MRCLASS = {82B24 (60F10 60J60 81Q20)},
  MRNUMBER = {4961323},
       DOI = {10.1007/s00205-025-02130-y},
       URL = {https://doi.org/10.1007/s00205-025-02130-y},
}

@book {BBH,
    AUTHOR = {Bethuel, Fabrice and Brezis, Ha\"im and H\'elein,
              Fr\'ed\'eric},
     TITLE = {Ginzburg-{L}andau vortices},
    SERIES = {Progress in Nonlinear Differential Equations and their
              Applications},
    VOLUME = {13},
 PUBLISHER = {Birkh\"auser Boston, Inc., Boston, MA},
      YEAR = {1994},
     PAGES = {xxviii+159},
      ISBN = {0-8176-3723-0},
   MRCLASS = {58E20 (35Q55 49-02 58E50 82D50)},
  MRNUMBER = {1269538},
       DOI = {10.1007/978-1-4612-0287-5},
       URL = {https://doi.org/10.1007/978-1-4612-0287-5},
}

@article {BG99,
    AUTHOR = {Bodineau, Thierry and Guionnet, Alice},
     TITLE = {About the stationary states of vortex systems},
   JOURNAL = {Ann. Inst. H. Poincar\'e{} Probab. Statist.},
  FJOURNAL = {Annales de l'Institut Henri Poincar\'e. Probabilit\'es et
              Statistiques},
    VOLUME = {35},
      YEAR = {1999},
    NUMBER = {2},
     PAGES = {205--237},
      ISSN = {0246-0203},
   MRCLASS = {60F10 (60F05 60K35 82C22)},
  MRNUMBER = {1678526},
MRREVIEWER = {Paolo\ Dai Pra},
       DOI = {10.1016/S0246-0203(99)80011-9},
       URL = {https://doi.org/10.1016/S0246-0203(99)80011-9},
}

@book{Bog98,
  author    = {Bogachev, Vladimir I.},
  title     = {Gaussian measures},
  series    = {Mathematical Surveys and Monographs},
  volume    = {62},
  publisher = {American Mathematical Society},
  address   = {Providence, RI},
  year      = {1998},
  doi       = {10.1090/surv/062},
}

@article {BD,
    AUTHOR = {Bou\'e, Michelle and Dupuis, Paul},
     TITLE = {A variational representation for certain functionals of
              {B}rownian motion},
   JOURNAL = {Ann. Probab.},
  FJOURNAL = {The Annals of Probability},
    VOLUME = {26},
      YEAR = {1998},
    NUMBER = {4},
     PAGES = {1641--1659},
      ISSN = {0091-1798,2168-894X},
   MRCLASS = {60J65 (60F10 60H99)},
  MRNUMBER = {1675051},
MRREVIEWER = {Catherine\ Donati-Martin},
       DOI = {10.1214/aop/1022855876},
       URL = {https://doi.org/10.1214/aop/1022855876},
}

@article {Bring,
    AUTHOR = {Bringmann, Bjoern},
     TITLE = {On {G}ibbs measures and topological solitons of exterior
              equivariant wave maps},
   JOURNAL = {Rev. Mat. Iberoam.},
  FJOURNAL = {Revista Matem\'atica Iberoamericana},
    VOLUME = {40},
      YEAR = {2024},
    NUMBER = {3},
     PAGES = {859--900},
      ISSN = {0213-2230,2235-0616},
   MRCLASS = {35L05 (28C20 35C08 37K40 53E99)},
  MRNUMBER = {4739825},
       DOI = {10.4171/rmi/1473},
       URL = {https://doi.org/10.4171/rmi/1473},
    eprint = {2210.00537},
}

@article{CLWY26,
  author        = {Chen, Hong-Ge and Liu, Yong and Wei, Juncheng and Yang, Wen},
  title         = {On {Brezis}' Open Problem 2.2},
  year          = {2026},
  journal        = {ArXiv preprint},
  eprint        = {2608.15957},
  archivePrefix = {arXiv},
  primaryClass  = {math.AP}
}

@article {CM96,
    AUTHOR = {Comte, Myriam and Mironescu, Petru},
     TITLE = {The behavior of a {G}inzburg-{L}andau minimizer near its
              zeroes},
   JOURNAL = {Calc. Var. Partial Differential Equations},
  FJOURNAL = {Calculus of Variations and Partial Differential Equations},
    VOLUME = {4},
      YEAR = {1996},
    NUMBER = {4},
     PAGES = {323--340},
      ISSN = {0944-2669,1432-0835},
   MRCLASS = {35Q55 (49J10)},
  MRNUMBER = {1393268},
MRREVIEWER = {Jie\ Yang},
       DOI = {10.1007/BF01190822},
       URL = {https://doi.org/10.1007/BF01190822},
}

@article{DJM25,
      title={Vortex dynamics for the {G}ross--{P}itaevskii equation}, 
      author={Manuel del Pino and Rowan Juneman and Monica Musso},
      year={2025},
      journal={arXiv preprint},
      eprint={2507.18590},
      archivePrefix={arXiv},
      primaryClass={math.AP},
      url={https://arxiv.org/abs/2507.18590}, 
}

@article {FM87,
    AUTHOR = {Fr\"ohlich, J. and Marchetti, P. A.},
     TITLE = {Soliton quantization in lattice field theories},
   JOURNAL = {Comm. Math. Phys.},
  FJOURNAL = {Communications in Mathematical Physics},
    VOLUME = {112},
      YEAR = {1987},
    NUMBER = {2},
     PAGES = {343--383},
      ISSN = {0010-3616,1432-0916},
   MRCLASS = {81E25 (81E05 82A15 82A68)},
  MRNUMBER = {905172},
MRREVIEWER = {C.\ A.\ Hurst},
       URL = {http://projecteuclid.org/euclid.cmp/1104159883},
}

@article {FM88,
    AUTHOR = {Fr\"ohlich, J\"urg and Marchetti, Pieralberto},
     TITLE = {Bosonization, topological solitons and fractional charges in
              two-dimensional quantum field theory},
   JOURNAL = {Comm. Math. Phys.},
  FJOURNAL = {Communications in Mathematical Physics},
    VOLUME = {116},
      YEAR = {1988},
    NUMBER = {1},
     PAGES = {127--173},
      ISSN = {0010-3616,1432-0916},
   MRCLASS = {81E08 (81E25)},
  MRNUMBER = {937363},
MRREVIEWER = {C.\ A.\ Hurst},
       URL = {http://projecteuclid.org/euclid.cmp/1104161199},
}

@article {FM89,
    AUTHOR = {Fr\"ohlich, J. and Marchetti, P. A.},
     TITLE = {Quantum field theories of vortices and anyons},
   JOURNAL = {Comm. Math. Phys.},
  FJOURNAL = {Communications in Mathematical Physics},
    VOLUME = {121},
      YEAR = {1989},
    NUMBER = {2},
     PAGES = {177--223},
      ISSN = {0010-3616,1432-0916},
   MRCLASS = {81E13},
  MRNUMBER = {985396},
MRREVIEWER = {Omar\ Foda},
       URL = {http://projecteuclid.org/euclid.cmp/1104178064},
}

@article {FUN95,
    AUTHOR = {Funaki, T.},
     TITLE = {The scaling limit for a stochastic {PDE} and the separation of
              phases},
   JOURNAL = {Probab. Theory Related Fields},
  FJOURNAL = {Probability Theory and Related Fields},
    VOLUME = {102},
      YEAR = {1995},
    NUMBER = {2},
     PAGES = {221--288},
      ISSN = {0178-8051,1432-2064},
   MRCLASS = {60H15 (35R60 82C31)},
  MRNUMBER = {1337253},
MRREVIEWER = {Krystyna\ Twardowska},
       DOI = {10.1007/BF01213390},
       URL = {https://doi.org/10.1007/BF01213390},
}

@article {GPS22,
    AUTHOR = {Gravejat, Philippe and Pacherie, Eliot and Smets, Didier},
     TITLE = {On the stability of the {G}inzburg--{L}andau vortex},
   JOURNAL = {Proc. Lond. Math. Soc. (3)},
  FJOURNAL = {Proceedings of the London Mathematical Society. Third Series},
    VOLUME = {125},
      YEAR = {2022},
    NUMBER = {5},
     PAGES = {1015--1065},
       DOI = {10.1112/plms.12475},
       URL = {https://doi.org/10.1112/plms.12475},
}

@article {GR20,
    AUTHOR = {Grotto, Francesco and Romito, Marco},
     TITLE = {A central limit theorem for {G}ibbsian invariant measures of
              2{D} {E}uler equations},
   JOURNAL = {Comm. Math. Phys.},
  FJOURNAL = {Communications in Mathematical Physics},
    VOLUME = {376},
      YEAR = {2020},
    NUMBER = {3},
     PAGES = {2197--2228},
      ISSN = {0010-3616,1432-0916},
   MRCLASS = {60F05 (35Q31 37A50 60G60)},
  MRNUMBER = {4104546},
MRREVIEWER = {Jianyu\ Chen},
       DOI = {10.1007/s00220-020-03724-1},
       URL = {https://doi.org/10.1007/s00220-020-03724-1},
    eprint = {1904.01871},
}

@article {GLR24,
    AUTHOR = {Grotto, Francesco and Luongo, Eliseo and Romito, Marco},
     TITLE = {Gibbs equilibrium fluctuations of point vortex dynamics},
   JOURNAL = {Ann. Appl. Probab.},
  FJOURNAL = {The Annals of Applied Probability},
    VOLUME = {34},
      YEAR = {2024},
    NUMBER = {6},
     PAGES = {5426--5461},
      ISSN = {1050-5164,2168-8737},
   MRCLASS = {60H30 (35Q31 35Q82 76D06)},
  MRNUMBER = {4839628},
MRREVIEWER = {Benjamin\ Jourdain},
       DOI = {10.1214/24-aap2095},
       URL = {https://doi.org/10.1214/24-aap2095},
    eprint = {2308.00163},
}

@article{GS0,
      title={The {FBSDE} approach to sine--{G}ordon up to $6\pi$}, 
      author={Massimiliano Gubinelli and Sarah-Jean Meyer},
      year={2026},
      journal={arXiv preprint},
      eprint={2401.13648},
      archivePrefix={arXiv},
      primaryClass={math-ph},
      url={https://arxiv.org/abs/2401.13648}, 
}

@misc{Hai26,
    AUTHOR = {Hairer, Martin},
    TITLE = {Advanced Stochastic Analysis},
    HOWPUBLISHED = {Lecture notes},
    YEAR = {2026},
    URL = {https://www.hairer.org/notes/Malliavin.pdf},
    NOTE = {Available at \url{https://www.hairer.org/notes/Malliavin.pdf}}
}

@article {ILR,
    AUTHOR = {Ignat, L. and Lefter, C. and Radulescu, V. D.},
     TITLE = {Minimization of the renormalized energy in the unit ball of
              {$\bold R^2$}},
   JOURNAL = {Nieuw Arch. Wiskd. (5)},
  FJOURNAL = {Nieuw Archief voor Wiskunde. Vijfde Serie},
    VOLUME = {1},
      YEAR = {2000},
    NUMBER = {3},
     PAGES = {278--280},
      ISSN = {0028-9825},
   MRCLASS = {49J10 (82D55)},
  MRNUMBER = {1782239},
}

@article{KM24,
  AUTHOR = {Klose, Tom and Mayorcas, Avi},
  TITLE = {Large Deviations of the {$\Phi^4_3$} Measure via Stochastic Quantisation},
  YEAR = {2024},
  eprint = {2402.00975},
  journal        = {ArXiv preprint},
  archivePrefix = {arXiv},
  primaryClass = {math.PR},
  URL = {https://arxiv.org/abs/2402.00975},
}

@article {LS25,
    AUTHOR = {Landoulsi, Oussama and Shahshahani, Sohrab},
     TITLE = {Equivariant stability of vortices in {M}anton's
              {C}hern--{S}imons--{S}chr{\"o}dinger system on the
              hyperbolic plane},
      YEAR = {2025},
    eprint = {2509.06090},
  journal        = {ArXiv preprint},
archivePrefix = {arXiv},
primaryClass = {math.AP},
       URL = {https://arxiv.org/abs/2509.06090},
}

@article {LS18,
    AUTHOR = {Lebl\'e, Thomas and Serfaty, Sylvia},
     TITLE = {Fluctuations of two dimensional {C}oulomb gases},
   JOURNAL = {Geom. Funct. Anal.},
  FJOURNAL = {Geometric and Functional Analysis},
    VOLUME = {28},
      YEAR = {2018},
    NUMBER = {2},
     PAGES = {443--508},
      ISSN = {1016-443X,1420-8970},
   MRCLASS = {60F05 (60B10 60B20 60G15 60K35 82D05)},
  MRNUMBER = {3788208},
       DOI = {10.1007/s00039-018-0443-1},
       URL = {https://doi.org/10.1007/s00039-018-0443-1},
    eprint = {1609.08088},
}

@article{LRS88,
  author  = {Lebowitz, Joel L. and Rose, Harvey A. and Speer, Eugene R.},
  title   = {Statistical mechanics of the nonlinear {Schr\"odinger} equation},
  journal = {J. Statist. Phys.},
  volume  = {50},
  number  = {3-4},
  pages   = {657--687},
  year    = {1988},
  doi     = {10.1007/BF01026495}
}

@article {LL94,
    AUTHOR = {Lieb, Elliott H. and Loss, Michael},
    TITLE = {Symmetry of the {Ginzburg--Landau} minimizer in a disc},
    JOURNAL = {Math. Res. Lett.},
    FJOURNAL = {Mathematical Research Letters},
    VOLUME = {1},
    YEAR = {1994},
    NUMBER = {6},
    PAGES = {701--715},
}

@article {Lin97,
    AUTHOR = {Lin, Tai-Chia},
     TITLE = {The stability of the radial solution to the {G}inzburg-{L}andau equation},
   JOURNAL = {Comm. Partial Differential Equations},
  FJOURNAL = {Communications in Partial Differential Equations},
    VOLUME = {22},
      YEAR = {1997},
    NUMBER = {3-4},
     PAGES = {619--632},
      ISSN = {0360-5302},
   MRCLASS = {35J65 (34B15 35Q55)},
  MRNUMBER = {1443051},
MRREVIEWER = {Peter\ E.\ Zhidkov},
       DOI = {10.1080/03605309708821276},
       URL = {https://doi.org/10.1080/03605309708821276},
}

@article {Lin00,
    AUTHOR = {Lin, Tai-Chia},
     TITLE = {Spectrum of the linearized operator for the {G}inzburg-{L}andau equation},
   JOURNAL = {Electron. J. Differential Equations},
  FJOURNAL = {Electronic Journal of Differential Equations},
      YEAR = {2000},
    NUMBER = {42},
     PAGES = {1--25},
      ISSN = {1072-6691},
   MRCLASS = {35P15 (34B15 35Q55 82D55)},
       URL = {https://ejde.math.txstate.edu/Volumes/2000/42/lin.pdf},
}

@article {LPPSS26c,
    AUTHOR = {L{\"u}hrmann, Jonas and Palacios, Jos{\'e} M. and
              Pusateri, Fabio and Schlag, Wilhelm and
              Shahshahani, Sohrab},
     TITLE = {Asymptotic stability of the degree-one vortex in the
              abelian {Y}ang--{M}ills--{H}iggs model},
      YEAR = {2026},
  journal        = {ArXiv preprint},
    eprint = {2608.10610},
archivePrefix = {arXiv},
primaryClass = {math.AP},
       URL = {https://arxiv.org/abs/2608.10610},
}

@article{LSS25,
      title={On the {G}ross--{P}itaevskii evolution linearized around the degree-one vortex}, 
      author={Jonas L{\"u}hrmann and Wilhelm Schlag and Sohrab Shahshahani},
      year={2025},
      journal={arXiv preprint},
      eprint={2503.07345},
      archivePrefix={arXiv},
      primaryClass={math.AP},
      url={https://arxiv.org/abs/2503.07345}, 
}

@book {MSTOPSOL,
    AUTHOR = {Manton, Nicholas and Sutcliffe, Paul},
     TITLE = {Topological solitons},
    SERIES = {Cambridge Monographs on Mathematical Physics},
 PUBLISHER = {Cambridge University Press, Cambridge},
      YEAR = {2004},
     PAGES = {xii+493},
      ISBN = {0-521-83836-3},
   MRCLASS = {58E50 (37N20 53C07 57-02 81-02 81T10 81T13)},
  MRNUMBER = {2068924},
       DOI = {10.1017/CBO9780511617034},
       URL = {https://doi.org/10.1017/CBO9780511617034},
}

@incollection {McK1,
    AUTHOR = {McKean, Henry P.},
     TITLE = {A {M}artin boundary connected with the {$\infty$}-volume limit
              of the focussing cubic {S}chr\"odinger equation},
 BOOKTITLE = {It\^o's stochastic calculus and probability theory},
     PAGES = {251--259},
 PUBLISHER = {Springer, Tokyo},
      YEAR = {1996},
      ISBN = {4-431-70186-9},
   MRCLASS = {82B05 (31C35 35Q55 60H25 60J45 82B31)},
  MRNUMBER = {1439529},
MRREVIEWER = {Zdzis\l aw\ Brze\'zniak},
}

@article {Mir95,
    AUTHOR = {Mironescu, Petru},
     TITLE = {On the stability of radial solutions of the {G}inzburg-{L}andau equation},
   JOURNAL = {J. Funct. Anal.},
  FJOURNAL = {Journal of Functional Analysis},
    VOLUME = {130},
      YEAR = {1995},
    NUMBER = {2},
     PAGES = {334--344},
      ISSN = {0022-1236},
   MRCLASS = {35Q55},
  MRNUMBER = {1335384},
       DOI = {10.1006/jfan.1995.1073},
       URL = {https://doi.org/10.1006/jfan.1995.1073},
}

@article {MIR,
    AUTHOR = {Mironescu, Petru},
     TITLE = {Les minimiseurs locaux pour l'\'equation de
              {G}inzburg-{L}andau sont \`a{} sym\'etrie radiale},
   JOURNAL = {C. R. Acad. Sci. Paris S\'er. I Math.},
  FJOURNAL = {Comptes Rendus de l'Acad\'emie des Sciences. S\'erie I.
              Math\'ematique},
    VOLUME = {323},
      YEAR = {1996},
    NUMBER = {6},
     PAGES = {593--598},
      ISSN = {0764-4442},
   MRCLASS = {35Q55 (35J60)},
  MRNUMBER = {1411048},
}

@incollection {Nelson,
    AUTHOR = {Nelson, Edward},
     TITLE = {A quartic interaction in two dimensions},
 BOOKTITLE = {Mathematical {T}heory of {E}lementary {P}articles ({P}roc.
              {C}onf., {D}edham, {M}ass., 1965)},
     PAGES = {69--73},
 PUBLISHER = {MIT Press, Cambridge, Mass.-London},
      YEAR = {1966},
   MRCLASS = {81.47},
  MRNUMBER = {210416},
MRREVIEWER = {G.\ Heber},
}

@article{OOT24,
  author  = {Oh, Tadahiro and Okamoto, Mamoru and Tolomeo, Leonardo},
  title   = {Focusing {$\Phi^4_3$}-model with a {Hartree}-type nonlinearity},
  journal = {Mem. Amer. Math. Soc.},
  volume  = {304},
  number  = {1529},
  pages   = {vi+143},
  year    = {2024},
  doi     = {10.1090/memo/1529}
}

@book{OOT25,
  author    = {Oh, Tadahiro and Okamoto, Mamoru and Tolomeo, Leonardo},
  title     = {Stochastic quantization of the {$\Phi^3_3$}-model},
  series    = {Mem. Eur. Math. Soc.},
  volume    = {16},
  publisher = {EMS Press},
  address   = {Berlin},
  year      = {2025},
  doi       = {10.4171/MEMS/16}
}

@article {OSeoT,
    AUTHOR = {Oh, Tadahiro and Seong, Kihoon and Tolomeo, Leonardo},
     TITLE = {A remark on {G}ibbs measures with log-correlated {G}aussian
              fields},
   JOURNAL = {Forum Math. Sigma},
  FJOURNAL = {Forum of Mathematics. Sigma},
    VOLUME = {12},
      YEAR = {2024},
     PAGES = {Paper No. e50, 40},
      ISSN = {2050-5094},
   MRCLASS = {60G60 (35L71 35Q53 35Q55 60G15 60H30 81T08)},
  MRNUMBER = {4728493},
MRREVIEWER = {Ou\ Zhao},
       DOI = {10.1017/fms.2024.28},
       URL = {https://doi.org/10.1017/fms.2024.28},
    eprint = {2012.06729},
}

@article{OST22,
  author  = {Oh, Tadahiro and Sosoe, Philippe and Tolomeo, Leonardo},
  title   = {Optimal integrability threshold for {Gibbs} measures associated with focusing {NLS} on the torus},
  journal = {Inventiones mathematicae},
  volume  = {227},
  number  = {3},
  pages   = {1323--1429},
  year    = {2022},
  doi     = {10.1007/s00222-021-01080-y}
}

@article {OTh,
    AUTHOR = {Oh, Tadahiro and Thomann, Laurent},
     TITLE = {A pedestrian approach to the invariant {G}ibbs measures for
              the 2-{$d$} defocusing nonlinear {S}chr\"odinger equations},
   JOURNAL = {Stoch. Partial Differ. Equ. Anal. Comput.},
  FJOURNAL = {Stochastics and Partial Differential Equations. Analysis and
              Computations},
    VOLUME = {6},
      YEAR = {2018},
    NUMBER = {3},
     PAGES = {397--445},
      ISSN = {2194-0401,2194-041X},
   MRCLASS = {35Q55 (35R01 58J65)},
  MRNUMBER = {3844655},
MRREVIEWER = {Gaetano\ Siciliano},
       DOI = {10.1007/s40072-018-0112-2},
       URL = {https://doi.org/10.1007/s40072-018-0112-2},
    eprint = {1509.02093},
}

@article {OWW14,
    AUTHOR = {Otto, Felix and Weber, Hendrik and Westdickenberg, Maria G.},
     TITLE = {Invariant measure of the stochastic {A}llen-{C}ahn equation:
              the regime of small noise and large system size},
   JOURNAL = {Electron. J. Probab.},
  FJOURNAL = {Electronic Journal of Probability},
    VOLUME = {19},
      YEAR = {2014},
     PAGES = {no. 23, 76},
      ISSN = {1083-6489},
   MRCLASS = {60H15 (37L40 60F10)},
  MRNUMBER = {3174835},
MRREVIEWER = {Meihua\ Yang},
       DOI = {10.1214/EJP.v19-2813},
       URL = {https://doi.org/10.1214/EJP.v19-2813},
    eprint = {1301.0408},
}

@book {PR00,
    AUTHOR = {Pacard, Frank and Rivi\`ere, Tristan},
     TITLE = {Linear and nonlinear aspects of vortices},
    SERIES = {Progress in Nonlinear Differential Equations and their
              Applications},
    VOLUME = {39},
      NOTE = {The Ginzburg-Landau model},
 PUBLISHER = {Birkh\"auser Boston, Inc., Boston, MA},
      YEAR = {2000},
     PAGES = {x+342},
      ISBN = {0-8176-4133-5},
   MRCLASS = {35J20 (35B25 35J60 35J65 58E50)},
  MRNUMBER = {1763040},
MRREVIEWER = {Marcel\ Oliver},
       DOI = {10.1007/978-1-4612-1386-4},
       URL = {https://doi.org/10.1007/978-1-4612-1386-4},
}

@article{PP24,
      title={Linearized dynamic stability for vortices of {G}inzburg--{L}andau evolutions}, 
      author={José M. Palacios and Fabio Pusateri},
      year={2024},
      journal={arXiv preprint},
      eprint={2409.04393},
      archivePrefix={arXiv},
      primaryClass={math.AP},
      url={https://arxiv.org/abs/2409.04393}, 
}

@book {RS78,
    AUTHOR = {Reed, Michael and Simon, Barry},
    TITLE = {Methods of modern mathematical physics. {IV}. {A}nalysis of operators},
    PUBLISHER = {Academic Press [Harcourt Brace Jovanovich Publishers]},
    ADDRESS = {New York},
    YEAR = {1978},
    PAGES = {xv+396},
    ISBN = {0-12-585004-2},
    MRCLASS = {47-02 (81.47)},
    MRNUMBER = {0493421 (58 \#12429c)},
}

@article {Rider,
    AUTHOR = {Rider, Brian C.},
     TITLE = {On the {$\infty$}-volume limit of the focusing cubic
              {S}chr\"odinger equation},
   JOURNAL = {Comm. Pure Appl. Math.},
  FJOURNAL = {Communications on Pure and Applied Mathematics},
    VOLUME = {55},
      YEAR = {2002},
    NUMBER = {10},
     PAGES = {1231--1248},
      ISSN = {0010-3640,1097-0312},
   MRCLASS = {82B05 (35Q55 60H25)},
  MRNUMBER = {1912096},
MRREVIEWER = {Kiyomasa\ Narita},
       DOI = {10.1002/cpa.10043},
       URL = {https://doi.org/10.1002/cpa.10043},
}

@article {RV07,
    AUTHOR = {Rider, Brian and Vir{\'a}g, B{\'a}lint},
     TITLE = {The noise in the circular law and the {G}aussian free field},
   JOURNAL = {Int. Math. Res. Not. IMRN},
  FJOURNAL = {International Mathematics Research Notices},
    VOLUME = {2007},
      YEAR = {2007},
    NUMBER = {2},
     PAGES = {Art. ID rnm006, 33},
      ISSN = {1073-7928},
   MRCLASS = {60F05 (82B05)},
  MRNUMBER = {2361453},
       DOI = {10.1093/imrn/rnm006},
       URL = {https://doi.org/10.1093/imrn/rnm006},
    eprint = {math/0606663},
}

@book {SS07,
    AUTHOR = {Sandier, Etienne and Serfaty, Sylvia},
     TITLE = {Vortices in the magnetic {G}inzburg-{L}andau model},
    SERIES = {Progress in Nonlinear Differential Equations and their
              Applications},
    VOLUME = {70},
 PUBLISHER = {Birkh\"auser Boston, Inc., Boston, MA},
      YEAR = {2007},
     PAGES = {xii+322},
      ISBN = {978-0-8176-4316-4; 0-8176-4316-8},
   MRCLASS = {82D55 (35B25 35B27 35J60 58E50 82-02)},
  MRNUMBER = {2279839},
MRREVIEWER = {Stanley\ A.\ Alama},
}

@article{SS24,
      title={Central limit theorem for the focusing $\Phi^4$-measure in the infinite volume limit}, 
      author={Kihoon Seong and Philippe Sosoe},
      year={2025},
      journal={arXiv preprint},
      eprint={2411.07840},
      archivePrefix={arXiv},
      primaryClass={math.PR},
      url={https://arxiv.org/abs/2411.07840}, 
}

@article{SSS25,
      title={Concentration and fluctuations of sine--{G}ordon measure around topological multi-soliton manifold}, 
      author={Kihoon Seong and Hao Shen and Philippe Sosoe},
      year={2026},
      journal={arXiv preprint},
      eprint={2512.23957},
      archivePrefix={arXiv},
      primaryClass={math.PR},
      url={https://arxiv.org/abs/2512.23957}, 
}

@article{Ser23,
    AUTHOR = {Serfaty, Sylvia},
    TITLE = {Gaussian fluctuations and free energy expansion for {Coulomb} gases at any temperature},
    JOURNAL = {Ann. Inst. Henri Poincar{\'e} Probab. Stat.},
    FJOURNAL = {Annales de l'Institut Henri Poincar{\'e}, Probabilit{\'e}s et Statistiques},
    VOLUME = {59},
    YEAR = {2023},
    NUMBER = {2},
    PAGES = {1074--1142},
    MRNUMBER = {4575026},
    DOI = {10.1214/22-AIHP1285},
    URL = {https://doi.org/10.1214/22-AIHP1285},
    eprint = {2003.11704},
}

@article {SHA,
    AUTHOR = {Shafrir, Itai},
     TITLE = {{$L^\infty$}-approximation for minimizers of the
              {G}inzburg-{L}andau functional},
   JOURNAL = {C. R. Acad. Sci. Paris S\'er. I Math.},
  FJOURNAL = {Comptes Rendus de l'Acad\'emie des Sciences. S\'erie I.
              Math\'ematique},
    VOLUME = {321},
      YEAR = {1995},
    NUMBER = {6},
     PAGES = {705--710},
      ISSN = {0764-4442},
   MRCLASS = {49J10 (58E05)},
  MRNUMBER = {1354710},
}

@book {Simon,
    AUTHOR = {Simon, Barry},
     TITLE = {Trace ideals and their applications},
    SERIES = {Mathematical Surveys and Monographs},
    VOLUME = {120},
   EDITION = {Second},
 PUBLISHER = {American Mathematical Society},
   ADDRESS = {Providence, RI},
      YEAR = {2005},
  MRNUMBER = {2154153},
}

@article {TW,
    AUTHOR = {Tolomeo, Leonardo and Weber, Hendrik},
     TITLE = {Phase transition for invariant measures of the focusing
              {S}chr\"odinger equation},
   JOURNAL = {Comm. Math. Phys.},
  FJOURNAL = {Communications in Mathematical Physics},
    VOLUME = {407},
      YEAR = {2026},
    NUMBER = {4},
     PAGES = {Paper No. 82, 55},
      ISSN = {0010-3616,1432-0916},
   MRCLASS = {35Q55 (81Q05)},
  MRNUMBER = {5049396},
       DOI = {10.1007/s00220-026-05586-5},
       URL = {https://doi.org/10.1007/s00220-026-05586-5},
    eprint = {2306.07697},
}

@article {Ust,
    AUTHOR = {{\"U}st{\"u}nel, A. S.},
     TITLE = {Variational calculation of {L}aplace transforms via entropy on
              {W}iener space and applications},
   JOURNAL = {J. Funct. Anal.},
  FJOURNAL = {Journal of Functional Analysis},
    VOLUME = {267},
      YEAR = {2014},
    NUMBER = {8},
     PAGES = {3058--3083},
      ISSN = {0022-1236,1096-0783},
   MRCLASS = {60H07 (49J55 58E50)},
  MRNUMBER = {3255483},
MRREVIEWER = {Shi\ Zan\ Fang},
       DOI = {10.1016/j.jfa.2014.07.006},
       URL = {https://doi.org/10.1016/j.jfa.2014.07.006},
    eprint = {1402.6576},
}

@article {WEB10,
    AUTHOR = {Weber, Hendrik},
     TITLE = {Sharp interface limit for invariant measures of a stochastic
              {A}llen-{C}ahn equation},
   JOURNAL = {Comm. Pure Appl. Math.},
  FJOURNAL = {Communications on Pure and Applied Mathematics},
    VOLUME = {63},
      YEAR = {2010},
    NUMBER = {8},
     PAGES = {1071--1109},
      ISSN = {0010-3640,1097-0312},
   MRCLASS = {82C24 (35Q40 35R60 37L40 37L55 60H15)},
  MRNUMBER = {2642385},
MRREVIEWER = {Enrico\ Valdinoci},
       DOI = {10.1002/cpa.20323},
       URL = {https://doi.org/10.1002/cpa.20323},
    eprint = {0908.2717},
}

@article {WX96,
    AUTHOR = {Weinstein, M. I. and Xin, J.},
     TITLE = {Dynamic stability of vortex solutions of {G}inzburg-{L}andau
              and nonlinear {S}chr\"odinger equations},
   JOURNAL = {Comm. Math. Phys.},
  FJOURNAL = {Communications in Mathematical Physics},
    VOLUME = {180},
      YEAR = {1996},
    NUMBER = {2},
     PAGES = {389--428},
      ISSN = {0010-3616,1432-0916},
   MRCLASS = {35Q55 (35B35 81Q05)},
  MRNUMBER = {1405957},
  doi = {10.1007/BF02099719},
MRREVIEWER = {R.\ G.\ Airapetyan},
       URL = {http://projecteuclid.org/euclid.cmp/1104287354},
}

@article {XZZ25,
    AUTHOR = {Xu, Weijun and Zhao, Wenhao and Zhou, Shuhan},
     TITLE = {Interface fluctuations for 1{D} stochastic {A}llen-{C}ahn
              equation revisited},
   JOURNAL = {Arch. Ration. Mech. Anal.},
  FJOURNAL = {Archive for Rational Mechanics and Analysis},
    VOLUME = {249},
      YEAR = {2025},
    NUMBER = {5},
     PAGES = {Paper No. 52, 68},
      ISSN = {0003-9527,1432-0673},
   MRCLASS = {35R60 (35C07 60H15)},
  MRNUMBER = {4947202},
       DOI = {10.1007/s00205-025-02121-z},
       URL = {https://doi.org/10.1007/s00205-025-02121-z},
    eprint = {2402.19070},
}
\bibliographystyle{Martin}

\end{document}